\documentclass[10pt]{amsart}
\usepackage[T1]{fontenc}
\usepackage{lmodern}
\usepackage[utf8]{inputenc}
\usepackage[british]{babel}
\usepackage[a4paper,margin=1in]{geometry}
\usepackage{amsmath,amssymb,amsthm,mathtools,mathrsfs}
\usepackage{microtype}
\usepackage{tikz-cd}
\usepackage{tikz}
\usetikzlibrary{patterns}
\usepackage{enumitem}
\usepackage{needspace}
\usepackage{xcolor}
\definecolor{midnightblue}{rgb}{0.00,0.40,0.58}
\usepackage[colorlinks=true,allcolors=midnightblue,linktocpage=true]{hyperref}
\hypersetup{pdftitle={Quantum Kirwan and shift operators},pdfauthor={Eduardo Gonzalez}}
\newtheorem{theorem}{Theorem}[section]
\newtheorem{proposition}[theorem]{Proposition}
\newtheorem{lemma}[theorem]{Lemma}
\newtheorem{corollary}[theorem]{Corollary}
\theoremstyle{definition}
\newtheorem{definition}[theorem]{Definition}
\newtheorem{example}[theorem]{Example}
\newtheorem{remark}[theorem]{Remark}
\setlist[enumerate]{itemsep=5pt,topsep=5pt}
\title{Quantum Kirwan and shift operators}
\author{Eduardo Gonz\'alez}
\date{8 December 2026}
\begin{document}
\begin{abstract}
The quantum Kirwan map relates the equivariant quantum cohomology of a smooth projective variety to the quantum cohomology of its GIT quotient. We prove that its linearisation turns the shift operator of a central cocharacter of the gauge group into multiplication by a Novikov monomial and intertwines, up to such a monomial, the shift operators of a commuting torus action on the variety and on its quotient. We also prove the corresponding relations in quantum K-theory.
\end{abstract}
\maketitle
\enlargethispage{5pt}

\section{Introduction}\label{s:introduction}

Let \(T\) be an algebraic torus acting on a smooth connected projective variety \(X\) over \(\mathbb{C}\), and let \(L\) be an ample \(T\)-linearised line bundle on \(X\). We let \(X^{\operatorname{ss}}\) and \(X^{\operatorname{s}}\) denote the loci of semistable and stable points of \(X\) with respect to \(L\), and we assume that these two loci agree and are non-empty \cite{MuFo-Ge94,Ki-Co84}. The \emph{GIT quotient} \(\mathcal{X}=[X^{\operatorname{ss}}/T]\) is then a proper Deligne-Mumford stack with finite stabilisers. We use its orbifold cohomology \cite{ChRu-A-04}, whose underlying vector space is the rational cohomology of the inertia stack \(I\mathcal{X}\).

Recall that the big quantum cohomology of \(X\) is a family of products \(*_\tau\) on the equivariant cohomology \(H_T^*(X)\), depending on a \emph{bulk parameter} \(\tau\), that is, on a cohomology class with formal coefficients (see Definition~\ref{def:big-products}). The \emph{quantum Kirwan map} \(\kappa_X^T\) of Woodward \cite{Wo-Qu15a,Wo-Qu15b,Wo-Qu15c} is a non-linear map from the equivariant quantum cohomology of \(X\) to the quantum cohomology of \(\mathcal{X}\), defined by virtual counts of stable affine gauged maps. It is a morphism of cohomological field theory algebras in the sense of Nguyen-Woodward-Ziltener \cite{NgWo-Mo09}, by \cite[Theorem 8.6]{Wo-Qu15c}. In particular, its linearisation \(D_\tau\kappa_X^T\) at \(\tau\) is a homomorphism from the quantum product \(*_\tau\) of \(X\) to the quantum product of \(\mathcal{X}\) at the bulk parameter \(\kappa_X^T(\tau)\). We refer to Ziltener \cite{Zi-Qu14} for the symplectic approach to this map, through the bubbling and Fredholm theory of vortices over the plane.

Affine gauged maps interpolate between the quotient stack \([X/T]\) and the GIT quotient \(\mathcal{X}\). An \emph{affine gauged map} consists of a nodal curve \(C\) of genus zero equipped with a \emph{scaling}, that is, a meromorphic one-form with a double pole at a root marking, together with a principal \(T\)-bundle over \(C\) and a section of the associated \(X\)-bundle. The stability condition requires the section to take values in the semistable locus where the scaling is infinite, and the bundle to be trivial on every component on which the scaling is zero. The multiplicative group acts on these maps by multiplying the scaling or, equivalently, by rotating the domain. We call it the \emph{rotation group}, and we denote it by \(\mathbb{C}_z^\times\), where \(z\) is its equivariant parameter. Taking equivariant virtual push-forwards with respect to this action gives an equivariant extension \(\widehat{\kappa}_X^T\) of the quantum Kirwan map. We let \(D_\tau\widehat{\kappa}_X^T\) denote the linearisation of this equivariant map at \(\tau\), and we let \(D_0\widehat{\kappa}_X^T\) denote its linearisation at the origin.

Shift operators were introduced by Okounkov-Pandharipande \cite{OkPa-Th10}, Braverman-Maulik-Okounkov \cite{BMO-Quantum10}, and Maulik-Okounkov \cite{MO-Quantum12}, and they are equivariant generalisations of Seidel's construction \cite{Se-pi97}. We recall them in the conventions of Iritani \cite[\S 3]{Ir-Sh17}. A cocharacter \(\eta:\mathbb{C}^\times\to T\) determines an \(X\)-bundle \(p:E_\eta(X)\to\mathbb{P}^1\), called the \emph{Seidel space} (Definition~\ref{def:seidel-space}), and we let \(X_0\) and \(X_\infty\) denote its fibres over \(0\) and \(\infty\). Counting sections of \(p\) defines a virtual correspondence from \(X_0\) to \(X_\infty\) \cite{Se-pi97,GoMa-Af23}. The rotation of the base lifts to \(E_\eta(X)\), and the action that it induces on \(X_\infty\) differs from the action on \(X_0\) by \(\eta\). Following \cite[Definition 3.9]{Ir-Sh17}, we undo this difference by a change of equivariant parameters. For a character \(\chi\) of \(T\), let \(\lambda_\chi\) denote the equivariant first Chern class of the corresponding one-dimensional representation, and let \(\langle\chi,\eta\rangle\) be the integer such that \(\chi(\eta(s))=s^{\langle\chi,\eta\rangle}\). If \(\widetilde{\mathbb{S}}_\eta(\tau)\) denotes the operator defined by the section correspondence with bulk parameter \(\tau\), then the \emph{shift operator} of \(\eta\) is
\[
\mathbb{S}_\eta(\tau)=\Phi_\eta^{-1}\circ\widetilde{\mathbb{S}}_\eta(\tau),
\qquad\text{where}\qquad
\Phi_\eta(\lambda_\chi)=\lambda_\chi+\langle\chi,\eta\rangle z.
\]
For non-zero \(\tau\), the section count uses a canonical lift of \(\tau\) to the Seidel space, which we recall in \S\ref{s:big-shift}.

In this paper, we show that the linearised quantum Kirwan map intertwines the shift operator of \(\eta\) with multiplication by a monomial in the Novikov variable, so that attaching sections of the Seidel space to affine gauged maps changes their count only by a shift of the degree.

To state the result, let \(q\) denote the Novikov variable. The shift operator is normalised by means of the \emph{minimal section class} \(\sigma_\eta^{\min}\) of \(E_\eta(X)\) \cite[\S 3.2 and Definition 3.9]{Ir-Sh17}. We let \(\delta_\eta\in H_2^T(X;\mathbb{Q})\) denote its \emph{gauged degree}, that is, the equivariant degree of a minimal section regarded as a map to the quotient stack \([X/T]\). Let \(\widehat{T}=\mathbb{C}_z^\times\times T\) be the extension by the rotation group.  We let \(\mathcal{QH}_{\widehat{T}}(X)\) and \(\mathcal{QH}_{\mathbb{C}^\times}(\mathcal{X})\) denote the Novikov completions of \(H_T^*(X)[z]\) and of \(H^*(I\mathcal{X};\mathbb{Q})[z]\) defined in \S\ref{s:coefficients} and in Definition~\ref{def:state-spaces}, in which the monomials \(q^{\pm\delta_\eta}\) make sense. At zero bulk, the shift operator becomes multiplication by \(q^{-\delta_\eta}\) after applying \(D_0\widehat{\kappa}_X^T\).

\Needspace{8\baselineskip}
\begin{theorem}\label{th:main}
Let \(X\), \(T\), and \(L\) be as above, and let \(\eta\) be a cocharacter of \(T\). Then, for every \(a\in\mathcal{QH}_{\widehat{T}}(X)\), we have
\begin{equation}\label{eq:main}
D_0\widehat{\kappa}_X^T\bigl(\mathbb{S}_\eta(0)(a)\bigr)
=q^{-\delta_\eta}D_0\widehat{\kappa}_X^T(a).
\end{equation}
The equality holds in \(\mathcal{QH}_{\mathbb{C}^\times}(\mathcal{X})\), without inverting the equivariant parameter \(z\).
\end{theorem}

The proof is geometric and does not use equivariant localisation. By adding extra marked points, the same argument works at a formal bulk parameter. The following theorem is proved as Theorem~\ref{thm:big-composition}, and it recovers Theorem~\ref{th:main} by setting \(\tau=0\).

\begin{theorem}\label{th:intro-big}
Let \(\tau_1,\ldots,\tau_\ell\in H_T^*(X)\) be classes of even degree, let \(t_1,\ldots,t_\ell\) be independent formal variables, and let \(\tau=\sum_{j=1}^{\ell}t_j\tau_j\). Then, for every cocharacter \(\eta\) of \(T\) and every \(a\in\mathcal{QH}_{\widehat{T}}(X)[[t_1,\ldots,t_\ell]]\), we have
\begin{equation}\label{eq:intro-big}
D_\tau\widehat{\kappa}_X^T\bigl(\mathbb{S}_\eta(\tau)(a)\bigr)
=q^{-\delta_\eta}D_\tau\widehat{\kappa}_X^T(a),
\end{equation}
where \(\mathbb{S}_\eta(\tau)\) is the big shift operator of Definition~\ref{def:big-shift}.
\end{theorem}

Setting \(z=0\) relates the bulk-deformed quantum products of \(X\) and of \(\mathcal{X}\) through Seidel elements. Under this specialisation \(D_\tau\widehat{\kappa}_X^T\) restricts to \(D_\tau\kappa_X^T\). Let \(1_X\) be the unit of \(H_T^*(X)\), and let \(s_\eta(\tau)=\mathbb{S}_\eta(\tau)(1_X)|_{z=0}\) be the \emph{Seidel element} of \(\eta\) at \(\tau\). In Corollary~\ref{cor:big-product} we show that
\[
D_\tau\kappa_X^T\bigl(s_\eta(\tau)*_\tau a\bigr)
=q^{-\delta_\eta}D_\tau\kappa_X^T(a).
\]
In particular, the class \(s_\eta(\tau)-q^{-\delta_\eta}1_X\) lies in the kernel of the linearised quantum Kirwan map \(D_\tau\kappa_X^T\). The bulk parameter \(\kappa_X^T(\tau)\) on the quotient can be non-zero even when \(\tau=0\).

The proofs adapt the degeneration argument of the author and Iritani \cite{GoIr-Se17}. One attaches a section of the Seidel space at the finite marking of an affine gauged map, and then one smooths the domain. To carry this out, we work inside the moduli space of affine gauged maps with target \(E_\eta(X)\), with one finite marking and one root marking, and we require the projection to \(\mathbb{P}^1\) to have degree one and to send the finite marking to \(0\) and the root marking to \(\infty\). Forgetting the principal bundle and the map to \(X\), and stabilising, leaves a scaled curve with a map of degree one to \(\mathbb{P}^1\). The moduli space \(B\) of these objects is a projective line. If \(c\) denotes its coordinate, then over \(c\in\mathbb{C}^\times\) the scaling is \(c\,dw\), where \(w\) is the affine coordinate on \(\mathbb P^1\).

The theorems follow by comparing the fibres of this family over \(c=1\) and over \(c=0\). Over \(c=1\), the identification \([E_\eta(X)/T]\cong[X/T]\times\mathbb{P}^1\) of Proposition~\ref{prop:product} turns the fibre into the moduli space of affine gauged maps to \(X\), at the cost of twisting the principal bundle by \(\eta\). Over \(c=0\), the domain has two parts. The part of degree one has zero scaling, so its bundle is trivial and it carries an ordinary section of the Seidel space, whilst the part containing the root marking is an affine gauged map to \(X_\infty\). Cutting at the node where the two parts meet gives the composition of the shift operator with the quantum Kirwan correspondence. To compute the virtual class over \(c=0\), we first determine the multiplicity of each branch on the stack of projected scaled domains. We then compare the obstruction theories after cutting at the corresponding node. With bulk insertions, the same cut determines which labelled markings lie on each side.

The same argument also applies to a connected reductive group when the cocharacter is central. Let \(G\) be a connected complex reductive group acting on \(X\), and let \(L\) be an ample \(G\)-linearised line bundle on \(X\) for which the stable and the semistable loci for the action of \(G\) agree and are non-empty. We let \(\mathcal{X}_G\) denote the GIT quotient of \(X\) by \(G\), and we let \(\widehat{G}=\mathbb{C}_z^\times\times G\). The quantum Kirwan map \(\kappa_X^G\) of Woodward is defined in this generality, and its rotation-equivariant extension \(\widehat{\kappa}_X^G\) is defined by taking equivariant virtual counts. Let \(\eta\) be a cocharacter of the centre of \(G\). Since \(\eta\) commutes with \(G\), the group \(\widehat{G}\) acts on the Seidel space \(E_\eta(X)\), and the definitions above give a shift operator \(\mathbb{S}^G_\eta(\tau)\) on the Novikov completion \(\mathcal{QH}_{\widehat{G}}(X)\) of \(H_G^*(X)[z]\), together with the gauged degree \(\delta_\eta\in H_2^G(X;\mathbb{Q})\) of the minimal section class. The following theorem is proved as Theorem~\ref{thm:central}.

\begin{theorem}\label{th:intro-central}
Let \(G\), \(X\), and \(L\) be as above, let \(\eta\) be a cocharacter of the centre of \(G\), and let \(\tau=\sum_{j=1}^{\ell}t_j\tau_j\), where \(\tau_1,\ldots,\tau_\ell\in H_G^*(X)\) are classes of even degree. Then, for every \(a\in\mathcal{QH}_{\widehat{G}}(X)[[t_1,\ldots,t_\ell]]\), we have
\begin{equation}\label{eq:intro-central}
D_\tau\widehat{\kappa}_X^G\bigl(\mathbb{S}^G_\eta(\tau)(a)\bigr)
=q^{-\delta_\eta}D_\tau\widehat{\kappa}_X^G(a).
\end{equation}
\end{theorem}

The proof is the same as for a torus. Since \(\eta\) is central, the group \(G\) acts on the Seidel space, and a principal \(G\)-bundle can be twisted by a principal bundle for the centre. The argument then applies with minor changes, which we describe in \S\ref{s:central}. At \(z=0\) we find again that the linearised quantum Kirwan map sends the Seidel element of \(\eta\) to \(q^{-\delta_\eta}\) times the unit (Corollary~\ref{cor:central-seidel}).

The cobordism has a third distinguished fibre, over \(c=\infty\), in which the component of degree one has infinite scaling. Comparing it with the fibre over \(c=0\) gives a relation for torus actions which are not part of the gauge group \(T\). Let \(T'\) be a second torus acting on \(X\) and on \(L\), and suppose that its action commutes with that of \(T\). A cocharacter \(\eta\) of \(T'\) induces an action \(\bar\eta\) of \(\mathbb{C}^\times\) on the quotient, which in this context we denote by \(Y=\mathcal{X}\). There is a corresponding Seidel space of \(Y\), and counting its twisted sections defines a shift operator \(\mathbb{S}^Y_{\bar\eta}\) on the quantum cohomology of \(Y\) (Definition~\ref{def:quotient-shift}). Let \(\mathbb{S}^X_\eta\) denote the shift operator of \(\eta\) on \(X\), in which we keep the equivariance for \(T\times T'\). In Theorem~\ref{thm:residual-shift} we show that, for every bulk parameter \(\tau\) and every class \(a\),
\[
D_\tau\widehat{\kappa}_X^T\bigl(\mathbb{S}^X_\eta(\tau)(a)\bigr)
=q^{\Delta_\eta}\,\mathbb{S}^Y_{\bar\eta}\bigl(\widehat{\kappa}_X^T(\tau)\bigr)\bigl(D_\tau\widehat{\kappa}_X^T(a)\bigr),
\]
where \(\Delta_\eta\in H_2^T(X;\mathbb{Q})\) is the difference between the reference section classes of the two Seidel spaces (see \eqref{eq:residual-reference}). Over \(c=\infty\) the section of the Seidel space of \(Y\) is attached to an affine gauged map at the distinguished marking, which gives the linearised quantum Kirwan map, and to further affine gauged maps at moving points, which give the bulk parameter \(\widehat{\kappa}_X^T(\tau)\) of the quotient. For a cocharacter of the gauge torus the induced action on \(Y\) is trivial and \(\Delta_\eta=-\delta_\eta\), in agreement with Theorem~\ref{th:intro-big}.

In \S\ref{s:quantum-k} we prove the corresponding relations in quantum \(K\)-theory, for the quantum Kirwan map of our joint work with Woodward \cite{GoWo-Qu22}. The argument follows the same cobordism, with virtual structure sheaves in place of virtual fundamental classes. The structure sheaf of the fibre over \(c=0\) is not the sum of the structure sheaves of its boundary branches. Already at a domain with two cutting nodes, the two branches contribute their structure sheaves, and their intersection contributes its structure sheaf with a minus sign. Summing these contributions over the chains of cutting nodes produces the inverse of the quantum metric of \(X\), which is therefore part of the definition of the shift operator in quantum \(K\)-theory (Definition~\ref{def:k-shift}). The quantum metric of the quotient also enters, at the root marking, through the Maurer-Cartan map of \cite{GoWo-Qu22}. With these conventions, the linearised quantum Kirwan map in quantum \(K\)-theory sends the shift operator of a central cocharacter of the gauge group to the multiplication by \(q^{-\delta_\eta}\) (Theorem~\ref{thm:gauge-quantum-k}). For a free torus quotient, Theorem~\ref{thm:k-residual} gives the analogue of the relation for a commuting torus action, keeping the rotation character. Its proof uses the localised adiabatic limit theorem \cite[Theorem~5.4]{GoWo-Qu22} and a count of gauged graphs with two marked points.

The relation for a commuting torus action also holds for some targets which are not projective. In \S\ref{s:toric-shifts} we consider a representation of \(T\) whose quotient is a smooth toric variety, with the torus of the coordinates in the role of \(T'\). We prove the properness which is needed for the cobordism (Proposition~\ref{prop:toric-seidel-properness}), and we obtain the relation of Theorem~\ref{thm:residual-shift} for the cocharacters with non-negative weights on the coordinates (Theorem~\ref{thm:toric-lift-comparison}). For a smooth projective toric variety, the shift operators of the gauge cocharacters then give the quantum Stanley-Reisner relations (Proposition~\ref{prop:toric-shift-binomials}), which were shown in \cite[Proposition~3.5]{GoWo-To19} to lie in the kernel of the linearised quantum Kirwan map, and the rotations of the coordinates show that the quantum Kirwan map satisfies the differential equations of Iritani \cite[Theorem~1.3]{Ir-Sh17} for the toric mirror map. In \S\ref{s:toric-quantum-k} we prove the corresponding statements in quantum \(K\)-theory, where the relations are the quantum \(K\)-theoretic Stanley-Reisner relations of \cite[Proposition~4.1]{GoWo-Qu22}.

This paper grew out of the quantum GIT programme of Teleman \cite{Te-Ga14,Te-Ro21} and Pomerleano-Teleman \cite{PoTe-Qu26}, and out of conversations about it. For a compact equivariantly monotone Hamiltonian manifold with the anticanonical linearisation, Pomerleano-Teleman state an identification of the quantum cohomology of a free reduction by base change along the augmentation of the equivariant homology of the based loop group, which for a torus sends each cocharacter to the unit. They outline the additive comparison and use a Lagrangian correspondence for the multiplicative structure, and they discuss the expected factorisation of the map of Woodward \cite[Theorem~1 and Remark~1.5(iv)--(v)]{PoTe-Qu26}. We work instead with the individual operators defined by the affine gauged maps of Woodward, keeping the rotation parameter and the formal bulk insertions, and we identify the reference degree, also when the quotient is an orbifold. Iritani \cite[Theorems~1.2 and~1.3]{Ir-Sh17} uses the shift operators of toric divisors to derive the differential equations of the toric mirror theorem, and in \cite{Ir-Fo25} he relates the behaviour under reduction to Fourier duality. The degeneration of \cite{GoIr-Se17} compares disc counts with section counts in a Seidel space, whereas here the component attached to the section is an affine gauged map. For computations of Seidel elements of Hamiltonian circle actions on toric manifolds, see McDuff-Tolman \cite{McTo-Ha06}.

The paper is organised as follows. In \S\ref{s:bundles} we fix our conventions for torus bundles, gauged maps, Novikov coefficients, and virtual correspondences. In \S\ref{s:seidel} we recall the Seidel space and the shift operator, and in \S\ref{s:affine} we recall affine gauged maps and the quantum Kirwan map. In \S\ref{s:product} we identify the quotient of the Seidel space by \(T\) with \([X/T]\times\mathbb{P}^1\). In \S\ref{s:comparison} we construct the cobordism and study its fibres over \(c=1\) and \(c=0\), and in \S\ref{s:proof} we prove Theorem~\ref{th:main} and recover the small quantum relation of a projective space. In \S\ref{s:big-shift} we treat the bulk deformation, prove Theorem~\ref{th:intro-big}, and compute the shift operator at a bulk parameter given by a character. In \S\ref{s:central} we explain the changes which are needed for a central cocharacter of a connected reductive group, and we prove Theorem~\ref{th:intro-central}. In \S\ref{s:end-fibres} we compare the fibres over \(c=0\) and \(c=\infty\) for a torus action which commutes with the gauge torus, and we prove the relation between the shift operators of \(X\) and of the quotient. In \S\ref{s:toric-shifts} we extend this relation to a representation whose quotient is a smooth toric variety, and we recover the quantum Stanley-Reisner relations and the differential equations of the toric mirror map. In \S\ref{s:quantum-k} we prove the relations in quantum \(K\)-theory, and in \S\ref{s:toric-quantum-k} we treat the smooth toric quotients in quantum \(K\)-theory.

\subsection*{Acknowledgements}

The author thanks Chris Woodward and Davesh Maulik for helpful discussions, and owes a special debt of gratitude to Dan Pomerleano for many illuminating discussions on the subject.

\subsection*{Use of AI}
The author used AI to prepare TikZ diagrams from a hand-drawn figure, to edit the text, and to check references. AI was also used to assist with typo and grammar corrections, mathematical revisions, including the orbifold convention, merging several drafts including the quantum \(K\)-theoretic counterpart and some computations in the examples.

\section{Bundles and gauged maps}\label{s:bundles}

The sign of the reference degree \(\delta_\eta\) depends on our convention for the line bundle associated with a character, which we fix in Definition~\ref{def:associated}.

\subsection{Torus bundles}

Let \(T\cong(\mathbb{C}^\times)^r\) be a torus of rank \(r\geq0\). Its \emph{character lattice} and its \emph{cocharacter lattice} are the groups of homomorphisms
\[
\mathcal{X}^*(T)=\operatorname{Hom}(T,\mathbb{C}^\times),
\qquad
\mathcal{X}_*(T)=\operatorname{Hom}(\mathbb{C}^\times,T).
\]
They carry the integral pairing \(\langle\chi,\eta\rangle\) determined by the composition
\[
\chi\circ\eta:\mathbb{C}^\times\longrightarrow\mathbb{C}^\times,
\qquad s\longmapsto s^{\langle\chi,\eta\rangle}.
\]
A character \(\chi\) defines the one-dimensional representation \(\mathbb{C}_\chi\) of \(T\), on which \(t\in T\) acts by \(t\cdot v=\chi(t)v\).

We work with principal bundles in the algebraic category, which are locally trivial in the faithfully flat topology. A right \emph{principal bundle} with structure group \(T\), or \(T\)-torsor, over a scheme \(S\) is a scheme \(P\to S\) with a right action of \(T\), together with a faithfully flat cover \(S'\to S\) of finite presentation over which there is a \(T\)-equivariant isomorphism
\[
P\times_SS'\cong S'\times T,
\qquad (s,t)\cdot t'=(s,tt').
\]
We also say that \(P\) is a principal \(T\)-bundle. For a principal \(T\)-bundle \(P\to C\) on a family of curves \(C\to S\) with a section \(a:S\to C\), a \emph{framing} of \(P\) at \(a\) is a \(T\)-equivariant isomorphism
\[
\theta_a:a^*P\xrightarrow{\ \cong\ }S\times T.
\]
We use the following convention for associated bundles and for the degree of a principal bundle on a curve.

\begin{definition}\label{def:associated}
Let \(P\to S\) be a right principal \(T\)-bundle and let \(Y\) be a left \(T\)-variety. The \emph{associated bundle} with fibre \(Y\) is
\[
P(Y)=(P\times Y)/T\longrightarrow S,
\qquad (p,y)\cdot t=(pt,t^{-1}y).
\]
In particular, a character \(\chi\) gives the associated line bundle \(P(\mathbb{C}_\chi)\). If \(S=C\) is a projective curve, the \emph{degree} of \(P\) is the homomorphism
\[
\deg(P):\mathcal{X}^*(T)\longrightarrow\mathbb{Z},
\qquad \langle\chi,\deg(P)\rangle=\deg P(\mathbb{C}_\chi),
\]
which we regard as an element of \(\mathcal{X}_*(T)\) by means of the pairing between characters and cocharacters.
\end{definition}

For \(T=(\mathbb{C}^\times)^r\), a principal \(T\)-bundle is the same as an \(r\)-tuple of line bundles, obtained from the coordinate characters. A line bundle on \(\mathbb{P}^1\) is determined up to isomorphism by its degree, so \(\deg(P)\in\mathcal{X}_*(T)\) determines the isomorphism class of a principal \(T\)-bundle \(P\) on \(\mathbb{P}^1\). On a twisted curve the same definition gives rational degrees, because of the stacky points.

\subsection{Tensor products and extension of structure group}

Since \(T\) is commutative, principal \(T\)-bundles can be tensored, and a line bundle can be turned into a principal \(T\)-bundle by means of a cocharacter.

\begin{definition}\label{def:tensor}
Let \(P\) and \(Q\) be principal \(T\)-bundles over \(S\). Their \emph{tensor product} is
\[
P\otimes Q=(P\times_SQ)/T,
\qquad (p,q)\cdot t=(pt,qt^{-1}).
\]
It is a principal \(T\)-bundle over \(S\) for the residual right action
\[
[p,q]\cdot t'=[pt',q]=[p,qt'].
\]
Let \(A\to S\) be a line bundle, and let \(A^\times=A\setminus0_S\) denote the complement of its zero section. For a cocharacter \(\eta\), the \emph{extension of structure group} of \(A^\times\) by \(\eta\) is the principal \(T\)-bundle
\[
A^\times\times_\eta T=(A^\times\times T)/\mathbb{C}^\times,
\qquad (a,t)\cdot s=(as,\eta(s)^{-1}t).
\]
\end{definition}

The following standard lemma computes the associated line bundles and the degrees of both constructions.

\begin{lemma}\label{lem:tensor}
Let \(P\), \(Q\), \(A\), and \(\eta\) be as in Definition~\ref{def:tensor}. For every character \(\chi\), there are natural isomorphisms
\[
\begin{aligned}
(P\otimes Q)(\mathbb{C}_\chi)
&\cong P(\mathbb{C}_\chi)\otimes Q(\mathbb{C}_\chi),\\
(A^\times\times_\eta T)(\mathbb{C}_\chi)
&\cong A^{\otimes\langle\chi,\eta\rangle}.
\end{aligned}
\]
If \(S\) is a projective curve, then \(\deg(P\otimes Q)=\deg(P)+\deg(Q)\) and \(\deg(A^\times\times_\eta T)=(\deg A)\eta\).
\end{lemma}
\begin{proof}
On a common trivialising cover, let \(g_{ij}\) and \(h_{ij}\) be the transition functions of \(P\) and \(Q\). The transition functions of the associated character line of \(P\otimes Q\) are \(\chi(g_{ij}h_{ij})=\chi(g_{ij})\chi(h_{ij})\). If \(a_{ij}\) are the transition functions of \(A\), those of the second character line are \(\chi(\eta(a_{ij}))=a_{ij}^{\langle\chi,\eta\rangle}\). This gives the two isomorphisms, and taking degrees gives both identities.
\end{proof}

Inverting the transition functions of a principal \(T\)-bundle \(P\) gives the \emph{inverse bundle} \(P^{-1}\), for which \(P\otimes P^{-1}\) is trivial, so tensoring with a fixed principal \(T\)-bundle is an equivalence of the category of principal \(T\)-bundles over \(S\) with itself. This operation does not extend to sections of the associated bundles (see Proposition~\ref{prop:product}).

\subsection{Gauged maps}

We recall the definition of a quotient stack, since we shall need explicit identifications of quotient stacks and of moduli spaces later.

\begin{definition}\label{def:quotient-stack}
Let \(Y\) be a \(T\)-variety. The \emph{quotient stack} \([Y/T]\) assigns to a scheme \(S\) the groupoid whose objects are the pairs \((P,u)\) consisting of a principal \(T\)-bundle \(P\to S\) and a section \(u:S\to P(Y)\). A morphism \((P,u)\to(P',u')\) is a \(T\)-equivariant isomorphism \(\varphi:P\to P'\) over \(S\) such that \(\varphi_Y\circ u=u'\), where \(\varphi_Y:P(Y)\to P'(Y)\) is the induced map. A base change \(f:S'\to S\) sends \((P,u)\) to \((f^*P,f^*u)\).
\end{definition}

From now on \(X\) is a smooth projective \(T\)-variety with a linearisation \(L\to X\), as in the introduction. A \emph{gauged map} with target \(X\) is a map from a curve \(C\) to \([X/T]\), that is, a pair
\[
v:C\longrightarrow[X/T]
\quad\longleftrightarrow\quad
(P\to C,\ u:C\longrightarrow P(X)).
\]
Its isomorphisms are the isomorphisms of bundles \(\varphi\) of Definition~\ref{def:quotient-stack}.

The quotient \([X/T]\) is an Artin stack. Points of \(X^{\operatorname{s}}\) have finite stabilisers, so \(\mathcal{X}=[X^{\operatorname{ss}}/T]\) is a Deligne-Mumford stack. Forgetting the section gives a morphism to the \emph{classifying stack} \(BT=[\mathrm{pt}/T]\), which we denote by
\begin{equation}\label{eq:classif}
\varrho:[X/T]\longrightarrow BT,\qquad (P,u)\longmapsto P.
\end{equation}
For a contractible space \(ET\) with a free action of \(T\), the equivariant cohomology and homology of \(X\) are
\[
H_T^*(X)=H^*([X/T])=H^*(ET\times_TX;\mathbb{Q}),
\qquad
H_*^T(X)=H_*([X/T])=H_*(ET\times_TX;\mathbb{Q}).
\]

\subsection{Degrees and the Novikov ring}\label{s:coefficients}

The \emph{gauged degree} of a gauged map \(v:C\to[X/T]\) from a proper curve \(C\) is the class \(d=v_*[C]\in H_2^T(X)\). We let \(\iota:H_2(X)\to H_2^T(X)\) be the map induced by the inclusion of a fibre of \(ET\times_TX\to BT\), and we let \(\varrho_*\) be the map induced by \eqref{eq:classif}. Then we have
\[
H_2(X)\xrightarrow{\ \iota\ }H_2^T(X)
\xrightarrow{\ \varrho_*\ }H_2(BT),
\qquad \varrho_*d=\deg(P),\qquad \varrho_*\iota(\beta)=0,
\]
where we use the identification \(H_2(BT;\mathbb{Q})\cong\mathcal{X}_*(T)\otimes\mathbb{Q}\) given by the degrees of the line bundles associated with characters.

We call a class \(\beta\in H_2(X)\) an \emph{ordinary class} and a class \(d\in H_2^T(X)\) a \emph{gauged class}, since these are the degrees of stable maps to \(X\) and of gauged maps to \([X/T]\) respectively. Equivariant Gromov-Witten theory of \(X\) counts maps of ordinary degree \(\beta\), whereas in the gauged theory the principal bundle is allowed to vary, and one obtains gauged degrees \(d\). When both kinds of degree appear in the same generating series, we regard the ordinary degrees as gauged degrees via \(\iota\), without choosing a splitting of the equivariant homology.

Let \(\jmath:\mathcal{X}\hookrightarrow[X/T]\) be the inclusion. We use gauged Novikov coefficients for the quotient product \cite[\S 8.2]{Wo-Qu15c}, so a quotient curve of degree \(\gamma\) contributes \(q^{\jmath_*\gamma}\). We fix an additive subgroup \(\Gamma\subset H_2^T(X;\mathbb{Q})\) which contains the degrees of all affine gauged maps (see \S\ref{s:affine}), the ordinary degrees \(\iota(\beta)\), the quotient degrees \(\jmath_*\gamma\), and the reference degrees \(\delta_\eta\) of Definition~\ref{def:delta} below. The \emph{energy} of \(d\in\Gamma\) is \(\omega(d)=\langle c_1^T(L),d\rangle\), which depends on the chosen linearisation \(L\). The \emph{Novikov ring} is the set of formal sums
\begin{equation}\label{eq:novikov}
\Lambda=\left\{\sum_{d\in\Gamma}c_dq^d:
\#\{d:c_d\ne0,\ \omega(d)<E\}<\infty
\text{ for every }E\in\mathbb{R}\right\}
\end{equation}
with rational coefficients \(c_d\), with the multiplication determined by \(q^dq^{d'}=q^{d+d'}\).

For \(F=\sum_dc_dq^d\in\Lambda\), we let \(\operatorname{supp}(F)=\{d:c_d\ne0\}\) denote its support. The condition in \eqref{eq:novikov} says that \(\Lambda\) is the completion of the group algebra \(\mathbb{Q}[\Gamma]\) with respect to the energy filtration. Indeed, for every \(E\in\mathbb{R}\) the truncation
\[
F_{<E}=\sum_{\omega(d)<E}c_dq^d
\]
is a finite sum, and these truncations converge to \(F\) as \(E\to+\infty\) in the topology defined by the energy filtration. Since \(\Gamma\) is a group, every monomial \(q^\gamma\) is invertible in \(\mathbb{Q}[\Gamma]\), and hence in \(\Lambda\), with inverse \(q^{-\gamma}\). Multiplication by \(q^\gamma\) shifts supports and energies, that is,
\[
\operatorname{supp}(q^\gamma F)=\gamma+\operatorname{supp}(F),
\qquad
\omega(d+\gamma)=\omega(d)+\omega(\gamma).
\]

\begin{remark}\label{rem:energy}
Energies of stable affine gauged maps are non-negative, and the energy vanishes only if the bundle and the section are trivialisable on every component of the domain \cite[Proposition 7.3]{GoSo-Pr17}. The non-zero energies are bounded below by a positive constant \cite[Corollary 7.4]{GoSo-Pr17}, and below any energy bound only finitely many degrees have non-empty moduli spaces, since the union of the moduli spaces below the bound is of finite type \cite[Theorem 1.1 and Corollary 9.2]{GoSo-Pr17}. With our choice of coefficients, it follows that all the generating series below are well defined. Lemma~\ref{lem:polarisation} describes how the energy changes under the twist by the Seidel space.
\end{remark}

We shall also consider an extra action of the multiplicative group on moduli spaces. Let \(\widehat{T}=\mathbb{C}_z^\times\times T\). We call \(T\) the \emph{gauge torus} and \(\mathbb{C}_z^\times\) the \emph{rotation group}. We let \(\mathbb{C}_m\) denote the representation of \(\mathbb{C}_z^\times\) of weight \(m\in\mathbb{Z}\), we let \(z=c_1^{\mathbb{C}_z^\times}(\mathbb{C}_1)\) be the equivariant first Chern class of the representation of weight one, and we let \(\lambda_\chi=c_1^T(\mathbb{C}_\chi)\) for a character \(\chi\). For \(f\in H^*(B\widehat{T})\), the expression \(f(\lambda-\eta z,z)\) denotes the result of the substitution \(\lambda_\chi\mapsto\lambda_\chi-\langle\chi,\eta\rangle z\) for all characters \(\chi\), and \(f(\lambda+\eta z,z)\) denotes the result of the inverse substitution. The rotation group commutes with the gauge torus, so its action on a \(\widehat{T}\)-variety descends to the quotient by \(T\).

\subsection{Refined pull-backs and virtual classes}\label{ss:vir}

We take virtual fundamental classes, refined intersections, and rational equivalences in Chow groups with rational coefficients, equivariantly when a group acts. For cohomological insertions we first apply the cycle class map to Borel-Moore homology. In particular, the insertions may be arbitrary cohomology classes.

A \emph{two-term perfect complex} on a stack \(M\) is a complex \(E^\bullet=[E^{-1}\to E^0]\) in degrees \(-1\) and \(0\) which is locally represented by vector bundles. A \emph{relative perfect obstruction theory} for a morphism \(M\to B\) is a morphism
\[
\phi:E^\bullet\longrightarrow L_{M/B}
\]
to the relative cotangent complex \(L_{M/B}\) such that \(h^0(\phi)\) is an isomorphism and \(h^{-1}(\phi)\) is surjective. The dual complex \((E^\bullet)^\vee\) gives the relative deformation and obstruction spaces in degrees \(0\) and \(1\). Over a pure-dimensional base \(B\), the associated virtual pull-back of \([B]\) gives the \emph{virtual fundamental class} \([M]^{\mathrm{vir}}\in A_{\operatorname{vdim}M}(M)_{\mathbb Q}\) \cite[\S\S 5 and 7]{BeFa-Th97}, \cite{Ma-Vi12}. Its \emph{virtual dimension} is
\[
\operatorname{vdim}M
=\dim B+\operatorname{rk}E^0-\operatorname{rk}E^{-1}.
\]

Let \(i:Z\hookrightarrow B\) be a regular embedding of codimension \(r\), let \(M\to B\) be a morphism, and let \(M_Z=M\times_BZ\). The fibre diagram
\[
\begin{tikzcd}[column sep=large]
M_Z \arrow[r,"j"] \arrow[d] & M \arrow[d]\\
Z \arrow[r,"i"] & B
\end{tikzcd}
\]
induces the \emph{refined pull-back}
\[
i^!:A_k(M)_{\mathbb Q}\longrightarrow A_{k-r}(M_Z)_{\mathbb Q}
\]
of \cite[\S 6.2]{Fu-In98}. The map \(j\) need not be a regular embedding. When \(Z\) is a Cartier divisor and \(\alpha\in A_*(M)_{\mathbb Q}\), we have the refined intersection formula
\[
j_*i^!\alpha=c_1(\mathcal{O}_B(Z)|_M)\cap\alpha.
\]
We use the formula in this form when a whole component of a moduli space lies over a special value of a parameter.

All the operators in this paper are defined by virtual correspondences, in the following sense.

\begin{definition}\label{def:correspondence}
Let \(Y_1\) and \(Y_2\) be smooth varieties. A \emph{virtual correspondence} from \(Y_1\) to \(Y_2\) is a diagram
\[
Y_1\xleftarrow{\ e_1\ }M\xrightarrow{\ e_2\ }Y_2,
\]
where \(M\) is a stack equipped with a virtual fundamental class \([M]^{\mathrm{vir}}\) and \(e_2\) is proper. It induces the map
\[
H^*(Y_1)\longrightarrow H^*(Y_2),\qquad
a\longmapsto
\operatorname{PD}_{Y_2}^{-1}
\left((e_2)_*(e_1^*a\cap[M]^{\mathrm{vir}})\right)
\]
in cohomology, where \(\operatorname{PD}_{Y_2}:H^*(Y_2)\to H_*(Y_2)\) denotes Poincar\'e duality, with its usual shift of degree.
\end{definition}

When a group acts on a virtual correspondence, we use the equivariant versions of these operations \cite{GrPa-Lo99}. Two virtual correspondences are composed by matching the evaluations to the intermediate variety, that is,
\[
\bigl(Y_1\xleftarrow{\ e_1\ }M\xrightarrow{\ e_2\ }Y\bigr)\circ
\bigl(Y\xleftarrow{\ f_1\ }N\xrightarrow{\ f_2\ }Y_2\bigr)
=\bigl(Y_1\xleftarrow{\ e_1\ }M\times_YN\xrightarrow{\ f_2\ }Y_2\bigr).
\]
The diagonal \(\Delta_Y:Y\to Y\times Y\) is a regular embedding, so the fibre diagram
\[
\begin{tikzcd}[column sep=large]
M\times_YN \arrow[d] \arrow[r]&
M\times N \arrow[d,"{(e_2,f_1)}"]\\
Y \arrow[r,"\Delta_Y"'] &
Y\times Y
\end{tikzcd}
\]
equips \(M\times_YN\) with the virtual class \(\Delta_Y^!([M]^{\mathrm{vir}}\boxtimes[N]^{\mathrm{vir}})\), where \(\boxtimes\) denotes the exterior product.

In \S\ref{ss:zero-fibre} the intermediate evaluation of one of the two correspondences takes values in a quotient stack, and the correspondences are composed after the choice of a framing. The following lemma describes the composition in this situation.

\begin{lemma}\label{lem:framed-composition}
Let \(Y_1\) and \(Y\) be smooth \(T\)-varieties, and let \(Y_1\xleftarrow{\ f_1\ }N\xrightarrow{\ f_2\ }Y\) be a \(T\)-equivariant virtual correspondence. Let \(A\) be a stack equipped with a virtual fundamental class and with a morphism \(e:A\to[Y/T]\), let \(A^{\mathrm{fr}}=A\times_{[Y/T]}Y\) be the induced principal \(T\)-bundle over \(A\), and let \(e^{\mathrm{fr}}:A^{\mathrm{fr}}\to Y\) be the equivariant map which lifts \(e\). We equip the quotient
\[
\mathcal{G}=\left[\left(A^{\mathrm{fr}}\times_YN\right)/T\right]\cong A\times_{[Y/T]}[N/T]
\]
by the diagonal action of \(T\) with the virtual class obtained by descent from \(\Delta_Y^!([A^{\mathrm{fr}}]^{\mathrm{vir}}\boxtimes[N]^{\mathrm{vir}})\), where \([A^{\mathrm{fr}}]^{\mathrm{vir}}\) is the pull-back of \([A]^{\mathrm{vir}}\), and we let \(\operatorname{pr}_A:\mathcal{G}\to A\) and \(\operatorname{pr}_N:\mathcal{G}\to[N/T]\) denote the two projections. Then, for every \(a\in H_T^*(Y_1)\), we have
\[
(\operatorname{pr}_A)_*\bigl(\operatorname{pr}_N^*f_1^*a\cap[\mathcal{G}]^{\mathrm{vir}}\bigr)
=e^*\operatorname{PD}_Y^{-1}\bigl((f_2)_*(f_1^*a\cap[N]^{\mathrm{vir}})\bigr)\cap[A]^{\mathrm{vir}},
\]
where \(\operatorname{PD}_Y^{-1}((f_2)_*(f_1^*a\cap[N]^{\mathrm{vir}}))\in H_T^*(Y)\) is the image of \(a\) under the map induced by the correspondence. If a further group acts on these data and commutes with \(T\), then the identity holds equivariantly for that group.
\end{lemma}
\begin{proof}
We argue on the framed spaces, on which \(T\) acts, and we descend at the end. The projection \(A^{\mathrm{fr}}\times_YN\to A^{\mathrm{fr}}\) is the base change of \(f_2\), so it is proper. Since proper push-forward commutes with refined pull-back \cite[Theorem 6.2(a)]{Fu-In98}, the push-forward of \(f_1^*a\cap\Delta_Y^!([A^{\mathrm{fr}}]^{\mathrm{vir}}\boxtimes[N]^{\mathrm{vir}})\) to \(A^{\mathrm{fr}}\) is the refined pull-back along \(\Delta_Y\) of the class \([A^{\mathrm{fr}}]^{\mathrm{vir}}\boxtimes(f_2)_*(f_1^*a\cap[N]^{\mathrm{vir}})\) on \(A^{\mathrm{fr}}\times Y\). The second factor of this class is the Poincar\'e dual of the class \(b=\operatorname{PD}_Y^{-1}((f_2)_*(f_1^*a\cap[N]^{\mathrm{vir}}))\). The fibre product of \(A^{\mathrm{fr}}\times Y\) with the diagonal is the graph of \(e^{\mathrm{fr}}\), and the refined pull-back of \([A^{\mathrm{fr}}]^{\mathrm{vir}}\boxtimes(b\cap[Y])\) is \((e^{\mathrm{fr}})^*b\cap[A^{\mathrm{fr}}]^{\mathrm{vir}}\). All these classes are \(T\)-equivariant, and descending along the principal \(T\)-bundle \(A^{\mathrm{fr}}\to A\) gives the stated identity. The same operations can be performed equivariantly for a group which commutes with \(T\).
\end{proof}

Pushing forward along a proper morphism from \(A\) then gives the composition of the two correspondences. In \S\ref{ss:zero-fibre} this morphism is the evaluation at the root marking, and we use the normalised push-forward of Definition~\ref{def:orbifold-pushforward} below.

\subsection{Stable maps and quantum products}

For a class \(\beta\in H_2(X)\), let \(\overline{\mathcal{M}}_{0,n}(X,\beta)\) denote the moduli space of stable maps to \(X\) of genus zero and class \(\beta\) with \(n\) markings. We let \(\pi\), \(\zeta_i\), and \(u\) denote the universal curve, the universal markings, and the universal map,
\[
\pi:\mathcal{C}\longrightarrow\overline{\mathcal{M}}_{0,n}(X,\beta),
\qquad
\zeta_i:\overline{\mathcal{M}}_{0,n}(X,\beta)\longrightarrow\mathcal{C},
\qquad
u:\mathcal{C}\longrightarrow X.
\]
The evaluation at the \(i\)-th marking is \(\operatorname{ev}_i=u\circ\zeta_i\). The relative obstruction theory is \((R\pi_*u^*T_X)^\vee\), that is, the deformations and the obstructions at a stable map \(u:C\to X\) are \(H^0(C,u^*T_X)\) and \(H^1(C,u^*T_X)\), and it defines the virtual fundamental class \([\overline{\mathcal{M}}_{0,n}(X,\beta)]^{\mathrm{vir}}\) \cite{BeFa-Th97,LiTi-Vi98A}. The torus \(T\) acts on \(\overline{\mathcal{M}}_{0,n}(X,\beta)\) by composition, and we use the same notation for the resulting equivariant virtual class. The \emph{equivariant Gromov-Witten invariants} of \(X\) are
\[
\langle a_1,\ldots,a_m\rangle^{X,T}_{0,m,\beta}
=\int_{[\overline{\mathcal{M}}_{0,m}(X,\beta)]^{\mathrm{vir}}}
\prod_{i=1}^m\operatorname{ev}_i^*a_i\in H^*(BT)
\]
for \(a_1,\ldots,a_m\in H_T^*(X)\).

A \emph{bulk parameter} is a formal class \(\tau=\sum_jt_j\tau_j\), where the \(\tau_j\) are classes in \(H_T^*(X)\) and the \(t_j\) are formal variables. Let \((a,b)_T=\int_Xa\cup b\) denote the \(T\)-equivariant Poincar\'e pairing on \(X\). The equivariant \emph{quantum product} \(a*_\tau b\) of \(X\) at \(\tau\) is defined by the condition \cite{KoMa-Gr94,Gi-Eq96,GrPa-Lo99}
\begin{equation}\label{eq:quantum-product}
(a*_\tau b,c)_T
=\sum_{\beta,n}\frac{q^{\iota(\beta)}}{n!}
\langle a,b,c,\tau,\ldots,\tau\rangle^{X,T}_{0,n+3,\beta}
\end{equation}
for all classes \(c\), where the sum is over the effective ordinary classes \(\beta\) and the integers \(n\geq0\). The bulk parameter is made precise in \S\ref{s:big-shift}.

\subsection{Orbifold cohomology}

Since \(\mathcal{X}\) is a Deligne-Mumford stack, we use orbifold quantum cohomology, as developed by Chen-Ruan and Abramovich-Graber-Vistoli \cite{ChRu-A-04,ChRu-Or02,AbCo-Tw03,AbGr-Gr08}. As a vector space it is the cohomology of the \emph{inertia stack} \(I\mathcal{X}\), whose objects over a scheme \(S\) are the pairs \((x,g)\) with \(x\in\mathcal{X}(S)\) and \(g\in\operatorname{Aut}_{\mathcal{X}(S)}(x)\), and whose morphisms \((x,g)\to(x',g')\) are the isomorphisms \(h:x\to x'\) with \(h\circ g=g'\circ h\). We only consider its rational cohomology \(H^*(I\mathcal{X};\mathbb{Q})\), and we ignore the shift of the grading by the age, since it plays no role in this paper. The involution
\[
\operatorname{inv}:I\mathcal{X}\longrightarrow I\mathcal{X},
\qquad (x,g)\longmapsto(x,g^{-1}),
\]
defines the \emph{orbifold pairing}
\[
(a,b)_{\mathrm{orb}}=\int_{I\mathcal{X}}a\cup\operatorname{inv}^*b.
\]

For \(r\geq1\), let \(I_r\mathcal{X}\subset I\mathcal{X}\) be the union of the sectors on which \(g\) has order \(r\). \emph{Rigidification} removes the cyclic group \(\langle g\rangle\) from the automorphism groups and gives morphisms
\[
\varpi_r:I_r\mathcal{X}\longrightarrow\overline{I}_r\mathcal{X},
\qquad
\overline{I}\mathcal{X}=\coprod_{r\geq1}\overline{I}_r\mathcal{X}.
\]
We call \(\overline{I}\mathcal{X}\) the \emph{rigidified inertia stack}, and we let \(\varpi=\coprod_r\varpi_r:I\mathcal{X}\to\overline{I}\mathcal{X}\). Each \(\varpi_r\) is a gerbe with fibre \(B\mu_r\), so it induces an isomorphism in rational cohomology, and we have
\[
\int_{I_r\mathcal{X}}\varpi_r^*\gamma
=\frac{1}{r}\int_{\overline{I}_r\mathcal{X}}\gamma.
\]
The involution \(\operatorname{inv}\) descends to an involution \(\overline{\operatorname{inv}}\) of \(\overline{I}\mathcal{X}\).

An evaluation map at a twisted marking takes values in \(\overline{I}\mathcal{X}\) and not in \(I\mathcal{X}\), because a twisted marking does not in general come with a trivialisation of its gerbe (see \cite[\S 4]{GoSo-Pr17}). We therefore need a uniform way of turning a push-forward to \(\overline{I}\mathcal{X}\) into a class on \(I\mathcal{X}\), and we use the following normalisation, cf.~\cite[\S 6.1.3]{AbGr-Gr08}.

\begin{definition}\label{def:orbifold-pushforward}
Let \(M\) be a stack equipped with a virtual fundamental class, let \(e:M\to\overline{I}\mathcal{X}\) be a proper map, and let \(\alpha\) be a homology class on \(M\). For \(r\geq1\), let \(M_r=e^{-1}(\overline{I}_r\mathcal{X})\), \(e_r=e|_{M_r}\), and \(\alpha_r=\alpha|_{M_r}\). The \emph{normalised orbifold push-forward} of \(\alpha\) along \(e\) is the class
\[
e_*^{\mathrm{orb}}(\alpha)
=\sum_{r\geq1}r\,\varpi_r^*\overline{\operatorname{inv}}^*
\operatorname{PD}_{\overline{I}_r\mathcal{X}}^{-1}
\bigl((e_r)_*\alpha_r\bigr)
\in H^*(I\mathcal{X};\mathbb{Q}).
\]
When a group acts and \(e\) is equivariant, we use the same definition equivariantly.
\end{definition}

With respect to the orbifold pairing, the class \(e_*^{\mathrm{orb}}(\alpha)\) represents the functional given by integration against \(\alpha\), by Lemma~\ref{lem:root-normalisation} below. When \(e\) is the evaluation at the root marking of a moduli space of affine gauged maps, this is the functional obtained by varying the insertion at the root in the affine invariants of \cite[Definitions 8.3(a) and 8.5]{Wo-Qu15c}.

\begin{lemma}\label{lem:root-normalisation}
Let \(M\), \(e\), and \(\alpha\) be as in Definition~\ref{def:orbifold-pushforward}. Then, for every \(\bar\gamma\in H^*(\overline I\mathcal X;\mathbb Q)\), we have
\[
\bigl(e_*^{\mathrm{orb}}(\alpha),\varpi^*\bar\gamma\bigr)_{\mathrm{orb}}
=\int_M e^*\bar\gamma\cap\alpha,
\]
and this property determines the class \(e_*^{\mathrm{orb}}(\alpha)\).
\end{lemma}
\begin{proof}
For \(r\geq1\), let \(\bar a_r=\operatorname{PD}^{-1}_{\overline I_r\mathcal X}((e_r)_*\alpha_r)\), so that \(\int_{M_r}e_r^*\bar\gamma\cap\alpha_r=\int_{\overline I_r\mathcal X}\bar a_r\cup\bar\gamma\). The map \(\varpi_r\) has degree \(1/r\), and the inversion commutes with rigidification, so the contribution of the sectors of order \(r\) to the pairing on the left-hand side is
\[
\int_{I_r\mathcal X} r\,\varpi_r^*\overline{\operatorname{inv}}^*(\bar a_r\cup\bar\gamma)
=\int_{\overline I_r\mathcal X}\bar a_r\cup\bar\gamma
=\int_{M_r}e_r^*\bar\gamma\cap\alpha_r.
\]
Summing over \(r\) proves the formula. Since the orbifold pairing is non-degenerate and \(\varpi^*\) is an isomorphism in rational cohomology, the formula determines \(e_*^{\mathrm{orb}}(\alpha)\).
\end{proof}

Thus the passage from the class \(\bar a_r\) on the rigidified inertia stack, which is the one used with ordinary integration in \cite[Definition 8.5]{Wo-Qu15c}, to the class \(e_*^{\mathrm{orb}}(\alpha)\) on the inertia stack uses one inversion and the factor \(r\). Equivalently, one may push forward along the inverted evaluation and use only the factor \(r\), which is the convention of \cite[Definition 6.1.2 and Propositions 6.1.4 and 6.4.2]{AbGr-Gr08}.

The Gromov-Witten invariants and the quantum product of \(\mathcal{X}\) are defined by the same formulae as in \eqref{eq:quantum-product}, using the moduli spaces of twisted stable maps from twisted curves \cite{AbCo-Tw03,AbGr-Gr08,ChRu-Or02}.

Our generating series lie in the following Novikov completions.

\begin{definition}\label{def:state-spaces}
The \emph{Novikov completion} of a rational vector space \(V\) is
\[
V\widehat{\otimes}\Lambda
=\left\{\sum_{d\in\Gamma}q^da_d:
a_d\in V,\quad
\#\{d:a_d\ne0,\ \omega(d)<E\}<\infty
\text{ for every }E\in\mathbb{R}\right\}.
\]
The completed \emph{quantum cohomology} of the \(T\)-variety \(X\) and of the GIT quotient \(\mathcal{X}\) are
\[
\mathcal{QH}_T(X)=H_T^*(X)\widehat{\otimes}\Lambda,
\qquad
\mathcal{QH}(\mathcal{X})=H^*(I\mathcal{X};\mathbb{Q})\widehat{\otimes}\Lambda,
\]
equipped with their quantum products. Their rotation-equivariant versions are
\[
\mathcal{QH}_{\widehat{T}}(X)=H_T^*(X)[z]\widehat{\otimes}\Lambda,
\qquad
\mathcal{QH}_{\mathbb{C}^\times}(\mathcal{X})=H^*(I\mathcal{X};\mathbb{Q})[z]\widehat{\otimes}\Lambda.
\]
\end{definition}

In an element of \(\mathcal{QH}_{\widehat{T}}(X)\), each coefficient \(a_d\) is a polynomial in \(z\) with coefficients in cohomology, whilst the sum over the degrees may be infinite as long as only finitely many terms lie below each energy level. We do not invert \(z\), and the degrees in \(z\) of the coefficients need not be bounded. The rotation-equivariant versions are the equivariant cohomology groups for the trivial action of the rotation group on \(X\) and on \(\mathcal{X}\).

\section{The shift operator}\label{s:seidel}

We recall the Seidel space and the shift operator of a cocharacter, with the conventions of Iritani \cite[\S 3]{Ir-Sh17}.

\subsection{The Seidel space}

We begin with the Seidel space of a cocharacter and with the action of \(\widehat{T}\) on it.

\begin{definition}\label{def:seidel-space}
Let \(\eta\) be a cocharacter of \(T\), and let \(V=\mathbb{C}^2\setminus\{0\}\). The \emph{Seidel space} associated with \(\eta\) is the quotient
\begin{equation}\label{eq:seidel-space}
E_\eta(X)=(X\times V)/\mathbb{C}^\times,
\qquad
s\cdot(x,v_1,v_2)=(\eta(s)x,s^{-1}v_1,s^{-1}v_2).
\end{equation}
It is equipped with the projection
\[
p:E_\eta(X)\longrightarrow\mathbb{P}^1,
\qquad [x,v_1,v_2]\longmapsto[v_1:v_2].
\]
We let \(0=[1:0]\) and \(\infty=[0:1]\), and we let \(w=v_2/v_1\) be the affine coordinate on \(\mathbb{P}^1\setminus\{\infty\}\). The group \(\widehat{T}\) acts on \(E_\eta(X)\) by
\begin{equation}\label{eq:residual-action}
(r,t)\cdot[x,v_1,v_2]=[tx,v_1,rv_2].
\end{equation}
We let \(i_0(x)=[x,1,0]\) and \(i_\infty(x)=[x,0,1]\) denote the inclusions of the fibres \(X_0\) and \(X_\infty\) of \(p\) over \(0\) and \(\infty\).
\end{definition}

The action of \(\mathbb{C}^\times\) on \(V\) is free, so \(E_\eta(X)\) is a fibre bundle over \(\mathbb{P}^1\) with fibre \(X\) and with smooth total space. The gauge torus \(T\) acts on each fibre and commutes with the rotation. The fibres \(X_0\) and \(X_\infty\) are preserved by the rotation as well, so they carry actions of \(\widehat{T}\). Regarded as actions on \(X\), these two actions differ by an automorphism of \(\widehat{T}\) determined by \(\eta\). For an action \(\rho\) of \(\widehat{T}\) on \(X\), we let \(H^*_{\widehat{T},\rho}(X)\) denote the corresponding equivariant cohomology. The following lemma is proved in \cite{Ir-Sh17}, and we repeat the proof in our notation.

\begin{lemma}\label{lem:fibre-actions}
Under \(i_0\) and \(i_\infty\), the action \eqref{eq:residual-action} restricts to the actions
\[
\rho_0(r,t)x=tx,
\qquad
\rho_\eta(r,t)x=t\eta(r)x
\]
of \(\widehat{T}\) on \(X\). The automorphism
\[
\alpha_\eta:\widehat{T}\longrightarrow\widehat{T},
\qquad (r,t)\longmapsto(r,t\eta(r)),
\]
induces an isomorphism
\[
\Phi_\eta:H^*_{\widehat{T},\rho_0}(X)\longrightarrow
H^*_{\widehat{T},\rho_\eta}(X),
\qquad \lambda_\chi\longmapsto\lambda_\chi+\langle\chi,\eta\rangle z.
\]
\end{lemma}
\begin{proof}
At zero we have \((r,t)\cdot[x,1,0]=[tx,1,0]\), which gives \(\rho_0\). At infinity we have \((r,t)\cdot[x,0,1]=[tx,0,r]\), and applying \eqref{eq:seidel-space} with \(s=r\) changes this representative to \([\eta(r)tx,0,1]\), which gives \(\rho_\eta\). Since \(\rho_\eta=\rho_0\circ\alpha_\eta\), the automorphism \(\alpha_\eta\) induces the stated isomorphism of homotopy quotients. The pull-back of the representation \(\mathbb{C}_\chi\) by \(\alpha_\eta\) is given by
\[
\chi(t\eta(r))=\chi(t)r^{\langle\chi,\eta\rangle},
\qquad
\alpha_\eta^*\mathbb{C}_\chi
\cong\mathbb{C}_\chi\otimes\mathbb{C}_{\langle\chi,\eta\rangle},
\]
where the second factor is a representation of the rotation group. Taking first Chern classes, we find that \(\Phi_\eta(\lambda_\chi)=\lambda_\chi+\langle\chi,\eta\rangle z\).
\end{proof}

The inverse of \(\alpha_\eta\) is \(\alpha_{-\eta}\), so \(\Phi_\eta^{-1}\) is given by the same formula with the opposite sign.

\subsection{The reference bundle}

The total space of \(\mathcal{O}_{\mathbb{P}^1}(-1)^\times\) is canonically identified with \(V\), with the right action of \(\mathbb{C}^\times\) by scalar multiplication. The \emph{reference bundle} of \(\eta\) is the principal \(T\)-bundle
\[
P_\eta=\mathcal{O}_{\mathbb{P}^1}(-1)^\times\times_\eta T
\]
on \(\mathbb{P}^1\). The next lemma identifies the Seidel space with the associated bundle of \(P_\eta\).

\begin{lemma}\label{lem:seidel-degree}
The associated bundle \(P_\eta(X)\) is the Seidel space \(E_\eta(X)\), and \(\deg(P_\eta)=-\eta\).
\end{lemma}
\begin{proof}
By Definition~\ref{def:associated}, the bundle \(P_\eta(X)\) is the quotient of \(V\times X\) by the action \((v,x)\cdot s=(vs,\eta(s)^{-1}x)\) of \(\mathbb{C}^\times\). Replacing \(s\) by \(s^{-1}\) gives \eqref{eq:seidel-space}, which proves the first claim. For the second claim, let \(\chi\) be a character and set \(m=\langle\chi,\eta\rangle\). By Lemma~\ref{lem:tensor}, the line bundle \(P_\eta(\mathbb{C}_\chi)\) is \(\mathcal{O}_{\mathbb{P}^1}(-1)^{\otimes m}=\mathcal{O}_{\mathbb{P}^1}(-m)\), which has degree \(-m\). Hence \(\langle\chi,\deg(P_\eta)\rangle=-\langle\chi,\eta\rangle\) for every character \(\chi\), that is, \(\deg(P_\eta)=-\eta\).
\end{proof}

\begin{remark}\label{rem:sign}
Our action in \eqref{eq:seidel-space} is that of \cite[Definition 3.2]{Ir-Sh17}, with \(k=\eta\). In particular, a normal direction of weight \(m\) at an \(\eta\)-fixed point gives the line bundle \(\mathcal O_{\mathbb P^1}(-m)\) along the corresponding section. Reversing the cocharacter replaces \(P_\eta\) by \(P_{-\eta}\). It can also change the fixed component which determines the minimal section.
\end{remark}

\subsection{Section classes and the reference degree}\label{ss:section-classes}

A \emph{section class} of \(E_\eta(X)\) is a class \(\sigma\in H_2(E_\eta(X);\mathbb{Z})\) with \(p_*\sigma=[\mathbb{P}^1]\). A \emph{stable section} of class \(\sigma\) is a stable map
\[
u:(C,\underline{\zeta})\longrightarrow E_\eta(X),
\qquad u_*[C]=\sigma,
\]
where \(\underline{\zeta}\) denotes the markings. The degrees of \(p\circ u\) on the irreducible components of \(C\) are non-negative and add up to one, so there is exactly one component \(C_0\) on which \(p\circ u\) has degree one, and \(p\circ u\) maps \(C_0\) isomorphically onto \(\mathbb{P}^1\). Every other component is mapped by \(p\circ u\) to a point, so its image under \(u\) lies in a fibre of \(p\). As usual, we call these components \emph{fibre bubbles}.

We let \(\operatorname{Eff}(X)\subset H_2(X)\) denote the semigroup of effective ordinary classes. The fixed locus \(X^\eta\) of \(\eta(\mathbb{C}^\times)\) has a unique component \(F_{\min}\) such that the set of points \(x\in X\) whose limit \(\lim_{s\to0}\eta(s)x\) lies in \(F_{\min}\) is open and dense. Equivalently, all the weights of \(\eta\) on the normal bundle of \(F_{\min}\) are positive. The limits exist because \(X\) is projective, and the uniqueness follows from the connectedness of \(X\) and the Bia\l{}ynicki-Birula decomposition \cite{Bi-So73}. If \(\eta\) is trivial, then \(F_{\min}=X\). As in \cite[\S 3.2]{Ir-Sh17}, a point \(x\in F_{\min}\) defines the constant section
\[
s_x:\mathbb{P}^1\longrightarrow E_\eta(X),
\qquad [v_1:v_2]\longmapsto[x,v_1,v_2],
\]
which is well defined because \(\eta(s)x=x\). The \emph{minimal section class} is \(\sigma_\eta^{\min}=(s_x)_*[\mathbb{P}^1]\). It does not depend on \(x\), because the sections \(s_x\) form a family over the connected variety \(F_{\min}\). We regard a class \(\beta\in H_2(X)\) as the class \((i_0)_*\beta\in H_2(E_\eta(X))\), which by abuse of notation we also denote by \(\beta\). Here and below we consider curve classes modulo torsion. The map \((i_0)_*\) from \(H_2(X)\) to \(H_2(E_\eta(X);\mathbb{Q})\) is injective, so different classes \(\beta\) give different classes in the Seidel space. Indeed, \(E_\eta(X)\) is the restriction to \(\mathbb{P}^1\subset\mathbb{P}^\infty\) of the Borel construction of \(X\) for the circle in \(\eta(\mathbb{C}^\times)\), and the restriction from the equivariant cohomology of \(X\) for this circle to \(H^*(X;\mathbb{Q})\) is surjective by equivariant formality \cite[Proposition 5.8]{Ki-Co84}, so the restriction from \(H^*(E_\eta(X);\mathbb{Q})\) to the cohomology of a fibre is surjective as well. Since \(X\) is projective, the cocharacter \(\eta\) is negative in the sense of \cite[Definition 3.3]{Ir-Sh17}, as observed in \cite[Remark 3.4]{Ir-Sh17}. By \cite[Lemma 3.6]{Ir-Sh17}, the effective section classes are then exactly the classes in
\begin{equation}\label{eq:effective-sections}
\sigma_\eta^{\min}+\operatorname{Eff}(X).
\end{equation}

We construct a map from the Seidel space to \([X/T]\), which we use to compare section classes with gauged degrees. Since \(E_\eta(X)=P_\eta(X)\) by Lemma~\ref{lem:seidel-degree}, the pull-back of \(P_\eta\) along \(p\) is a principal \(T\)-bundle
\[
\mathcal{P}_\eta=p^*P_\eta
=E_\eta(X)\times_{\mathbb{P}^1}P_\eta
\longrightarrow E_\eta(X)
\]
over the Seidel space. Its associated \(X\)-bundle is the fibre product
\[
\mathcal{P}_\eta(X)\cong
E_\eta(X)\times_{\mathbb{P}^1}E_\eta(X),
\]
with the first projection as the bundle projection, and the diagonal gives the tautological section
\[
u_{\mathrm{taut}}:E_\eta(X)\longrightarrow\mathcal{P}_\eta(X),
\qquad e\longmapsto(e,e).
\]
By Definition~\ref{def:quotient-stack}, the pair \((\mathcal{P}_\eta,u_{\mathrm{taut}})\) is a morphism of stacks
\[
c_\eta:E_\eta(X)\longrightarrow[X/T],
\]
which we call the \emph{classifying map} of the Seidel space. Explicitly, \(c_\eta\) sends a map \(h:S\to E_\eta(X)\) to the pair consisting of the bundle \((p\circ h)^*P_\eta\) and the section \(S\to S\times_{\mathbb{P}^1}E_\eta(X)\), \(s\mapsto(s,h(s))\), and this construction commutes with base change in \(S\). We let
\[
\operatorname{cl}_\eta=(c_\eta)_*:
H_2(E_\eta(X);\mathbb{Q})\longrightarrow H_2^T(X;\mathbb{Q})
\]
denote the induced map on curve classes. For a map \(u:C\to E_\eta(X)\) of class \(\sigma\), the class \(\operatorname{cl}_\eta(\sigma)=(c_\eta\circ u)_*[C]\) is the degree of the gauged map with bundle \((p\circ u)^*P_\eta\) and with the section induced by \(u\). Since \(\operatorname{cl}_\eta\) is induced by a morphism of stacks, it lets us define gauged degrees of section classes without choosing a splitting of \(H_2^T(X)\).

\begin{definition}\label{def:delta}
The \emph{gauged degree} of a section class \(\sigma\) is \(\operatorname{cl}_\eta(\sigma)\in H_2^T(X;\mathbb{Q})\). The \emph{reference degree} of the cocharacter \(\eta\) is the gauged degree \(\delta_\eta=\operatorname{cl}_\eta(\sigma_\eta^{\min})\) of the minimal section class.
\end{definition}

The next lemma expresses the gauged degree of every effective section class in terms of \(\delta_\eta\).

\begin{lemma}\label{lem:classifying-degree}
For every ordinary class \(\beta\in H_2(X)\), we have
\begin{equation}\label{eq:classifying-degree}
\operatorname{cl}_\eta(\sigma_\eta^{\min}+\beta)
=\delta_\eta+\iota(\beta),
\qquad \varrho_*\delta_\eta=-\eta,
\end{equation}
where \(\varrho\) is the forgetful map \eqref{eq:classif}.
\end{lemma}
\begin{proof}
The restriction of \(\mathcal{P}_\eta\) to a fibre of \(p\) is pulled back from a point, so it is trivial. Hence the composition \(c_\eta\circ i_0:X\to[X/T]\) is the quotient map, and \((c_\eta)_*(i_0)_*\beta=\iota(\beta)\). Since \(\operatorname{cl}_\eta\) is additive, we obtain
\[
\operatorname{cl}_\eta(\sigma_\eta^{\min}+\beta)
=(c_\eta)_*\sigma_\eta^{\min}+(c_\eta)_*(i_0)_*\beta
=\delta_\eta+\iota(\beta).
\]
For the second equality, let \(u\) be a stable section and let \(f=p\circ u\), which has total degree one. For every character \(\chi\) we have
\[
\deg\bigl(f^*P_\eta(\mathbb{C}_\chi)\bigr)
=\deg f^*\mathcal{O}_{\mathbb{P}^1}(-\langle\chi,\eta\rangle)
=-\langle\chi,\eta\rangle,
\]
and this holds also when the domain has fibre bubbles, since \(f\) is constant on them. Therefore \(\varrho_*\operatorname{cl}_\eta(\sigma)=-\eta\) for every section class \(\sigma\), and in particular \(\varrho_*\delta_\eta=-\eta\).
\end{proof}

\subsection{The shift operator as a virtual correspondence}\label{ss:shift-correspondence}

Let \(\overline{\mathcal{M}}_{0,2}(E_\eta(X),\sigma)\) denote the moduli space of stable maps to \(E_\eta(X)\) of genus zero and class \(\sigma\) with two markings \(\zeta_0\) and \(\zeta_\infty\), and let \(\operatorname{ev}_0\) and \(\operatorname{ev}_\infty\) be the evaluations at these markings. We let
\[
N_{\eta,\sigma}
=\overline{\mathcal{M}}_{0,2}(E_\eta(X),\sigma)
\mathop{\times}_{\mathbb{P}^1\times\mathbb{P}^1}
\{(0,\infty)\}
\]
be the fibre product taken over the map \((p\circ\operatorname{ev}_0,p\circ\operatorname{ev}_\infty)\). It parametrises the stable sections \(u\) with \(p(u(\zeta_0))=0\) and \(p(u(\zeta_\infty))=\infty\). Let \(j\) be the inclusion of the point \((0,\infty)\) in \(\mathbb{P}^1\times\mathbb{P}^1\). We define the virtual class of \(N_{\eta,\sigma}\) by the refined pull-back
\[
[N_{\eta,\sigma}]^{\mathrm{vir}}
=j^![\overline{\mathcal{M}}_{0,2}(E_\eta(X),\sigma)]^{\mathrm{vir}}
\]
of \S\ref{ss:vir}. The evaluations factor through the fibres \(X_0\) and \(X_\infty\), and we obtain the virtual correspondence
\[
X_0\xleftarrow{\ e_0\ }N_{\eta,\sigma}\xrightarrow{\ e_\infty\ }X_\infty,
\qquad
e_0([u])=u(\zeta_0),\quad
e_\infty([u])=u(\zeta_\infty),
\]
which we call the \emph{section correspondence}. The shift operator is built from the maps induced by these correspondences.

\begin{definition}\label{def:section-correspondence}
For a section class \(\sigma\), we let
\begin{equation}\label{eq:B-section}
B_{\eta,\sigma}:H^*_{\widehat{T},\rho_0}(X_0)
\longrightarrow H^*_{\widehat{T},\rho_\eta}(X_\infty),
\qquad
a\longmapsto\operatorname{PD}_{X_\infty}^{-1}
\left((e_\infty)_*
\bigl(e_0^*a\cap[N_{\eta,\sigma}]^{\mathrm{vir}}\bigr)\right)
\end{equation}
denote the map in cohomology induced by the section correspondence.
\end{definition}

The two evaluations are \(\widehat T\)-equivariant, so for \(f\in H^*(B\widehat T)\) the pull-backs of \(f\) from the two fibres to \(N_{\eta,\sigma}\) agree, and the projection formula gives \(B_{\eta,\sigma}(fa)=fB_{\eta,\sigma}(a)\). To pass from the equivariant cohomology of \(X_\infty\) with the action \(\rho_\eta\) to that of \(X_0\) with the action \(\rho_0\), we apply \(\Phi_\eta^{-1}\).

\begin{definition}\label{def:shift}
The \emph{section operator} of \(\eta\) at zero bulk is the sum
\begin{equation}\label{eq:tilde-shift}
\widetilde{\mathbb{S}}_\eta(0)
=\sum_{\beta\in\operatorname{Eff}(X)}q^{\iota(\beta)}
B_{\eta,\sigma_\eta^{\min}+\beta}
\end{equation}
over all the effective classes of \(X\), extended linearly over \(\Lambda\). The \emph{shift operator} of \(\eta\) at zero bulk, or \emph{small shift operator}, is
\begin{equation}\label{eq:shift}
\mathbb{S}_\eta(0)=\Phi_\eta^{-1}\circ
\widetilde{\mathbb{S}}_\eta(0):
\mathcal{QH}_{\widehat{T}}(X)\longrightarrow\mathcal{QH}_{\widehat{T}}(X).
\end{equation}
\end{definition}

We have written Definition~\ref{def:shift} in a form which makes the comparison with the quantum Kirwan map direct. It agrees with the standard definition of the shift operator, for instance with \cite[Definition 3.9]{Ir-Sh17}, as the following lemma shows. Let \((\cdot,\cdot)_{\widehat{T},\rho_\eta}\) denote the \(\widehat{T}\)-equivariant Poincar\'e pairing on \(X_\infty\).

\begin{lemma}\label{lem:iritani-correspondence}
For \(a\in H^*_{\widehat{T},\rho_0}(X_0)\) and \(b\in H^*_{\widehat{T},\rho_\eta}(X_\infty)\), we have
\begin{equation}\label{eq:iritani-pairing}
\bigl(B_{\eta,\sigma}(a),b\bigr)_{\widehat{T},\rho_\eta}
=\left\langle i_{0*}a,i_{\infty*}b\right\rangle^{E_\eta(X),\widehat{T}}_{0,2,\sigma}.
\end{equation}
\end{lemma}
\begin{proof}
Let \(M_{\eta,\sigma}=\overline{\mathcal{M}}_{0,2}(E_\eta(X),\sigma)\), and let \(k:N_{\eta,\sigma}\to M_{\eta,\sigma}\) be the inclusion. The evaluation maps form the Cartesian diagram
\[
\begin{tikzcd}[column sep=large]
N_{\eta,\sigma} \arrow[d,"{(e_0,e_\infty)}"'] \arrow[r,"k"]&
M_{\eta,\sigma}\arrow[d,"{(\operatorname{ev}_0,\operatorname{ev}_\infty)}"]\\
X_0\times X_\infty \arrow[r,"i_0\times i_\infty"'] &
E_\eta(X)\times E_\eta(X)
\end{tikzcd}
\]
whose bottom arrow is a regular embedding of codimension two. This embedding is the base change of \(j\) along the smooth map \(p\times p\), so its refined pull-back gives the virtual class of \(N_{\eta,\sigma}\) defined above. Applying the projection formula to the proper map \(e_\infty\), and then the refined intersection formula, we obtain
\begin{align*}
\bigl(B_{\eta,\sigma}(a),b\bigr)_{\widehat{T},\rho_\eta}
&=\int_{[N_{\eta,\sigma}]^{\mathrm{vir}}}e_0^*a\cup e_\infty^*b\\
&=\int_{[M_{\eta,\sigma}]^{\mathrm{vir}}}
(\operatorname{ev}_0,\operatorname{ev}_\infty)^*
(i_0\times i_\infty)_*(a\boxtimes b)\\
&=\int_{[M_{\eta,\sigma}]^{\mathrm{vir}}}
\operatorname{ev}_0^*(i_{0*}a)\cup
\operatorname{ev}_\infty^*(i_{\infty*}b),
\end{align*}
where \(a\boxtimes b=\operatorname{pr}_1^*a\cup\operatorname{pr}_2^*b\). The last integral is the Gromov-Witten invariant on the right-hand side of \eqref{eq:iritani-pairing}.
\end{proof}

Multiplying \eqref{eq:iritani-pairing} by \(q^{\iota(\beta)}\) with \(\sigma=\sigma_\eta^{\min}+\beta\), and summing over \(\beta\), gives the corresponding identity for \(\widetilde{\mathbb{S}}_\eta(0)\), without the use of localisation.

We describe the change of equivariant parameters under the shift operator. An additive map \(F\) between modules over \(H^*(B\widehat{T})\) is called \emph{semilinear} with respect to a ring automorphism \(\varphi\) of \(H^*(B\widehat{T})\) if \(F(fa)=\varphi(f)F(a)\) for all \(f\in H^*(B\widehat{T})\) and all elements \(a\) of the source. We use the automorphism
\[
\varphi_\eta(f)(\lambda,z)=f(\lambda-\eta z,z),
\]
which on the generators is given by \(\varphi_\eta(\lambda_\chi)=\lambda_\chi-\langle\chi,\eta\rangle z\) and \(\varphi_\eta(z)=z\).

\begin{lemma}\label{lem:semilinearity}
The shift operator \(\mathbb{S}_\eta(0)\) is semilinear with respect to \(\varphi_\eta\), that is, for \(f\in H^*(B\widehat{T})\) and \(a\in H^*_{\widehat{T},\rho_0}(X_0)\) we have
\begin{equation}\label{eq:semilinearity}
\mathbb{S}_\eta(0)(fa)
=f(\lambda-\eta z,z)\,\mathbb{S}_\eta(0)(a).
\end{equation}
\end{lemma}
\begin{proof}
Since each \(B_{\eta,\sigma}\) is linear over \(H^*(B\widehat{T})\), we have \(\widetilde{\mathbb{S}}_\eta(0)(fa)=f\,\widetilde{\mathbb{S}}_\eta(0)(a)\). By Lemma~\ref{lem:fibre-actions}, the map \(\Phi_\eta^{-1}\) is semilinear with respect to \(\varphi_\eta\), and therefore
\[
\mathbb{S}_\eta(0)(fa)
=\Phi_\eta^{-1}\bigl(f\,\widetilde{\mathbb{S}}_\eta(0)(a)\bigr)
=f(\lambda-\eta z,z)\,
\Phi_\eta^{-1}\bigl(\widetilde{\mathbb{S}}_\eta(0)(a)\bigr)
=f(\lambda-\eta z,z)\,\mathbb{S}_\eta(0)(a).
\]
This proves \eqref{eq:semilinearity}.
\end{proof}

\begin{remark}\label{rem:composition-degree}
The reference degrees also determine the monomial in the composition of two shift operators. Let \(\eta\) and \(\xi\) be cocharacters of \(T\). With the normalisation of Definition~\ref{def:shift}, \cite[Corollary 3.16]{Ir-Sh17} gives
\[
\mathbb S_\eta(0)\circ\mathbb S_\xi(0)
=q^{\delta_{\eta+\xi}-\delta_\eta-\delta_\xi}\,\mathbb S_{\eta+\xi}(0).
\]
To identify the exponent, consider the \(X\)-bundle over \(\mathbb P^1\times\mathbb P^1\) associated with the tensor product of the pull-backs of the reference bundles \(P_\eta\) and \(P_\xi\) from the two factors. Its restrictions to the two coordinate lines and to the diagonal are \(E_\eta(X)\), \(E_\xi(X)\), and \(E_{\eta+\xi}(X)\), and in the base the diagonal is homologous to the sum of the two coordinate lines. The exponent in \cite[Corollary 3.16]{Ir-Sh17} is the ordinary class in a fibre given by the minimal section class over the diagonal minus the sum of the minimal section classes over the two coordinate lines. As in \S\ref{ss:section-classes}, the tensor product bundle and its tautological section define a classifying map from the total space of this \(X\)-bundle to \([X/T]\). It restricts to the classifying maps \(c_\eta\), \(c_\xi\), and \(c_{\eta+\xi}\) over the three lines, and on a fibre it induces \(\iota\), so the image of the exponent is \(\delta_{\eta+\xi}-\delta_\eta-\delta_\xi\). This is consistent with Theorem~\ref{th:main}. Applying the theorem to \(\eta\) and then to \(\xi\) gives the factor \(q^{-\delta_\eta-\delta_\xi}\), and applying it to \(\eta+\xi\) after the composition formula gives \(q^{\delta_{\eta+\xi}-\delta_\eta-\delta_\xi}q^{-\delta_{\eta+\xi}}\).
\end{remark}

\section{Affine gauged maps and the quantum Kirwan map}\label{s:affine}

We recall affine gauged maps and the quantum Kirwan map of Woodward \cite{Wo-Qu15a,Wo-Qu15b,Wo-Qu15c,NgWo-Mo09}.

\subsection{Scaled curves}

A \emph{nodal curve of genus zero} is a connected proper curve whose only singularities are ordinary double points and whose arithmetic genus is zero. Its irreducible components are projective lines, and its dual graph \(\Gamma_C=(V(\Gamma_C),E(\Gamma_C))\) is a tree, with one vertex for each irreducible component \(C_v\) and one edge for each node \(b_e\). Thus
\[
C=\bigcup_{v\in V(\Gamma_C)}C_v,\qquad
C_v\cong\mathbb{P}^1,\qquad
|E(\Gamma_C)|=|V(\Gamma_C)|-1.
\]
Removing an edge \(e\) divides \(\Gamma_C\) into two trees, which describe the two pieces obtained by normalising \(C\) at the node \(b_e\). By a \emph{special point} of a component we mean a marking or a node lying on it, and we call a component \emph{terminal} if it contains at most one node. A \emph{root marking} \(x_0\) singles out a root vertex, and moving \emph{towards the root} means moving towards this vertex along the unique path in the tree.

The dualising line bundle \(\omega_C\) extends the cotangent bundle of the smooth part of \(C\) across the nodes. On the normalisation, its sections are meromorphic differentials with at most simple poles at the preimages of the nodes, whose residues at the two branches of each node are opposite. A section of the projectivised bundle \(\mathbb{P}(\omega_C\oplus\mathcal{O}_C)\) can take the values zero and infinity as well as finite non-zero values. The finite values lie in the affine chart where the coordinate of \(\mathcal{O}_C\) is non-zero, and there the section is an ordinary differential.

The domains of affine gauged maps are scaled curves. A scaled curve consists of a curve together with a scaling, which is a projectivised differential that is infinite at the root marking, finite and non-zero on at most one component along each path from the root, and zero beyond that component. The following definition uses the monotonicity and marking conditions of \cite[Definition 2.4]{GoSo-Pr17} and \cite[Example 4.2(d)]{Wo-Qu15b}.

\Needspace{12\baselineskip}
\begin{definition}\label{def:scaled-curve}
An \emph{affine scaled curve} with \(n\) finite markings is a tuple \((C,x_0,x_1,\ldots,x_n,\Omega)\), where \(C\) is a nodal curve of genus zero, the markings \(x_0,\ldots,x_n\) are distinct smooth points of \(C\), and \(\Omega\) is a section of \(\mathbb{P}(\omega_C\oplus\mathcal{O}_C)\), called the \emph{scaling}, such that the following conditions hold.
\begin{enumerate}[label=(\roman*),nosep]
\item\label{it:scaled-pole} Let \(C_v\) be a component on which the scaling is finite and non-zero, and let \(\mathfrak{r}_v\in C_v\) be its special point towards the root. Then the meromorphic differential \(\Omega_v=\Omega|_{C_v}\) on \(C_v\cong\mathbb{P}^1\) satisfies
\[
\operatorname{div}(\Omega_v)=-2\mathfrak{r}_v.
\]
Equivalently, on \(C_v\setminus\{\mathfrak{r}_v\}\) we have \(\Omega_v=c_v\,dy_v\) for an affine coordinate \(y_v\) and some \(c_v\in\mathbb{C}^\times\). An affine coordinate whose differential is \(\Omega_v\) is unique up to translation.
\item\label{it:scaled-monotone} Along every path \(C_{v_0},\ldots,C_{v_k}\) of components from the root to a terminal component, there is at most one index \(j\) such that the scaling on \(C_{v_j}\) is finite and non-zero. If such an index exists, then
\[
\Omega|_{C_{v_i}}=
\begin{cases}
\infty,&i<j,\\
\text{finite and non-zero},&i=j,\\
0,&i>j.
\end{cases}
\]
\item\label{it:scaled-markings} The values at the markings satisfy \(\Omega(x_0)=\infty\) and \(\Omega(x_i)\ne\infty\) for \(1\leq i\leq n\).
\end{enumerate}
We call \ref{it:scaled-monotone} the \emph{monotonicity condition}, and we call a component with finite non-zero scaling a \emph{transition component}. Families and isomorphisms of affine scaled curves are required to preserve the scaling and the labelled markings.
\end{definition}

Every path from the root to a finite marking contains exactly one transition component. The scaling has a single value at each node, so a component with identically infinite scaling cannot meet a component with identically zero scaling. Starting from the infinite value at the root, the path to a finite marking must therefore meet a transition component, and monotonicity gives uniqueness. A path which ends at a component without markings may, however, lie wholly in the locus of infinite scaling. Such paths occur on trees which carry non-constant maps to the quotient.

The double pole in condition~\ref{it:scaled-pole} matches the value infinity of the projectivised section at \(\mathfrak{r}_v\). For example, on \(\mathbb{P}^1\) with affine coordinate \(y\), the differential \(dy\) has a double pole at \(y=\infty\). A change of coordinate \(y\mapsto ay+e\) preserves \(dy\) only when \(a=1\), so it is a translation, and if it also fixes a finite point then it is the identity. Hence two special points are enough to stabilise a transition component, even when the map on it is constant.

We let \(\underline{x}=(x_0,\ldots,x_n)\) denote the markings. An affine scaled curve is \emph{stable} if its automorphism group \(\operatorname{Aut}(C,\underline{x},\Omega)\) is finite, and we say \emph{prestable} when stability is not required. If \(s_v\) denotes the number of special points on \(C_v\), then stability is equivalent to the conditions
\[
\Omega|_{C_v}\in\{0,\infty\}\Longrightarrow s_v\geq3,
\qquad
\Omega|_{C_v}\notin\{0,\infty\}\Longrightarrow s_v\geq2
\]
for all components \(C_v\). The \emph{stabilisation} is the canonical contraction
\[
h:(C,\underline{x},\Omega)\longrightarrow
(C^{\mathrm{st}},\underline{x}^{\mathrm{st}},\Omega^{\mathrm{st}})
\]
of the components which violate these conditions, and it is compatible with families \cite[\S 4.2]{Wo-Qu15b}. In \S\ref{s:comparison} we work with prestable curves instead, so that our proofs need no stabilisation in families.

\subsection{Affine gauged maps}

The quantum Kirwan map counts the following objects.

\begin{definition}\label{def:affine-gauged}
A \emph{stable affine gauged map} to \(X\) is a tuple \((C,x_0,\ldots,x_n,\Omega,P,u)\), where \((C,x_0,\ldots,x_n,\Omega)\) is an affine scaled curve as in Definition~\ref{def:scaled-curve}, \(P\to C\) is a principal \(T\)-bundle, and \(u:C\to P(X)\) is a section, such that the associated morphism \(v=(P,u):C\to[X/T]\) is representable and the following conditions hold.
\begin{enumerate}[label=(\roman*),nosep]
\item\label{it:gauged-semistable} On the locus \(\Omega^{-1}(\infty)\) of infinite scaling, the morphism \(v\) factors through the semistable locus \([X^{\operatorname{ss}}/T]\subset[X/T]\).
\item\label{it:gauged-trivial} If \(\Omega|_{C_v}=0\), then the restriction of \(P\) to \(C_v\) is trivialisable, that is, \(P|_{C_v}\cong C_v\times T\).
\item\label{it:gauged-stable} The automorphism group \(\operatorname{Aut}(C,\underline{x},\Omega,P,u)\) is finite.
\end{enumerate}
\end{definition}

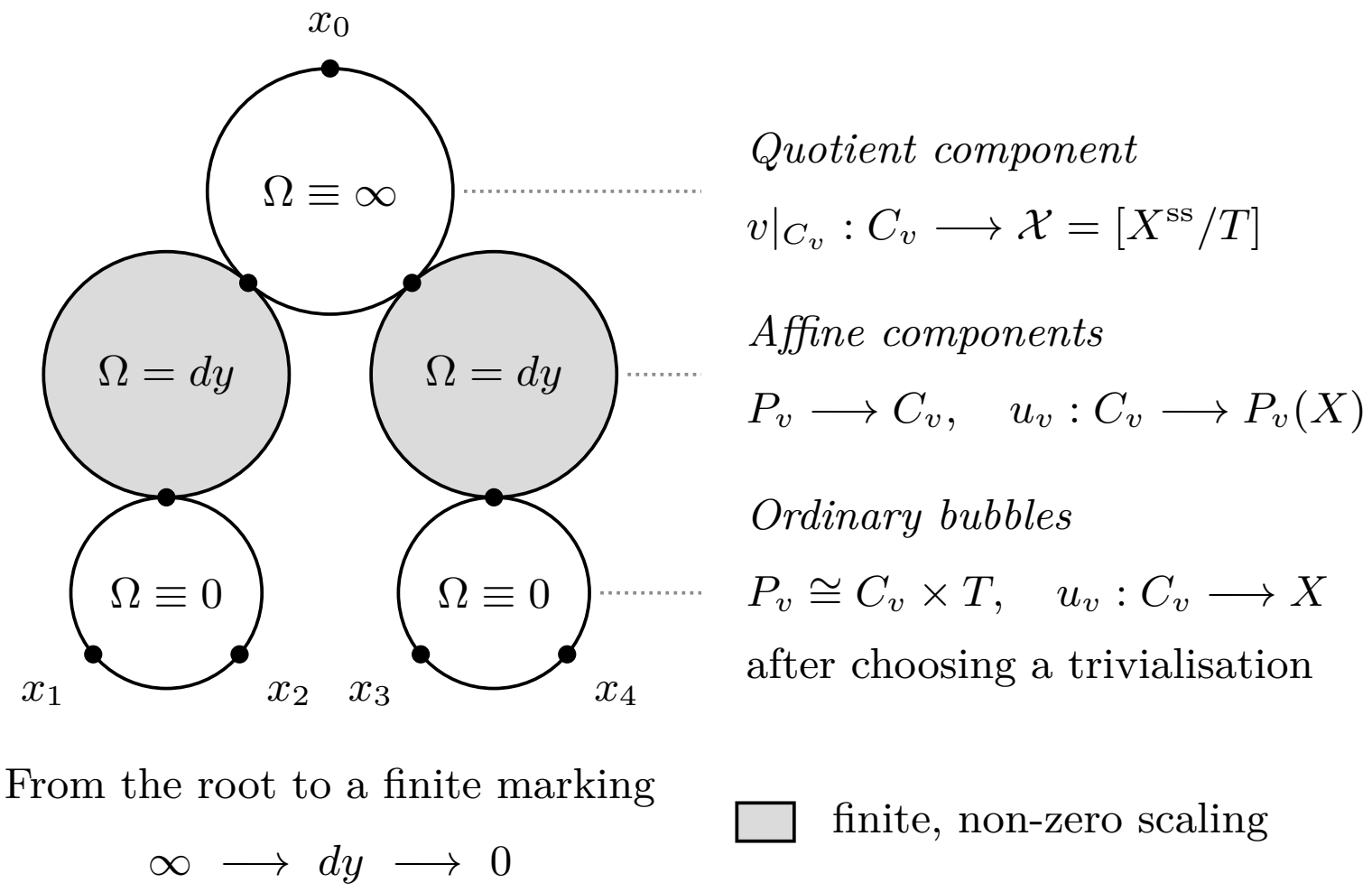
\begin{figure}[htbp]
\centering
\begin{tikzpicture}[x=1cm,y=1cm,line width=0.7pt,font=\small]
  \draw[fill=white] (3.00,6.50) circle[radius=0.90];
  \draw[fill=black!14] (1.80,5.158359) circle[radius=0.90];
  \draw[fill=black!14] (4.20,5.158359) circle[radius=0.90];
  \draw[fill=white] (1.80,3.558359) circle[radius=0.70];
  \draw[fill=white] (4.20,3.558359) circle[radius=0.70];

  \fill (2.40,5.829180) circle[radius=1.9pt];
  \fill (3.60,5.829180) circle[radius=1.9pt];
  \fill (1.80,4.258359) circle[radius=1.9pt];
  \fill (4.20,4.258359) circle[radius=1.9pt];

  \fill (3.00,7.40) circle[radius=1.9pt];
  \node[above=3pt] at (3.00,7.40) {\(x_0\)};
  \fill (1.263769,3.108408) circle[radius=1.9pt];
  \fill (2.336231,3.108408) circle[radius=1.9pt];
  \fill (3.663769,3.108408) circle[radius=1.9pt];
  \fill (4.736231,3.108408) circle[radius=1.9pt];
  \node[below left=2pt] at (1.263769,3.108408) {\(x_1\)};
  \node[below right=2pt] at (2.336231,3.108408) {\(x_2\)};
  \node[below left=2pt] at (3.663769,3.108408) {\(x_3\)};
  \node[below right=2pt] at (4.736231,3.108408) {\(x_4\)};

  \node at (3.00,6.50) {\(\Omega\equiv\infty\)};
  \node at (1.80,5.158359) {\(\Omega=dy\)};
  \node at (4.20,5.158359) {\(\Omega=dy\)};
  \node at (1.80,3.558359) {\(\Omega\equiv0\)};
  \node at (4.20,3.558359) {\(\Omega\equiv0\)};

  \draw[densely dotted,black!45] (3.98,6.50) -- (5.72,6.50);
  \draw[densely dotted,black!45] (5.18,5.158359) -- (5.72,5.158359);
  \draw[densely dotted,black!45] (4.98,3.558359) -- (5.72,3.558359);
  \node[anchor=west,align=left] at (5.92,6.50) {\textit{Quotient component}\\[5pt]\(v|_{C_v}:C_v\longrightarrow\mathcal X=[X^{\operatorname{ss}}/T]\)};
  \node[anchor=west,align=left] at (5.92,5.158359) {\textit{Affine components}\\[5pt]\(P_v\longrightarrow C_v,\quad u_v:C_v\longrightarrow P_v(X)\)};
  \node[anchor=west,align=left] at (5.92,3.558359) {\textit{Ordinary bubbles}\\[5pt]\(P_v\cong C_v\times T,\quad u_v:C_v\longrightarrow X\)\\[4pt]after choosing a trivialisation};

  \node[align=center] at (3.00,1.85) {From the root to a finite marking\\[5pt]\(\infty\ \longrightarrow\ dy\ \longrightarrow\ 0\)};
  \draw[fill=black!14] (5.98,1.74) rectangle (6.40,2.02);
  \node[anchor=west] at (6.55,1.88) {finite, non-zero scaling};
\end{tikzpicture}
\caption{A stable affine gauged map \((C,x_0,\ldots,x_4,\Omega,P,u)\) with associated map \(v=(P,u):C\to[X/T]\). The grey components are the transition components, and on each of them \(\Omega=dy\) in an affine coordinate whose pole is the node towards the root marking \(x_0\). The component with infinite scaling maps to \(\mathcal{X}=[X^{\operatorname{ss}}/T]\). On each component with zero scaling the bundle is trivial, and choosing a trivialisation gives an ordinary map to \(X\). The domain is stable even if all the maps are constant. In general, finite markings can also lie on the transition components, and there may be orbifold points.}
\label{fig:affine-gauged-maps}
\end{figure}

Thus the components with infinite scaling map to the GIT quotient, the components with zero scaling carry ordinary maps to \(X\) after a choice of trivialisation, and the transition components interpolate between the two. As in Figure~\ref{fig:affine-gauged-maps}, we call these three kinds of components the \emph{quotient components}, the \emph{ordinary bubbles}, and the transition components (or \emph{affine components}).

When \(\mathcal{X}\) has non-trivial stabilisers, we allow the domain \(C\) to be a balanced twisted nodal curve, with stacky points only at the root marking and at the nodes with infinite scaling. Here \emph{twisted} means that a finite cyclic stabiliser is allowed at these points, \emph{balanced} means that the two tangent characters at a node are inverse to each other, and \emph{representable} means that the homomorphism induced by \(v\) on each stabiliser is injective. There are no stacky points at the finite markings or at the nodes with zero scaling. Let \(\overline{C}\) denote the coarse curve of \(C\). The scaling and its stabilisation are defined on \(\overline{C}\), whilst \(P\) and \(v\) are defined on \(C\), that is,
\[
\Omega:\overline{C}\longrightarrow\mathbb{P}(\omega_{\overline{C}}\oplus\mathcal{O}_{\overline{C}}),
\qquad v:C\longrightarrow[X/T].
\]
At a twisted node whose stabiliser has order \(r\), the balanced local model is the quotient
\[
\left[\operatorname{Spec}\mathbb{C}[x,y]/(xy)\,\big/\,\mu_r\right],
\qquad \zeta\cdot(x,y)=(\zeta x,\zeta^{-1}y)\quad(\zeta\in\mu_r),
\]
and representability requires the induced map from \(\mu_r\) to the stabiliser of the image point to be injective. We refer to \cite[Definition 7.2]{GoSo-Pr17} for more details.

Condition~\ref{it:gauged-semistable} of Definition~\ref{def:affine-gauged} includes the point \(\mathfrak{r}_v\) of a transition component, where the scaling is infinite. In general the domain of a stable affine gauged map is a tree of ordinary bubbles, affine components, and quotient components. An isomorphism between two stable affine gauged maps consists of an isomorphism \(\varphi:C\to C'\) and an isomorphism of bundles \(\widetilde{\varphi}:P\to\varphi^*P'\) such that
\[
\varphi(x_i)=x_i',\qquad
\varphi^*\Omega'=\Omega,\qquad
\widetilde{\varphi}_X\circ u=\varphi^*u'.
\]

\subsection{The quantum Kirwan map}

We let
\[
A_{n,d}(X)=\overline{M}_{n,1}^{T}(\mathbb{A},X,d),
\qquad A_d(X)=A_{1,d}(X),
\]
denote the moduli space of stable affine gauged maps to \(X\) with \(n\) finite markings and gauged degree \(d=v_*[C]\in H_2^T(X)\), where the symbol \(\mathbb{A}\) refers to the affine line. It is proper \cite[Theorem 1.1]{GoSo-Pr17}, and it carries a virtual fundamental class \([A_{n,d}(X)]^{\mathrm{vir}}\) \cite{Wo-Qu15a,Wo-Qu15b,Wo-Qu15c}. The evaluation maps at the finite markings are
\[
e_i:A_{n,d}(X)\longrightarrow[X/T],\qquad
(C,\underline{x},\Omega,P,u)\longmapsto(x_i^*P,u|_{x_i}),
\qquad 1\leq i\leq n.
\]
Because of the stabiliser, the evaluation at the root marking takes values in the rigidified inertia stack. For an affine gauged map \(v=(P,u)\) the root marking is a gerbe \(\Sigma_0\cong B\mu_r\), and the restriction \(v|_{\Sigma_0}:B\mu_r\to\mathcal{X}\) is given, after choosing a framing, by a point \(x\in X^{\operatorname{ss}}\) and a homomorphism \(\rho_\infty:\mu_r\to\operatorname{stab}(x)\) to the stabiliser of \(x\), which is injective because \(v\) is representable. Then \(g=\rho_\infty(e^{2\pi i/r})\) fixes \(x\) and has order \(r\). In families the gerbe at the marking need not admit a global trivialisation, and the canonical evaluation is the map
\[
e_\infty:A_{n,d}(X)\longrightarrow\overline{I}\mathcal{X},
\qquad v=(P,u)\longmapsto(x,g),
\]
where the rigidification keeps the sector labelled by \(g\) and replaces the stabiliser \(\operatorname{stab}(x)\) by \(\operatorname{stab}(x)/\langle g\rangle\). We refer to \cite[\S 4 and Definition 7.2]{GoSo-Pr17} for further details. In cohomology we use the normalised orbifold push-forward \((e_\infty)_*^{\mathrm{orb}}\) of Definition~\ref{def:orbifold-pushforward}, which already contains the inversion \(g\mapsto g^{-1}\). We obtain the correspondences
\begin{equation}\label{eq:affine-correspondence}
[X/T]^n\xleftarrow{\ (e_1,\ldots,e_n)\ }A_{n,d}(X)\xrightarrow{\ e_\infty\ }\overline{I}\mathcal{X},
\qquad
[X/T]\xleftarrow{\ e_1\ }A_d(X)\xrightarrow{\ e_\infty\ }\overline{I}\mathcal{X},
\end{equation}
which induce maps in cohomology as in Definition~\ref{def:correspondence}, with the normalised orbifold push-forward in place of the push-forward. The quantum Kirwan map is the generating series of these correspondences.

We regard the quantum Kirwan map as a formal map near the origin. To this end we fix a formal variable \(t\), and we evaluate the Taylor series of the quantum Kirwan map on bulk classes which are divisible by \(t\). The same convention applies with several formal variables and the ideal which they generate, as in \S\ref{s:big-shift}. Alternatively, by Remark~\ref{rem:energy} the series converges on even bulk classes of strictly positive Novikov valuation.

\begin{definition}\label{def:K}
The \emph{quantum Kirwan map} is the formal map
\begin{equation}\label{eq:kappa}
\kappa_X^T:t\,\mathcal{QH}_T^{\mathrm{even}}(X)[[t]]\longrightarrow\mathcal{QH}(\mathcal{X})[[t]],
\qquad
\tau\longmapsto\sum_d\sum_{n\geq0}\frac{q^d}{n!}
(e_\infty)_*^{\mathrm{orb}}\left(\prod_{j=1}^ne_j^*\tau
\cap[A_{n,d}(X)]^{\mathrm{vir}}\right),
\end{equation}
where \(\mathcal{QH}_T^{\mathrm{even}}(X)\subset\mathcal{QH}_T(X)\) denotes the subspace of the classes of even degree, and \(d\) runs over the classes in \(H_2^T(X)\) which are degrees of stable affine gauged maps.
\end{definition}

For an even tangent vector \(a\), the \emph{linearisation} at the origin sends \(a\) to the coefficient of \(t\) in the expansion
\[
\kappa_X^T(ta)=\kappa_X^T(0)+t\,D_0\kappa_X^T(a)+O(t^2).
\]
For an odd tangent vector we take the coefficient of an odd parameter with square zero. The constant term \(\kappa_X^T(0)\) need not vanish. Explicitly, \(D_0\kappa_X^T\) is the sum over the degrees of the maps induced by the correspondences \(A_d(X)\), that is,
\begin{equation}\label{eq:K}
D_0\kappa_X^T:T_0\mathcal{QH}_T(X)\longrightarrow T_{\kappa_X^T(0)}\mathcal{QH}(\mathcal{X}),
\qquad
a\longmapsto\sum_dq^d(e_\infty)_*^{\mathrm{orb}}
\left(e_1^*a\cap[A_d(X)]^{\mathrm{vir}}\right).
\end{equation}
More generally, the linearisation at a bulk parameter \(\tau\) is given by the correspondences \(A_{n+1,d}(X)\), that is,
\[
D_\tau\kappa_X^T(a)=
\sum_d\sum_{n\geq0}\frac{q^d}{n!}(e_\infty)_*^{\mathrm{orb}}
\left(e_1^*a\prod_{j=2}^{n+1}e_j^*\tau
\cap[A_{n+1,d}(X)]^{\mathrm{vir}}\right).
\]
We use this formula in \S\ref{s:big-shift}.

The rotation-equivariant version is constructed in \cite[\S\S 8.2 and 9.4]{Wo-Qu15c}. The rotation group \(\mathbb{C}_z^\times\) acts on affine gauged maps by
\[
r\cdot(C,\underline{x},\Omega,P,u)
=(C,\underline{x},r\Omega,P,u).
\]
In the affine chart of the projectivised scaling this is \(r\cdot[\Omega:1]=[r\Omega:1]\). The values zero and infinity are fixed, so the action extends to the whole moduli space. We obtain an equivariant virtual fundamental class \([A_{n,d}(X)]^{\mathrm{vir}}_{\mathbb{C}_z^\times}\), and the correspondences \eqref{eq:affine-correspondence} are equivariant for the trivial action of the rotation group on \([X/T]\) and on \(\overline{I}\mathcal{X}\).

\begin{definition}\label{def:Khat}
The \emph{equivariant quantum Kirwan map}
\[
\widehat{\kappa}_X^T \colon  t\,\mathcal{QH}_{\widehat{T}}^{\mathrm{even}}(X)[[t]]\longrightarrow\mathcal{QH}_{\mathbb{C}^\times}(\mathcal{X})[[t]]
\]
is defined by the formula \eqref{eq:kappa}, with the virtual fundamental classes replaced by the \(\mathbb{C}_z^\times\)-equivariant ones. Its linearisation at \(\tau=0\) is
\begin{equation}\label{eq:Khat}
D_0\widehat{\kappa}_X^T(a)=\sum_dq^dA_d(a),
\qquad\text{where}\qquad
A_d(a)=(e_\infty)_*^{\mathrm{orb}}
\left(e_1^*a\cap[A_d(X)]^{\mathrm{vir}}_{\mathbb{C}_z^\times}\right).
\end{equation}
\end{definition}

\begin{remark}\label{rem:linearity}
The operators \(A_d\) and \(D_0\widehat{\kappa}_X^T\) are linear over \(H^*(B\mathbb{C}_z^\times)=\mathbb{Q}[z]\), and \(D_0\widehat{\kappa}_X^T\) is also linear over \(\Lambda\), that is,
\[
A_d(f(z)a)=f(z)A_d(a),\qquad
D_0\widehat{\kappa}_X^T(q^\gamma a)=q^\gamma D_0\widehat{\kappa}_X^T(a).
\]
These identities follow from the projection formula and from the definition of the Novikov completion. However, the operators are not linear over \(H^*(BT)\), because \(T\) has been quotiented out at the root marking. For example, if \(P_{\mathrm{univ}}\) denotes the universal bundle, then
\[
e_1^*\lambda_\chi
=c_1\bigl(x_1^*P_{\mathrm{univ}}(\mathbb{C}_\chi)\bigr),
\]
and there is no corresponding class \(\lambda_\chi\) on \(I\mathcal{X}\) that could be taken outside \((e_\infty)_*^{\mathrm{orb}}\). In other words, an equivariant class pulled back by the evaluation at a finite marking stays inside the integral, and we use this when we apply \(\Phi_\eta^{-1}\) in the gluing formula.
\end{remark}

We shall use the fact that there is only one stable affine scaled curve with one finite marking.

\begin{lemma}\label{lem:one-marked-curve}
Every stable affine scaled curve with one finite marking is isomorphic to \((\mathbb{P}^1,\infty,0,dy)\), where \(y\) is the affine coordinate on \(\mathbb{P}^1\), and this curve has no non-trivial automorphisms.
\end{lemma}
\begin{proof}
Let \((C,x_0,x_1,\Omega)\) be a stable affine scaled curve with one finite marking. A terminal component without markings has only one special point, so it is unstable whatever its scaling. Hence every terminal component contains a marking, and \(C\) is a chain of components with \(x_0\) and \(x_1\) on its two ends. If \(C\) is irreducible, its only special points are the two markings. Otherwise each end of the chain contains one marking and one node, and every other component contains two nodes and no marking. In both cases every component has exactly two special points, so by stability every component is a transition component. By the monotonicity condition there is at most one transition component on the path from the root to the component containing \(x_1\), and therefore \(C\) is irreducible. By condition~\ref{it:scaled-pole} of Definition~\ref{def:scaled-curve}, we have \(\Omega=c\,dy'\) for some \(c\in\mathbb{C}^\times\), where \(y'\) is an affine coordinate on \(C\) with a pole at \(x_0\) and a zero at \(x_1\). The coordinate \(y=cy'\) identifies \((C,x_0,x_1,\Omega)\) with \((\mathbb{P}^1,\infty,0,dy)\). An automorphism of this curve fixes \(0\) and \(\infty\), so it is of the form \(y\mapsto ay\), and it preserves \(dy\) only if \(a=1\). This completes the proof.
\end{proof}

\section{The quotient of the Seidel space}\label{s:product}

The quotient stack \([E_\eta(X)/T]\) is isomorphic to the product \([X/T]\times\mathbb{P}^1\) (Proposition~\ref{prop:product}). This is the description of gauged maps to the Seidel space that we use in the cobordism, and it also allows us to choose a polarisation of the Seidel space.

\subsection{The base projection}

Let \((P,u)\) be a gauged map with target \(E_\eta(X)\), so that \(\pi_P:P\to C\) is a principal \(T\)-bundle and \(u:C\to P(E_\eta(X))\) is a section of the associated bundle. The torus \(T\) acts on \(E_\eta(X)\) along the fibres of the projection \(p:E_\eta(X)\to\mathbb{P}^1\), that is, \(p(t\cdot e)=p(e)\) for \(t\in T\) and \(e\in E_\eta(X)\). Hence there is a well-defined map
\[
p_P:P(E_\eta(X))\longrightarrow C\times\mathbb{P}^1,
\qquad
[a,e]\longmapsto\bigl(\pi_P(a),p(e)\bigr).
\]
We use it to project a gauged map to the base of the Seidel space.

\begin{definition}\label{def:base-projection}
The \emph{base projection} of a gauged map \((P,u)\) with target \(E_\eta(X)\) is the composition
\[
f=\operatorname{pr}_2\circ p_P\circ u:
C\longrightarrow\mathbb{P}^1.
\]
The base projection of an affine gauged map \((C,\underline{x},\Omega,P,u)\) with target \(E_\eta(X)\) is that of its underlying pair \((P,u)\).
\end{definition}

Equivalently, \(f\) is the map characterised by \(p_P\circ u=(\operatorname{id}_C,f)\). If \(u(y)=[a,[x,v_1,v_2]]\) for a point \(y\in C\), then \(f(y)=[v_1:v_2]\). The construction commutes with base change.

\subsection{The product description}

The quotient stack \([E_\eta(X)/T]\) has a product description. Under this identification, a gauged map with base projection \(f\) carries the principal bundle obtained by twisting its original bundle by \(f^*P_\eta\).

\begin{proposition}\label{prop:product}
There is a canonical isomorphism of stacks
\begin{equation}\label{eq:product-stack}
[E_\eta(X)/T]\cong[X/T]\times\mathbb{P}^1,
\end{equation}
which is equivariant for the rotation group acting by \(w\mapsto rw\) on \(\mathbb{P}^1\) and trivially on \([X/T]\). Under this isomorphism, a gauged map \((P,u):C\to[E_\eta(X)/T]\) corresponds to a triple \((Q,v,f)\), where \(f\) is the base projection of \((P,u)\) and \((Q,v)\) is a gauged map to \([X/T]\) with bundle
\begin{equation}\label{eq:tensor-change}
Q=P\otimes f^*P_\eta.
\end{equation}
The inverse correspondence is given by \(P=Q\otimes(f^*P_\eta)^{-1}\).
\end{proposition}
\begin{proof}
By definition we have
\[
[E_\eta(X)/T]=[(X\times V)/(T\times\mathbb{C}^\times)],
\]
where \(T\times\mathbb{C}^\times\) acts by \((t,s)\cdot(x,v)=(t\eta(s)x,s^{-1}v)\). The automorphism \((t,s)\mapsto(t\eta(s),s)\) of \(T\times\mathbb{C}^\times\), whose inverse is \((t',s)\mapsto(t'\eta(s)^{-1},s)\), untwists this action. In the new coordinates \((t',s)\) the action is \((t',s)\cdot(x,v)=(t'x,s^{-1}v)\), so each factor of the group acts on only one factor of the product, and
\[
[(X\times V)/(T\times\mathbb{C}^\times)]
\cong[X/T]\times[V/\mathbb{C}^\times]
\cong[X/T]\times\mathbb{P}^1.
\]
This proves \eqref{eq:product-stack}. The rotation changes only the second coordinate of \(v\), since \(r\cdot[x,v_1,v_2]=[x,v_1,rv_2]\) by \eqref{eq:residual-action}. Hence it commutes with the change of coordinates, and the isomorphism is equivariant.

For the second statement, choose local frames \(p_i\) of \(P\) and \(r_i\) of \(f^*P_\eta\) over an open cover \(\{U_i\}\) of \(C\), with transition functions \(g_{ij}\) and \(h_{ij}\), that is, \(p_j=p_ig_{ij}\) and \(r_j=r_ih_{ij}\). In these frames the section \(u\) is represented by maps \(u_i:U_i\to X\), and by the convention of Definition~\ref{def:associated} they satisfy \(u_i=g_{ij}h_{ij}u_j\). The local frames \([p_i,r_i]\) of \(Q=P\otimes f^*P_\eta\) have transition functions \(g_{ij}h_{ij}\), so the same maps \(u_i\) define a section \(v:C\to Q(X)\), and \((Q,v)\) is the gauged map of the statement. Inverting the transition functions \(h_{ij}\) reverses this construction. This completes the proof.
\end{proof}

We let \(\Psi\) denote the composition of the isomorphism \eqref{eq:product-stack} with the projection to \([X/T]\), that is,
\[
\Psi:[E_\eta(X)/T]\xrightarrow{\ \cong\ }[X/T]\times\mathbb{P}^1
\xrightarrow{\ \operatorname{pr}_1\ }[X/T].
\]
From now on \(P\) denotes the bundle of a gauged map to the Seidel space, and \(Q\) denotes the bundle in the product description. By Lemma~\ref{lem:tensor}, for every character \(\chi\) we have
\[
Q(\mathbb{C}_\chi)
=P(\mathbb{C}_\chi)\otimes f^*P_\eta(\mathbb{C}_\chi),
\qquad
P(\mathbb{C}_\chi)
=Q(\mathbb{C}_\chi)\otimes f^*P_\eta(\mathbb{C}_\chi)^\vee.
\]
The product description also splits the equivariant degree of a map to the Seidel space into a gauged degree and a degree on the base.

\begin{corollary}\label{cor:product-degree}
There is an identification \(H_2^T(E_\eta(X);\mathbb{Q})\cong H_2^T(X;\mathbb{Q})\oplus\mathbb{Q}\) under which a gauged map with product description \((Q,v,f)\) has degree \((D,m)\), where \(D\) is the gauged degree of \((Q,v)\) and \(m=\deg f\). If the bundle \(P\) of the gauged map is trivial and the map is an ordinary section of class \(\sigma\), then \((D,m)=(\operatorname{cl}_\eta(\sigma),1)\).
\end{corollary}
\begin{proof}
Since \(H_1(\mathbb{P}^1)=0\), the K\"unneth formula for \eqref{eq:product-stack} gives the direct sum decomposition in degree two, and the two components of a class are its push-forwards under the two projections. If \(P\) is trivial, then \eqref{eq:tensor-change} gives \(Q=f^*P_\eta\) with its tautological section. This is the gauged map defined by the classifying map \(c_\eta\) of \S\ref{ss:section-classes}, so \(D=\operatorname{cl}_\eta(\sigma)\) by Definition~\ref{def:delta}, and the degree of \(f\) is one for a section.
\end{proof}

We call \(m=\deg f\) the \emph{base degree} of the gauged map, and we use the same name for the degree of \(f\) on a single component of the domain.

We shall also need the restrictions of \(\Psi\) to the fibres of the Seidel space over \(0\) and \(\infty\). By Proposition~\ref{prop:product}, the morphism \(\Psi\) is equivariant for the trivial action of the rotation group on \([X/T]\), so it induces a pull-back
\[
\Psi^*:H_T^*(X)[z]\longrightarrow H_{\widehat{T}}^*(E_\eta(X)).
\]
We give \(\mathcal{O}_{\mathbb{P}^1}(-1)\) the linearisation induced by the action \((r,(v_1,v_2))\mapsto(v_1,rv_2)\) of the rotation group on its total space, and we let \(\vartheta=c_1^{\mathbb{C}_z^\times}(\mathcal{O}_{\mathbb{P}^1}(-1))\) denote its equivariant first Chern class. Over \(0\) the pull-back \(\Psi^*\) is the identity, and over \(\infty\) it is the change of equivariant parameters \(\Phi_\eta\) of Lemma~\ref{lem:fibre-actions}.

\begin{lemma}\label{lem:Psi-restrictions}
For every \(b\in H_T^*(X)[z]\), we have
\begin{equation}\label{eq:Psi-restrictions}
i_0^*\Psi^*b=b,\qquad
i_\infty^*\Psi^*b=\Phi_\eta(b).
\end{equation}
Moreover, for every character \(\chi\) we have
\begin{equation}\label{eq:Psi-character}
\Psi^*\lambda_\chi=\lambda_\chi1_{E_\eta(X)}+\langle\chi,\eta\rangle\,p^*\vartheta,
\qquad
\vartheta|_0=0,\qquad
\vartheta|_\infty=z.
\end{equation}
\end{lemma}
\begin{proof}
We use the description \eqref{eq:tensor-change} of \(\Psi\). A map from a scheme to \(X_0\) is a gauged map to \(E_\eta(X)\) with trivial bundle and with base projection constant equal to \(0\), so the bundle of its product description is the trivial bundle whose fibre is the fibre of \(P_\eta\) over \(0\). This fibre is trivialised by the point \((1,0)\) of \(V\), which is fixed by the rotation group. Hence \(\Psi\circ i_0\) is the quotient map \(X\to[X/T]\), equivariantly for the action \(\rho_0\) on \(X\) and for the trivial action of the rotation group on \([X/T]\), and \(i_0^*\Psi^*\) is the identity. In the same way, \(\Psi\circ i_\infty\) is the quotient map once the fibre of \(P_\eta\) over \(\infty\) is trivialised by the point \((0,1)\) of \(V\). The rotation by \(r\) sends this point to \((0,r)\), which in \(P_\eta=\mathcal{O}_{\mathbb{P}^1}(-1)^\times\times_\eta T\) is its translate by \(\eta(r)\in T\). Therefore \(\Psi\circ i_\infty\) is the morphism of quotient stacks induced by the identity of \(X\) and by the automorphism \(\alpha_\eta\) of \(\widehat{T}\), which intertwines the action \(\rho_\eta\) with the action \(\rho_0\). By Lemma~\ref{lem:fibre-actions}, the map which it induces in cohomology is \(\Phi_\eta\). This proves \eqref{eq:Psi-restrictions}.

For \eqref{eq:Psi-character}, recall that \(\lambda_\chi\) is the first Chern class of the line bundle on \([X/T]\) whose pull-back by a gauged map with bundle \(Q\) is \(Q(\mathbb{C}_\chi)\). By the formula for \(Q(\mathbb{C}_\chi)\) after Proposition~\ref{prop:product} and by the proof of Lemma~\ref{lem:seidel-degree}, its pull-back by \(\Psi\) is the tensor product of the line bundle defined by the character \(\chi\) of \(T\) with \(p^*\mathcal{O}_{\mathbb{P}^1}(-1)^{\otimes\langle\chi,\eta\rangle}\), compatibly with the rotation. Taking equivariant first Chern classes gives the formula for \(\Psi^*\lambda_\chi\). Finally, the fibres of \(\mathcal{O}_{\mathbb{P}^1}(-1)\) over \(0\) and \(\infty\) are spanned by \((1,0)\) and \((0,1)\), on which the rotation group acts with weights zero and one. This completes the proof.
\end{proof}

\subsection{The polarisation}

We choose a polarisation of the Seidel space, starting from the linearisation \(L\to X\).

\begin{lemma}\label{lem:polarisation}
For every sufficiently large integer \(N\), the Seidel space \(E_\eta(X)\) carries a \(T\)-linearised ample line bundle \(\mathscr{L}_N\), obtained from \(L\) and from a twist by \(\mathcal{O}_{\mathbb{P}^1}(N)\) on the base, whose semistable and stable loci satisfy
\[
E_\eta(X)^{\operatorname{ss}}=E_\eta(X)^{\operatorname{s}}
=E_\eta(X^{\operatorname{ss}}),
\qquad
[E_\eta(X)^{\operatorname{ss}}/T]\cong\mathcal{X}\times\mathbb{P}^1.
\]
With respect to \(\mathscr{L}_N\), a gauged map of degree \((D,1)\) has energy \(\omega(D)+N\).
\end{lemma}
\begin{proof}
The cocharacter \(\eta\) acts on \(L\) through the \(T\)-linearisation, and we descend \(L\) to the line bundle
\[
\mathscr{L}=(L\times V)/\mathbb{C}^\times
\longrightarrow E_\eta(X),\qquad
s\cdot(\ell,v)=(\eta(s)\ell,s^{-1}v),
\]
which is \(T\)-linearised and relatively ample over \(\mathbb{P}^1\). Under the isomorphism of Proposition~\ref{prop:product} we have \(c_1^T(\mathscr{L})=\Psi^*c_1^T(L)\). A power \(L^{\otimes k}\) embeds \(X\) equivariantly in a projective space, so \(E_\eta(X)\) is a closed subvariety of the projectivisation of a vector bundle on \(\mathbb{P}^1\), and the projection \(p\) is projective. Hence the line bundle \(\mathscr{L}_N=\mathscr{L}\otimes p^*\mathcal{O}_{\mathbb{P}^1}(N)\) is ample for \(N\) sufficiently large. We give \(p^*\mathcal{O}_{\mathbb{P}^1}(N)\) the trivial \(T\)-linearisation.

For a one-parameter subgroup \(\xi:\mathbb{C}^\times\to T\) and a \(T\)-linearised line bundle \(M\), let \(\mu^M(e,\xi)\) denote the weight of \(\xi\) on the fibre of \(M\) at the limit point \(\lim_{s\to0}\xi(s)e\). Let \(e\in E_\eta(X)\). A non-zero vector \(v\) on the line \(p(e)\) identifies \(X\) with the fibre of \(p\) through \(e\) by \(x\mapsto[x,v]\), and we let \(x\) denote the point which corresponds to \(e\). This identification is compatible with the action of \(T\) and with the linearisation of \(L\), since \(T\) commutes with \(\eta\). A change of \(v\) acts through \(\eta\), so the weights below do not depend on \(v\). We have
\[
\mu^{p^*\mathcal{O}_{\mathbb{P}^1}(N)}(e,\xi)=0,\qquad
\mu^{\mathscr{L}_N}(e,\xi)=\mu^L(x,\xi).
\]
By the Hilbert-Mumford numerical criterion, the semistable and stable loci of \(\mathscr{L}_N\) in each fibre of \(p\) are those of \(L\). Restricting \eqref{eq:product-stack} to the semistable locus gives
\[
[E_\eta(X^{\operatorname{ss}})/T]
\cong[X^{\operatorname{ss}}/T]\times\mathbb{P}^1
=\mathcal{X}\times\mathbb{P}^1.
\]
Finally, the first Chern class of \(\mathscr{L}_N\) and its pairing with a degree \((D,m)\) are
\[
c_1^T(\mathscr{L}_N)
=\Psi^*c_1^T(L)+N\,p^*c_1(\mathcal{O}_{\mathbb{P}^1}(1)),
\qquad
\left\langle c_1^T(\mathscr{L}_N),(D,m)\right\rangle
=\omega(D)+Nm.
\]
Taking \(m=1\) gives the energy \(\omega(D)+N\).
\end{proof}

Since \(N\) does not depend on the map, an energy bound \(\omega(D)+N<E\) for maps to the Seidel space is the same as the bound \(\omega(D)<E-N\).

\section{The cobordism}\label{s:comparison}

We construct a family of moduli spaces of affine gauged maps to the Seidel space over a projective line \(B\), and we compute the correspondences defined by its fibres over \(c=1\) and \(c=0\).

\subsection{The parameter line}

We begin with the base of the family. We let \(\mathbb{P}^1_w\) denote the base of the Seidel space with its affine coordinate \(w\), and similarly we let \(\mathbb{P}^1_c\) denote a projective line with affine coordinate \(c\).

\begin{definition}\label{def:B}
Let \(B\) be the moduli space of stable affine scaled maps to \(\mathbb{P}^1\) of degree one with trivial gauge group, whose finite marking maps to \(0\) and whose root marking maps to \(\infty\). Its objects are the tuples
\[
(C,x_0,x_1,\Omega,f),\qquad f:C\longrightarrow\mathbb{P}^1,\qquad
f_*[C]=[\mathbb{P}^1],\quad f(x_1)=0,\quad f(x_0)=\infty,
\]
where \((C,x_0,x_1,\Omega)\) is an affine scaled curve with one finite marking. Stability means that the group of automorphisms of \((C,x_0,x_1,\Omega)\) which preserve \(f\) is finite. We call the objects of \(B\) \emph{projected scaled maps}.
\end{definition}

\begin{figure}[htbp]
\centering
\begin{tikzpicture}[x=1cm,y=1cm,line width=0.7pt,font=\small]
  \node at (5.1,6.35) {\(B\cong\mathbb P^1_c\)};
  \draw (-0.25,5.35) -- (10.45,5.35);
  \draw (0.45,5.24) -- (0.45,5.46);
  \draw (5.15,5.24) -- (5.15,5.46);
  \draw (9.85,5.24) -- (9.85,5.46);
  \node[above] at (0.45,5.48) {\(c=0\)};
  \node[above] at (5.15,5.48) {\(c=1\)};
  \node[above] at (9.85,5.48) {\(c=\infty\)};
  \draw[densely dotted,black!50] (0.45,5.17) -- (0.45,4.77);
  \draw[densely dotted,black!50] (5.15,5.17) -- (5.15,4.77);
  \draw[densely dotted,black!50] (9.85,5.17) -- (9.85,4.77);

  \draw[fill=white] (0.45,3.54) circle[radius=0.72];
  \draw[pattern=north east lines,pattern color=black!35] (0.45,2.10) circle[radius=0.72];
  \fill (0.45,4.26) circle[radius=1.7pt];
  \fill (0.45,2.82) circle[radius=1.7pt];
  \fill (0.45,1.38) circle[radius=1.7pt];
  \node[above=3pt] at (0.45,4.26) {\(x_0\)};
  \node[below=3pt] at (0.45,1.38) {\(x_1\)};
  \node[anchor=west,align=left] at (1.35,3.54) {\(\Omega=dy\)\\[3pt]\(f\equiv\infty\)};
  \node[anchor=west,align=left] at (1.35,2.10) {\(\Omega\equiv0\)\\[3pt]\(\deg f=1\)};

  \draw[pattern=north east lines,pattern color=black!35] (5.15,2.82) circle[radius=1.44];
  \fill (5.15,4.26) circle[radius=1.7pt];
  \fill (5.15,1.38) circle[radius=1.7pt];
  \node[above=3pt] at (5.15,4.26) {\(x_0\)};
  \node[below=3pt] at (5.15,1.38) {\(x_1\)};
  \node[anchor=west,align=left] at (6.80,2.82) {\(\Omega=dw\)\\[3pt]\(f=\operatorname{id}\)};

  \draw[pattern=north east lines,pattern color=black!35] (9.85,3.54) circle[radius=0.72];
  \draw[fill=white] (9.85,2.10) circle[radius=0.72];
  \fill (9.85,4.26) circle[radius=1.7pt];
  \fill (9.85,2.82) circle[radius=1.7pt];
  \fill (9.85,1.38) circle[radius=1.7pt];
  \node[above=3pt] at (9.85,4.26) {\(x_0\)};
  \node[below=3pt] at (9.85,1.38) {\(x_1\)};
  \node[anchor=west,align=left] at (10.75,3.54) {\(\Omega\equiv\infty\)\\[3pt]\(\deg f=1\)};
  \node[anchor=west,align=left] at (10.75,2.10) {\(\Omega=dy\)\\[3pt]\(f\equiv0\)};

  \draw[pattern=north east lines,pattern color=black!35] (-0.20,0.30) rectangle (0.27,0.60);
  \node[anchor=west] at (0.42,0.45) {component of degree one};
  \node at (7.45,0.45) {\(f(x_1)=0,\qquad f(x_0)=\infty\)};
\end{tikzpicture}
\caption{The space \(B\cong\mathbb{P}^1_c\) at \(c=0\), \(c=1\), and \(c=\infty\). Each circle represents an irreducible component, and the hatched components are those on which \(f\) has degree one. For \(c\in\mathbb{C}^\times\) we have \(f=\operatorname{id}\) and \(\Omega=c\,dw\). The transition component on which \(f\) is constant is mapped to \(\infty\) at \(c=0\) and to \(0\) at \(c=\infty\), and \(dy\) denotes its scaling in an affine coordinate \(y\).}
\label{fig:projected-scaled-maps}
\end{figure}
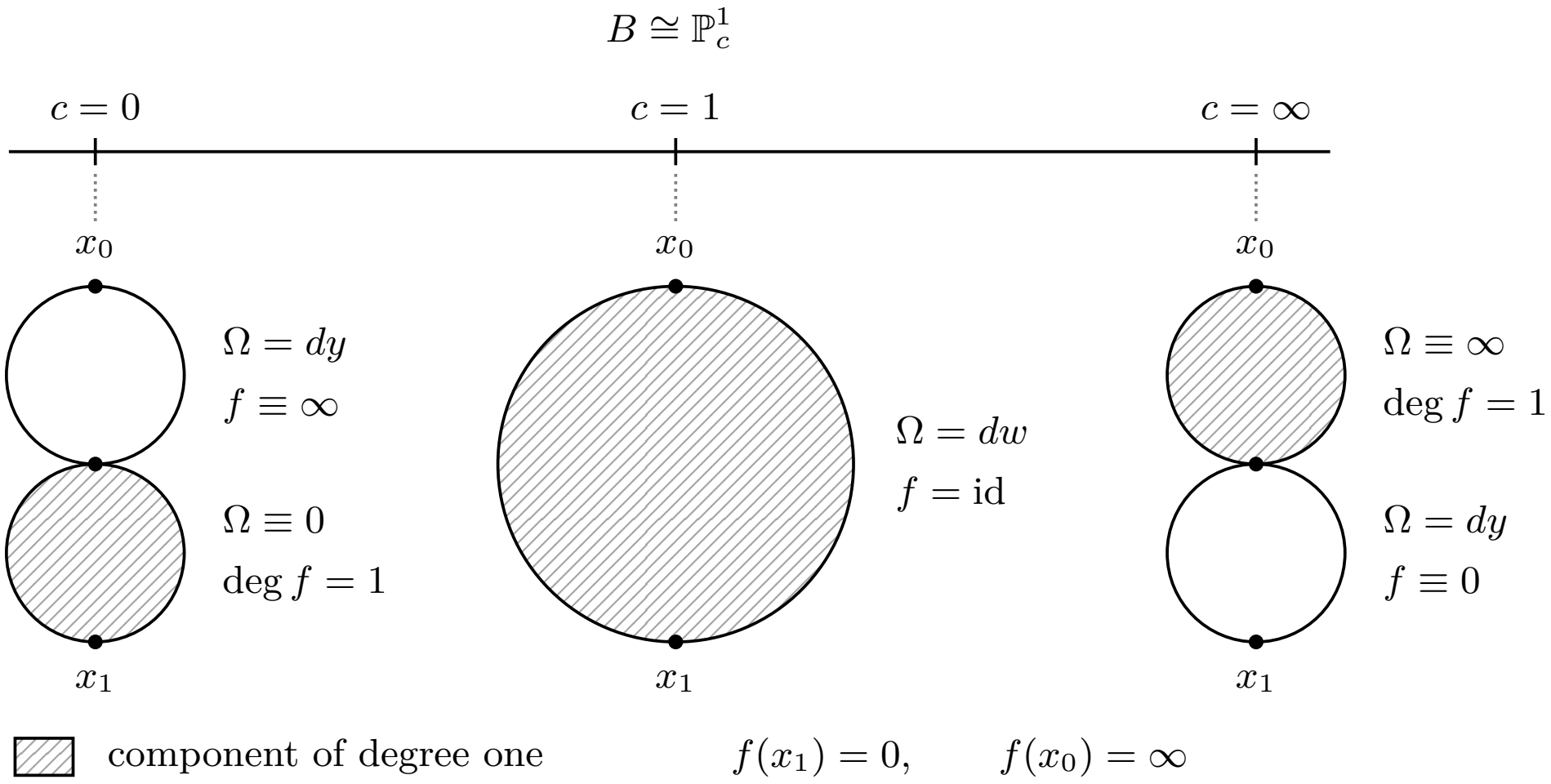

The space \(B\) can also be described as a fibre product. Let \(\mathcal{M}_{\mathbb{P}^1}=\overline{\mathcal{M}}_{1,1}(\mathbb{A},\mathbb{P}^1,1)\) be the moduli space of stable affine scaled maps to \(\mathbb{P}^1\) of degree one with one finite marking and trivial gauge group. The evaluation \(\operatorname{ev}\) at the two markings and the inclusion of the point \((0,\infty)\) in \((\mathbb{P}^1)^2\) give the Cartesian diagram
\[
\begin{tikzcd}[column sep=large]
B \arrow[r]\arrow[d]&
\mathcal{M}_{\mathbb{P}^1}\arrow[d,"\operatorname{ev}"]\\
\{(0,\infty)\}\arrow[r]&(\mathbb{P}^1)^2
\end{tikzcd}
\]
The next proposition describes \(B\) explicitly (see Figure~\ref{fig:projected-scaled-maps}).

\begin{proposition}\label{prop:B}
The space \(B\) is isomorphic to \(\mathbb{P}^1_c\). Over \(c\in\mathbb{C}^\times\) the map \(f\) is an isomorphism, and the corresponding object of \(B\) is
\begin{equation}\label{eq:ordinary-B}
(\mathbb{P}^1_w,\infty,0,c\,dw,\operatorname{id}).
\end{equation}
At \(c=0\), the domain consists of a component of degree one with zero scaling, which carries \(x_1\), and of a transition component on which \(f\) is constant, which carries \(x_0\) and which is attached to the first component at its point over \(\infty\). At \(c=\infty\), the domain consists of a component of degree one with infinite scaling, which carries \(x_0\), and of a transition component on which \(f\) is constant, which carries \(x_1\) and which is attached to the first component at its point over \(0\). Both boundary points are reduced and have trivial stabiliser.
\end{proposition}
\begin{proof}
We first describe the objects of \(B\). Since the total degree is one, exactly one component has degree one and \(f\) maps it isomorphically onto \(\mathbb{P}^1\), whilst \(f\) is constant on all the other components. The path between the two markings must contain the component of degree one, since \(f(x_1)\ne f(x_0)\). A branch off this path would end in a component on which \(f\) is constant and which has only one special point, and such a component is unstable whatever its scaling. Removing it and repeating the argument removes the whole branch, so a stable object has no such branches. Every remaining component on which \(f\) is constant lies on the path and has exactly two special points, so by stability it is a transition component. By the monotonicity condition there is at most one transition component on the path.

If the component of degree one is itself a transition component, then it is the only component. The degree-one map identifies it with \(\mathbb{P}^1_w\), with the two markings over \(\infty\) and \(0\). Its scaling is \(c\,dw\) for a unique \(c\in\mathbb{C}^\times\). This gives \eqref{eq:ordinary-B}. If the component of degree one has zero scaling, then the root marking cannot lie on it, since the scaling is infinite at the root marking. Hence there is a transition component between it and the root marking, which carries the root marking and which \(f\) maps to \(\infty\), and the finite marking lies on the component of degree one, at the point over \(0\). If instead the component of degree one has infinite scaling, then the finite marking cannot lie on it, so the transition component lies between it and the finite marking, it is mapped to \(0\), and it carries the finite marking, whilst the root marking lies on the component of degree one. These are the two boundary objects of the statement. Their stabilisers are trivial, because the component of degree one has no non-trivial automorphisms over \(\mathbb P^1_w\), and on the transition component the double pole and the other special point determine an affine coordinate \(y\) with \(\Omega=dy\), so that this component has no automorphisms either.

It remains to identify \(B\) with \(\mathbb{P}^1_c\) and to show that the boundary points are reduced. We construct a family over \(\mathbb{P}^1_c\) by a degeneration which is close to the deformation to the normal cone used in \cite{GoIr-Se17}. Let \(\mathcal{C}\) be the blow-up of \(\mathbb{P}^1_w\times\mathbb{P}^1_c\) at the two points \((\infty,0)\) and \((0,\infty)\). The projection to \(\mathbb{P}^1_c\) makes \(\mathcal{C}\) a family of nodal curves, and the projection to \(\mathbb{P}^1_w\) gives the map \(f\). We take the proper transforms of the sections \(w=\infty\) and \(w=0\) as the root marking and the finite marking, and we use the scaling \(c\,dw\) over \(c\in\mathbb{C}^\times\). Near \((\infty,0)\), let \(x=1/w\). The exceptional component has the coordinate \(y=c/x=cw\), and for fixed \(c\) we have \(dy=c\,dw\), so the limit of the scaling at \(c=0\) is \(dy\) on the exceptional component and zero on the proper transform of the fibre. On the exceptional component the node is the point \(y=0\) and the root marking is the point \(y=\infty\), and we obtain the boundary object at \(c=0\). Near \((0,\infty)\), let \(\varepsilon=1/c\) and \(y=w/\varepsilon=cw\). Again \(dy=c\,dw\) on each fibre, so the scaling on the exceptional component is \(dy\), the finite marking is the point \(y=0\), the node is the point \(y=\infty\), and the proper transform of the fibre has infinite scaling. This is the boundary object at \(c=\infty\). The local equations of the two nodes are
\[
xy=c\quad\text{near }c=0,\qquad
w(1/y)=\varepsilon\quad\text{near }c=\infty,
\]
which shows that the scaling extends to a section of the projectivised bundle.

Let \(h:\mathbb{P}^1_c\to B\) denote the morphism defined by this family. To see that \(h\) is an isomorphism, we use the parameter constructed in Lemma~\ref{lem:fixed-parameter}\ref{it:param-c} below on the stack \(\mathfrak{B}^{\mathrm{pre}}\) of prestable projected scaled maps. Its construction uses only the component of degree one and its differential, and it does not depend on the present proposition. The space \(B\) is the open substack of the stable objects of \(\mathfrak{B}^{\mathrm{pre}}\), and we let \(c:B\to\mathbb{P}^1_c\) denote the restriction of the parameter. By the local equations above and the classification of the geometric points, \(c\circ h\) is the identity on geometric points, and hence it is the identity, because \(\mathbb{P}^1_c\) is reduced. Conversely, \(B\) is reduced, because \(\mathfrak{B}^{\mathrm{pre}}\) is reduced by the proof of that lemma, and it is a separated algebraic space, by the properness of stable affine gauged maps with trivial gauge group \cite[Theorem 1.1]{GoSo-Pr17} and the triviality of its stabilisers. Hence the equaliser of \(h\circ c\) and the identity of \(B\) is closed. It contains all the geometric points by the classification, so the two morphisms agree. Thus \(h\) and \(c\) are inverse to each other, also on families over non-reduced bases.
\end{proof}

We shall also need the parameter \(c\) for curves which are not stable, and we define it directly, without stabilising. Let \(\mathfrak{C}^{\mathrm{pre}}\) denote the stack of prestable affine scaled curves with one finite marking, in the sense of Definition~\ref{def:scaled-curve}. It is an algebraic stack, locally of finite type \cite[Example 4.2(c),(d)]{Wo-Qu15b}, and it is reduced. To see this, we choose local charts by adding auxiliary sections through the smooth locus, pairwise distinct, until every component has three special points. These sections only provide coordinates for the deformations of the domain. They impose no condition on the scaling, so they may also be chosen on a component with infinite scaling which carries no marking, and the morphism which forgets them, without contracting any component, is smooth. On such a chart the deformations of the scaling satisfy the balanced gluing equations of \cite[proof of Theorem 2.5]{GoSo-Pr17}, which involve only the transition components and the nodes. The resulting local models are products of smooth factors and reduced toric varieties, and hence \(\mathfrak{C}^{\mathrm{pre}}\) is reduced. A \emph{prestable projected scaled map} is a tuple \((C,x_0,x_1,\Omega,f)\) as in Definition~\ref{def:B}, but without the stability condition. Thus \((C,x_0,x_1,\Omega)\) is an object of \(\mathfrak{C}^{\mathrm{pre}}\), and \(f\) is a map of degree one from \(C\) to \(\mathbb{P}^1\) such that \(f(x_1)=0\) and \(f(x_0)=\infty\). We let \(\mathfrak{B}^{\mathrm{pre}}\) denote the stack of prestable projected scaled maps, and we let
\[
\varphi:\mathfrak{B}^{\mathrm{pre}}\longrightarrow\mathfrak{C}^{\mathrm{pre}}
\]
be the morphism which forgets \(f\). As in the proof of Proposition~\ref{prop:B}, the domain of a prestable projected scaled map has exactly one component on which \(f\) has degree one, this component lies on the path between the two markings, and \(f\) is constant on every other component. The rotation group acts on \(\mathfrak{B}^{\mathrm{pre}}\) by \(f\mapsto rf\) in the coordinate \(w\) and by \(\Omega\mapsto r\Omega\). The following lemma defines the parameter \(c\) on \(\mathfrak{B}^{\mathrm{pre}}\) as the ratio of \(\Omega\) to \(f^*(dw)\), in which the two effects of the rotation cancel.

\begin{lemma}\label{lem:fixed-parameter}
The stacks \(\mathfrak{B}^{\mathrm{pre}}\) and \(\mathfrak{C}^{\mathrm{pre}}\) have the following properties.
\begin{enumerate}[label=(\roman*),nosep]
\item\label{it:param-smooth} The morphism \(\varphi\) is representable and smooth of relative dimension one. Its relative tangent space at an object is spanned by the vector field \(w\partial_w\) on \(\mathbb P^1_w\), which rescales \(f\).
\item\label{it:param-c} There is a unique morphism \(c:\mathfrak{B}^{\mathrm{pre}}\to\mathbb{P}^1_c\) whose value at an object \((C,x_0,x_1,\Omega,f)\) over a point is determined by the equation \(\Omega=c\,f^*(dw)\) on the component of degree one. Thus \(c=0\) if this component has zero scaling, \(c=\infty\) if it has infinite scaling, and \(c\in\mathbb{C}^\times\) if it is a transition component. The morphism \(c\) is invariant under the rotation group.
\item\label{it:param-product} The morphism \((\varphi,c)\) restricts to an isomorphism from \(c^{-1}(\mathbb{C}^\times)\) to \(\mathfrak{C}^{\mathrm{pre}}\times\mathbb{C}^\times\). In particular, for every \(c_0\in\mathbb{C}^\times\), every family of prestable affine scaled curves with one finite marking carries a unique map \(f\) which makes it a family of prestable projected scaled maps with parameter \(c_0\).
\end{enumerate}
\end{lemma}
\begin{proof}
We start with \ref{it:param-smooth}, for which we use the deformation theory of maps from a fixed curve. Let \((C,x_0,x_1,\Omega,f)\) be a prestable projected scaled map over a point, let \(C_*\) denote the component of degree one, and let \(F_{\mathrm{base}}=f^*T_{\mathbb{P}^1}\). Then
\[
F_{\mathrm{base}}|_{C_*}\cong\mathcal{O}_{\mathbb{P}^1}(2),
\qquad
F_{\mathrm{base}}|_{C_v}\cong\mathcal{O}_{\mathbb{P}^1}
\quad(C_v\ne C_*).
\]
Suppose that \(C\ne C_*\), and choose a terminal component \(C_v\ne C_*\), which meets the union \(C'\) of the other components at a single node \(b\). A section of \(F_{\mathrm{base}}\) on \(C'\) extends uniquely to \(C_v\), since a constant section on \(C_v\) is determined by its value at \(b\). Moreover, the evaluation at \(b\) of the sections on \(C_v\) is surjective, and \(H^1(C_v,F_{\mathrm{base}}|_{C_v})=0\). The normalisation sequence at \(b\) therefore gives
\[
H^i(C,F_{\mathrm{base}})
\cong H^i(C',F_{\mathrm{base}}|_{C'})
\qquad(i=0,1).
\]
Removing terminal components in this way until only \(C_*\) remains, we find that
\[
f^*:H^0(\mathbb{P}^1,T_{\mathbb{P}^1})
\xrightarrow{\ \cong\ }H^0(C,F_{\mathrm{base}}),
\qquad
H^1(C,F_{\mathrm{base}})=0.
\]
By cohomology and base change, the same holds in families. Let \(\mathfrak{H}\) denote the stack of objects of \(\mathfrak{C}^{\mathrm{pre}}\) together with a map \(f\) of degree one from the curve to \(\mathbb{P}^1\) such that \(f(x_0)\ne f(x_1)\), which is representable over \(\mathfrak{C}^{\mathrm{pre}}\) \cite[\S 4.3]{Wo-Qu15b}. The deformations and the obstructions of \(f\) for a fixed domain are \(H^0(C,F_{\mathrm{base}})\) and \(H^1(C,F_{\mathrm{base}})\), so \(\mathfrak{H}\) is smooth over \(\mathfrak{C}^{\mathrm{pre}}\) of relative dimension three, and its relative tangent space is \(H^0(\mathbb{P}^1,T_{\mathbb{P}^1})\). A vector field on \(\mathbb{P}^1\) can be prescribed at two distinct points, so the morphism from \(\mathfrak{H}\) to \(\mathfrak{C}^{\mathrm{pre}}\times(\mathbb{P}^1)^2\) given by the domain and by the evaluation of \(f\) at the two markings is smooth. At the point \((0,\infty)\) the differential of the evaluation is the surjection in the exact sequence
\[
0\longrightarrow\mathbb{C}\,w\partial_w
\longrightarrow H^0(\mathbb{P}^1,T_{\mathbb{P}^1})
\xrightarrow{\ (\operatorname{ev}_0,\operatorname{ev}_\infty)\ }
T_0\mathbb{P}^1\oplus T_\infty\mathbb{P}^1
\longrightarrow0.
\]
The vector field \(w\partial_w\) generates rotation of \(\mathbb P^1_w\) and fixes both incidence points. Hence the fibre \(\mathfrak{B}^{\mathrm{pre}}\) of the evaluation over \((0,\infty)\) is smooth over \(\mathfrak{C}^{\mathrm{pre}}\) of relative dimension one, with relative tangent space \(\mathbb{C}\,w\partial_w\). This proves \ref{it:param-smooth}.

For \ref{it:param-c}, note first that \(\mathfrak{B}^{\mathrm{pre}}\) is reduced, since \(\mathfrak{C}^{\mathrm{pre}}\) is reduced and \(\varphi\) is smooth. Let \(\mathcal{C}\to\mathfrak{B}^{\mathrm{pre}}\) be the universal curve, and let \(\mathcal{C}^\circ\subset\mathcal{C}\) be the open substack of the points at which the curve is smooth over the base, the map \(f\) is unramified, and \(f\ne\infty\). The fibre of \(\mathcal{C}^\circ\) over an object is the component of degree one without its nodes and without its point over \(\infty\), so \(\mathcal{C}^\circ\to\mathfrak{B}^{\mathrm{pre}}\) is smooth and surjective with connected fibres. On \(\mathcal{C}^\circ\) the differential \(f^*(dw)\) generates the relative dualising sheaf, so there is a unique morphism \(\widetilde{c}:\mathcal{C}^\circ\to\mathbb{P}^1_c\) such that \(\Omega=\widetilde{c}\,f^*(dw)\) as sections of the projectivised bundle. We claim that \(\widetilde{c}\) is constant on the fibre over every point. This is clear if the component of degree one \(C_*\) has zero or infinite scaling. If \(C_*\) is a transition component, let \(\mathfrak{r}\) be its special point towards the root. It is either the root marking, or the node which joins \(C_*\) to the components towards the root, and these form a connected curve which contains \(x_0\) and on which \(f\) is constant. In both cases \(f(\mathfrak{r})=\infty\). By condition~\ref{it:scaled-pole} of Definition~\ref{def:scaled-curve}, the divisor of \(\Omega\) on \(C_*\) is \(-2\mathfrak{r}\), and this is also the divisor of \(f^*(dw)\), because \(f\) maps \(C_*\) isomorphically onto \(\mathbb{P}^1\). Hence the ratio of the two differentials is a constant in \(\mathbb{C}^\times\), which proves the claim. Since \(\mathcal{C}^\circ\times_{\mathfrak{B}^{\mathrm{pre}}}\mathcal{C}^\circ\) is reduced, the two pull-backs of \(\widetilde{c}\) to it agree, because they agree at every point. By descent along the smooth cover \(\mathcal{C}^\circ\to\mathfrak{B}^{\mathrm{pre}}\), the morphism \(\widetilde{c}\) is the pull-back of a unique morphism \(c\), which has the stated values. The rotation by \(r\) multiplies both \(\Omega\) and \(f^*(dw)\) by \(r\), so \(c\) is invariant. This proves \ref{it:param-c}.

For \ref{it:param-product}, let \((C,x_0,x_1,\Omega)\) be an object of \(\mathfrak{C}^{\mathrm{pre}}\) over a point, and let \(c_0\in\mathbb{C}^\times\). The scaling is infinite at \(x_0\), it is not infinite at \(x_1\), and it takes a single value at each node. By the monotonicity condition, the path between the two markings therefore contains exactly one transition component \(C_*\). Let \(y\) be the affine coordinate on \(C_*\) such that \(dy=\Omega\) and such that \(y\) vanishes at \(x_1\), or at the node of \(C_*\) towards \(x_1\) if \(x_1\) does not lie on \(C_*\). By \ref{it:param-c}, a map \(f\) with parameter \(c_0\) has degree one on \(C_*\), it is equal to \(y/c_0\) there, and it is constant on every other component. Conversely, these conditions define such a map. Hence \(f\) exists and is unique, and every automorphism of \((C,x_0,x_1,\Omega)\) preserves it. It follows that \((\varphi,c)\) induces a bijection between the isomorphism classes of the points of \(c^{-1}(\mathbb{C}^\times)\) and of \(\mathfrak{C}^{\mathrm{pre}}\times\mathbb{C}^\times\), and isomorphisms between their automorphism groups. To see that \((\varphi,c)\) is \'etale on \(c^{-1}(\mathbb{C}^\times)\), we deform \(f\) to \(f_\epsilon=(1+\epsilon)f\), with \(\epsilon^2=0\), keeping the domain and \(\Omega\) fixed. We obtain
\[
c_\epsilon
=\frac{\Omega}{f_\epsilon^*(dw)}
=\frac{c}{1+\epsilon}
=(1-\epsilon)c,
\qquad
dc(w\partial_w)=-c\ne0.
\]
By \ref{it:param-smooth}, both stacks are smooth of relative dimension one over \(\mathfrak{C}^{\mathrm{pre}}\), and \(w\partial_w\) spans the relative tangent space of \(\varphi\), so \((\varphi,c)\) is \'etale there. It is representable, because \(\varphi\) is, and by the first part of the argument its fibre over each geometric point of \(\mathfrak C^{\mathrm{pre}}\times\mathbb C^\times\) consists of a single point without automorphisms. A representable \'etale morphism with this property is an open immersion, and it is surjective, so it is an isomorphism. This proves the first statement. The second statement follows by restricting the inverse isomorphism to \(\mathfrak{C}^{\mathrm{pre}}\times\{c_0\}\). This completes the proof.
\end{proof}

The object \eqref{eq:ordinary-B} of \(B\) has parameter \(c\), and the two boundary objects of Proposition~\ref{prop:B} have parameters \(0\) and \(\infty\). We henceforth identify \(B\) with the projective line \(\mathbb{P}^1_c\), and all the families below are mapped to it by means of the parameter \(c\). In particular, the arguments below do not use the scheme structure of \(B\) as a moduli space.

The domains of affine gauged maps are twisted curves, and we shall need the same statements for them. Let \(\mathfrak{C}^{\mathrm{tw}}\) denote the stack of prestable twisted affine scaled curves with one finite marking, with stacky points as in \S\ref{s:affine} \cite{Wo-Qu15b}, and let
\[
\mathfrak{B}^{\mathrm{tw}}=\mathfrak{B}^{\mathrm{pre}}\times_{\mathfrak{C}^{\mathrm{pre}}}\mathfrak{C}^{\mathrm{tw}},
\]
where the morphism \(\mathfrak{C}^{\mathrm{tw}}\to\mathfrak{C}^{\mathrm{pre}}\) takes the coarse curve with its scaling. Thus an object of \(\mathfrak{B}^{\mathrm{tw}}\) is a twisted scaled curve together with a map \(f\) from its coarse curve as above. The morphism \(\mathfrak{C}^{\mathrm{tw}}\to\mathfrak{C}^{\mathrm{pre}}\) is flat. Indeed, its local charts are those of the stack of twisted curves, pulled back to the stack of scaled domains \cite[Example 4.2(d)]{Wo-Qu15b}. On a chart with fixed orders of the stabilisers, the coarse smoothing parameter of a balanced node of order \(r\) is the \(r\)-th power of its twisted smoothing parameter, whilst twisting a marking introduces no parameter. Adjoining these \(r\)-th roots gives a finite free extension, and the chart of \(\mathfrak{C}^{\mathrm{tw}}\) is its quotient by a finite group. By base change, the statements \ref{it:param-smooth} and \ref{it:param-product} of Lemma~\ref{lem:fixed-parameter} hold for the morphism \(\mathfrak{B}^{\mathrm{tw}}\to\mathfrak{C}^{\mathrm{tw}}\) and for the pull-back of \(c\) to \(\mathfrak{B}^{\mathrm{tw}}\), which we denote by the same letter.

\subsection{The family of affine gauged maps}\label{ss:family}

To define the cobordism, we take the moduli space of affine gauged maps to \(E_\eta(X)\) of base degree one, and we fix the values of the base projection at the two markings. Forgetting everything except the scaled curve and the base projection, and taking the parameter \(c\) of Lemma~\ref{lem:fixed-parameter}, then gives a family over \(B\).

\begin{definition}\label{def:W}
Let \(D\in H_2^T(X)\), and let \(\overline{M}^T_{1,1}(\mathbb{A},E_\eta(X),(D,1))\) be the moduli stack of stable affine gauged maps to \(E_\eta(X)\), polarised as in Lemma~\ref{lem:polarisation}, with one finite marking and degree \((D,1)\) in the sense of Corollary~\ref{cor:product-degree}. We let
\[
W_{\eta,D}\subset\overline{M}^T_{1,1}(\mathbb{A},E_\eta(X),(D,1))
\]
denote the closed substack of maps whose base projection \(f\) satisfies \(f(x_1)=0\) and \(f(x_0)=\infty\).
\end{definition}

Equivalently, let \(\mathcal{A}=\overline{M}^T_{1,1}(\mathbb{A},E_\eta(X),(D,1))\), and let \(\operatorname{ev}^{\mathrm{base}}:\mathcal{A}\to(\mathbb{P}^1)^2\) denote the evaluation of the base projection at the two markings. Then \(W_{\eta,D}\) is the fibre product
\[
\begin{tikzcd}[column sep=large]
W_{\eta,D}\arrow[r]\arrow[d]&
\mathcal{A}\arrow[d,"\operatorname{ev}^{\mathrm{base}}"]\\
\{(0,\infty)\}\arrow[r]&(\mathbb{P}^1)^2
\end{tikzcd}
\]
We equip \(W_{\eta,D}\) with the virtual fundamental class obtained from that of \(\mathcal{A}\) by refined pull-back along the inclusion \(\{(0,\infty)\}\hookrightarrow(\mathbb{P}^1)^2\). Forgetting the bundle and the map to \(X\), and keeping the twisted scaled curve and the base projection \(f\) of Definition~\ref{def:base-projection}, defines a morphism \(\Theta:W_{\eta,D}\to\mathfrak{B}^{\mathrm{tw}}\). Here \(f\) factors through the coarse domain because \(\mathbb{P}^1\) is a scheme. We let
\begin{equation}\label{eq:pi-W}
\pi=c\circ\Theta:W_{\eta,D}\longrightarrow B,
\qquad
(C,x_0,x_1,\Omega,P,u)\longmapsto
c(C,x_0,x_1,\Omega,f),
\end{equation}
where \(c\) is the parameter of Lemma~\ref{lem:fixed-parameter}. Thus an object of \(W_{\eta,D}\) lies over \(0\), over \(c\in\mathbb{C}^\times\), or over \(\infty\) according to whether the scaling on its component of degree one is zero, equal to \(c\,f^*(dw)\), or infinite. The space \(W_{\eta,D}\) inherits properness and an equivariant virtual class from \(\mathcal{A}\).

\begin{lemma}\label{lem:W-proper}
The stack \(W_{\eta,D}\) is proper and carries a virtual fundamental class. The action of the rotation group \(\mathbb{C}_z^\times\) which rotates the base of the Seidel space and multiplies the scaling preserves \(W_{\eta,D}\), and \(\pi\) is equivariant for the trivial action on \(B\).
\end{lemma}
\begin{proof}
The Seidel space \(E_\eta(X)\) is smooth and projective, and its stable and semistable loci agree by Lemma~\ref{lem:polarisation}, so the properness theorem \cite[Theorem 1.1]{GoSo-Pr17} applies to the moduli space of affine gauged maps to \(E_\eta(X)\) in each degree, and the closed substack defined by the two incidence conditions is proper as well. The refined pull-back along the regular embedding of \(\{(0,\infty)\}\) in the smooth surface \((\mathbb{P}^1)^2\) is defined whether or not the evaluation map is transverse to it, so the virtual class is well defined. The rotation of \(E_\eta(X)\) commutes with the action of \(T\) and preserves the semistable locus, and the multiplication of the scaling preserves the values zero and infinity and the conditions of Definition~\ref{def:scaled-curve}. The obstruction theory is functorial for these actions and has an equivariant lift, as in the construction of \(\widehat{\kappa}_X^T\). Since the points \(0\) and \(\infty\) of \(\mathbb{P}^1\) are fixed by the rotation, the action preserves \(W_{\eta,D}\), and the forgetful morphism \(\Theta\) is equivariant. By Lemma~\ref{lem:fixed-parameter} the parameter \(c\) is invariant, so \(\pi\) is equivariant for the trivial action on \(B\).
\end{proof}

For the computations in the fibres of \(\pi\) we describe the virtual class of \(W_{\eta,D}\) relative to \(\mathfrak{B}^{\mathrm{tw}}\). Recall that the tangent complex of a quotient stack \([Y/T]\) is represented on \(Y\) by
\begin{equation}\label{eq:quotient-tangent}
[\mathfrak{t}\otimes\mathcal{O}_Y\longrightarrow T_Y],
\end{equation}
where \(\mathfrak{t}=\operatorname{Lie}(T)\) is placed in degree \(-1\) and the differential is the infinitesimal action. The isomorphism \eqref{eq:product-stack} gives the splitting
\begin{equation}\label{eq:tangent-splitting}
T_{[E_\eta(X)/T]}
\cong\Psi^*T_{[X/T]}\oplus p^*T_{\mathbb{P}^1}.
\end{equation}
The obstruction theory of \(\mathcal{A}\) is relative to the stack \(\mathfrak{C}^{\mathrm{tw}}\) of scaled domains, and it is the dual of the derived push-forward of the pull-back of \(T_{[E_\eta(X)/T]}\) to the universal curve \cite[Examples 6.4(f) and 6.6(c)]{Wo-Qu15b}. Let \(\pi_C\) denote the projection of the universal curve, and let \(v_X=\Psi\circ v\) denote the universal gauged map \((Q,v)\) to \([X/T]\) of the product description. Only the first summand of \eqref{eq:tangent-splitting} is needed once we work relative to \(\mathfrak{B}^{\mathrm{tw}}\).

\begin{lemma}\label{lem:relative-class}
The complex
\[
E_X=\bigl(R\pi_{C*}v_X^*T_{[X/T]}\bigr)^\vee
\]
is a perfect relative obstruction theory for \(\Theta:W_{\eta,D}\to\mathfrak{B}^{\mathrm{tw}}\), and the virtual class which it defines is the class \([W_{\eta,D}]^{\mathrm{vir}}\) of Definition~\ref{def:W}. The same holds equivariantly for the rotation group.
\end{lemma}
\begin{proof}
We use the virtual pull-backs of Manolache \cite{Ma-Vi12}. For a morphism \(g\) with a perfect relative obstruction theory \(E\), let \(g^!_E\) denote the virtual pull-back, so that the virtual class defined by \(E\) is the virtual pull-back of the fundamental class of the base. Let \(\mathfrak{H}^{\mathrm{tw}}\) be the base change to \(\mathfrak{C}^{\mathrm{tw}}\) of the stack \(\mathfrak{H}\) of the proof of Lemma~\ref{lem:fixed-parameter}. Its objects are the objects of \(\mathfrak{C}^{\mathrm{tw}}\) together with a map \(f\) of degree one from the coarse curve to \(\mathbb{P}^1\) which takes different values at the two markings. By that proof, \(\mathfrak{H}^{\mathrm{tw}}\) is smooth over \(\mathfrak{C}^{\mathrm{tw}}\) with relative tangent bundle \(\pi_{C*}f^*T_{\mathbb{P}^1}\), the evaluation \(\mathfrak{H}^{\mathrm{tw}}\to(\mathbb{P}^1)^2\) at the two markings is flat, and \(\mathfrak{B}^{\mathrm{tw}}\) is its fibre over \((0,\infty)\). Let \(\mathcal{A}^\circ\subset\mathcal{A}\) be the open substack of the maps whose base projection takes different values at the two markings, which contains \(W_{\eta,D}\). By Proposition~\ref{prop:product}, a gauged map to \(E_\eta(X)\) is a gauged map to \(X\) together with a map to \(\mathbb{P}^1\). Hence the morphism \(\Theta_{\mathcal{A}}:\mathcal{A}^\circ\to\mathfrak{H}^{\mathrm{tw}}\) which forgets the bundle and the map to \(X\) identifies \(\mathcal{A}^\circ\) with an open substack of the relative stack of representable maps from the universal curve of \(\mathfrak{H}^{\mathrm{tw}}\) to \([X/T]\). This open substack is defined by the stability condition and by the conditions on the bundle of Definition~\ref{def:affine-gauged}, which are imposed on the gauged map to \(E_\eta(X)\), that is, after the inverse twist of Proposition~\ref{prop:product}. Away from the locus where \(c\) is finite and non-zero, the projection to \([X/T]\) by itself need not be an affine gauged map. The construction of the obstruction theory of a relative stack of maps gives \(E_X\) as an obstruction theory for \(\Theta_{\mathcal{A}}\), which is perfect on the stable locus by \cite[Example 6.4(b),(d),(f)]{Wo-Qu15b}. By \eqref{eq:tangent-splitting}, the obstruction theory of \(\mathcal{A}^\circ\) relative to \(\mathfrak{C}^{\mathrm{tw}}\) is the direct sum of \(E_X\) and of the pull-back of the cotangent bundle of \(\mathfrak{H}^{\mathrm{tw}}\) relative to \(\mathfrak{C}^{\mathrm{tw}}\). This splitting is compatible with the maps to the cotangent complexes, because the universal map to the product \([X/T]\times\mathbb{P}^1\) is the pair of its two projections, and its differential is the pair of their differentials. We therefore have a compatible triple of obstruction theories for the composition \(\mathcal{A}^\circ\to\mathfrak{H}^{\mathrm{tw}}\to\mathfrak{C}^{\mathrm{tw}}\) in the sense of \cite[Definition 4.5]{Ma-Vi12}, as in the proof of functoriality in \cite{KiKr-Fu03}. Since the virtual pull-back along a smooth morphism is the flat pull-back \cite[Remark 3.10]{Ma-Vi12}, the functoriality of virtual pull-backs \cite[Theorem 4.8]{Ma-Vi12} gives
\[
[\mathcal{A}^\circ]^{\mathrm{vir}}
=(\Theta_{\mathcal{A}})^!_{E_X}[\mathfrak{H}^{\mathrm{tw}}].
\]
Next, the inclusion \(i:\mathfrak{B}^{\mathrm{tw}}\to\mathfrak{H}^{\mathrm{tw}}\) is the base change of the inclusion \(j\) of the point \((0,\infty)\) in \((\mathbb{P}^1)^2\) along a flat morphism. Hence \(i\) is a regular embedding of codimension two, we have \(i^!=j^!\) on classes over \(\mathfrak{H}^{\mathrm{tw}}\) \cite[Theorem 6.2]{Fu-In98}, and \(i^![\mathfrak{H}^{\mathrm{tw}}]=[\mathfrak{B}^{\mathrm{tw}}]\). Since \(W_{\eta,D}=\mathcal{A}^\circ\times_{\mathfrak{H}^{\mathrm{tw}}}\mathfrak{B}^{\mathrm{tw}}\), and since virtual pull-backs commute with refined pull-backs along regular embeddings \cite[Theorem 4.3 and Remark 3.9]{Ma-Vi12}, we obtain
\[
[W_{\eta,D}]^{\mathrm{vir}}
=j^![\mathcal{A}^\circ]^{\mathrm{vir}}
=i^!(\Theta_{\mathcal{A}})^!_{E_X}[\mathfrak{H}^{\mathrm{tw}}]
=\Theta^!_{E_X}\,i^![\mathfrak{H}^{\mathrm{tw}}]
=\Theta^!_{E_X}[\mathfrak{B}^{\mathrm{tw}}].
\]
All the stacks and morphisms above carry compatible actions of the rotation group, and the same argument applies to the equivariant classes. This completes the proof.
\end{proof}

We let \(e^W_1\) and \(e^W_\infty\) denote the evaluations at the finite marking and at the root marking, followed by the projections to \([X/T]\) and to \(\overline I\mathcal X\) respectively, that is,
\[
\begin{aligned}
e^W_1:\quad
W_{\eta,D}&\xrightarrow{\ \operatorname{ev}_1\ }[E_\eta(X)/T]
\xrightarrow{\ \Psi\ }[X/T],\\
e^W_\infty:\quad
W_{\eta,D}&\xrightarrow{\ \operatorname{ev}_\infty\ }
\overline{I}(\mathcal{X}\times\mathbb{P}^1)
\cong\overline{I}\mathcal{X}\times\mathbb{P}^1
\xrightarrow{\ \operatorname{pr}_1\ }\overline{I}\mathcal{X},
\end{aligned}
\]
where \(\operatorname{ev}_1\) and \(\operatorname{ev}_\infty\) are the evaluations of affine gauged maps to \(E_\eta(X)\) at the finite marking and at the root marking. The identification of the rigidified inertia stacks in the second line holds because points of \(\mathbb{P}^1\) have trivial stabilisers. By Proposition~\ref{prop:product}, the map \(e^W_1\) is equivariant for the trivial action of \(\mathbb{C}_z^\times\) on \([X/T]\), so every \(a\in H_T^*(X)[z]\) defines a class
\[
(e^W_1)^*a\in H^*_{\mathbb{C}_z^\times}(W_{\eta,D}),
\]
which we can restrict to every fibre of \(\pi\). At the root marking we use the normalised orbifold push-forward \((e^W_\infty)_*^{\mathrm{orb}}\) of Definition~\ref{def:orbifold-pushforward}. The virtual class of a fibre of \(\pi\) is defined by refined pull-back from the corresponding point of \(B\).

\begin{definition}\label{def:fibre}
For a point \(c_0\in B\), let \(j_{c_0}:\{c_0\}\hookrightarrow B\) be the inclusion, and let \(W_{\eta,D,c_0}=W_{\eta,D}\times_B\{c_0\}\) be the fibre of \(\pi\) over \(c_0\). Its virtual class is the refined pull-back
\[
[W_{\eta,D,c_0}]^{\mathrm{vir}}=j_{c_0}^![W_{\eta,D}]^{\mathrm{vir}}.
\]
\end{definition}

We use the fibres over \(c_0=1\) and \(c_0=0\).

\subsection{The fibre over \texorpdfstring{\(c=1\)}{c=1}}

Over \(c=1\) the base projection can be recovered from the scaling. The change of bundle of Proposition~\ref{prop:product} then identifies the fibre, its evaluations, and its virtual class with those of the moduli space of affine gauged maps to \(X\).

\begin{proposition}\label{prop:general-fibre}
There is a \(\mathbb{C}_z^\times\)-equivariant isomorphism of stacks
\begin{equation}\label{eq:general-fibre}
W_{\eta,D,1}\cong A_D(X),
\end{equation}
which identifies the evaluations \(e^W_1\) and \(e^W_\infty\) with \(e_1\) and \(e_\infty\), and the virtual fundamental classes with each other.
\end{proposition}
\begin{proof}
We first show that the open substack \(\pi^{-1}(\mathbb{C}^\times)\) of \(W_{\eta,D}\) is isomorphic to \(A_D(X)\times\mathbb{C}^\times\), and then we compare the obstruction theories.

Let \((C,\underline{x},\Omega,P,u)\) be an object of \(\pi^{-1}(\mathbb{C}^\times)\), with base projection \(f\) and parameter \(c\). By Proposition~\ref{prop:product} it corresponds to a gauged map \((Q,v):C\to[X/T]\) with \(Q=P\otimes f^*P_\eta\), together with the map \(f\). Forgetting \(f\), we set
\[
F(C,\underline{x},\Omega,P,u)=\bigl((C,\underline{x},\Omega,Q,v),c\bigr).
\]
We check that \((C,\underline{x},\Omega,Q,v)\) is a stable affine gauged map to \(X\). Since \(c\in\mathbb{C}^\times\), by Lemma~\ref{lem:fixed-parameter} the component on which \(f\) has degree one is a transition component, and \(f\) is constant on every other component. On a component with zero scaling the bundle \(P\) is trivial and \(f^*P_\eta\) is pulled back from a point, so \(Q\) is trivial. This also holds in families, since there \(f^*P_\eta\) is pulled back from the base of the family, where it is locally trivial. On the components with infinite scaling, Lemma~\ref{lem:polarisation} identifies \([E_\eta(X)^{\operatorname{ss}}/T]\) with \(\mathcal{X}\times\mathbb{P}^1\), so \(v\) maps these components to \(\mathcal{X}\). At a point \(y\) of \(C\) with stabiliser \(\mu_r\), the map \(f\) factors through the coarse curve, so \(\mu_r\) acts trivially on the fibre of \(f^*P_\eta\). If \(\rho_{P,y}:\mu_r\to T\) denotes the homomorphism given by the action of the stabiliser on the fibre of \(P\) at \(y\), then
\[
\rho_{Q,y}(\zeta)
=\rho_{P,y}(\zeta)\rho_{f^*P_\eta,y}(\zeta)
=\rho_{P,y}(\zeta),
\]
so the homomorphism on the stabiliser does not change, and \((Q,v)\) is representable. As for stability, forgetting \(f\) does not affect the stability of a component on which \(f\) is constant. The component of degree one is a transition component and lies on the path between the two markings, so it has at least two special points, and it is stable as a component of the scaled curve even if its map to \(X\) is constant. Hence the automorphism group remains finite after forgetting \(f\). The degree of \((Q,v)\) is \(D\) by Corollary~\ref{cor:product-degree}, and so \(F\) takes values in \(A_D(X)\times\mathbb{C}^\times\).

Conversely, let \((C,\underline{x},\Omega,Q,v)\) be an object of \(A_D(X)\), and let \(c\in\mathbb{C}^\times\). By Lemma~\ref{lem:fixed-parameter}, the coarse scaled curve of \((C,\underline{x},\Omega)\) carries a unique map \(f\) to \(\mathbb{P}^1\) which makes it a prestable projected scaled map with parameter \(c\), and this also holds in families. We set \(P=Q\otimes(f^*P_\eta)^{-1}\), and we let \(u\) be the section with target \(E_\eta(X)\) obtained from \((v,f)\) by the inverse of the isomorphism \eqref{eq:product-stack}. The section \(u\) depends on \(f\) as well as on \(v\). The map \(f\) is constant on every component with zero or infinite scaling and has degree one on a transition component. The same argument as above, component by component, shows that \((C,\underline{x},\Omega,P,u)\) is a stable affine gauged map to \(E_\eta(X)\), and adding the map \(f\) does not enlarge the automorphism group. By construction it is an object of \(W_{\eta,D}\) over \(c\). This defines a functor \(G\) from \(A_D(X)\times\mathbb{C}^\times\) to \(\pi^{-1}(\mathbb{C}^\times)\).

The functors \(F\) and \(G\) are inverse to each other. Indeed, the map \(f\) is determined by the scaled curve and by \(c\), and on the bundles we have the canonical isomorphisms
\[
\begin{aligned}
\bigl(Q\otimes(f^*P_\eta)^{-1}\bigr)\otimes f^*P_\eta&\cong Q,\\
\bigl(P\otimes f^*P_\eta\bigr)\otimes(f^*P_\eta)^{-1}&\cong P,
\end{aligned}
\]
which are compatible with the sections by the description with transition functions in the proof of Proposition~\ref{prop:product}. Hence
\begin{equation}\label{eq:general-product}
\pi^{-1}(\mathbb{C}^\times)\cong A_D(X)\times\mathbb{C}^\times,
\end{equation}
compatibly with the projections to \(\mathbb{C}^\times\), and restricting to \(c=1\) gives \eqref{eq:general-fibre}. Under the simultaneous rotation, the gauged map \((Q,v)\) is invariant by Proposition~\ref{prop:product}, the parameter \(c\) is invariant by Lemma~\ref{lem:fixed-parameter}, and the scaling \(\Omega\) is sent to \(r\Omega\), which is the rotation action on \(A_D(X)\). Moreover, the two evaluations of \(W_{\eta,D,1}\) are the evaluations of \((Q,v)\), that is, \(e^W_1=e_1\circ F\) and \(e^W_\infty=e_\infty\circ F\).

It remains to compare the virtual classes. By Lemma~\ref{lem:relative-class}, the class \([W_{\eta,D}]^{\mathrm{vir}}\) is defined by the obstruction theory \(E_X\) relative to \(\mathfrak{B}^{\mathrm{tw}}\). By Lemma~\ref{lem:fixed-parameter}, the part of \(\mathfrak{B}^{\mathrm{tw}}\) over \(\mathbb{C}^\times\) is \(\mathfrak{C}^{\mathrm{tw}}\times\mathbb{C}^\times\), and \eqref{eq:general-product} is the base change of \(A_D(X)\to\mathfrak{C}^{\mathrm{tw}}\) along the projection to \(\mathfrak{C}^{\mathrm{tw}}\). Under this identification \(E_X\) is the pull-back of the obstruction theory of \(A_D(X)\) relative to \(\mathfrak{C}^{\mathrm{tw}}\), since both are the duals of the derived push-forward of the pull-back of \(T_{[X/T]}\) by the same universal gauged map \((Q,v)\). The projection is flat, and virtual pull-backs commute with flat pull-backs \cite[Theorem 4.1]{Ma-Vi12}, so the restriction of \([W_{\eta,D}]^{\mathrm{vir}}\) to \(\pi^{-1}(\mathbb{C}^\times)\) is \([A_D(X)]^{\mathrm{vir}}\boxtimes[\mathbb{C}^\times]\). Its refined pull-back to the point \(c=1\) is \([A_D(X)]^{\mathrm{vir}}\), and these identifications are equivariant for the rotation group. This completes the proof.
\end{proof}

Proposition~\ref{prop:general-fibre} computes the correspondence defined by the fibre over \(c=1\).

\begin{corollary}\label{cor:general-push}
For every \(a\in H_T^*(X)[z]\), we have
\[
(e^W_\infty)_*^{\mathrm{orb}}\bigl((e^W_1)^*a
\cap[W_{\eta,D,1}]^{\mathrm{vir}}\bigr)=A_D(a).
\]
\end{corollary}
\begin{proof}
This follows from the definition \eqref{eq:Khat} of \(A_D\) and from the identifications of the evaluations and of the virtual classes in Proposition~\ref{prop:general-fibre}.
\end{proof}

\subsection{The fibre over \texorpdfstring{\(c=0\)}{c=0}}\label{ss:zero-fibre}

The fibre over \(c=0\) parametrises affine gauged maps joined to stable sections of the Seidel space. We first describe the two pieces and their bubbles.

\begin{lemma}\label{lem:zero-tree}
Let \((C,\underline{x},\Omega,P,u)\) be an object of \(W_{\eta,D,0}\), with base projection \(f\). Then \(C\) has a unique component on which \(f\) has positive degree, and this component has zero scaling. The path from this component to the nearest transition component towards the root contains at least one node, and every component strictly between these two components has zero scaling and is mapped by \(f\) to \(\infty\). For every node \(b\) on this path, the normalisation of \(C\) at \(b\) is a disjoint union
\[
\nu:C_{\mathrm{sec}}\amalg C_{\mathrm{aff}}\longrightarrow C,
\qquad
\nu^{-1}(b)=\{b_{\mathrm{sec}},b_{\mathrm{aff}}\},
\]
such that
\[
\begin{aligned}
&x_1\in C_{\mathrm{sec}},\qquad
\Omega|_{C_{\mathrm{sec}}}=0,\qquad
\deg(f|_{C_{\mathrm{sec}}})=1,\qquad
f(b_{\mathrm{sec}})=\infty,\\
&x_0\in C_{\mathrm{aff}},\qquad
f|_{C_{\mathrm{aff}}}\equiv\infty.
\end{aligned}
\]
Moreover, the curve \(C_{\mathrm{aff}}\), with \(b_{\mathrm{aff}}\) as a new finite marking, is an affine scaled curve.
\end{lemma}
\begin{proof}
The object lies over \(c=0\), so the component of positive degree has zero scaling by the definition of the parameter \(c\) in Lemma~\ref{lem:fixed-parameter}. It lies on the path from \(x_1\) to \(x_0\), since otherwise \(f\) would be constant along that path, contrary to \(f(x_1)=0\) and \(f(x_0)=\infty\). By the monotonicity condition, the scaling is zero on the components of this path between the component of positive degree and the transition component towards the root. Every component which lies towards the root from the component of positive degree has base degree zero. These components form a connected curve containing \(x_0\), which is therefore mapped by \(f\) to \(\infty\). Cutting at a node of the path gives the two pieces of the statement, with the original scaling on the piece containing the root marking and zero scaling on the other piece.
\end{proof}

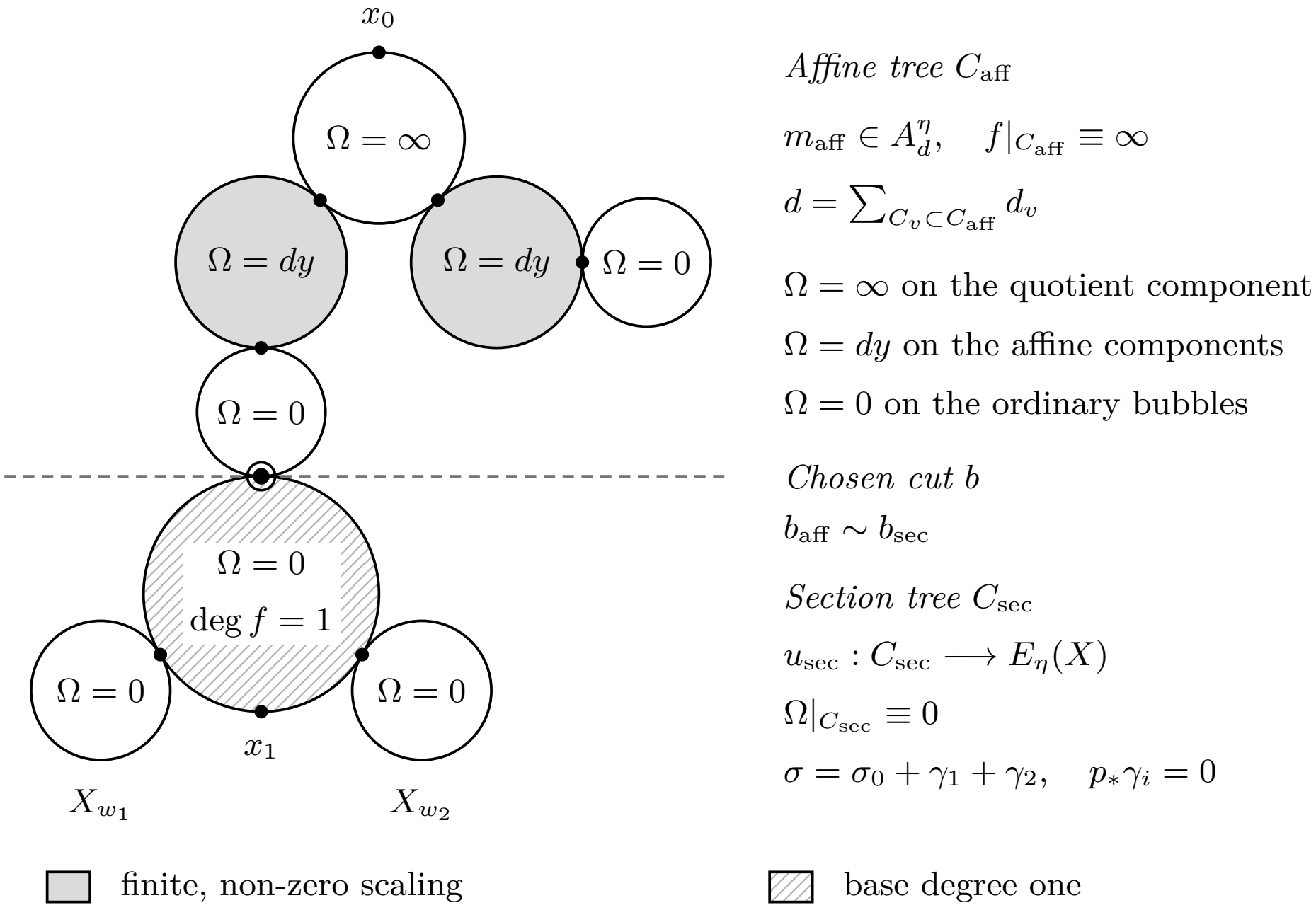
\begin{figure}[htbp]
\centering
\begin{tikzpicture}[x=1cm,y=1cm,line width=0.7pt,font=\small]
  \draw[fill=white] (3.10,9.30) circle[radius=0.80];
  \draw[fill=black!14] (2.00,8.138105) circle[radius=0.80];
  \draw[fill=black!14] (4.20,8.138105) circle[radius=0.80];
  \node at (3.10,9.30) {\(\Omega=\infty\)};
  \node at (2.00,8.138105) {\(\Omega=dy\)};
  \node at (4.20,8.138105) {\(\Omega=dy\)};
  \fill (2.55,8.719053) circle[radius=1.8pt];
  \fill (3.65,8.719053) circle[radius=1.8pt];
  \fill (3.10,10.10) circle[radius=1.8pt];
  \node[above=3pt] at (3.10,10.10) {\(x_0\)};

  \draw[fill=white] (2.00,6.738105) circle[radius=0.60];
  \draw[fill=white] (5.60,8.138105) circle[radius=0.60];
  \node at (2.00,6.738105) {\(\Omega=0\)};
  \node at (5.60,8.138105) {\(\Omega=0\)};
  \fill (2.00,7.338105) circle[radius=1.8pt];
  \fill (5.00,8.138105) circle[radius=1.8pt];

  \draw[pattern=north east lines,pattern color=black!30] (2.00,5.038105) circle[radius=1.10];
  \node[fill=white,inner sep=2pt,align=center] at (2.00,5.038105) {\(\Omega=0\)\\[4pt]\(\deg f=1\)};

  \draw[fill=white] (0.50,4.136717) circle[radius=0.65];
  \draw[fill=white] (3.50,4.136717) circle[radius=0.65];
  \node at (0.50,4.136717) {\(\Omega=0\)};
  \node at (3.50,4.136717) {\(\Omega=0\)};
  \fill (1.057143,4.471518) circle[radius=1.8pt];
  \fill (2.942857,4.471518) circle[radius=1.8pt];
  \node[below=4pt] at (0.50,3.486717) {\(X_{w_1}\)};
  \node[below=4pt] at (3.50,3.486717) {\(X_{w_2}\)};
  \fill (2.00,3.938105) circle[radius=1.8pt];
  \node[below=4pt] at (2.00,3.938105) {\(x_1\)};

  \draw[densely dashed,black!55] (-0.40,6.138105) -- (1.82,6.138105);
  \draw[densely dashed,black!55] (2.18,6.138105) -- (6.35,6.138105);
  \fill (2.00,6.138105) circle[radius=2.2pt];
  \draw (2.00,6.138105) circle[radius=0.13];
  \node[anchor=west] at (6.75,6.138105) {\textit{Chosen cut \(b\)}};
  \node[anchor=west] at (6.75,5.65) {\(b_{\mathrm{aff}}\sim b_{\mathrm{sec}}\)};

  \node[anchor=west] at (6.75,9.95) {\textit{Affine tree \(C_{\mathrm{aff}}\)}};
  \node[anchor=west] at (6.75,9.30) {\(m_{\mathrm{aff}}\in A_d^\eta,\quad f|_{C_{\mathrm{aff}}}\equiv\infty\)};
  \node[anchor=west] at (6.75,8.65) {\(d=\sum_{C_v\subset C_{\mathrm{aff}}}d_v\)};
  \node[anchor=west] at (6.75,7.90) {\(\Omega=\infty\) on the quotient component};
  \node[anchor=west] at (6.75,7.35) {\(\Omega=dy\) on the affine components};
  \node[anchor=west] at (6.75,6.80) {\(\Omega=0\) on the ordinary bubbles};
  \node[anchor=west] at (6.75,5.00) {\textit{Section tree \(C_{\mathrm{sec}}\)}};
  \node[anchor=west] at (6.75,4.45) {\(u_{\mathrm{sec}}:C_{\mathrm{sec}}\longrightarrow E_\eta(X)\)};
  \node[anchor=west] at (6.75,3.90) {\(\Omega|_{C_{\mathrm{sec}}}\equiv0\)};
  \node[anchor=west] at (6.75,3.35) {\(\sigma=\sigma_0+\gamma_1+\gamma_2,\quad p_*\gamma_i=0\)};

  \draw[fill=black!14] (0.00,2.16) rectangle (0.40,2.44);
  \node[anchor=west] at (0.56,2.30) {finite, non-zero scaling};
  \draw[pattern=north east lines,pattern color=black!30] (6.75,2.16) rectangle (7.15,2.44);
  \node[anchor=west] at (7.31,2.30) {base degree one};
  \node at (6.10,1.60) {The maps on the four unmarked bubbles with zero scaling are not constant.};

  \node at (6.10,0.80) {\(e_b^{\mathrm{fr}}(m_{\mathrm{aff}},\theta_b)=e_\infty(m_{\mathrm{sec}})\ \in X_\infty\)};
  \node at (6.10,0.00) {\(G_{d,\sigma}=\left[\left(A_d^{\eta,\mathrm{fr}}\times_{X_\infty}N_{\eta,\sigma}\right)/T\right]\ \xrightarrow{\ g_{d,\sigma}\ }\ W_{\eta,D,0}\)};
  \node at (6.10,-0.75) {\(D=d+\operatorname{cl}_\eta(\sigma),\qquad f(x_1)=0,\qquad f(x_0)=\infty\)};
\end{tikzpicture}
\caption{An object of \(W_{\eta,D,0}\) with a chosen cut \(b\), which separates the affine tree \(C_{\mathrm{aff}}\) from the section tree \(C_{\mathrm{sec}}\). The affine tree is mapped by \(f\) to \(\infty\), and \(d_v\) denotes the degree of its component \(C_v\). In the section tree, the hatched component has degree one and class \(\sigma_0\), and the two fibre bubbles have classes \(\gamma_1\) and \(\gamma_2\) and lie in the fibres \(X_{w_i}=p^{-1}(w_i)\) with \(w_i\notin\{0,\infty\}\). The last three lines use the notation of Definition~\ref{def:gluing-space} and Lemma~\ref{lem:gluing-objects}.}
\label{fig:zero-fibre-bubbles}
\end{figure}

We call a node \(b\) as in Lemma~\ref{lem:zero-tree} a \emph{cut}, and we call \(C_{\mathrm{sec}}\) and \(C_{\mathrm{aff}}\) the \emph{section tree} and the \emph{affine tree} of the cut. An object of \(W_{\eta,D,0}\) with several components of zero scaling on the path admits several cuts, and the morphism which forgets the cut has one geometric preimage for each of them. Thus the choice of a cut separates the branches of the boundary of the stack of domains which meet at such an object, and each cut describes the same map by gluing (see Figure~\ref{fig:zero-fibre-bubbles}). We use the following lemma to trivialise the bundle on the section tree in families.

\begin{lemma}\label{lem:tree-bundle}
Let \(\pi_C:C\to S\) be a proper flat family of connected nodal curves of genus zero, with a section \(b:S\to C\) through the smooth locus, and let \(P\to C\) be a principal \(T\)-bundle which is trivial on every irreducible component of every geometric fibre of \(\pi_C\). Then there is a canonical isomorphism
\[
P\cong\pi_C^*b^*P,
\]
and a framing of \(b^*P\) extends uniquely to a trivialisation of \(P\).
\end{lemma}
\begin{proof}
Let \(M\) be a line bundle on \(C\) which has degree zero on every component of every geometric fibre \(C_s\). Matching constant sections along the tree shows that
\[
\operatorname{ev}_{b(s)}:H^0(C_s,M_s)\xrightarrow{\ \cong\ }M_s|_{b(s)},
\qquad
H^1(C_s,M_s)=0,
\]
where the vanishing follows by removing terminal components, as in the proof of Lemma~\ref{lem:fixed-parameter}. By cohomology and base change, the evaluation at \(b\) identifies \((\pi_C)_*M\) with \(b^*M\), and the adjunction map gives \(M\cong\pi_C^*b^*M\). We apply this to the line bundles \(P(\mathbb{C}_\chi)\) associated with the characters \(\chi\) of \(T\). The resulting isomorphisms are compatible with tensor products, and hence they give the stated isomorphism of principal \(T\)-bundles. Finally, since \((\pi_C)_*\mathcal{O}_C=\mathcal{O}_S\), every automorphism \(C\to T\) of a trivial bundle is pulled back from \(S\), and if it preserves the framing then it is the identity. This proves the uniqueness.
\end{proof}

By condition~\ref{it:gauged-trivial} of Definition~\ref{def:affine-gauged}, the bundle \(P\) is trivial on each component of the section tree \(C_{\mathrm{sec}}\), and this curve has no stacky points. By Lemma~\ref{lem:tree-bundle}, a framing of \(P\) at \(b_{\mathrm{sec}}\) therefore turns the restriction of \(u\) into an ordinary stable map
\[
u_{\mathrm{sec}}:(C_{\mathrm{sec}},x_1,b_{\mathrm{sec}})\longrightarrow E_\eta(X),
\qquad
\sigma=(u_{\mathrm{sec}})_*[C_{\mathrm{sec}}],
\]
of base degree one, which maps \(x_1\) to \(X_0\) and \(b_{\mathrm{sec}}\) to \(X_\infty\). Thus \(u_{\mathrm{sec}}\) is a point of \(N_{\eta,\sigma}\). Replacing the node by a marking preserves stability. The restriction of \((P,u)\) to the affine tree \(C_{\mathrm{aff}}\) is an affine gauged map to \(X_\infty\), with all its quotient components, affine components, and ordinary bubbles, and we let \(d\) denote its degree in the product description of Proposition~\ref{prop:product}.

A framing at the attaching point allows us to match the two evaluations inside \(X_\infty\), and afterwards we forget the framing by taking the quotient by the diagonal action of \(T\). Let \(A_d^\eta\) denote the moduli space of stable affine gauged maps to the fibre \(X_\infty\) of degree \(d\) with one finite marking, on which the rotation group acts through the action \(\rho_\eta\) on \(X_\infty\) and through the multiplication of the scaling. The superscript only indicates the action of the rotation group, and the stability condition is the usual one. We denote the finite marking by \(b\), since it will be the attaching point, and we let \(A_d^{\eta,\mathrm{fr}}\) denote the moduli space of such maps together with a framing
\[
\theta_b:b^*P\xrightarrow{\ \cong\ }S\times T
\]
at \(b\). Forgetting the framing makes \(A_d^{\eta,\mathrm{fr}}\to A_d^\eta\) a principal \(T\)-bundle, where \(T\) acts on the framing, and the \emph{framed evaluation} is the map
\[
e_b^{\mathrm{fr}}:A_d^{\eta,\mathrm{fr}}\longrightarrow X_\infty,
\qquad
e_b^{\mathrm{fr}}(m,t\theta_b)=t\,e_b^{\mathrm{fr}}(m,\theta_b).
\]
Without the framing, the evaluation takes values in \([X_\infty/T]\). The gluing space parametrises a framed affine gauged map and a section which agree at the attaching point, modulo the change of framing.

\begin{definition}\label{def:gluing-space}
For a degree \(d\in H_2^T(X)\) and a section class \(\sigma\), the \emph{gluing space} is
\begin{equation}\label{eq:gluing-stack}
G_{d,\sigma}
=\left[\left(A_d^{\eta,\mathrm{fr}}\times_{X_\infty}N_{\eta,\sigma}\right)/T\right],
\end{equation}
where the fibre product is defined by the matching equation \(e_b^{\mathrm{fr}}(m_{\mathrm{aff}},\theta_b)=e_\infty(m_{\mathrm{sec}})\) for \((m_{\mathrm{aff}},\theta_b)\in A_d^{\eta,\mathrm{fr}}\) and \(m_{\mathrm{sec}}\in N_{\eta,\sigma}\), and where \(T\) acts diagonally on the framing and on the section. Its virtual fundamental class is obtained by descent from the refined pull-back
\[
\Delta_{X_\infty}^!
\bigl([A_d^{\eta,\mathrm{fr}}]^{\mathrm{vir}}
\boxtimes[N_{\eta,\sigma}]^{\mathrm{vir}}\bigr)
\]
along the diagonal of \(X_\infty\), which is a regular embedding because \(X\) is smooth. We let \(g_{d,\sigma}:G_{d,\sigma}\to W_{\eta,D,0}\), where \(D=d+\operatorname{cl}_\eta(\sigma)\), denote the morphism which glues the two attaching points (see Lemma~\ref{lem:gluing-objects}).
\end{definition}

This is the framed construction of \cite[Definition 8.1 and Proposition 8.2]{Wo-Qu15c}. The next lemma identifies the objects produced by gluing.

\begin{lemma}\label{lem:gluing-objects}
The gluing space \(G_{d,\sigma}\) parametrises the objects of \(W_{\eta,D,0}\) together with a choice of a cut, where
\begin{equation}\label{eq:degree-sum}
D=d+\operatorname{cl}_\eta(\sigma).
\end{equation}
Gluing preserves the automorphism groups and introduces no additional stabiliser.
\end{lemma}
\begin{proof}
Let \((m_{\mathrm{aff}},\theta_b,m_{\mathrm{sec}})\) represent a point of \(G_{d,\sigma}\), let \(C_{\mathrm{aff}}\) and \(P_{\mathrm{aff}}\) denote the domain and the bundle of \(m_{\mathrm{aff}}\), and let \(C_{\mathrm{sec}}\) denote the domain of \(m_{\mathrm{sec}}\), with attaching points \(b_{\mathrm{aff}}\) and \(b_{\mathrm{sec}}\). On the section tree we take the trivial bundle \(P_{\mathrm{sec}}=C_{\mathrm{sec}}\times T\). The framing identifies the fibres at the attaching points by
\[
\alpha:(P_{\mathrm{sec}})|_{b_{\mathrm{sec}}}
\cong T\xrightarrow{\ \theta_b^{-1}\ }
(P_{\mathrm{aff}})|_{b_{\mathrm{aff}}}.
\]
By the matching equation, the sections descend together with the bundles to
\[
C=C_{\mathrm{sec}}\cup_{b_{\mathrm{sec}}\sim b_{\mathrm{aff}}}C_{\mathrm{aff}},
\qquad
P=P_{\mathrm{sec}}\cup_\alpha P_{\mathrm{aff}}.
\]
We give the section tree zero scaling and keep the scaling of the affine tree. The monotonicity condition holds, because the section tree is attached at a finite marking of the affine tree, that is, on or beyond a transition component. The base projections of the two pieces agree at the node, where they take the value \(\infty\), and the resulting projected scaled map lies over \(c=0\). Stability is unchanged, because on each side a node replaces a marking.

Conversely, given an object of \(W_{\eta,D,0}\) with a chosen cut, we normalise at the cut and frame the bundle there. By Lemma~\ref{lem:tree-bundle} we obtain a stable section and a framed affine gauged map, and the two constructions are inverse to each other in families. Changing the framing is the action of \(T\) in \eqref{eq:gluing-stack}, so the descent preserves the automorphism groups. The node is an ordinary node, its two sides are distinguished by their base degrees, and no condition on tangent vectors is needed for gluing, so there is no cyclic or permutation factor. Finally, by the additivity of the degree in the product description and by Corollary~\ref{cor:product-degree}, we have
\[
(D,1)=(\operatorname{cl}_\eta(\sigma),1)+(d,0),
\]
which gives \eqref{eq:degree-sum}.
\end{proof}

To compute the virtual class of the fibre over \(c=0\), we need the multiplicities of its boundary components, which we express through smoothing parameters. Recall that a \emph{smoothing parameter} of an ordinary node in a family of curves over a base \(S\) is a local function \(\varepsilon\) on \(S\) such that the family has the local equation \(xy=\varepsilon\) at the node. A change of coordinates multiplies \(\varepsilon\) by a unit, so its divisor of zeros is well defined. The following lemma rests on the local structure of the moduli of scaled curves and on the behaviour of the scaling at a node.

\begin{lemma}\label{lem:boundary-multiplicity}
Let \(S\to\mathfrak{B}^{\mathrm{pre}}\) be a smooth morphism from a scheme, let \(s\in S\) be a point with \(c(s)=0\), and let \(\Pi\) be the set of nodes of the curve over \(s\) on the path from the component of degree one to the nearest transition component towards the root. For \(e\in\Pi\), let \(\varepsilon_e\) be a smoothing parameter of the node \(e\). Then, \'etale locally at \(s\), the scheme \(S\) is the product of a reduced scheme and an affine space on which the parameters \(\varepsilon_e\), for \(e\in\Pi\), are coordinates. Moreover, we have
\begin{equation}\label{eq:node-product}
c=u\prod_{e\in\Pi}\varepsilon_e,
\end{equation}
where \(u\) is an invertible function. In particular, \(c^{-1}(0)\) is a reduced Cartier divisor in \(\mathfrak{B}^{\mathrm{pre}}\). Its local branches at \(s\) are the divisors \(\varepsilon_e=0\) along which the nodes \(e\in\Pi\) persist, and each of them occurs with multiplicity one.
\end{lemma}
\begin{proof}
We first prove the statement about the local structure. The morphism \(\varphi\) is smooth by Lemma~\ref{lem:fixed-parameter}, and the smoothing parameters are pulled back from \(\mathfrak{C}^{\mathrm{pre}}\), so it suffices to consider a smooth chart of \(\mathfrak{C}^{\mathrm{pre}}\). The charts of \cite[Theorem 2.5]{GoSo-Pr17} are obtained from the balanced labellings of \cite{MaWo-Ge10}. Their local models are products of a smooth factor and a toric variety. The toric variety is defined by the balancing relations amongst the smoothing parameters of the nodes which lie on the paths between transition components, and the smoothing parameters of the other nodes are coordinates of the affine space. Every edge of \(\Pi\) lies beyond a transition component, on the side of zero scaling, and by monotonicity the subtree on that side contains no transition component. Hence the edges of \(\Pi\) occur in none of the balancing relations, and their smoothing parameters are free coordinates. Passing from this chart to a smooth chart of \(\mathfrak{B}^{\mathrm{pre}}\) only adds smooth directions, which proves the first assertion.

For the formula \eqref{eq:node-product}, let \(e_1,\ldots,e_k\) be the nodes of \(\Pi\), in the order from the transition component \(C_0\) to the component of degree one \(C_k\), and let \(C_i\) be the component between \(e_i\) and \(e_{i+1}\). Near \(e_i\) the family has the equation \(x_iy_i=\varepsilon_i\), where \(\varepsilon_i\) denotes the smoothing parameter of \(e_i\), the function \(y_i\) restricts to a local coordinate on \(C_{i-1}\), and \(x_i\) restricts to a local coordinate on \(C_i\). On the fibres with \(\varepsilon_i\ne0\), the function \(x_i'=1/x_i\) is a coordinate near \(C_i\), and we have
\[
y_i=\varepsilon_ix_i',
\qquad
dy_i=\varepsilon_i\,dx_i'.
\]
Thus a differential which is finite and non-zero at \(e_i\) on \(C_{i-1}\) becomes, in the coordinate of \(C_i\), the product of \(\varepsilon_i\) with a differential which is finite and non-zero on \(C_i\) away from \(e_i\). This is the statement of \cite[Remark 2.3]{GoSo-Pr17} that the scaling on a component beyond a node is obtained from the scaling before the node by multiplication by the smoothing parameter. As an ordinary differential on the normalisation of \(C_0\), the scaling is regular and non-zero at the branch of \(e_1\). Applying the statement to the nodes \(e_1,\ldots,e_k\) in turn, we find that near the component of degree one
\[
\Omega=\Bigl(\prod_{e\in\Pi}\varepsilon_e\Bigr)\Omega',
\]
where \(\Omega'\) is a relative differential whose restriction to the curve over \(s\) is finite and non-zero on \(C_k\) away from \(e_k\). Since \(f\) is an isomorphism on the component of degree one, the same holds for \(f^*(dw)\). Comparing with the equation \(\Omega=c\,f^*(dw)\) of Lemma~\ref{lem:fixed-parameter}, we obtain \eqref{eq:node-product}, where \(u\) is the ratio of \(\Omega'\) to \(f^*(dw)\), which is invertible near \(s\). In the local model, the product of the coordinates \(\varepsilon_e\) is not a zero divisor, the ideal which it generates is the intersection of the ideals generated by the individual coordinates, and the quotient by each coordinate is reduced. These properties are preserved by \'etale base change, which proves the assertions about the divisor.
\end{proof}

The virtual class of the fibre over \(c=0\) is a sum over the gluing spaces.

\begin{proposition}\label{prop:zero-virtual}
The virtual class of the fibre over \(c=0\) is
\begin{equation}\label{eq:zero-virtual}
[W_{\eta,D,0}]^{\mathrm{vir}}
=\sum_{d+\operatorname{cl}_\eta(\sigma)=D}
(g_{d,\sigma})_*[G_{d,\sigma}]^{\mathrm{vir}},
\end{equation}
where the sum runs over the degrees \(d\) and the effective section classes \(\sigma\) for which the gluing space is non-empty. This is an equality of \(\mathbb{C}_z^\times\)-equivariant classes on \(W_{\eta,D,0}\).
\end{proposition}
\begin{proof}
We first express the fibre over \(c=0\) through the boundary of \(\mathfrak{B}^{\mathrm{tw}}\), and then we cut at the node. In \cite[Proposition 8.2(a)--(c)]{Wo-Qu15c} the collapsing and cutting identities refer to strata of the stack of twisted scaled domains and to affine gauged maps over those strata. Here the divisor is the zero locus of the parameter on the stack of projected domains, after the two base incidences have been imposed. We prove the identity for this divisor using its local equation and the normalisation sequence at a cut, following the cutting argument of \cite{Be-Gr97}. As in the proof of Lemma~\ref{lem:relative-class}, we let \(g^!_E\) denote the virtual pull-back along a morphism \(g\) with the obstruction theory \(E\).

By Lemma~\ref{lem:relative-class}, the class \([W_{\eta,D}]^{\mathrm{vir}}\) is the virtual pull-back of \([\mathfrak{B}^{\mathrm{tw}}]\) along \(\Theta\) for the obstruction theory \(E_X\). Let \(\mathfrak{D}\subset\mathfrak{B}^{\mathrm{tw}}\) be the zero locus of \(c\). It is the pull-back of the divisor \(c^{-1}(0)\) of \(\mathfrak{B}^{\mathrm{pre}}\) along the flat morphism \(\mathfrak{B}^{\mathrm{tw}}\to\mathfrak{B}^{\mathrm{pre}}\), so by Lemma~\ref{lem:boundary-multiplicity} it is a Cartier divisor, and we have \(W_{\eta,D,0}=W_{\eta,D}\times_{\mathfrak{B}^{\mathrm{tw}}}\mathfrak{D}\). Let \(\Theta_0:W_{\eta,D,0}\to\mathfrak{D}\) denote the restriction of \(\Theta\), with the restricted obstruction theory. Since virtual pull-backs commute with refined pull-backs along regular embeddings \cite[Theorem 4.3 and Remark 3.9]{Ma-Vi12}, we have
\[
[W_{\eta,D,0}]^{\mathrm{vir}}
=j_0^!\,\Theta^!_{E_X}[\mathfrak{B}^{\mathrm{tw}}]
=(\Theta_0)^!_{E_X}[\mathfrak{D}].
\]
Let \(\mathfrak{D}^\nu\) be the stack of the objects of \(\mathfrak{D}\) together with a choice of a cut. Normalising at the cut, as in Lemma~\ref{lem:zero-tree}, identifies \(\mathfrak{D}^\nu\) with the product \(\mathfrak{C}^{\mathrm{tw}}\times\mathfrak{S}^{\mathrm{pre}}\). Here the first factor parametrises the affine tree with its new finite marking, and \(\mathfrak{S}^{\mathrm{pre}}\) denotes the stack of prestable curves of genus zero with two markings \(x_1\) and \(b_{\mathrm{sec}}\) and with a map \(f\) of degree one to \(\mathbb{P}^1\) such that \(f(x_1)=0\) and \(f(b_{\mathrm{sec}})=\infty\), which parametrises the section tree. Let \(\nu:\mathfrak{D}^\nu\to\mathfrak{D}\) be the finite morphism which forgets the cut. By Lemma~\ref{lem:boundary-multiplicity}, the divisor \(c^{-1}(0)\) of \(\mathfrak{B}^{\mathrm{pre}}\) is locally the union of the divisors \(\varepsilon_e=0\) with \(e\in\Pi\), each with multiplicity one, and the stack of its objects with a chosen cut is locally their disjoint union. Hence the fundamental class of this divisor is the push-forward of the fundamental class of the stack of cuts. A cut is a node without stacky structure, so \(\mathfrak{D}^\nu\) is the base change of the stack of cuts to \(\mathfrak{B}^{\mathrm{tw}}\), and by flat pull-back we obtain \(\nu_*[\mathfrak{D}^\nu]=[\mathfrak{D}]\). By Lemma~\ref{lem:gluing-objects}, the fibre product \(W_{\eta,D,0}\times_{\mathfrak{D}}\mathfrak{D}^\nu\) is the disjoint union of the gluing spaces \(G_{d,\sigma}\) with \(d+\operatorname{cl}_\eta(\sigma)=D\), and the base change of \(\nu\) is the disjoint union of the gluing morphisms \(g_{d,\sigma}\). Let \(\Theta_{d,\sigma}:G_{d,\sigma}\to\mathfrak{D}^\nu\) denote the base change of \(\Theta_0\). Since virtual pull-backs commute with proper push-forwards \cite[Theorem 4.1]{Ma-Vi12}, we obtain
\begin{equation}\label{eq:zero-collapse}
[W_{\eta,D,0}]^{\mathrm{vir}}
=(\Theta_0)^!_{E_X}\nu_*[\mathfrak{D}^\nu]
=\sum_{d+\operatorname{cl}_\eta(\sigma)=D}
(g_{d,\sigma})_*(\Theta_{d,\sigma})^!_{E_X}[\mathfrak{D}^\nu].
\end{equation}
Thus every local branch of the divisor is taken into account, and by Lemma~\ref{lem:boundary-multiplicity} each cut occurs exactly once. It remains to show that
\begin{equation}\label{eq:zero-cut}
(\Theta_{d,\sigma})^!_{E_X}[\mathfrak{D}^\nu]=[G_{d,\sigma}]^{\mathrm{vir}},
\end{equation}
which is the cutting statement of \cite[Proposition 8.2]{Wo-Qu15c} for a node of zero scaling, where the diagonal is that of the smooth variety \(X_\infty\) and the gluing space is the framed construction of \cite[Definition 8.1]{Wo-Qu15c}. To this end we compare the obstruction theories.

Let \(\pi_C:\mathcal{C}\to G_{d,\sigma}\) be the glued universal curve, let \(j_b:G_{d,\sigma}\to\mathcal{C}\) be the section given by the distinguished node, and let \(\nu_C:\mathcal{C}_{\mathrm{sec}}\amalg\mathcal{C}_{\mathrm{aff}}\to\mathcal{C}\) be the normalisation along \(j_b\). Let \(\mathcal{F}=v_X^*T_{[X/T]}\) denote the pull-back of the tangent complex by the universal gauged map \(v_X=(Q,v)\) of the product description. The normalisation sequence, applied term by term to the complex \eqref{eq:quotient-tangent} for \(Y=X\), gives
\begin{equation}\label{eq:normalisation}
0\longrightarrow\mathcal{F}
\longrightarrow\nu_{C*}\nu_C^*\mathcal{F}
\longrightarrow j_{b*}j_b^*\mathcal{F}
\longrightarrow0,
\end{equation}
where the last arrow takes the difference of the two values at the node. Let \(\mathcal{D}_C=R\pi_{C*}\mathcal{F}\), and let \(\mathcal{D}_{\mathrm{sec}}\) and \(\mathcal{D}_{\mathrm{aff}}\) denote the corresponding complexes on the two pieces. Taking derived push-forwards, we obtain the exact triangle
\begin{equation}\label{eq:normalisation-triangle}
\mathcal{D}_C\longrightarrow
\mathcal{D}_{\mathrm{sec}}\oplus\mathcal{D}_{\mathrm{aff}}
\longrightarrow e_b^*T_{[X/T]}
\longrightarrow\mathcal{D}_C[1],
\end{equation}
where \(e_b=v_X\circ j_b\) is the evaluation at the node. The dual of \(\mathcal{D}_C\) is the obstruction theory of \(\Theta_{d,\sigma}\), and we identify the three other terms.

On the affine tree the base projection is constant, so by Proposition~\ref{prop:product} the gauged map \((Q,v)\) is the affine gauged map of \(A_d^\eta\), regarded as an affine gauged map to \(X\). Hence the dual of \(\mathcal{D}_{\mathrm{aff}}\) is the pull-back of the obstruction theory of \(A_d^\eta\) relative to the factor \(\mathfrak{C}^{\mathrm{tw}}\) of \(\mathfrak{D}^\nu\). On the section tree, the framing trivialises the bundle \(P\) by Lemma~\ref{lem:tree-bundle}, and by Corollary~\ref{cor:product-degree} the gauged map \((Q,v)\) is then the composition of \(u_{\mathrm{sec}}\) with the classifying map \(c_\eta\). The pull-back of \(T_{[X/T]}\) by \(c_\eta\) is represented by the complex \([\mathfrak{t}\otimes\mathcal{O}\to T_p]\), where \(T_p\) denotes the relative tangent bundle of \(p:E_\eta(X)\to\mathbb{P}^1\). Since the derived push-forward of the structure sheaf of the section tree is the structure sheaf of the base, we obtain an exact triangle
\[
\mathfrak{t}\otimes\mathcal{O}
\longrightarrow R\pi_{C*}u_{\mathrm{sec}}^*T_p
\longrightarrow\mathcal{D}_{\mathrm{sec}}
\longrightarrow\mathfrak{t}\otimes\mathcal{O}[1].
\]
The dual of the middle term is the obstruction theory of \(N_{\eta,\sigma}\) relative to \(\mathfrak{S}^{\mathrm{pre}}\), for the morphism \(N_{\eta,\sigma}\to\mathfrak{S}^{\mathrm{pre}}\) which remembers the domain and the map \(p\circ u_{\mathrm{sec}}\). By the argument of Lemma~\ref{lem:relative-class}, applied to the exact sequence \(0\to T_p\to T_{E_\eta(X)}\to p^*T_{\mathbb{P}^1}\to0\) in place of the splitting \eqref{eq:tangent-splitting}, this obstruction theory defines the class \([N_{\eta,\sigma}]^{\mathrm{vir}}\) of \S\ref{ss:shift-correspondence}. The first term \(\mathfrak{t}\otimes\mathcal{O}\) accounts for the changes of the framing, that is, for the passage from \(N_{\eta,\sigma}\) to its quotient by \(T\). Similarly, after the framing at the node, the complex \(e_b^*T_{[X/T]}\) is represented by \([\mathfrak{t}\otimes\mathcal{O}\to(e_b^{\mathrm{fr}})^*T_{X_\infty}]\), and \(T_{X_\infty}\) is the normal bundle of the diagonal of \(X_\infty\).

Thus \eqref{eq:normalisation-triangle} says that the obstruction theory of \(\Theta_{d,\sigma}\) is obtained from the obstruction theories of \(A_d^{\eta,\mathrm{fr}}\) and of \(N_{\eta,\sigma}\) by the diagonal condition in \(X_\infty\), followed by the descent along the simultaneous action of \(T\) on the framing and on the section, in which the copies of \(\mathfrak{t}\) cancel. Restriction and evaluation commute with base change and with the maps to the cotangent complexes, so these obstruction theories are compatible over the diagonal of \(X_\infty\) in the sense of \cite[\S 7]{BeFa-Th97}. Hence the virtual pull-back of \([\mathfrak{D}^\nu]\) is the descent of the refined pull-back \(\Delta_{X_\infty}^!([A_d^{\eta,\mathrm{fr}}]^{\mathrm{vir}}\boxtimes[N_{\eta,\sigma}]^{\mathrm{vir}})\), which is the class \([G_{d,\sigma}]^{\mathrm{vir}}\) of Definition~\ref{def:gluing-space}. This proves \eqref{eq:zero-cut}. By Lemma~\ref{lem:gluing-objects} there are no additional factors coming from stabilisers, and all the constructions are compatible with the simultaneous rotation. Substituting \eqref{eq:zero-cut} into \eqref{eq:zero-collapse}, we obtain \eqref{eq:zero-virtual}.
\end{proof}

Before computing the correspondence defined by the fibre over \(c=0\), we compare the affine factor \(A_d^\eta\) of the gluing space with \(A_d(X)\). The inverse of \(\Phi_\eta\) appears here because the fibre \(X_\infty\) carries the twisted action \(\rho_\eta\).

\begin{lemma}\label{lem:untwist-affine}
Let \(e_1^\eta:A_d^\eta\to[X_\infty/T]\) and \(e_\infty^\eta:A_d^\eta\to\overline{I}\mathcal{X}\) denote the evaluations at the finite marking and at the root marking. Then, for every class \(b\in H^*_{\widehat{T},\rho_\eta}(X_\infty)\), we have
\begin{equation}\label{eq:untwist-affine}
(e_\infty^\eta)_*^{\mathrm{orb}}
\bigl((e_1^\eta)^*b\cap[A_d^\eta]^{\mathrm{vir}}\bigr)
=A_d\bigl(\Phi_\eta^{-1}b\bigr).
\end{equation}
\end{lemma}
\begin{proof}
Let \(U:A_d^\eta\to A_d(X)\) be the isomorphism induced by the isomorphism \([E_\eta(X)/T]\cong[X/T]\times\mathbb{P}^1\) of Proposition~\ref{prop:product} over the point \(\infty\in\mathbb{P}^1\). The composition of \(e_1^\eta\) with the restriction of \(\Psi\) to \([X_\infty/T]\) is \(e_1\circ U\), and we have \(b=i_\infty^*\Psi^*(\Phi_\eta^{-1}b)\) by Lemma~\ref{lem:Psi-restrictions}, so the evaluations at the finite marking are related by
\[
(e_1^\eta)^*b=U^*e_1^*(\Phi_\eta^{-1}b),
\qquad
\Phi_\eta^{-1}(\lambda_\chi)
=\lambda_\chi-\langle\chi,\eta\rangle z.
\]
The isomorphism \(U\) preserves the action of the rotation group, the virtual class, and the evaluation at the root marking, including its monodromy and the order of the stabiliser, so that \(e_\infty^\eta=e_\infty\circ U\). Therefore
\[
(e_\infty^\eta)_*^{\mathrm{orb}}
\bigl((e_1^\eta)^*b\cap[A_d^\eta]^{\mathrm{vir}}\bigr)
=(e_\infty)_*^{\mathrm{orb}}
\bigl(e_1^*(\Phi_\eta^{-1}b)\cap[A_d(X)]^{\mathrm{vir}}_{\mathbb{C}_z^\times}\bigr)
=A_d(\Phi_\eta^{-1}b).
\]
This proves \eqref{eq:untwist-affine}.
\end{proof}

The correspondence defined by the fibre over \(c=0\) is the sum, over the splittings of the degree, of the section correspondence followed by the correspondence of affine gauged maps.

\begin{proposition}\label{prop:zero-push}
For every \(a\in H_T^*(X)[z]\), we have
\begin{equation}\label{eq:zero-push}
(e^W_\infty)_*^{\mathrm{orb}}\bigl((e^W_1)^*a
\cap[W_{\eta,D,0}]^{\mathrm{vir}}\bigr)
=\sum_{d+\operatorname{cl}_\eta(\sigma)=D}
A_d\bigl(\Phi_\eta^{-1}B_{\eta,\sigma}(a)\bigr).
\end{equation}
\end{proposition}
\begin{proof}
We apply \eqref{eq:zero-virtual} and the projection formula for each gluing morphism \(g_{d,\sigma}\). The marking \(x_1\) lies on the section tree over \(0\in\mathbb{P}^1\), where the fibre action is \(\rho_0\), and pushing the section factor forward along its evaluation at the attaching point gives \(B_{\eta,\sigma}(a)\) by \eqref{eq:B-section}. By Lemma~\ref{lem:framed-composition} and Lemma~\ref{lem:untwist-affine}, we obtain
\[
(e^W_\infty\circ g_{d,\sigma})_*^{\mathrm{orb}}
\bigl((e^W_1\circ g_{d,\sigma})^*a
\cap[G_{d,\sigma}]^{\mathrm{vir}}\bigr)
=A_d\bigl(\Phi_\eta^{-1}B_{\eta,\sigma}(a)\bigr)
\]
for each splitting of the degree. Summing over the splittings proves \eqref{eq:zero-push}.
\end{proof}

The equivariant parameters pass through \eqref{eq:zero-push} as follows. For \(f\in H^*(B\widehat T)\) we have \(B_{\eta,\sigma}(fa)=fB_{\eta,\sigma}(a)\), so after the identification of the two fibre actions the class inserted at the attaching point of the affine tree is \(\varphi_\eta(f)\,\Phi_\eta^{-1}B_{\eta,\sigma}(a)\), where \(\varphi_\eta(f)=f(\lambda-\eta z,z)\). By Remark~\ref{rem:linearity}, the coefficient \(\varphi_\eta(f)\) cannot be taken outside \(A_d\), and it is evaluated on the bundle of the affine gauged map at the attaching point.

\section{Proof of the main theorem}\label{s:proof}

The points \(0\) and \(1\) of \(B\) are rationally equivalent. Comparing the virtual classes of the two fibres gives the following identity in each degree.

\begin{lemma}\label{lem:fibre-equivalence}
For every \(a\in H_T^*(X)[z]\) and every degree \(D\in H_2^T(X)\), we have
\begin{equation}\label{eq:degreewise-identity}
A_D(a)=\sum_{d+\operatorname{cl}_\eta(\sigma)=D}
A_d\bigl(\Phi_\eta^{-1}B_{\eta,\sigma}(a)\bigr).
\end{equation}
\end{lemma}
\begin{proof}
The rational function \(c/(c-1)\) on \(B=\mathbb{P}^1_c\) has divisor \([0]-[1]\), and it is invariant under the rotation group, since the action on \(B\) is trivial by Lemma~\ref{lem:fixed-parameter}. Let \(j_{c_0,W}:W_{\eta,D,c_0}\to W_{\eta,D}\) denote the inclusion of the fibre over \(c_0\). The refined pull-backs along the inclusions of the two points therefore satisfy
\[
(j_{0,W})_*[W_{\eta,D,0}]^{\mathrm{vir}}
=(j_{1,W})_*[W_{\eta,D,1}]^{\mathrm{vir}}
\]
in the rational equivariant Chow group of \(W_{\eta,D}\). After applying the cycle class map, we cap both sides with the class \((e^W_1)^*a\) and apply the normalised orbifold push-forward \((e^W_\infty)_*^{\mathrm{orb}}\). By Proposition~\ref{prop:zero-push} the left-hand side becomes the right-hand side of \eqref{eq:degreewise-identity}, and by Corollary~\ref{cor:general-push} the right-hand side becomes \(A_D(a)\).
\end{proof}

\begin{proof}[Proof of Theorem~\ref{th:main}]
We first take \(a\in H_T^*(X)[z]\). By \eqref{eq:effective-sections}, every effective section class is of the form \(\sigma=\sigma_\eta^{\min}+\beta\) with \(\beta\in\operatorname{Eff}(X)\), and by Lemma~\ref{lem:classifying-degree} the degrees in \eqref{eq:degreewise-identity} are then related by
\[
D=d+\delta_\eta+\iota(\beta).
\]
Multiplying \eqref{eq:degreewise-identity} by \(q^D\) and summing over \(D\), we obtain
\begin{align*}
D_0\widehat{\kappa}_X^T(a)
&=\sum_{d,\beta}q^{d+\delta_\eta+\iota(\beta)}
A_d\bigl(\Phi_\eta^{-1}
B_{\eta,\sigma_\eta^{\min}+\beta}(a)\bigr)\\
&=q^{\delta_\eta}\sum_{d,\beta}q^{d+\iota(\beta)}
A_d\bigl(\Phi_\eta^{-1}
B_{\eta,\sigma_\eta^{\min}+\beta}(a)\bigr)\\
&=q^{\delta_\eta}D_0\widehat{\kappa}_X^T\left(
\Phi_\eta^{-1}\sum_\beta q^{\iota(\beta)}
B_{\eta,\sigma_\eta^{\min}+\beta}(a)\right)\\
&=q^{\delta_\eta}D_0\widehat{\kappa}_X^T\bigl(\mathbb{S}_\eta(0)(a)\bigr),
\end{align*}
where we use the definitions of \(D_0\widehat{\kappa}_X^T\) and of \(\mathbb{S}_\eta(0)\), the linearity of \(D_0\widehat{\kappa}_X^T\) over \(\Lambda\), and the fact that \(\Phi_\eta^{-1}\) fixes the Novikov variable. The rearrangement of the sums is justified as follows. By Lemma~\ref{lem:polarisation}, every splitting of the degree satisfies
\[
\omega(D)+N
=\omega(d)+\omega(\iota(\beta))+\omega(\delta_\eta)+N,
\qquad
\omega(d),\ \omega(\iota(\beta))\geq0.
\]
Hence a bound on the energy of \(D\) bounds the energies of \(d\) and of \(\beta\), and the truncated sums are finite. Passing to the Novikov completion and multiplying by the invertible monomial \(q^{-\delta_\eta}\), we obtain \eqref{eq:main} for \(a\in H_T^*(X)[z]\). By linearity over \(\Lambda\) and by passing to the completion, the identity extends to every \(a\in\mathcal{QH}_{\widehat{T}}(X)\).
\end{proof}

\subsection{The Seidel element}

Setting \(z=0\) turns the shift operator into the multiplication by a Seidel element \cite{Se-pi97,Ir-Sh17}, and Theorem~\ref{th:main} then gives relations in the quantum cohomology of the quotient.

\begin{definition}\label{def:seidel-element}
The \emph{Seidel element} of \(\eta\) at zero bulk is
\[
s_\eta=\left.\mathbb{S}_\eta(0)(1_X)\right|_{z=0},
\]
with the normalisation of Definition~\ref{def:shift}.
\end{definition}

By Lemma~\ref{lem:semilinearity} the shift operator commutes with multiplication by \(z\), so it can be specialised to \(z=0\), and its specialisation satisfies
\begin{equation}\label{eq:Seidel-multiplication}
\left.\mathbb{S}_\eta(0)(a)\right|_{z=0}
=s_\eta*_0\left(a|_{z=0}\right),
\end{equation}
as explained after \cite[Definition 3.17]{Ir-Sh17}. On the other hand, the quantum Kirwan map is a morphism of cohomological field theory algebras \cite[Theorem 8.6]{Wo-Qu15c}, and hence its linearisation is a homomorphism of the tangent algebras \cite[Proposition 2.16]{NgWo-Mo09}, that is,
\begin{equation}\label{eq:K-multiplicative}
D_0\kappa_X^T(a*_0b)=D_0\kappa_X^T(a)*_{\kappa_X^T(0)}D_0\kappa_X^T(b).
\end{equation}
Recall that the bulk parameter \(\kappa_X^T(0)\) on the quotient need not vanish. The following remark explains why \eqref{eq:K-multiplicative} holds for the orbifold product with our normalisation of the push-forward at the root marking.

\begin{remark}\label{rem:orbifold-splitting}
The identity \eqref{eq:K-multiplicative} follows from the splitting axiom at a node with infinite scaling, in the following way. We pair \(D_0\kappa_X^T(a*_0 b)\) with an arbitrary class on \(I\mathcal X\). By Lemma~\ref{lem:root-normalisation}, each coefficient of this pairing is an affine invariant in the sense of \cite[Definition 8.3(a)]{Wo-Qu15c}. At a node of a quotient component, the virtual cutting formula matches the evaluations of the two branches, which have inverse monodromies \cite[Proposition 8.2(c)]{Wo-Qu15c}, \cite[Proposition 5.3.1]{AbGr-Gr08}. For a balanced node of order \(r\), a twisted smoothing \(xy=\varepsilon\) has the coarse equation \(x^ry^r=\varepsilon^r\), so the pull-back of the boundary divisor of the stack of coarse curves has multiplicity \(r\) at this node. On the other hand, on the rigidified sectors of order \(r\) the orbifold pairing is \(1/r\) times the ordinary intersection pairing composed with the inversion, so its inverse joins the two branches with the coefficient \(r\) \cite[Proposition 6.4.2]{AbGr-Gr08}. This is the contraction which one obtains by inserting the normalised push-forward from the affine branch at the matching marking of the quotient branch. Hence the numerical cutting identity of \cite[Proposition 8.4(c) and Theorem 8.6]{Wo-Qu15c}, paired with every insertion at the root marking, gives \eqref{eq:K-multiplicative} for the orbifold product.
\end{remark}

We shall also use the fact that the linearised quantum Kirwan map preserves the unit.

\begin{lemma}\label{lem:unit}
For every bulk parameter \(\tau\), in particular \(\tau=0\), we have
\[
D_\tau\kappa_X^T(1_X)=1_{\mathcal X},
\]
where \(1_{\mathcal X}\) is the unit of \(H^*(I\mathcal X;\mathbb Q)\).
\end{lemma}
\begin{proof}
Consider the term of \(D_\tau\kappa_X^T(1_X)\) with \(n\) bulk markings and degree \(d\). Suppose first that \((n,d)\ne(0,0)\). Forgetting the marking which carries \(1_X\), and stabilising, defines a proper morphism \(A_{n+1,d}(X)\to A_{n,d}(X)\), through which the remaining evaluations factor, including the evaluation at the root marking. By the forgetting-tails formula \cite[Proposition 8.2(d)]{Wo-Qu15c}, the virtual class of \(A_{n+1,d}(X)\) is the pull-back of the virtual class of \(A_{n,d}(X)\) along this morphism, which has relative dimension one. The pull-back of a cycle of dimension \(k\) has dimension \(k+1\) and is mapped into the support of that cycle, so its proper push-forward vanishes. By the projection formula, the term in question vanishes. Suppose now that \((n,d)=(0,0)\). In this case forgetting the only finite marking would leave an unstable constant map, and we compute the term directly. By Remark~\ref{rem:energy}, the bundle and the section of an affine gauged map of degree zero are trivialisable. Representability then excludes stacky points on the domain, and by Lemma~\ref{lem:one-marked-curve} the scaled curve is unique, so that \(A_{1,0}(X)=\mathcal X\). The deformations are unobstructed because \(H^1(\mathbb P^1,\mathcal O_{\mathbb{P}^1})=0\), so the virtual class is the fundamental class. Under this identification, the evaluation at the root marking is the inclusion of the untwisted sector, and the term is \(1_{\mathcal X}\).
\end{proof}

Combining \eqref{eq:Seidel-multiplication} and \eqref{eq:K-multiplicative} with Theorem~\ref{th:main}, we obtain the following corollary.

\begin{corollary}\label{cor:ordinary}
For every \(a\in\mathcal{QH}_T(X)\), we have
\begin{equation}\label{eq:ordinary-main}
D_0\kappa_X^T(s_\eta*_0a)=q^{-\delta_\eta}D_0\kappa_X^T(a)
=D_0\kappa_X^T(s_\eta)*_{\kappa_X^T(0)}D_0\kappa_X^T(a).
\end{equation}
In particular,
\begin{equation}\label{eq:K-Seidel}
D_0\kappa_X^T(s_\eta)=q^{-\delta_\eta}D_0\kappa_X^T(1_X)=q^{-\delta_\eta}1_{\mathcal{X}},
\end{equation}
where \(1_{\mathcal{X}}\) is the unit of \(H^*(I\mathcal{X};\mathbb{Q})\), and \(s_\eta-q^{-\delta_\eta}1_X\) lies in the kernel of \(D_0\kappa_X^T\).
\end{corollary}
\begin{proof}
We set \(z=0\) in Theorem~\ref{th:main}. Proper push-forward commutes with this specialisation, so \(D_0\widehat{\kappa}_X^T\) becomes \(D_0\kappa_X^T\), and \eqref{eq:Seidel-multiplication} gives the first equality in \eqref{eq:ordinary-main}. The second equality then follows from \eqref{eq:K-multiplicative}. Taking \(a=1_X\) and using Lemma~\ref{lem:unit}, we obtain the last two assertions.
\end{proof}

\subsection{A projective-space quotient}\label{ss:projective-example}

We illustrate Corollary~\ref{cor:ordinary} by recovering the small quantum relation of a projective space from a Seidel element. Let \(n\geq2\), and let \(T=\mathbb C^\times\) act on \(X=\mathbb P^n\) by
\[
t\cdot[x_0:\cdots:x_{n-1}:x_n]=[tx_0:\cdots:tx_{n-1}:x_n].
\]
Let \(H=c_1^T(\mathcal O_X(1))\in H_T^2(X)\) be the equivariant first Chern class of \(\mathcal O_X(1)\) with its natural linearisation, and let \(\lambda=c_1^T(\mathbb C_1)\in H^2(BT)\) be that of the representation of weight one. We choose the polarisation \(L=\mathcal O_X(r)\otimes\mathbb C_s\) with integers \(0<s<r\). The invariant monomials amongst the sections of its positive powers show that a point is semistable precisely when \(x_n\ne0\) and at least one of the first \(n\) coordinates is non-zero. In the chart \(x_n=1\) the quotient map is the usual projection \(\mathbb C^n\setminus\{0\}\to\mathbb P^{n-1}\), and the action is free, so that \(\mathcal{X}=\mathbb P^{n-1}\). Let \(h\in H^2(\mathbb P^{n-1})\) denote the hyperplane class, and recall the inclusion \(\jmath:\mathbb P^{n-1}\to[X/T]\) of \S\ref{s:coefficients}. The coordinate \(x_n\) is an invariant section which trivialises the line bundle of class \(H\) on the semistable locus, whilst \(x_0,\ldots,x_{n-1}\) are invariant sections of the line bundle of class \(H+\lambda\), and they descend to the homogeneous coordinates of \(\mathbb P^{n-1}\). Thus
\[
\jmath^*H=0,\qquad\jmath^*(H+\lambda)=h.
\]

Let \(\eta\) be the identity cocharacter of \(T\). The component \(F_{\min}\) of \S\ref{ss:section-classes} is the fixed point \(o=[0:\cdots:0:1]\), at which all the tangent weights are equal to one. The fibres at \(o\) of the line bundles of classes \(H\) and \(\lambda\) have weights zero and one respectively, and the reference bundle has degree \(-\eta\) by Lemma~\ref{lem:seidel-degree}. Hence
\[
\langle H,\delta_\eta\rangle=0,\qquad\langle H+\lambda,\delta_\eta\rangle=-1.
\]
By the equivariant projective bundle formula, the classes \(H\) and \(\lambda\) form a basis of \(H_T^2(X)\), so these two pairings determine a gauged degree. In particular, if \(\ell\in H_2(\mathbb P^{n-1})\) denotes the class of a line, then \(\jmath_*\ell=-\delta_\eta\), and \(\omega(-\delta_\eta)=s\).

We compute the Seidel element of \(\eta\). The Seidel space \(E_\eta(X)\) is the bundle of lines in the vector bundle \(\mathcal O_{\mathbb{P}^1}(-1)^{\oplus n}\oplus\mathcal O_{\mathbb{P}^1}\) over \(\mathbb P^1\). Its relative hyperplane line bundle is generated by global sections, it has degree zero on the section given by the trivial summand, and it has positive degree on every non-constant curve in a fibre. A section on which this line bundle has degree zero is given by a subbundle isomorphic to \(\mathcal O_{\mathbb{P}^1}\), whose projection to \(\mathcal O_{\mathbb{P}^1}(-1)^{\oplus n}\) must vanish. Thus the section given by the trivial summand, with its two markings over \(0\) and \(\infty\), is the only stable section in the minimal class. Its normal bundle is \(\mathcal O_{\mathbb{P}^1}(-1)^{\oplus n}\), so it is unobstructed, and it contributes the class of the fixed point \(o\), which is \((H+\lambda)^n\) because \(o\) is the common zero locus of the sections \(x_0,\ldots,x_{n-1}\). For the section class obtained by adding \(k\) times the class of a line in a fibre to the minimal class, the corresponding term of \(s_\eta\) has complex codimension \(n-(n+1)k\) in \(H_T^*(\mathbb P^n)\). This is negative for \(k\geq1\), so only the minimal class contributes, and
\[
s_\eta=(H+\lambda)^n.
\]
The same degree count shows that, for \(k\leq n\), the \(k\)-th power of \(H+\lambda\) for the small equivariant quantum product \(*_0\) agrees with its \(k\)-th cup power.

It remains to compute \(D_0\kappa_X^T(H+\lambda)\). For the degree \(d\) of an affine gauged map, let \(d_1=\langle H,d\rangle\) and \(d_2=\langle H+\lambda,d\rangle\). Both pairings are non-negative on every component of the domain. On a transition component, semistability at the pole gives a non-zero section \(x_n\) of the first line bundle and a non-zero section \(x_i\), for some \(i<n\), of the second one. On an ordinary bubble both degrees are equal to the ordinary degree, and on a quotient component they are zero and the degree in \(\mathbb P^{n-1}\) respectively. The equivariant Euler sequence gives \(\langle c_1^T(T_X),d\rangle=d_1+nd_2\). By the Riemann-Roch theorem, the virtual dimension of the moduli space of affine gauged maps of degree \(d\) with \(m\) finite markings is therefore
\[
(n-1)+(m-1)+d_1+nd_2,
\]
where \(m-1\) is the dimension of the stack of affine scaled curves, and where there are no age terms because the quotient is free. For \(m=1\), it follows that a term of positive degree in \(D_0\kappa_X^T(H+\lambda)\) is a multiple of the unit and has \((d_1,d_2)=(1,0)\). For such a map, the line bundle of class \(H+\lambda\) has degree zero on every component of the domain, so the sections \(x_0,\ldots,x_{n-1}\) are constant in a trivialisation of this line bundle, they are not all zero at the root marking, and they define a constant map from the domain to \(\mathbb P^{n-1}\), whose value is the evaluation at the root marking. In families this line bundle is pulled back from the base, by the argument in the proof of Lemma~\ref{lem:tree-bundle}, and comparing its fibres at the two markings we obtain \(e_1^*(H+\lambda)=e_\infty^*h\) on this moduli space. By the projection formula the term vanishes, because the virtual dimension \(n\) of the moduli space exceeds the dimension of the quotient. Since the term of degree zero is \(\jmath^*(H+\lambda)=h\), we conclude that
\[
D_0\kappa_X^T(H+\lambda)=h.
\]

For \(m=0\), the same dimension count shows that all the terms of \(\kappa_X^T(0)\) are multiples of the unit, since an affine gauged map of degree zero without finite markings is unstable. By the fundamental class axiom, a bulk parameter which is proportional to the unit does not change the quantum product. Applying \eqref{eq:K-multiplicative} and Corollary~\ref{cor:ordinary} to the Seidel element computed above, we therefore obtain the small quantum relation
\[
h^{*n}=D_0\kappa_X^T\bigl((H+\lambda)^n\bigr)=q^{\jmath_*\ell}1_{\mathbb P^{n-1}}
\]
of \(\mathbb P^{n-1}\).

\section{Bulk deformation and the big shift operator}\label{s:big-shift}

We allow extra finite markings carrying a formal bulk parameter, and we prove Theorem~\ref{th:intro-big} by the same cobordism argument. We first make the bulk parameter precise, and then we define the bulk-deformed shift operator and the lift of the bulk parameter to the Seidel space.

\subsection{Bulk parameters}

For simplicity we only work with bulk parameters of even degree. Let \(H_T^{\mathrm{even}}(X)\subset H_T^*(X)\) denote the subspace of classes of even degree.

\begin{definition}\label{def:big-bulk}
Let \(\tau_1,\ldots,\tau_\ell\in H_T^{\mathrm{even}}(X)\), and let \(t_1,\ldots,t_\ell\) be formal variables. We call
\[
\tau=\sum_{j=1}^{\ell}t_j\tau_j
\]
a \emph{bulk parameter}, and we let \(\mathfrak{m}=(t_1,\ldots,t_\ell)\) denote the maximal ideal of \(\mathbb{Q}[[t_1,\ldots,t_\ell]]\). For each of the spaces of Definition~\ref{def:state-spaces}, we add \([[\mathbf{t}]]\) to the notation for the space of formal power series in \(t_1,\ldots,t_\ell\) with coefficients in that space, for instance
\[
\mathcal{QH}_{\widehat{T}}(X)[[\mathbf{t}]]=\mathcal{QH}_{\widehat{T}}(X)[[t_1,\ldots,t_\ell]],
\qquad
\mathcal{QH}_{\mathbb{C}^\times}(\mathcal{X})[[\mathbf{t}]]=\mathcal{QH}_{\mathbb{C}^\times}(\mathcal{X})[[t_1,\ldots,t_\ell]].
\]
Bulk parameters on \(\mathcal{X}\) are defined in the same way.
\end{definition}

As in Definition~\ref{def:state-spaces}, the variable \(z\) is adjoined before the Novikov completion is taken. The classes \(\tau_j\) may have any even degree and may involve equivariant parameters, and the change of parameters \(\Phi_\eta\) fixes the variables \(t_j\). Restricting to even classes avoids signs when we distribute the markings, and we leave the general case to the reader. We restate the definition of the quantum products in the form that we need, including the product of the quotient at a formal bulk parameter.

\begin{definition}\label{def:big-products}
The \emph{big quantum product} of \(X\) at \(\tau\) is defined by
\begin{equation}\label{eq:big-source-product}
(a*_\tau b,c)_T
=\sum_{\beta\in\operatorname{Eff}(X)}\sum_{n\geq0}
\frac{q^{\iota(\beta)}}{n!}
\left\langle a,b,c,\underbrace{\tau,\ldots,\tau}_{n}\right\rangle^{X,T}_{0,n+3,\beta}
\end{equation}
for \(a,b,c\in H_T^*(X)\), as in \eqref{eq:quantum-product}. Let \(\operatorname{Eff}(\mathcal{X})\) denote the semigroup of effective classes of \(\mathcal{X}\). The big quantum product of \(\mathcal{X}\) at a formal bulk parameter \(\xi\) is defined by
\begin{equation}\label{eq:big-target-product}
(b*_\xi c,e)_{\mathrm{orb}}
=\sum_{\gamma\in\operatorname{Eff}(\mathcal{X})}\sum_{n\geq0}
\frac{q^{\jmath_*\gamma}}{n!}
\left\langle b,c,e,\underbrace{\xi,\ldots,\xi}_{n}\right\rangle^{\mathcal{X}}_{0,n+3,\gamma}
\end{equation}
for \(b,c,e\in H^*(I\mathcal{X};\mathbb{Q})\), where we use the orbifold Gromov-Witten invariants of \(\mathcal{X}\). These formulae define products on the tangent spaces \(T_\tau\mathcal{QH}_{\widehat{T}}(X)[[\mathbf{t}]]\) and \(T_\xi\mathcal{QH}_{\mathbb{C}^\times}(\mathcal{X})[[\mathbf{t}]]\).
\end{definition}

We are interested in the case \(\xi=\kappa_X^T(\tau)\). Recall that \(\kappa_X^T(0)\) need not vanish. It has positive Novikov valuation, however, since an affine gauged map of degree zero with no finite marking is unstable. Let \(R(\mathbf{t})=\kappa_X^T(\tau)-\kappa_X^T(0)\), so that \(R(0)=0\). Each factor of \(\kappa_X^T(0)\) contributes at least a fixed positive energy, whilst each factor of \(R(\mathbf{t})\) contributes at least one formal variable. Hence, for a fixed energy bound and a fixed total degree in the variables \(t_j\), only finitely many terms contribute to \eqref{eq:big-target-product}, and the substitution \(\xi=\kappa_X^T(\tau)\) is well defined as a formal power series with coefficients in the Novikov completion. Compare the finiteness argument in \cite[Theorem 8.6]{Wo-Qu15c}.

Consider the moduli spaces \(A_{n+1,d}(X)\) of affine gauged maps with \(n+1\) finite markings, with their evaluations \(e_i\) at the finite markings, the normalised orbifold push-forward \((e_\infty)_*^{\mathrm{orb}}\) of \S\ref{s:affine}, and their \(\mathbb{C}_z^\times\)-equivariant virtual classes. We single out the first finite marking.

\begin{definition}\label{def:big-affine}
For \(d\in H_2^T(X)\) and \(n\geq0\), we let
\begin{equation}\label{eq:big-A}
\begin{aligned}
A_{d;n}:H_T^*(X)[z]\times\bigl(H_T^{\mathrm{even}}(X)\bigr)^n
&\longrightarrow H^*(I\mathcal{X};\mathbb{Q})[z],\\
(a;b_1,\ldots,b_n)
&\longmapsto(e_\infty)_*^{\mathrm{orb}}\left(
e_1^*a\prod_{j=1}^ne_{j+1}^*b_j
\cap[A_{n+1,d}(X)]^{\mathrm{vir}}_{\mathbb{C}_z^\times}
\right).
\end{aligned}
\end{equation}
In particular, \(A_{d;0}=A_d\). Extending linearly in the Novikov variable, in \(z\), and in the formal variables, we regard the equivariant quantum Kirwan map of Definition~\ref{def:Khat} as the formal map
\begin{equation}\label{eq:big-kappa}
\begin{aligned}
\widehat{\kappa}_X^T:
\mathfrak{m}\,\mathcal{QH}_{\widehat{T}}^{\mathrm{even}}(X)[[\mathbf{t}]]
&\longrightarrow\mathcal{QH}_{\mathbb{C}^\times}(\mathcal{X})[[\mathbf{t}]],\\
\alpha&\longmapsto
\sum_d\sum_{n\geq0}\frac{q^d}{n!}
(e_\infty)_*^{\mathrm{orb}}\left(
\prod_{j=1}^ne_j^*\alpha
\cap[A_{n,d}(X)]^{\mathrm{vir}}_{\mathbb{C}_z^\times}\right),
\end{aligned}
\end{equation}
where the superscript in \(\mathcal{QH}_{\widehat{T}}^{\mathrm{even}}(X)\) indicates that we only insert classes of even degree.
\end{definition}

Differentiating \eqref{eq:big-kappa} at \(\tau\) singles out one insertion, and we obtain the linearisation
\begin{equation}\label{eq:big-K}
D_\tau\widehat{\kappa}_X^T:
\mathcal{QH}_{\widehat{T}}(X)[[\mathbf{t}]]
\longrightarrow\mathcal{QH}_{\mathbb{C}^\times}(\mathcal{X})[[\mathbf{t}]],
\qquad
a\longmapsto
\sum_d\sum_{n\geq0}\frac{q^d}{n!}
A_{d;n}(a;\tau,\ldots,\tau).
\end{equation}
For an insertion \(a\) of odd degree, the derivative is defined by means of an odd parameter \(\epsilon\) with \(\epsilon^2=0\), using \(\tau+\epsilon a\). The map \(D_\tau\widehat{\kappa}_X^T\) is linear over \(\Lambda\), over \(z\), and over the formal variables. Since \(\tau\) does not depend on \(z\), setting \(z=0\) gives the linearisation of the quantum Kirwan map of Definition~\ref{def:K}, that is,
\[
D_\tau\kappa_X^T:\mathcal{QH}_T(X)[[\mathbf{t}]]
\longrightarrow\mathcal{QH}(\mathcal{X})[[\mathbf{t}]],
\qquad
a\longmapsto\left.D_\tau\widehat{\kappa}_X^T(a)\right|_{z=0}.
\]
At \(\tau=0\) only the term with no bulk markings survives, giving \eqref{eq:Khat} and, after setting \(z=0\), \eqref{eq:K}.

\subsection{The big shift operator}

The product description \([E_\eta(X)/T]\cong[X/T]\times\mathbb{P}^1\) gives a lift of the bulk insertions to the Seidel space with the required restrictions to the fibres over \(0\) and \(\infty\). It agrees with the lift used by Iritani \cite[Lemma 3.7 and Notation 3.8]{Ir-Sh17}.

\begin{definition}\label{def:big-lift}
Let \(\Psi:[E_\eta(X)/T]\to[X/T]\) be the projection of \S\ref{s:product}. The rotation group acts trivially on \([X/T]\). The \emph{lift} of a class \(b\in H_T^*(X)\) to the Seidel space is the class
\[
\widehat{b}_\eta=\Psi^*b\in H_{\widehat{T}}^*(E_\eta(X)),
\]
and the \emph{lifted bulk parameter} is
\[
\widehat{\tau}_\eta
=\sum_{j=1}^{\ell}t_j\widehat{\tau_j}_\eta
\in H_{\widehat{T}}^*(E_\eta(X))[[\mathbf{t}]].
\]
\end{definition}

By Lemma~\ref{lem:Psi-restrictions}, the lift restricts to the given class over \(0\) and to its image under the change of equivariant parameters over \(\infty\).

\begin{lemma}\label{lem:big-lift-restrictions}
For every \(b\in H_T^*(X)\), the lift satisfies
\begin{equation}\label{eq:big-lift-restrictions}
i_0^*\widehat{b}_\eta=b,\qquad
i_\infty^*\widehat{b}_\eta=\Phi_\eta(b).
\end{equation}
\end{lemma}
\begin{proof}
The two restrictions follow from \eqref{eq:Psi-restrictions}. By \cite[Lemma 3.7]{Ir-Sh17}, the restrictions to the two fibres are jointly injective in \(\widehat T\)-equivariant cohomology, so \(\Psi^*b\) is the class determined by these restrictions in \cite[Notation 3.8]{Ir-Sh17}.
\end{proof}

In particular, \(\Phi_\eta^{-1}(i_\infty^*\widehat{\tau}_\eta)=\tau\) for every cocharacter \(\eta\). The lift is linear over \(\mathbb{Q}\) but not over \(H^*(BT)\), since for a character \(\chi\) we have
\[
i_\infty^*(\lambda_\chi1_{E_\eta(X)})=\lambda_\chi,
\qquad
i_\infty^*\widehat{\lambda_\chi}_\eta
=\lambda_\chi+\langle\chi,\eta\rangle z.
\]
For this reason we keep the equivariant parameters inside the bulk insertions and treat only the variables \(t_j\) as scalars, cf.~\cite[Remark 3.11]{Ir-Sh17}.

For a section class \(\sigma\) and \(n\geq0\), let
\[
N_{\eta,\sigma;n}
=\overline{\mathcal{M}}_{0,n+2}(E_\eta(X),\sigma)
\mathop{\times}_{(\mathbb{P}^1)^2}\{(0,\infty)\}
\]
be the moduli space of stable sections \(u\) of class \(\sigma\) with markings \(\zeta_0,\zeta_\infty,y_1,\ldots,y_n\) such that \(p(u(\zeta_0))=0\) and \(p(u(\zeta_\infty))=\infty\), with the virtual class defined by refined pull-back as in \S\ref{ss:shift-correspondence}. The markings \(y_1,\ldots,y_n\) carry no incidence conditions. We let \(e_0:N_{\eta,\sigma;n}\to X_0\), \(e_\infty:N_{\eta,\sigma;n}\to X_\infty\), and \(\operatorname{ev}_{y_j}:N_{\eta,\sigma;n}\to E_\eta(X)\) denote the evaluations at \(\zeta_0\), \(\zeta_\infty\), and \(y_j\), and we set
\begin{equation}\label{eq:big-B}
\begin{aligned}
B_{\eta,\sigma;n}:H_T^*(X)[z]\times\bigl(H_T^{\mathrm{even}}(X)\bigr)^n
&\longrightarrow H_{\widehat{T},\rho_\eta}^*(X_\infty),\\
(a;b_1,\ldots,b_n)&\longmapsto
\operatorname{PD}_{X_\infty}^{-1}\left((e_\infty)_*\left(
e_0^*a\prod_{j=1}^n\operatorname{ev}_{y_j}^*\widehat{b_j}_\eta
\cap[N_{\eta,\sigma;n}]^{\mathrm{vir}}_{\widehat{T}}
\right)\right).
\end{aligned}
\end{equation}
In particular, \(B_{\eta,\sigma;0}=B_{\eta,\sigma}\). The big shift operator is defined in the same way as the shift operator at zero bulk.

\begin{definition}\label{def:big-shift}
Let \(\mathcal{QH}_{\widehat{T},\rho_\eta}(X_\infty)\) denote the Novikov completion of \(H^*_{\widehat{T},\rho_\eta}(X_\infty)\). The \emph{big section operator} of \(\eta\) at \(\tau\) is
\begin{equation}\label{eq:big-tilde-shift}
\begin{aligned}
\widetilde{\mathbb{S}}_\eta(\tau):
\mathcal{QH}_{\widehat{T}}(X)[[\mathbf{t}]]
&\longrightarrow\mathcal{QH}_{\widehat{T},\rho_\eta}(X_\infty)[[\mathbf{t}]],\\
a&\longmapsto
\sum_{\beta\in\operatorname{Eff}(X)}\sum_{n\geq0}
\frac{q^{\iota(\beta)}}{n!}
B_{\eta,\sigma_\eta^{\min}+\beta;n}(a;\tau,\ldots,\tau),
\end{aligned}
\end{equation}
and the \emph{big shift operator} of \(\eta\) at \(\tau\) is
\begin{equation}\label{eq:big-shift}
\mathbb{S}_\eta(\tau)=\Phi_\eta^{-1}\circ\widetilde{\mathbb{S}}_\eta(\tau):
\mathcal{QH}_{\widehat{T}}(X)[[\mathbf{t}]]
\longrightarrow\mathcal{QH}_{\widehat{T}}(X)[[\mathbf{t}]],
\end{equation}
where \(\Phi_\eta^{-1}\) fixes the Novikov variable and the formal variables. Both operators use the minimal section class of \S\ref{ss:section-classes}.
\end{definition}

By the argument of Lemma~\ref{lem:iritani-correspondence}, for \(b\in H_{\widehat{T},\rho_\eta}^*(X_\infty)\) we have
\[
\bigl(B_{\eta,\sigma;n}(a;\tau,\ldots,\tau),b\bigr)_{\widehat{T},\rho_\eta}
=\left\langle i_{0*}a,i_{\infty*}b,
\widehat{\tau}_\eta,\ldots,\widehat{\tau}_\eta
\right\rangle^{E_\eta(X),\widehat{T}}_{0,n+2,\sigma}.
\]
Hence \(\mathbb{S}_\eta(\tau)\) agrees with the big shift operator of \cite[Definition 3.9]{Ir-Sh17} in our notation. It is semilinear with respect to \(\varphi_\eta\), as at zero bulk.

\begin{lemma}\label{lem:big-semilinearity}
For a bulk parameter \(\tau\), a class \(f\in H^*(B\widehat{T})\), and \(a\in\mathcal{QH}_{\widehat{T}}(X)[[\mathbf{t}]]\), we have
\[
\mathbb{S}_\eta(\tau)(fa)
=f(\lambda-\eta z,z)\,\mathbb{S}_\eta(\tau)(a).
\]
\end{lemma}
\begin{proof}
By the projection formula, \(f\) can be taken outside the push-forward in \eqref{eq:big-B}, and applying \(\Phi_\eta^{-1}\) replaces it by \(f(\lambda-\eta z,z)\).
\end{proof}

\subsection{Proof of Theorem~\ref{th:intro-big}}

The following theorem is Theorem~\ref{th:intro-big} of the introduction.

\begin{theorem}\label{thm:big-composition}
Let \(\eta\) be a cocharacter of \(T\), and let \(\tau\) be a bulk parameter as in Definition~\ref{def:big-bulk}. Then, for every \(a\in\mathcal{QH}_{\widehat{T}}(X)[[\mathbf{t}]]\), we have
\begin{equation}\label{eq:big-main}
D_\tau\widehat{\kappa}_X^T\bigl(\mathbb{S}_\eta(\tau)(a)\bigr)
=q^{-\delta_\eta}D_\tau\widehat{\kappa}_X^T(a).
\end{equation}
The equality holds in \(\mathcal{QH}_{\mathbb{C}^\times}(\mathcal{X})[[\mathbf{t}]]\), without inverting \(z\).
\end{theorem}

The proof is the same as that of Theorem~\ref{th:main}, except that in the fibre over \(c=0\) we have to specify the side of the cut on which each bulk marking lies. We first introduce the corresponding moduli spaces. Let \(W_{\eta,D;n}\) be the substack of \(\overline{M}^T_{n+1,1}(\mathbb{A},E_\eta(X),(D,1))\), with root marking \(x_0\), distinguished finite marking \(x_1\), and bulk markings \(x_2,\ldots,x_{n+1}\), defined by the conditions \(f(x_1)=0\) and \(f(x_0)=\infty\) on the base projection \(f\). Its virtual class is defined by refined pull-back, as in \S\ref{ss:family}. We let
\[
\pi_n=c\circ\Theta_n:W_{\eta,D;n}\longrightarrow B,
\qquad
(C,\underline{x},\Omega,P,u)\longmapsto
c(C,x_0,x_1,\Omega,f),
\]
where \(\Theta_n:W_{\eta,D;n}\to\mathfrak{B}^{\mathrm{tw}}\) forgets the bundle, the map to \(X\), and the bulk markings, and \(c\) is the parameter of Lemma~\ref{lem:fixed-parameter}. No stabilisation is needed, because the objects of \(\mathfrak{B}^{\mathrm{tw}}\) are only prestable. For \(c_0\in B\) we let
\[
W_{\eta,D;n,c_0}=W_{\eta,D;n}\times_B\{c_0\},
\qquad
[W_{\eta,D;n,c_0}]^{\mathrm{vir}}
=j_{c_0}^![W_{\eta,D;n}]^{\mathrm{vir}}.
\]
Let \((Q,v)\) denote the gauged map corresponding to \((P,u)\) under the product description of Proposition~\ref{prop:product}. We use the evaluations
\[
e^W_i:W_{\eta,D;n}\longrightarrow[X/T],
\qquad
(C,\underline{x},\Omega,P,u)\longmapsto(x_i^*Q,v|_{x_i}),
\qquad 1\leq i\leq n+1,
\]
and the evaluation \(e^W_\infty:W_{\eta,D;n}\to\overline{I}\mathcal{X}\) of \((Q,v)\) at the root marking, defined as in \S\ref{s:affine}, along which we take the normalised orbifold push-forward. In particular, for \(n=0\) these are the two evaluations on \(W_{\eta,D}\) of \S\ref{ss:family}. As before, \(W_{\eta,D;n}\) is proper by \cite[Theorem 1.1]{GoSo-Pr17}, forgetting the bulk markings is equivariant, and the rotation group acts trivially on \(B\). The following lemma is the analogue of Lemma~\ref{lem:fibre-equivalence} with labelled bulk markings.

\begin{lemma}\label{lem:big-labelled}
For \(a\in H_T^*(X)[z]\) and \(b_1,\ldots,b_n\in H_T^{\mathrm{even}}(X)\), we have
\begin{equation}\label{eq:big-labelled}
A_{D;n}(a;b_1,\ldots,b_n)
=\sum_{\substack{d+\operatorname{cl}_\eta(\sigma)=D\\
I\sqcup J=\{1,\ldots,n\}}}
A_{d;|J|}\Bigl(
\Phi_\eta^{-1}B_{\eta,\sigma;|I|}(a;(b_i)_{i\in I});
(b_j)_{j\in J}\Bigr),
\end{equation}
where each tuple is ordered by its labels.
\end{lemma}
\begin{proof}
We go through the arguments of \S\ref{s:comparison} with the bulk markings. Let \(\mathfrak{C}^{\mathrm{tw}}_n\) denote the stack of prestable twisted affine scaled curves with the finite markings \(x_1,\ldots,x_{n+1}\), and let \(\mathfrak{B}^{\mathrm{tw}}_n=\mathfrak{B}^{\mathrm{tw}}\times_{\mathfrak{C}^{\mathrm{tw}}}\mathfrak{C}^{\mathrm{tw}}_n\), where the morphism \(\mathfrak{C}^{\mathrm{tw}}_n\to\mathfrak{C}^{\mathrm{tw}}\) forgets the bulk markings. This morphism is smooth, because the domains are prestable, so that no component is contracted, and the choices of the additional markings form the open substack of the \(n\)-fold fibre product of the smooth locus of the universal curve on which the points are pairwise distinct, are different from the existing markings, and have finite scaling. Hence the statements of Lemma~\ref{lem:fixed-parameter} and of Lemma~\ref{lem:boundary-multiplicity} which we have used for \(\mathfrak{B}^{\mathrm{tw}}\to\mathfrak{C}^{\mathrm{tw}}\) also hold for \(\mathfrak{B}^{\mathrm{tw}}_n\to\mathfrak{C}^{\mathrm{tw}}_n\) and for the pull-back of the parameter \(c\), by base change. The obstruction theory of the moduli space of affine gauged maps with \(n+1\) finite markings is relative to \(\mathfrak{C}^{\mathrm{tw}}_n\), and the proof of Lemma~\ref{lem:relative-class} applies without change. Thus \([W_{\eta,D;n}]^{\mathrm{vir}}\) is defined by the obstruction theory \(E_X\) relative to \(\mathfrak{B}^{\mathrm{tw}}_n\).

We first consider the fibre over \(c=1\). As in the proof of Proposition~\ref{prop:general-fibre}, the change of bundle \(Q=P\otimes f^*P_\eta\) and the parameter \(c\) define a morphism
\[
\pi_n^{-1}(\mathbb{C}^\times)\longrightarrow A_{n+1,D}(X)\times\mathbb{C}^\times,
\qquad
(C,\underline{x},\Omega,P,u)\longmapsto\bigl((C,\underline{x},\Omega,Q,v),c\bigr).
\]
It is an isomorphism. Indeed, for an object of the source the component of degree one is the transition component on the path between \(x_0\) and \(x_1\), and \(f\) is constant on all the other components, so the verification of the conditions of Definition~\ref{def:affine-gauged} is the same as before, whatever the positions of the bulk markings. Conversely, for an object of \(A_{n+1,D}(X)\) and \(c\in\mathbb{C}^\times\), the scaled curve \((C,x_0,x_1,\Omega)\) without its bulk markings is prestable, and by Lemma~\ref{lem:fixed-parameter} its coarse curve carries a unique map \(f\) with parameter \(c\). The comparison of the virtual classes is unchanged, since both sides are defined by the obstruction theory \(E_X\) relative to \(\mathfrak{C}^{\mathrm{tw}}_n\times\mathbb{C}^\times\). The evaluations \(e^W_i\) and \(e^W_\infty\) of \(W_{\eta,D;n}\) are by definition those of \((Q,v)\). Hence
\begin{equation}\label{eq:big-general-push}
(e^W_\infty)_*^{\mathrm{orb}}\left((e^W_1)^*a\prod_{j=1}^n(e^W_{j+1})^*b_j
\cap[W_{\eta,D;n,1}]^{\mathrm{vir}}\right)
=A_{D;n}(a;b_1,\ldots,b_n).
\end{equation}

Over \(c=0\), Lemma~\ref{lem:zero-tree} holds for the objects of \(W_{\eta,D;n,0}\), with the same proof, and for a chosen cut we let \(I\) and \(J\) be the sets of the labels \(i\in\{1,\ldots,n\}\) such that the bulk marking \(x_{i+1}\) lies on the section tree and on the affine tree respectively. For a splitting \(D=d+\operatorname{cl}_\eta(\sigma)\) and a partition \(I\sqcup J=\{1,\ldots,n\}\), the gluing space is
\[
G_{d,\sigma;I,J}
=\left[
\left(A_{|J|+1,d}^{\eta,\mathrm{fr}}
\times_{X_\infty}N_{\eta,\sigma;|I|}\right)/T
\right],
\]
where \(A_{|J|+1,d}^{\eta,\mathrm{fr}}\) is the framed moduli space of affine gauged maps to \(X_\infty\) with \(|J|+1\) finite markings, the first of which is the attaching point, and where the fibre product, the action of \(T\), and the virtual class are defined as in Definition~\ref{def:gluing-space}. Gluing at the attaching points defines a morphism \(g_{d,\sigma;I,J}:G_{d,\sigma;I,J}\to W_{\eta,D;n,0}\), and the proof of Lemma~\ref{lem:gluing-objects} shows that the disjoint union of the gluing spaces parametrises the objects of \(W_{\eta,D;n,0}\) together with a choice of a cut. The zero locus of \(c\) in \(\mathfrak{B}^{\mathrm{tw}}_n\) is the pull-back of the divisor \(\mathfrak{D}\) of the proof of Proposition~\ref{prop:zero-virtual} along a smooth morphism. The stack of its objects with a chosen cut is the disjoint union, over the partitions \(I\sqcup J\), of the products of the stack of affine trees with the markings labelled by \(J\) and the stack of section trees with the markings labelled by \(I\). The two steps of the proof of Proposition~\ref{prop:zero-virtual} therefore apply to each of these products, and they give
\begin{equation}\label{eq:big-virtual-split}
[W_{\eta,D;n,0}]^{\mathrm{vir}}
=\sum_{\substack{d+\operatorname{cl}_\eta(\sigma)=D\\
I\sqcup J=\{1,\ldots,n\}}}
(g_{d,\sigma;I,J})_*[G_{d,\sigma;I,J}]^{\mathrm{vir}}.
\end{equation}
Each labelled cut is counted once, and there is no permutation factor, because the markings are labelled.

We compute the push-forward of the class \((e^W_1)^*a\prod_{j=1}^n(e^W_{j+1})^*b_j\) from each gluing space. On the section tree the bundle \(P\) is trivial, so the evaluation of \((Q,v)\) at the marking labelled by \(i\in I\) is the composition of the evaluation \(\operatorname{ev}_{y_i}\) of the section with \(\Psi\), and the insertion is \(\operatorname{ev}_{y_i}^*\widehat{b_i}_\eta\) by Definition~\ref{def:big-lift}. Pushing the section factor forward along its evaluation at the attaching point therefore gives the class \(B_{\eta,\sigma;|I|}(a;(b_i)_{i\in I})\) of \eqref{eq:big-B}. On the affine tree, the evaluations of \((Q,v)\) at the markings labelled by \(J\) are the evaluations of the affine gauged map to \(X\) which corresponds to it under the isomorphism \(U\) of Lemma~\ref{lem:untwist-affine}. Hence these insertions are the classes \(b_j\) themselves, whilst the class at the attaching point is untwisted by \(\Phi_\eta^{-1}\), as in that lemma. With the extra insertions, the proof of Lemma~\ref{lem:untwist-affine} and the projection formula give
\[
(e^W_\infty\circ g)_*^{\mathrm{orb}}
\left((e^W_1\circ g)^*a\prod_{j=1}^n(e^W_{j+1}\circ g)^*b_j
\cap[G_{d,\sigma;I,J}]^{\mathrm{vir}}\right)
=A_{d;|J|}\Bigl(
\Phi_\eta^{-1}B_{\eta,\sigma;|I|}(a;(b_i)_{i\in I});
(b_j)_{j\in J}\Bigr),
\]
where \(g=g_{d,\sigma;I,J}\), as in the proof of Proposition~\ref{prop:zero-push}. By \eqref{eq:big-virtual-split}, the push-forward from the fibre over \(c=0\) is the right-hand side of \eqref{eq:big-labelled}. Finally, the points \(0\) and \(1\) of \(B\) are rationally equivalent, and the rotation group acts trivially on \(B\), so the argument of Lemma~\ref{lem:fibre-equivalence} shows that the push-forwards from the two fibres agree. Comparing with \eqref{eq:big-general-push}, we obtain \eqref{eq:big-labelled}.
\end{proof}

\begin{proof}[Proof of Theorem~\ref{thm:big-composition}]
We set \(b_j=\tau\) for all \(j\) in \eqref{eq:big-labelled}, multiply by \(q^D/n!\), and sum over \(D\) and \(n\). For \(|I|=r\) and \(|J|=s\), the number of partitions of the labels gives the factor
\[
\frac{1}{(r+s)!}\binom{r+s}{r}=\frac{1}{r!\,s!}.
\]
Using \eqref{eq:big-K}, we obtain
\[
D_\tau\widehat{\kappa}_X^T(a)
=\sum_{d,\sigma}\sum_{r,s\geq0}
\frac{q^{d+\operatorname{cl}_\eta(\sigma)}}{r!\,s!}
A_{d;s}\Bigl(
\Phi_\eta^{-1}B_{\eta,\sigma;r}(a;\tau,\ldots,\tau);
\tau,\ldots,\tau\Bigr).
\]
Every effective section class is of the form \(\sigma=\sigma_\eta^{\min}+\beta\) with \(\beta\in\operatorname{Eff}(X)\), and then \(\operatorname{cl}_\eta(\sigma)=\delta_\eta+\iota(\beta)\) by Lemma~\ref{lem:classifying-degree}. With this, \eqref{eq:big-tilde-shift} and \eqref{eq:big-shift} give
\[
\begin{aligned}
D_\tau\widehat{\kappa}_X^T(a)
&=q^{\delta_\eta}
\sum_{d,s}\frac{q^d}{s!}
A_{d;s}\Bigl(
\Phi_\eta^{-1}\widetilde{\mathbb{S}}_\eta(\tau)(a);
\tau,\ldots,\tau\Bigr)\\
&=q^{\delta_\eta}D_\tau\widehat{\kappa}_X^T\bigl(\mathbb{S}_\eta(\tau)(a)\bigr).
\end{aligned}
\]
Here only the Novikov variable and the formal variables have been moved outside the affine correspondence. Modulo \(\mathfrak{m}^{k+1}\), at most \(k\) bulk markings contribute, so for each \(k\) the rearrangement of the sums is justified by the finiteness below each energy bound, as in the proof of Theorem~\ref{th:main}. Passing to the completions and multiplying by \(q^{-\delta_\eta}\), we obtain \eqref{eq:big-main}.
\end{proof}

\begin{remark}\label{rem:big-same-bulk}
The lift of Definition~\ref{def:big-lift} keeps the bulk parameter on the affine tree equal to \(\tau\), since the restriction of \(\widehat{\tau}_\eta\) to the fibre over \(\infty\) is \(\Phi_\eta(\tau)\), which becomes \(\tau\) again after untwisting. Thus in \eqref{eq:big-main} the linearisation is applied to the shifted class, whilst the bulk parameter is the same on both sides.
\end{remark}

\subsection{Seidel elements at a bulk parameter}

Setting \(z=0\) gives relations between the quantum products \eqref{eq:big-source-product} and \eqref{eq:big-target-product} at the bulk parameters \(\tau\) and \(\kappa_X^T(\tau)\). The \emph{Seidel element} of \(\eta\) at \(\tau\) is the class
\[
s_\eta(\tau)=\left.\mathbb{S}_\eta(\tau)(1_X)\right|_{z=0}
\in\mathcal{QH}_T(X)[[\mathbf{t}]].
\]
As at zero bulk, the specialisation of the shift operator at \(z=0\) is the quantum multiplication by the Seidel element.

\begin{lemma}\label{lem:big-seidel-product}
For \(a\in\mathcal{QH}_T(X)[[\mathbf{t}]]\), we have
\begin{equation}\label{eq:big-seidel-product}
\left.\mathbb{S}_\eta(\tau)(a)\right|_{z=0}
=s_\eta(\tau)*_\tau a.
\end{equation}
\end{lemma}
\begin{proof}
At \(z=0\), the compatibility of the shift operator with the quantum connection \cite[Corollary 3.15 and Definition 3.17]{Ir-Sh17} gives
\[
\left.\mathbb{S}_\eta(\tau)(a)\right|_{z=0}
=\left.\mathbb{S}_\eta(\tau)(a*_\tau1_X)\right|_{z=0}
=a*_\tau\left.\mathbb{S}_\eta(\tau)(1_X)\right|_{z=0}
=s_\eta(\tau)*_\tau a.
\]
This proves \eqref{eq:big-seidel-product}.
\end{proof}

Combined with Theorem~\ref{thm:big-composition}, this gives the relation between the Seidel elements and the quantum Kirwan map stated in the introduction.

\begin{corollary}\label{cor:big-product}
For \(a\in\mathcal{QH}_T(X)[[\mathbf{t}]]\), we have
\[
D_\tau\kappa_X^T\bigl(s_\eta(\tau)*_\tau a\bigr)
=D_\tau\kappa_X^T\bigl(s_\eta(\tau)\bigr)*_{\kappa_X^T(\tau)}D_\tau\kappa_X^T(a)
=q^{-\delta_\eta}D_\tau\kappa_X^T(a).
\]
In particular,
\[
D_\tau\kappa_X^T\bigl(s_\eta(\tau)\bigr)=q^{-\delta_\eta}1_{\mathcal{X}},
\qquad
s_\eta(\tau)-q^{-\delta_\eta}1_X\in\ker(D_\tau\kappa_X^T).
\]
\end{corollary}
\begin{proof}
Setting \(z=0\) in \eqref{eq:big-main} and using \eqref{eq:big-seidel-product}, we find that the first and the last terms are equal. The first equality follows from the multiplicativity of the linearised quantum Kirwan map \cite[Theorem 8.6]{Wo-Qu15c}, \cite[Proposition 2.16]{NgWo-Mo09}, that is,
\[
D_\tau\kappa_X^T(a*_\tau b)
=D_\tau\kappa_X^T(a)*_{\kappa_X^T(\tau)}D_\tau\kappa_X^T(b).
\]
By Lemma~\ref{lem:unit} we have \(D_\tau\kappa_X^T(1_X)=1_{\mathcal X}\), and taking \(a=1_X\) proves the last two assertions.
\end{proof}

In the following example the bulk parameter is an equivariant parameter.

\begin{example}\label{ex:big-character}
Equivariant parameters are also bulk parameters, and for them the divisor equation on the space of sections gives a check of the signs. Let \(\chi\) be a character, let \(\tau=t\lambda_\chi\), and let \(m=\langle\chi,\eta\rangle\). By \eqref{eq:Psi-character}, the lift of \(\lambda_\chi\) is
\[
\widehat{\lambda_\chi}_\eta
=\lambda_\chi1_{E_\eta(X)}+m\,p^*\vartheta,
\qquad
\int_{\mathbb{P}^1}\vartheta=-1,
\]
where \(\vartheta\) is the equivariant first Chern class of \(\mathcal{O}_{\mathbb{P}^1}(-1)\) of Lemma~\ref{lem:Psi-restrictions}. We compute the degree of the lifted class on a section class \(\sigma\). After forgetting the equivariance, the term \(\lambda_\chi1_{E_\eta(X)}\), which comes from \(H^2(B\widehat{T})\), vanishes, whilst \(\vartheta\) becomes \(c_1(\mathcal{O}_{\mathbb{P}^1}(-1))\). Since \(p_*\sigma=[\mathbb{P}^1]\), we obtain
\[
\langle\widehat{\lambda_\chi}_\eta,\sigma\rangle
=m\left\langle p^*c_1(\mathcal{O}_{\mathbb{P}^1}(-1)),\sigma\right\rangle
=m\left\langle c_1(\mathcal{O}_{\mathbb{P}^1}(-1)),p_*\sigma\right\rangle
=-m.
\]
This also holds when the section has fibre bubbles, since their classes \(\beta\) satisfy \(p_*\beta=0\). The divisor equation therefore gives a factor \(-m\) for each insertion of \(\widehat{\lambda_\chi}_\eta\), that is,
\[
B_{\eta,\sigma;n}(a;\lambda_\chi,\ldots,\lambda_\chi)
=(-m)^nB_{\eta,\sigma}(a).
\]
Summing over \(n\), we obtain
\begin{equation}\label{eq:big-character-shift}
\mathbb{S}_\eta(t\lambda_\chi)=e^{-tm}\,\mathbb{S}_\eta(0),
\end{equation}
which agrees with \cite[Remark 3.12]{Ir-Sh17} and with the equality \(\langle\lambda_\chi,\delta_\eta\rangle=-m\). Substituting \eqref{eq:big-character-shift} into \eqref{eq:big-main}, we obtain the equivalent formula
\[
D_{t\lambda_\chi}\widehat{\kappa}_X^T\bigl(\mathbb{S}_\eta(0)(a)\bigr)
=e^{tm}q^{-\delta_\eta}D_{t\lambda_\chi}\widehat{\kappa}_X^T(a)
\]
in terms of the shift operator at zero bulk.
\end{example}

\section{Central cocharacters of reductive groups}\label{s:central}

The results of this paper extend from a torus to a connected reductive group, provided that the cocharacter takes values in the centre. The proofs are the same, and we only indicate the points at which the group enters.

\subsection{Twists by central bundles}

Let \(G\) be a connected complex reductive group, and let \(Z\) denote its \emph{centre}. Let \(X\) be a smooth connected projective variety with an action of \(G\), and let \(L\) be an ample \(G\)-linearised line bundle on \(X\). In this section \(X^{\operatorname{ss}}\) and \(X^{\operatorname{s}}\) denote the semistable and the stable loci for the action of \(G\), and we assume that they agree and are non-empty. Then the \emph{GIT quotient} \(\mathcal{X}_G=[X^{\operatorname{ss}}/G]\) is a proper Deligne-Mumford stack. A \emph{central cocharacter} is a homomorphism \(\eta:\mathbb{C}^\times\to Z\). We let \(\widehat{G}=\mathbb{C}_z^\times\times G\). Throughout this section we use the definitions and the notation of the previous sections with \(G\) in place of the torus and with \(\mathcal{X}_G\) in place of \(\mathcal{X}\). We also fix a \emph{maximal torus} of \(G\), which in this section we denote by \(T\), and we let \(\mathcal{W}\) denote its \emph{Weyl group}. The torus \(T\) acts on \(X\) by restriction, and when both groups occur we indicate the group by a superscript. When \(G\) is itself a torus, every cocharacter is central, and we recover the setting of the previous sections.

Let \(\mathcal{X}^*(G)\) denote the lattice of characters of \(G\), and for a character \(\chi\) let \(\lambda_\chi=c_1^G(\mathbb{C}_\chi)\). Since \(G\) is connected, we have \(H^2(BG;\mathbb{Q})=\mathcal{X}^*(G)\otimes\mathbb{Q}\). The degree \(\deg(P)\in H_2(BG;\mathbb Q)=\operatorname{Hom}(\mathcal X^*(G),\mathbb Q)\) of a principal \(G\)-bundle on a curve pairs with \(\chi\) as the degree of the associated line bundle \(P(\mathbb C_\chi)\). We let \([\eta]_G\in H_2(BG;\mathbb Q)\) denote the class whose pairing with \(\chi\) is the integer \(\langle\chi,\eta\rangle\) defined by \(\chi(\eta(s))=s^{\langle\chi,\eta\rangle}\).

Principal \(G\)-bundles cannot be tensored, but they can be twisted by principal bundles for the centre. For a principal \(G\)-bundle \(P\) and a principal \(Z\)-bundle \(R\) over the same base \(S\), the \emph{twist} of \(P\) by \(R\) is
\[
P\otimes R=(P\times_SR)/Z,
\qquad (p,r)\cdot h=(ph,rh^{-1}).
\]
It is a principal \(G\)-bundle for the action \([p,r]\cdot g=[pg,r]\), which is well defined because \(Z\) is central. If \(g_{ij}\) and \(h_{ij}\) are transition functions of \(P\) and of \(R\), then the products \(g_{ij}h_{ij}\) are transition functions of \(P\otimes R\). Hence Lemma~\ref{lem:tensor} and its proof hold for the twist, where for a character \(\chi\) of \(G\) the line bundle \(R(\mathbb{C}_\chi)\) is defined by the restriction of \(\chi\) to \(Z\). Let \(\mathfrak{g}\) denote the Lie algebra of \(G\), and let the \emph{adjoint bundle} of \(P\) be the vector bundle \(P(\mathfrak{g})\) associated with the adjoint representation. Since \(Z\) acts trivially on \(\mathfrak{g}\), the bundles \(P\otimes R\) and \(P\) have the same adjoint bundle. The reference bundle of a central cocharacter is the principal \(Z\)-bundle \(P_\eta=\mathcal{O}_{\mathbb{P}^1}(-1)^\times\times_\eta Z\), and its extension of structure group from \(Z\) to \(G\) has degree \(-[\eta]_G\) by the character computation of Lemma~\ref{lem:seidel-degree}.

The Seidel space \(E_\eta(X)\) of a central cocharacter is defined by \eqref{eq:seidel-space}, and it is the bundle associated with \(P_\eta\) and with the action of \(Z\) on \(X\). Since \(\eta(s)\) commutes with the action of \(G\), the formula
\begin{equation}\label{eq:central-action}
(r,g)\cdot[x,v_1,v_2]=[gx,v_1,rv_2]
\end{equation}
defines an action of \(\widehat{G}\) on \(E_\eta(X)\). This is the first point at which we use that \(\eta\) is central. On the fibres \(X_0\) and \(X_\infty\) the action \eqref{eq:central-action} restricts to the actions \(\rho_0(r,g)x=gx\) and \(\rho_\eta(r,g)x=g\eta(r)x\). The map \(\alpha_\eta(r,g)=(r,g\eta(r))\) is an automorphism of \(\widehat{G}\), again because \(\eta\) is central, and we have \(\rho_\eta=\rho_0\circ\alpha_\eta\). As in Lemma~\ref{lem:fibre-actions}, it induces an isomorphism
\[
\Phi_\eta:H^*_{\widehat{G},\rho_0}(X)\longrightarrow H^*_{\widehat{G},\rho_\eta}(X).
\]
Recall that the restriction of the group identifies \(H^*(B\widehat{G})\) with the ring of invariants of \(\mathcal{W}\) in \(H^*(B\widehat{T})\). On these coefficients, \(\Phi_\eta\) is the restriction of the substitution \(\lambda_\chi\mapsto\lambda_\chi+\langle\chi,\eta\rangle z\) for the characters \(\chi\) of \(T\), which commutes with \(\mathcal{W}\) because \(\eta\) is fixed by \(\mathcal{W}\). In the same way, for \(f\in H^*(B\widehat{G})\) the class \(f(\lambda-\eta z,z)\) of \S\ref{s:coefficients} is invariant under \(\mathcal{W}\), so it is again a class in \(H^*(B\widehat{G})\).

The product description of \S\ref{s:product} also holds for \(G\). Indeed, the map \((g,s)\mapsto(g\eta(s),s)\) is an automorphism of \(G\times\mathbb{C}^\times\), so the proof of Proposition~\ref{prop:product} gives a canonical isomorphism
\begin{equation}\label{eq:central-product}
[E_\eta(X)/G]\cong[X/G]\times\mathbb{P}^1,
\end{equation}
which is equivariant for the rotation group. Under \eqref{eq:central-product}, a gauged map \((P,u)\) to \([E_\eta(X)/G]\) with base projection \(f\) corresponds to the triple \((Q,v,f)\), where \(Q=P\otimes f^*P_\eta\) is the twist of \(P\) by the pull-back of the reference bundle. The proof with transition functions is the same, because the transition functions of \(f^*P_\eta\) take values in \(Z\). We let \(\Psi:[E_\eta(X)/G]\to[X/G]\) denote the composition of \eqref{eq:central-product} with the first projection.

\subsection{The shift operator of a central cocharacter}

With these conventions, the definitions of \S\ref{s:seidel} and of \S\ref{s:big-shift} apply to a central cocharacter. The component \(F_{\min}\) of the fixed locus of \(\eta\) is preserved by \(G\), because \(G\) is connected and commutes with \(\eta\). The classifying map \(c_\eta:E_\eta(X)\to[X/G]\) of \S\ref{ss:section-classes} is defined by the twist of the trivial principal \(G\)-bundle by \(p^*P_\eta\) and by the tautological section. As in Definition~\ref{def:delta} and Lemma~\ref{lem:classifying-degree}, we obtain the reference degree
\[
\delta_\eta=(c_\eta)_*\sigma_\eta^{\min}\in H_2^G(X;\mathbb{Q}),
\qquad \varrho_*\delta_\eta=-[\eta]_G,
\]
where \(\varrho:[X/G]\to BG\) is the forgetful map. The moduli spaces of sections \(N_{\eta,\sigma;n}\) and their evaluation maps are equivariant for \(\widehat{G}\). Let \(\tau=\sum_{j=1}^{\ell}t_j\tau_j\) be a bulk parameter, where the classes \(\tau_j\in H_G^*(X)\) have even degree. Then \eqref{eq:big-B} and Definition~\ref{def:big-shift} define the big section operator \(\widetilde{\mathbb{S}}^G_\eta(\tau)\), and the \emph{big shift operator} of the central cocharacter \(\eta\) is
\[
\mathbb{S}^G_\eta(\tau)=\Phi_\eta^{-1}\circ\widetilde{\mathbb{S}}^G_\eta(\tau):
\mathcal{QH}_{\widehat{G}}(X)[[\mathbf{t}]]
\longrightarrow\mathcal{QH}_{\widehat{G}}(X)[[\mathbf{t}]].
\]
By the proof of Lemma~\ref{lem:big-semilinearity}, it is semilinear with respect to the substitution \(f\mapsto f(\lambda-\eta z,z)\).

The product formula of Lemma~\ref{lem:big-seidel-product} was deduced from results of Iritani \cite{Ir-Sh17} for tori, so we compare the constructions above with those for the maximal torus \(T\). The constructions of \S\ref{s:seidel} and the product formula do not involve the GIT quotient, so they apply to \(T\) without any assumption on its semistable locus. Recall that, for a variety \(Y\) with an action of \(\widehat{G}\), the restriction of the group identifies \(H^*_{\widehat{G}}(Y)\) with the invariants of \(\mathcal{W}\) in \(H^*_{\widehat{T}}(Y)\). A central cocharacter is in particular a cocharacter of \(T\), and the Seidel space, its section classes, and the moduli spaces of sections do not depend on the group. The constructions for \(G\) are the restrictions of those for \(T\), in the following sense.

\begin{lemma}\label{lem:central-weyl}
Let \(\eta\) be a central cocharacter. Then the restriction of the group from \(\widehat{G}\) to \(\widehat{T}\) intertwines the isomorphism \(\Phi_\eta\), the lifts of Definition~\ref{def:big-lift}, the maps \(B_{\eta,\sigma;n}\) of \eqref{eq:big-B}, and the equivariant Gromov-Witten invariants of \(X\) for the group \(G\) with those for \(T\). In particular, Lemma~\ref{lem:big-seidel-product} holds for \(G\).
\end{lemma}
\begin{proof}
We use that the restriction of the group commutes with pull-backs, with proper push-forwards, and with Poincar\'e duality, and that it sends the equivariant virtual class for \(\widehat{G}\) to the equivariant virtual class for \(\widehat{T}\). The moduli spaces of stable maps to \(X\) and to \(E_\eta(X)\) and their evaluation maps are the same for both groups. Moreover, the automorphism \(\alpha_\eta\) of \(\widehat{G}\) preserves \(\widehat{T}\), and the projections \(\Psi\) for \(T\) and for \(G\) are compatible with the morphisms \([E_\eta(X)/T]\to[E_\eta(X)/G]\) and \([X/T]\to[X/G]\), because both are described by the same transition functions. This proves the first statement. For the second statement, recall that \eqref{eq:big-seidel-product} for the torus \(T\) is an identity between the coefficients of the monomials in \(q^{\iota(\beta)}\) and in the variables \(t_j\), and that these coefficients are built from the maps and the invariants above. Since the restriction from \(H^*_{\widehat{G}}(X)\) to \(H^*_{\widehat{T}}(X)\) is injective, the same identity holds for \(G\).
\end{proof}

\subsection{Proof of Theorem~\ref{th:intro-central}}

The moduli spaces of stable affine gauged maps, their virtual classes, and the quantum Kirwan map \(\kappa_X^G\) are defined for reductive groups in \cite{Wo-Qu15a,Wo-Qu15b,Wo-Qu15c}, and the properness of these moduli spaces is proved in the same generality in \cite{GoSo-Pr17}. The formula for \(D_\tau\widehat{\kappa}_X^G\) is the same as \eqref{eq:big-K} with gauge group \(G\), and setting \(z=0\) gives \(D_\tau\kappa_X^G\). In the proof of the main theorem we need Lemma~\ref{lem:tree-bundle} for principal \(G\)-bundles. Its proof used the line bundles associated with the characters, which do not determine a principal \(G\)-bundle, so we give a different argument.

\begin{lemma}\label{lem:central-tree}
Let \(\pi_C:C\to S\) and \(b:S\to C\) be as in Lemma~\ref{lem:tree-bundle}, and let \(P\to C\) be a principal \(G\)-bundle which is trivial on every irreducible component of every geometric fibre of \(\pi_C\). Then there is a canonical isomorphism \(P\cong\pi_C^*b^*P\), and a framing of \(b^*P\) extends uniquely to a trivialisation of \(P\).
\end{lemma}
\begin{proof}
We reduce to the case of vector bundles. Choose a faithful representation of \(G\) of dimension \(k\), and let \(M\) be the associated vector bundle of rank \(k\) on \(C\), which is trivial on every irreducible component of every geometric fibre. The argument in the proof of Lemma~\ref{lem:tree-bundle} applies to \(M\), and it gives an isomorphism \(M\cong\pi_C^*b^*M\) which restricts to the identity along \(b\), so the principal \(\operatorname{GL}_k\)-bundle \(P'\) of frames of \(M\) is isomorphic to \(\pi_C^*b^*P'\). The bundle \(P\) is a reduction of the structure group of \(P'\) to \(G\), that is, a section of \(P'/G\to C\), and under this isomorphism it becomes a morphism from \(C\) to \(b^*P'/G\) over \(S\). The fibre \(\operatorname{GL}_k/G\) of \(b^*P'/G\to S\) is an affine variety because \(G\) is reductive \cite{Ri-Af77}, so \(b^*P'/G\) is affine over \(S\). Since \((\pi_C)_*\mathcal{O}_C=\mathcal{O}_S\), every morphism over \(S\) from \(C\) to a scheme which is affine over \(S\) factors through \(\pi_C\). Therefore the reduction is pulled back from \(S\), and we obtain an isomorphism \(P\cong\pi_C^*b^*P\) which restricts to the identity along \(b\). For the same reason, an automorphism of \(\pi_C^*b^*P\) is pulled back from \(S\), because the group scheme of automorphisms of \(b^*P\) is affine over \(S\). Hence the isomorphism above is the only one which restricts to the identity along \(b\), so it does not depend on the representation, and a trivialisation of \(P\) is determined by the framing which it induces on \(b^*P\). This completes the proof.
\end{proof}

The following theorem is Theorem~\ref{th:intro-central} of the introduction. For a torus it is Theorem~\ref{thm:big-composition}.

\begin{theorem}\label{thm:central}
Let \(G\), \(X\), and \(L\) be as above, let \(\eta\) be a central cocharacter, and let \(\tau=\sum_{j=1}^{\ell}t_j\tau_j\) be a bulk parameter, where the classes \(\tau_j\in H_G^*(X)\) have even degree. Then, for every \(a\in\mathcal{QH}_{\widehat{G}}(X)[[\mathbf{t}]]\), we have
\begin{equation}\label{eq:central-main}
D_\tau\widehat{\kappa}_X^G\bigl(\mathbb{S}^G_\eta(\tau)(a)\bigr)
=q^{-\delta_\eta}D_\tau\widehat{\kappa}_X^G(a).
\end{equation}
The equality holds in \(\mathcal{QH}_{\mathbb{C}^\times}(\mathcal{X}_G)[[\mathbf{t}]]\), without inverting \(z\).
\end{theorem}
\begin{proof}
We follow the proofs of Theorem~\ref{th:main} and of Theorem~\ref{thm:big-composition}, and we go through the points at which the group enters.

In \S\ref{s:bundles} and \S\ref{s:affine}, the Novikov ring is defined by a subgroup of \(H_2^G(X;\mathbb{Q})\) and by the energy \(\omega(d)=\langle c_1^G(L),d\rangle\), and the statements of Remark~\ref{rem:energy} hold for \(G\), since the results of \cite{GoSo-Pr17} which we quoted there are proved for reductive groups. For \(x\in X^{\operatorname{ss}}\), let \(G_x\) denote its stabiliser, which is finite. The sectors of the inertia stack of \(\mathcal{X}_G\) are labelled by the conjugacy classes of the elements of finite order of \(G\) which fix a semistable point. At a root marking represented by a pair \((x,g)\), the automorphism group in the inertia stack is the centraliser of \(g\) in \(G_x\), and rigidification replaces this centraliser by its quotient by \(\langle g\rangle\). The corresponding gerbe again has degree \(1/\operatorname{ord}(g)\), so Lemma~\ref{lem:root-normalisation} holds with the same proof.

In \S\ref{s:product}, we use the product description \eqref{eq:central-product}. Lemma~\ref{lem:Psi-restrictions} holds with the same proof, since it only uses the automorphism \(\alpha_\eta\), and its second statement holds for the characters of \(G\). In the proof of Lemma~\ref{lem:polarisation}, the line bundle \(\mathscr{L}\) is \(G\)-linearised because \(\eta\) commutes with \(G\), and the one-parameter subgroups \(\xi\) are those of \(G\). The identification of a fibre of \(p\) with \(X\) is canonical up to the action of \(\eta(\mathbb{C}^\times)\), which commutes with \(\xi\) and preserves the linearisation, so the weight \(\mu^L(x,\xi)\) does not depend on it, and the Hilbert-Mumford criterion applies as before.

In \S\ref{s:comparison}, the group plays no role in the construction of the parameter \(c\), in Lemma~\ref{lem:fixed-parameter}, and in Lemma~\ref{lem:boundary-multiplicity}. In \eqref{eq:quotient-tangent} and in the proof of Proposition~\ref{prop:zero-virtual}, the Lie algebra \(\mathfrak{t}\) is replaced by \(\mathfrak{g}\) with the adjoint action, so that the tangent complex of \([Y/G]\) is represented by the \(G\)-equivariant complex \([\mathfrak{g}\otimes\mathcal{O}_Y\to T_Y]\). In the proof of Proposition~\ref{prop:general-fibre}, the homomorphism from \(\mu_r\) to \(G\) at a stacky point is defined up to conjugation, and it is not changed by the twist, because \(f^*P_\eta\) is pulled back from the coarse curve. In \S\ref{ss:zero-fibre}, the framings are trivialisations of principal \(G\)-bundles, Lemma~\ref{lem:tree-bundle} is replaced by Lemma~\ref{lem:central-tree}, the framed moduli space is a principal \(G\)-bundle over \(A_d^\eta\), and the gluing space of Definition~\ref{def:gluing-space} is the quotient by the diagonal action of \(G\). On the section tree, the bundle \(Q\) is the twist of a trivial bundle by a principal \(Z\)-bundle, so its adjoint bundle is trivial, and the pull-back of \(T_{[X/G]}\) by \(c_\eta\) is represented by \([\mathfrak{g}\otimes\mathcal{O}\to T_p]\) as before. In the comparison of the obstruction theories, the copies of \(\mathfrak{g}\) then cancel in the descent along \(G\), and Lemma~\ref{lem:untwist-affine} follows from Lemma~\ref{lem:Psi-restrictions} as for a torus.

With these changes, the arguments of \S\ref{s:comparison}, \S\ref{s:proof}, and \S\ref{s:big-shift} apply word for word, and they give Lemma~\ref{lem:big-labelled} for \(G\). The description \eqref{eq:effective-sections} of the effective section classes does not involve the group. Summing over the degrees and over the number of bulk markings, as in the proof of Theorem~\ref{thm:big-composition}, we obtain \eqref{eq:central-main}.
\end{proof}

Setting \(z=0\), we obtain the relation between the Seidel elements of central cocharacters and the quantum Kirwan map of \(G\).

\begin{corollary}\label{cor:central-seidel}
With the notation of Theorem~\ref{thm:central}, let \(s^G_\eta(\tau)=\mathbb{S}^G_\eta(\tau)(1_X)|_{z=0}\) be the Seidel element of \(\eta\) at \(\tau\). Then, for every \(a\in\mathcal{QH}_G(X)[[\mathbf{t}]]\), we have
\[
D_\tau\kappa_X^G\bigl(s^G_\eta(\tau)*_\tau a\bigr)
=D_\tau\kappa_X^G\bigl(s^G_\eta(\tau)\bigr)*_{\kappa_X^G(\tau)}D_\tau\kappa_X^G(a)
=q^{-\delta_\eta}D_\tau\kappa_X^G(a).
\]
In particular, we have \(D_\tau\kappa_X^G(s^G_\eta(\tau))=q^{-\delta_\eta}1_{\mathcal{X}_G}\).
\end{corollary}
\begin{proof}
We argue as in the proofs of Corollary~\ref{cor:ordinary} and of Corollary~\ref{cor:big-product}. By Lemma~\ref{lem:central-weyl}, the specialisation of \(\mathbb{S}^G_\eta(\tau)\) at \(z=0\) is the quantum multiplication by \(s^G_\eta(\tau)\). The quantum Kirwan map of \(G\) is a morphism of cohomological field theory algebras \cite[Theorem 8.6]{Wo-Qu15c}, so \(D_\tau\kappa_X^G\) is a homomorphism of the quantum products \cite[Proposition 2.16]{NgWo-Mo09}, and it preserves the unit by the proof of Lemma~\ref{lem:unit}, which does not depend on the group. Setting \(z=0\) in \eqref{eq:central-main}, we obtain both statements.
\end{proof}

\section{Commuting torus actions}\label{s:end-fibres}

We consider a torus action on \(X\) which commutes with the gauge torus. The cobordism of \S\ref{s:comparison} is defined in this setting, and we compare its fibres over \(c=0\) and over \(c=\infty\). Over \(c=\infty\) the component of degree one has infinite scaling, so it is a section of a Seidel space of the quotient, and the comparison relates the shift operator of \(X\) to a shift operator of the quotient (Theorem~\ref{thm:residual-shift}).

\subsection{The Seidel space of the quotient}

Let \(T'\) be a torus acting on \(X\) and on \(L\), and suppose that its action commutes with the action of \(T\). Let \(\eta:\mathbb{C}^\times\to T'\) be a cocharacter. In this section and the next we let \(Y\) denote the GIT quotient \(\mathcal{X}=[X^{\operatorname{ss}}/T]\), which makes the subscripts and superscripts below easier to read, and we let \(\bar\eta\) denote the action of \(\mathbb{C}^\times\) on \(Y\) induced by \(\eta\). We form the Seidel space \(p:E_\eta(X)\to\mathbb{P}^1_w\) by \eqref{eq:seidel-space}, and we let \(E=E_\eta(X)\). The torus \(T\) acts on \(E\) along the fibres of \(p\), and we let \(\mathcal{Z}=[E/T]\) denote the quotient stack. As in the proof of Lemma~\ref{lem:polarisation}, the line bundle obtained by descending \(L\) to \(E\) is relatively ample, and its tensor product with \(p^*\mathcal{O}_{\mathbb{P}^1}(N)\) is ample for \(N\) sufficiently large. Since \(T\) acts along the fibres of \(p\), its Hilbert-Mumford weights for this linearisation are those of \(L\) on each fibre. In particular, the stable and the semistable loci of \(E\) agree. Taking the quotient by \(T\) commutes with the associated bundle construction, so the quotient of the semistable locus is the \emph{Seidel space of the quotient}
\[
\mathcal{Y}=[E^{\operatorname{ss}}/T]\cong E_{\bar\eta}(Y)
=\bigl[(Y\times V)/\mathbb{C}^\times\bigr],
\qquad s\cdot(\bar x,v)=(\bar\eta(s)\bar x,s^{-1}v).
\]

We shall compare curve classes in \(X\), \(E\), \(Y\), and \(\mathcal{Y}\) inside \(H_2(\mathcal{Z};\mathbb{Q})=H_2^T(E;\mathbb{Q})\). Let \(\jmath_E:\mathcal{Y}\hookrightarrow\mathcal{Z}\) denote the inclusion of the semistable locus, let \(i:[X/T]\hookrightarrow\mathcal{Z}\) denote the inclusion of the fibre over \(0\), and let \(\iota_E:H_2(E;\mathbb{Q})\to H_2(\mathcal{Z};\mathbb{Q})\) denote the map induced by the quotient map \(E\to\mathcal{Z}\). The maps \(\jmath_E\) and \(\iota_E\) are the analogues for \(E\) of the maps \(\jmath\) and \(\iota\) of \S\ref{s:coefficients}. For a gauged degree \(d\in H_2^T(X;\mathbb{Q})\), the class \(i_*d\) is also the image of \(d\) under the inclusion of any other fibre, with any trivialisation of that fibre, because the structure group of the associated bundle is connected. All the curve classes in this section are classes in rational homology.

Fix a degree \(\beta\in H_2(\mathcal{Z};\mathbb{Q})\) with \(p_*\beta=[\mathbb{P}^1]\) and an integer \(n\geq0\). Let \(W\) be the stack of stable affine gauged maps to \(E\) of degree \(\beta\) with \(n+1\) finite markings whose base projection \(f\) satisfies \(f(x_1)=0\) and \(f(x_0)=\infty\). It is proper by \cite[Corollary 11.2]{GoSo-Pr17}. As in \S\ref{ss:family}, we equip \(W\) with the equivariant virtual class obtained by refined pull-back along \(\{(0,\infty)\}\hookrightarrow(\mathbb{P}^1)^2\), and by Lemma~\ref{lem:fixed-parameter} the scaled curve with its two distinguished markings and the base projection define a morphism \(\pi:W\to B\). For a point \(c_0\in B\) we use the notation of Definition~\ref{def:fibre} and of Lemma~\ref{lem:fibre-equivalence}. Thus \(W_{c_0}\) is the fibre of \(\pi\) over \(c_0\), with the virtual class \([W_{c_0}]^{\mathrm{vir}}=j_{c_0}^![W]^{\mathrm{vir}}\), and \(j_{c_0,W}:W_{c_0}\hookrightarrow W\) is its inclusion. When \(\eta\) is a cocharacter of the gauge torus \(T\), which is the setting of the previous sections, we have \(\beta=(D,1)\) for some \(D\in H_2^T(X;\mathbb{Q})\) by Corollary~\ref{cor:product-degree}, and \(W=W_{\eta,D;n}\).

The following proposition compares the classes of the fibres over \(0\) and \(\infty\) in the Chow group of the total space.

\begin{proposition}\label{prop:end-fibres}
For every \(\beta\) and \(n\) as above, we have
\[
(j_{\infty,W})_*[W_\infty]^{\mathrm{vir}}=(j_{0,W})_*[W_0]^{\mathrm{vir}}
\]
in \(A_*^{\mathbb{C}_z^\times\times T'}(W)_{\mathbb{Q}}\). If \(\eta\) is a cocharacter of the gauge torus \(T\) and \(\beta=(D,1)\), so that \(W=W_{\eta,D;n}\), then
\[
(j_{\infty,W})_*[W_\infty]^{\mathrm{vir}}
=\sum_{\substack{d+\operatorname{cl}_\eta(\sigma)=D\\ I\sqcup J=\{1,\ldots,n\}}}
(j_{0,W}\circ g_{d,\sigma;I,J})_*[G_{d,\sigma;I,J}]^{\mathrm{vir}},
\]
where the gluing morphisms \(g_{d,\sigma;I,J}\) are those of \eqref{eq:big-virtual-split}, and the correspondence defined by \(W_\infty\) with the insertions of Definition~\ref{def:big-affine} is \(A_{D;n}\).
\end{proposition}
\begin{proof}
The torus \(T'\) acts on \(W\) through its action on \(E\), so it does not change the projected scaled domain, and the simultaneous rotation of the base and of the scaling acts trivially on \(B\) by Lemma~\ref{lem:fixed-parameter}. Hence the rational function \(c\) on \(B\), whose divisor is \([0]-[\infty]\), is invariant. For \(c_0\in\{0,\infty\}\), the refined intersection formula of \S\ref{ss:vir} gives
\[
(j_{c_0,W})_*[W_{c_0}]^{\mathrm{vir}}
=c_1^{\mathbb{C}_z^\times\times T'}\bigl(\pi^*\mathcal{O}_B(c_0)\bigr)\cap[W]^{\mathrm{vir}},
\]
where \(\mathcal{O}_B(c_0)\) carries the linearisation defined by the invariant divisor \(c_0\). The function \(c\) defines an isomorphism between the two equivariant line bundles, which proves the first equality. For a cocharacter of the gauge torus, substituting \eqref{eq:big-virtual-split} gives the second equality. The same argument for the points \(1\) and \(\infty\) shows that the virtual classes of the fibres over these two points have the same push-forward to \(W\). Taking cycle classes, capping with \((e^W_1)^*a\prod_{j=1}^n(e^W_{j+1})^*b_j\), and applying the normalised orbifold push-forward at the root marking, we obtain \(A_{D;n}(a;b_1,\ldots,b_n)\) by \eqref{eq:big-general-push}.
\end{proof}

\subsection{The virtual class at infinity}

Over \(c=\infty\) the component of degree one has infinite scaling, and the domain is cut at nodes with infinite scaling. We first describe the pieces which meet at these nodes. Let \(k\geq1\), and choose an ordered decomposition \(J_1\sqcup\cdots\sqcup J_k=\{1,\ldots,n+1\}\) of the labels of the finite markings such that \(1\in J_1\), where the sets \(J_j\) with \(j>1\) are allowed to be empty. For a section class \(\sigma\) of \(\mathcal{Y}\), let \(S_{\sigma,k}\) denote the stack of \emph{stable sections} of \(\mathcal{Y}\) of class \(\sigma\), that is, of twisted stable maps to \(\mathcal{Y}\) of base degree one, with markings \(x_0,\zeta_1,\ldots,\zeta_k\) such that \(x_0\) is mapped to the fibre over \(\infty\) and \(\zeta_1\) is mapped to the fibre over \(0\). For a set of labels \(J\) and a gauged degree \(d\), let \(\mathcal{A}_{J,d}\to\mathbb{P}^1_w\) denote the \emph{family of affine gauged maps} to the fibres of \(E\) of degree \(d\), with finite markings labelled by \(J\). It is the bundle associated with \(V\to\mathbb{P}^1_w\) whose fibre is the stack of stable affine gauged maps to \(X\), which is proper. We equip \(S_{\sigma,k}\) with the virtual class of stable sections with the two incidence conditions, defined as in \S\ref{ss:shift-correspondence}, and we equip each \(\mathcal{A}_{J,d}\) with the virtual pull-back of the fundamental class of \(\mathbb{P}^1_w\) for the obstruction theory of affine gauged maps relative to \(\mathbb{P}^1_w\).

Let \(\underline{\sigma}=(\sigma,(J_j,d_j)_{j=1}^k)\) denote data of this kind such that \((\jmath_E)_*\sigma+\sum_{j=1}^ki_*d_j=\beta\). The \emph{gluing space} of \(\underline{\sigma}\) is the fibre product
\[
F_{\underline{\sigma}}=S_{\sigma,k}\mathop{\times}_{(\overline I\mathcal Y)^k}\prod_{j=1}^k\mathcal A_{J_j,d_j},
\]
where the section is evaluated at the markings \(\zeta_1,\ldots,\zeta_k\), and where on each affine factor the evaluation at the root marking is composed with the involution of the rigidified inertia stack. In particular, the affine gauged map which carries \(x_1\) lies in the fibre over \(0\), and the base points of the other affine gauged maps are determined by the section. We equip \(F_{\underline{\sigma}}\) with the virtual class \([F_{\underline{\sigma}}]^{\mathrm{vir}}\) defined by the refined pull-back of the exterior product of the virtual classes along the diagonal of \((\overline I\mathcal Y)^k\). Gluing at the balanced nodes defines a morphism \(g_{\underline{\sigma}}:F_{\underline{\sigma}}\to W_\infty\), and we let \(r_j\) denote the order of the stabiliser at the \(j\)-th node, which is a locally constant function on \(F_{\underline{\sigma}}\).

The gluing spaces include affine gauged maps without finite markings. For instance, let \(T\) and \(\eta\) be trivial and let \(X=\mathbb P^1\), so that \(E=X\times\mathbb{P}^1_w\). To the section \(w\mapsto(\infty,w)\) we attach, at \(w=0\), a transition component with a constant map which carries \(x_1\), and, at \(w=1\), a second transition component without finite markings, with scaling \(dy\) and with the map \(y\mapsto y\) to \(X\), whose pole \(y=\infty\) is the attaching point. The second component is stable because its map has positive degree.

The following proposition expresses the virtual class of the fibre over \(c=\infty\) as a sum over the gluing spaces. It is the analogue of Proposition~\ref{prop:zero-virtual}.

\begin{figure}[htbp]
\centering
\begin{tikzpicture}[x=1cm,y=1cm,line width=0.7pt,font=\small]
  \coordinate (section) at (2.80,5.70);
  \draw[pattern=north east lines,pattern color=black!30] (section) circle[radius=1.20];
  \node[fill=white,inner sep=2pt,align=center] at (section)
    {\(\Omega=\infty\)\\[4pt]\(\deg f=1\)};
  \fill (2.80,6.90) circle[radius=1.8pt];
  \node[above=3pt] at (2.80,6.90) {\(x_0\)};

  \coordinate (first)  at (1.20,4.50);
  \coordinate (second) at (4.40,4.50);
  \draw[fill=black!14] (first)  circle[radius=0.80];
  \draw[fill=black!14] (second) circle[radius=0.80];
  \node[align=center] at (first)  {\(\Omega=dy_1\)\\[3pt]\(f\equiv0\)};
  \node[align=center] at (second) {\(\Omega=dy_2\)\\[3pt]\(f\equiv w_2\)};
  \fill (0.40,4.50) circle[radius=1.8pt];
  \node[left=3pt] at (0.40,4.50) {\(x_1\)};

  \draw[fill=white] (1.20,3.04) circle[radius=0.66];
  \draw[fill=white] (4.40,3.04) circle[radius=0.66];
  \node at (1.20,3.04) {\(\Omega=0\)};
  \node at (4.40,3.04) {\(\Omega=0\)};
  \fill (1.20,3.70) circle[radius=1.8pt];
  \fill (4.40,3.70) circle[radius=1.8pt];
  \node[below=3pt] at (1.20,2.38) {\(X_0\)};
  \node[below=3pt] at (4.40,2.38) {\(X_{w_2}\)};

  \coordinate (b1) at (1.84,4.98);
  \coordinate (b2) at (3.76,4.98);
  \draw[densely dashed,black!55] (1.39,5.58) -- (1.732,5.124);
  \draw[densely dashed,black!55] (1.948,4.836) -- (2.29,4.38);
  \draw[densely dashed,black!55] (4.21,5.58) -- (3.868,5.124);
  \draw[densely dashed,black!55] (3.652,4.836) -- (3.31,4.38);
  \fill (b1) circle[radius=2.2pt];
  \fill (b2) circle[radius=2.2pt];
  \draw (b1) circle[radius=0.13];
  \draw (b2) circle[radius=0.13];
  \node[above left,inner sep=1pt] at (1.39,5.58) {\(b_1\)};
  \node[above right,inner sep=1pt] at (4.21,5.58) {\(b_2\)};

  \node[anchor=west] at (5.85,6.65) {\textit{Quotient section}};
  \node[anchor=west] at (5.85,6.13) {\(u_{\mathrm{sec}}:C_{\mathrm{sec}}\longrightarrow\mathcal Y=E_{\bar\eta}(Y)\)};
  \node[anchor=west] at (5.85,5.61) {\((u_{\mathrm{sec}})_*[C_{\mathrm{sec}}]=\sigma,\quad f(x_0)=\infty\)};
  \node[anchor=west] at (5.85,4.94) {\textit{Distinguished affine branch at \(b_1\)}};
  \node[anchor=west] at (5.85,4.42) {\(J_1=\{1\},\quad f(b_1)=0,\quad \text{degree }d_1\)};
  \node[anchor=west] at (5.85,3.75) {\textit{Unmarked affine branch at \(b_2\)}};
  \node[anchor=west] at (5.85,3.23) {\(J_2=\varnothing,\quad f(b_2)=w_2,\quad \text{degree }d_2\ne0\)};

  \node[anchor=west] at (5.85,2.52) {\textit{Ordinary bubbles}};
  \node[anchor=west] at (5.85,2.00) {nonconstant maps to \(X_0\) and \(X_{w_2}\)};

  \draw[fill=white] (0.00,1.08) rectangle (0.40,1.36);
  \node[anchor=west] at (0.55,1.22) {zero scaling};
  \draw[fill=black!14] (3.32,1.08) rectangle (3.72,1.36);
  \node[anchor=west] at (3.87,1.22) {finite, non-zero scaling};
  \draw[pattern=north east lines,pattern color=black!30] (8.20,1.08) rectangle (8.60,1.36);
  \node[anchor=west] at (8.75,1.22) {base degree one};

  \node at (5.62,0.40)
    {\(F_\lambda=S_{\sigma,2}\mathop{\times}_{(\overline I\mathcal Y)^2}
       \bigl(\mathcal A_{\{1\},d_1}\times\mathcal A_{\varnothing,d_2}\bigr)
       \xrightarrow{\ g_\lambda\ }W_\infty\)};
  \node at (5.62,-0.30) {\(\beta=j_*\sigma+i_*d_1+i_*d_2\)};
\end{tikzpicture}
\caption{An object of \(W_\infty\) with two affine branches and a zero-scaled bubble on each. The hatched component carries \(x_0\) and maps with degree one to \(\mathbb P^1_w\). Cutting at the circled nodes \(b_1,b_2\) separates the quotient section from the two affine trees. Each white bubble belongs to its affine tree and contributes to its total degree \(d_j\). For example, take \(T\) and \(\eta\) trivial, \(X=\mathbb P^1\), and \(w_2=1\). With a constant first transition, a degree-one second transition, and a degree-one map on each bubble, the tree degrees are \(d_1=1\) and \(d_2=2\).}
\label{fig:infinity-fibre-branches}
\end{figure}

\begin{proposition}\label{prop:infinity-virtual}
In the rational equivariant Chow group of \(W_\infty\), we have
\begin{equation}\label{eq:infinity-virtual}
[W_\infty]^{\mathrm{vir}}=
\sum_{k\geq1}\frac{1}{(k-1)!}
\sum_{\underline{\sigma}}(g_{\underline{\sigma}})_*
\left(\prod_{j=1}^k r_j\,[F_{\underline{\sigma}}]^{\mathrm{vir}}\right),
\end{equation}
where the inner sum runs over the data \(\underline{\sigma}\) with \(k\) affine factors and with total class \(\beta\). If \(T\) acts freely on \(X^{\operatorname{ss}}\), then \(r_j=1\) for all \(j\).
\end{proposition}
\begin{proof}
The adiabatic limit formula of Woodward \cite[Theorem~8.12 and \S 9.4]{Wo-Qu15c} cuts scaled maps from a fixed curve at the nodes with infinite scaling. In our situation the projection to \(\mathbb P^1_w\) is part of the map, so we argue directly. We first determine the components of the divisor \(c=\infty\) on the stack of projected domains and their multiplicities, for ordinary curves and then for twisted curves. We then describe the closures of these components by gluing, and finally we pull the resulting formula back to the gauged maps.

We begin with a dimension count on the stack of projected scaled maps with \(m=n+2\) markings, before imposing the equations for a map to \(\mathcal Z\). Consider the stratum of the domains with a given dual graph \(\Gamma_C\), and let \(V_{\mathrm{tr}}\subset V(\Gamma_C)\) denote the set of its transition components. On a component with \(s\) special points, the positions of these points contribute \(s-3\) to the dimension of the stratum as a stack. On a transition component the special point towards the root is the double pole of the scaling, and the choice of the non-zero differential contributes one further dimension. The numbers of special points of the components add up to \(m+2(|V(\Gamma_C)|-1)\). Finally, the map \(f\) of degree one with its two prescribed values contributes one dimension, as in Lemma~\ref{lem:fixed-parameter}. Hence the stratum has dimension
\[
m-|V(\Gamma_C)|+|V_{\mathrm{tr}}|-1,
\]
and in particular the stratum of smooth domains has dimension \(m-1\). Thus the codimension of a stratum is \(|V(\Gamma_C)|-|V_{\mathrm{tr}}|\), which is the number of its components with zero or infinite scaling.

All these strata lie in the closure of the stratum of smooth domains. To see this, we orient the tree \(\Gamma_C\) away from the root, and we choose integers \(h_v\), for \(v\in V(\Gamma_C)\), which decrease strictly along the edges, and which are positive on the components with infinite scaling, zero on the transition components, and negative on the components with zero scaling. Such integers exist by the monotonicity condition. On each component \(C_v\) we choose an affine coordinate \(y_v\) whose pole is the special point towards the root, and such that \(dy_v=\Omega_v\) if \(C_v\) is a transition component. If an edge \(e\) joins \(C_v\) to a component \(C_{v'}\) further from the root, attached at the point \(y_v=A_e\), we smooth the corresponding node over a disc with coordinate \(s\) by the equation
\[
(y_v-A_e)/y_{v'}=s^{h_v-h_{v'}}.
\]
The differentials \(s^{-h_v}dy_v\) then agree on the overlaps, and they define the scaling on the fibres with \(s\ne0\). We check that this scaling extends over the node. In the coordinates \(x=y_v-A_e\) and \(y=1/y_{v'}\), in which the node has the equation \(xy=s^{h_v-h_{v'}}\), the dualising sheaf is trivialised by \(dx/x\), and the coefficient of the scaling is \(s^{-h_v}x\). If \(h_v\leq0\), this is a regular function. If \(h_v>0\), then \(h_{v'}\geq0\), because a component with infinite scaling does not meet a component with zero scaling, and the reciprocal \(s^{h_{v'}}y\) of the coefficient is regular. In both cases we obtain the prescribed section of the projectivised bundle on the special fibre, also along a branch with infinite scaling which carries no marking. The same smoothing can be obtained from the deformation parameters of \cite[Remark 2.3]{GoSo-Pr17}. Since the forgetful morphism \(\varphi\) of Lemma~\ref{lem:fixed-parameter} is smooth, the smoothing lifts to the projected domains. It follows that the stack of ordinary projected domains has a single component of top dimension, namely the closure of the stratum of smooth domains, along which it is generically reduced.

Over \(c=\infty\) the component of degree one has infinite scaling. By the dimension count, a stratum over \(c=\infty\) has codimension one precisely when the component of degree one is its only component with zero or infinite scaling. All its other components are then transition components, which are attached directly to the component of degree one, the root marking \(x_0\) lies on the component of degree one, and one of the transition components carries \(x_1\). Every other stratum over \(c=\infty\) has codimension at least two. We compute the multiplicity of the divisor \(c=\infty\) along a stratum of codimension one with \(k\) transition components. On the \(j\)-th transition component we choose an affine coordinate \(y_j\) with \(dy_j=\Omega_j\), and we let \(a_j\) denote the value of the base coordinate \(w\) at its attaching point. Since \(\Omega=c\,dw\) on a smooth domain, the smoothing of the \(j\)-th node is given by
\[
(w-a_j)/y_j=\varepsilon
\]
up to an invertible function, where \(\varepsilon=1/c\). These are the balanced gluing equations of \cite[Remark 2.3 and proof of Theorem 2.5]{GoSo-Pr17}, in which all the nodes have the same smoothing parameter. More precisely, for \(k\geq2\) we add an auxiliary marking on each transition component without markings, so that the underlying scaled curve becomes stable. The morphism which forgets these markings is smooth, and the chart of \cite{GoSo-Pr17} has a single coordinate transverse to the stratum. For \(k=1\), the morphism which forgets the bulk markings is smooth at a general domain of the stratum, and the equation follows from the chart in the proof of Proposition~\ref{prop:B}. Hence each of these divisors occurs with multiplicity one in the fibre over \(c=\infty\) of the stack of ordinary projected domains.

We pass to twisted domains. At a general point of the stratum, let \(r_1,\ldots,r_k\) be the orders of the stabilisers at the nodes. The coarse smoothing parameter of the \(j\)-th node is the \(r_j\)-th power of its twisted smoothing parameter \(\varepsilon_j\). Up to smooth factors and invertible functions, a chart of the stack of twisted projected domains is therefore defined by the equations \(\varepsilon_j^{r_j}=\varepsilon\) for \(1\leq j\leq k\), and its fibre over \(\varepsilon=0\) has multiplicity \(\prod_jr_j\) along the reduced stratum. Since this computation is made on a chart of the stack, it takes the stabilisers into account.

In the closure of such a stratum, the \(k\) attaching nodes persist, whilst the section and the affine curves may become nodal. Normalising at the \(k\) nodes gives a projected tree on which the scaling is identically infinite, which is the domain of a section, together with \(k\) affine scaled curves, and conversely such pieces can be glued in families. The morphism which forgets the choice of the \(k\) nodes is finite, locally on the stack of domains. Indeed, the relative singular locus of a proper family of nodal curves is finite and unramified over the base, and its diagonal is open and closed. Hence an ordered tuple of distinct nodes extends over a specialisation after a finite base change, and the nodes remain distinct. The partial normalisation keeps the markings on their sides of the nodes, the scaling on the piece which contains the root marking remains identically infinite because this is a closed condition, and the base degrees of the pieces are locally constant. For the gerbes at the balanced nodes, the corresponding statement follows from the gluing of twisted curves \cite[\S 5.1]{AbGr-Gr08}. At a general point of the stratum, the branch which carries \(x_1\) is distinguished, and the orderings of the other branches give the degree \((k-1)!\). By the smoothing construction above, applied to each affine curve, and by the ordinary smoothing of the section tree, the stacks of glued domains are the closures of the loci where the cut pieces are smooth. Therefore their fundamental cycles, weighted by \(\prod_jr_j/(k-1)!\), add up to the refined pull-back to \(c=\infty\) of the fundamental class of the stack of twisted projected domains. Since this argument determines the cycle at its generic points, no further multiplicities arise along the deeper strata which lie on several of these closures.

It remains to pull this formula back to the gauged maps. Relative to the stack of twisted projected domains, the obstruction theory of \(W\) is the dual of the derived push-forward of the pull-back of the relative tangent complex \(T_{\mathcal Z/\mathbb P^1}\). This follows from the exact triangle of tangent complexes of \(\mathcal Z\to\mathbb P^1\) and from the smoothness of the deformations of the base projection in Lemma~\ref{lem:fixed-parameter}, by the argument with compatible obstruction theories in the proof of Lemma~\ref{lem:relative-class}. On the section tree this complex restricts to \(T_{\mathcal Y/\mathbb P^1}\). Let \(\mathcal{F}\) denote the pull-back of \(T_{\mathcal Z/\mathbb P^1}\) to the universal curve, and let \(\pi_C\) denote the projection of the universal curve. By the normalisation sequence, \(R\pi_{C*}\mathcal{F}\) is the homotopy fibre of the difference of the differentials of the evaluations, which maps the sum of the deformation complexes of the pieces to the sum of the restrictions of \(\mathcal{F}\) to the nodes. At the \(j\)-th node, the push-forward from the gerbe takes the invariants of \(\mu_{r_j}\), which is an exact functor in characteristic zero, so the target is the invariant part of the vertical tangent space. This is the vertical tangent space of the corresponding sector of the rigidified inertia stack, and the remaining tangent direction of the sector of \(\overline I\mathcal Y\) is the direction in which the base point moves. Equivalently, one first matches the projections to \(\mathbb P^1_w\) and then intersects with the relative diagonal.

The stack of gauged maps from the glued domains, with a choice of the nodes, is the fibre product which defines \(F_{\underline{\sigma}}\), because the evaluations on the two sides of a node identify the gerbes at the markings with opposite bands, as in \cite[Propositions 5.2.1 and 5.2.2]{AbGr-Gr08}. The normalisation sequence gives the compatibility of the obstruction theories which is needed for the pull-back along the diagonal, by \cite[Proposition 5.3.1]{AbGr-Gr08} applied at the disjoint nodes, or by the cutting argument of \cite[Proposition 8.2(c)]{Wo-Qu15c}. Virtual pull-backs commute with the refined pull-back to \(c=\infty\) and with the proper push-forward from the stack of domains with chosen nodes \cite[Theorems 4.1 and 4.3]{Ma-Vi12}, so applying the virtual pull-back to the cycle on the stack of domains gives \eqref{eq:infinity-virtual}. The sum is finite in each degree, because the proper stack \(W\) is of finite type, the number of nodes of its universal curve is bounded, and the degrees of the pieces are locally constant on the stacks of chosen nodes, which are finite over it. All the constructions commute with the action of \(T'\) and with the simultaneous rotation.
\end{proof}

\subsection{The correspondences on the two fibres}\label{ss:residual-correspondences}

We keep the equivariance for \(T'\) in the affine correspondences of \S\ref{s:big-shift}. Thus the bulk parameter is \(\tau=\sum_jt_j\tau_j\) with \(\tau_j\in H^{\mathrm{even}}_{T\times T'}(X)\), and \(a\in H^*_{T\times T'}(X)[z]\). For each affine degree \(d\), let \(C_d(\tau)\) denote the coefficient of \(q^d\) in \(\widehat\kappa_X^T(\tau)\), and let \(A_d(\tau)a\) denote its derivative in the direction \(a\), so that
\[
\widehat\kappa_X^T(\tau)=\sum_d q^d C_d(\tau),\qquad
D_\tau\widehat{\kappa}_X^T(a)=\sum_d q^d A_d(\tau)a,\qquad
A_d(\tau)a=\sum_{n\geq0}\frac{1}{n!}A_{d;n}(a;\tau,\ldots,\tau).
\]
Both classes lie in \(H^*_{T'}(IY)[z][[\mathbf t]]\).

We describe how the insertions at the nodes vary with their position on the base of the Seidel space. Let \(\mathcal{M}\) be a stack with commuting actions of \(T'\) and of the rotation group \(\mathbb{C}_z^\times\). As in \eqref{eq:seidel-space}, we let
\[
\mathcal{M}_\eta=\bigl[(\mathcal{M}\times V)/\mathbb C^\times\bigr],
\qquad s\cdot(m,v)=(\eta(s)m,s^{-1}v),
\]
and we let \(\mathbb{C}_z^\times\times T'\) act on \(\mathcal{M}_\eta\) by \((r,h)\cdot[m,v_1,v_2]=[rhm,v_1,rv_2]\). The projection \(\mathcal{M}\times V\to\mathcal{M}\) is equivariant for the homomorphism \((r,h,s)\mapsto(r,h\eta(s))\) from \(\mathbb{C}_z^\times\times T'\times\mathbb{C}^\times\) to \(\mathbb{C}_z^\times\times T'\), so it induces a morphism between the quotient stacks, and hence a pull-back
\[
\Psi_{\mathcal{M}}^*:H^*_{\mathbb{C}_z^\times\times T'}(\mathcal{M})\longrightarrow H^*_{\mathbb{C}_z^\times\times T'}(\mathcal{M}_\eta).
\]
This is the analogue of the pull-back \(\Psi^*\) of \S\ref{s:product}, and we call \(\Psi_{\mathcal{M}}^*b\) the \emph{lift} of the class \(b\). We again let \(i_0\) and \(i_\infty\) denote the inclusions of the fibres of \(\mathcal{M}_\eta\) over \(0\) and \(\infty\). The point \((1,0)\) of \(V\) over \(0\) is fixed by the rotation, whilst the rotation by \(r\) sends the point \((0,1)\) over \(\infty\) to \((0,r)\), which is identified with \((0,1)\) by the action of \(s=r\). As in Lemma~\ref{lem:Psi-restrictions}, we have
\[
i_0^*\Psi_{\mathcal{M}}^*b=b,\qquad i_\infty^*\Psi_{\mathcal{M}}^*b=\Phi_\eta^{\mathcal{M}}(b),
\]
where \(\Phi_\eta^{\mathcal{M}}\) denotes the change of action induced by the automorphism \((r,h)\mapsto(r,h\eta(r))\) of \(\mathbb{C}_z^\times\times T'\). In particular, the lift fixes \(z\). For \(\mathcal{M}=[X/T]\) we obtain the lift of the insertions to \(\mathcal{Z}=[E/T]\) and the change of action \(\Phi_\eta^X\), and for \(\mathcal{M}=IY\) we obtain the lift to \(I\mathcal{Y}\) and the change of action \(\Phi_{\bar\eta}^Y\). The construction commutes with rigidification and with the involution of the inertia stack, and we identify the rational cohomology of the inertia stack with that of the rigidified inertia stack as in Lemma~\ref{lem:root-normalisation}.

We define the section correspondences and the shift operator of \(X\) in this setting. For a section class \(\sigma\) of \(E\), let
\[
B^X_{\eta,\sigma}(\tau)a=\sum_{m\geq0}\frac{1}{m!}B_{\eta,\sigma;m}(a;\tau,\ldots,\tau),
\]
where \(B_{\eta,\sigma;m}\) is defined by \eqref{eq:big-B} for the torus \(T\times T'\), with the bulk insertions lifted by \(\Psi_{[X/T]}^*\). As in Definition~\ref{def:big-shift}, the \emph{shift operator} of \(\eta\) on \(X\) at \(\tau\) is
\[
\mathbb S^X_\eta(\tau)=(\Phi_\eta^X)^{-1}\circ\sum_{\gamma\in\operatorname{Eff}(X)}q^{\iota(\gamma)}B^X_{\eta,\sigma_\eta^{\min}+\gamma}(\tau).
\]
For a section class \(\nu\) of \(\mathcal{Y}\) and an integer \(k\geq0\), let \(N^Y_{\nu;k}=S_{\nu,k+1}\), where we rename the markings as \(\zeta_\infty=x_0\), \(\zeta_0=\zeta_1\), and \(y_j=\zeta_{j+1}\) for \(1\leq j\leq k\), in agreement with the notation of \S\ref{s:big-shift}. Let \(e_0\), \(e_\infty\), and \(\operatorname{ev}_{y_j}\) denote the evaluations at these markings, taken before the involution of the inertia stack. We set
\[
B^Y_{\bar\eta,\nu;k}(b_0;b_1,\ldots,b_k)
=(e_\infty)_*^{\mathrm{orb}}\left(
e_0^*b_0\prod_{j=1}^k\operatorname{ev}_{y_j}^*\Psi_{IY}^*b_j
\cap[N^Y_{\nu;k}]^{\mathrm{vir}}\right),
\]
where \(e_0\) and \(e_\infty\) take values in the rigidified inertia stacks of the fibres of \(\mathcal{Y}\) over \(0\) and \(\infty\), the push-forward at \(\zeta_\infty\) is the normalised one of Definition~\ref{def:orbifold-pushforward}, and the classes \(b_0,\ldots,b_k\) may involve \(z\).

The comparison of the fibres over \(c=0\) and \(c=\infty\) gives the following identity in each degree.

\begin{proposition}\label{prop:residual-composition}
For every class \(\beta\in H_2(\mathcal{Z};\mathbb{Q})\) with \(p_*\beta=[\mathbb{P}^1]\), we have
\begin{equation}\label{eq:residual-coefficient}
\begin{aligned}
 &\sum_{\iota_E(\sigma)+i_*d=\beta}
 A_d(\tau)\bigl((\Phi_\eta^X)^{-1}B^X_{\eta,\sigma}(\tau)a\bigr)
 \\[-2pt]
 &\qquad=(\Phi_{\bar\eta}^Y)^{-1}
 \sum_{\substack{k\geq0,\,\nu,d_0,\ldots,d_k\\
              (\jmath_E)_*\nu+i_*(d_0+\cdots+d_k)=\beta}}
 \frac{1}{k!}\,
 B^Y_{\bar\eta,\nu;k}\bigl(A_{d_0}(\tau)a;
              C_{d_1}(\tau),\ldots,C_{d_k}(\tau)\bigr),
\end{aligned}
\end{equation}
where the sum on the left-hand side runs over the section classes \(\sigma\) of \(E\) and the affine degrees \(d\), and the sum on the right-hand side runs over the integers \(k\geq0\), the section classes \(\nu\) of \(\mathcal{Y}\), and the affine degrees \(d_0,\ldots,d_k\).
\end{proposition}
\begin{proof}
We compute the correspondences defined by the fibres of \(W\) over \(c=0\) and over \(c=\infty\), and we compare them by means of Proposition~\ref{prop:end-fibres}.

We begin with the fibre over \(c=0\), in which a section of \(E\) meets an affine gauged map in the fibre over \(w=\infty\). The computation of the divisor in Lemma~\ref{lem:boundary-multiplicity} only involves the projected scaled curve, and the normalisation triangle for the pull-back of \(T_{\mathcal{Z}/\mathbb P^1}\) gives the same diagonal condition at the cut as in Proposition~\ref{prop:zero-virtual}. On the section tree the gauge bundle is trivial by Lemma~\ref{lem:tree-bundle}, and by Lemma~\ref{lem:framed-composition} the section tree contributes the class \(B^X_{\eta,\sigma}(\tau)a\) at the attaching point. On the affine tree the rotation acts on the target through \(\eta\) and multiplies the scaling by \(r\). The change of group \((r,h)\mapsto(r,h\eta(r))\) identifies this equivariant correspondence, with its virtual class, with the rotation-equivariant correspondence of affine gauged maps to \(X\). For the action over \(\infty\), the bulk insertions at the finite markings are \(\Phi_\eta^X(\tau)\), and the evaluation at the root takes values in \(IY\) with its action over \(\infty\). By the naturality of the normalised push-forward, the affine tree therefore sends a class \(b\) at the node to
\[
\Phi_{\bar\eta}^Y\!\left(
A_d(\tau)\bigl((\Phi_\eta^X)^{-1}b\bigr)\right).
\]
The distributions of the labelled bulk markings between the two trees give the factorials in \(B^X_{\eta,\sigma}(\tau)\) and in \(A_d(\tau)\), as in \eqref{eq:big-virtual-split}. Hence the fibre over \(c=0\) gives \(\Phi_{\bar\eta}^Y\) applied to the left-hand side of \eqref{eq:residual-coefficient}.

We turn to the fibre over \(c=\infty\), and we fix a choice of the cutting nodes as in Proposition~\ref{prop:infinity-virtual}. The affine tree which contains \(x_1\) lies over \(w=0\), also when its attaching point lies on a fibre bubble of the section. At its attaching point the frame \((1,0)\) of \(V\) identifies its push-forward with \(A_{d_0}(\tau)a\). Consider now an affine tree of degree \(d\) with \(m\) bulk markings which is attached at a moving point. The family of such affine gauged maps over \(\mathbb P^1_w\) is \((A_{m,d}(X))_\eta\), and its evaluation at the root is the bundle map associated with \(e_\infty:A_{m,d}(X)\to\overline IY\). Indeed, the base projection is constant on the tree, and a frame of \(V\) over its value identifies the target with \(X\), whilst a change of the frame acts by \(\eta\) on \(X\) and preserves the scaling. Moreover, the rotation sends the scaling \(\Omega\) of such a tree to \(r\Omega\), by the definition of the action on \(W\), cf.~\cite[Lemma 9.16]{Wo-Qu15c}. Thus the obstruction theory and the evaluations of the family descend from their products with \(V\). Proper push-forward commutes with this smooth base change and with the change of the equivariant group, and it also commutes with the involution of the sectors and with the factors \(r\) of Definition~\ref{def:orbifold-pushforward}. Summing over \(m\), we find that the class inserted at the moving node is \(\Psi_{IY}^*C_d(\tau)\). In particular, the rotation parameter in this insertion is the same \(z\) as for the affine tree which carries \(x_1\).

We apply the projection formula at each node in \eqref{eq:infinity-virtual}. At each node, the evaluation at the root of the affine tree, composed with the involution, is matched with the evaluation of the section. Thus the class contributed by the affine tree already includes the involution at that node, and the remaining push-forward at the root marking \(x_0\) is the one in \(B^Y_{\bar\eta,\nu;k}\). Suppose that the affine tree which carries \(x_1\) has \(m_0\) bulk markings and that the \(k\) other affine trees have \(m_1,\ldots,m_k\) bulk markings. The number of distributions of the labelled markings, divided by \((\sum_im_i)!\), is \(1/\prod_{i=0}^km_i!\) for ordered trees, and forgetting the order of the \(k\) other trees gives the factor \(1/k!\). A tree with \(m_i=0\), for \(i>0\), contributes the constant term of \(C_{d_i}(\tau)\) in the bulk variables, and it has positive energy by stability. Curve classes are additive under normalisation, which gives the two constraints on the degrees in \eqref{eq:residual-coefficient}. Hence the fibre over \(c=\infty\) gives the right-hand side of \eqref{eq:residual-coefficient} before the application of \((\Phi_{\bar\eta}^Y)^{-1}\), and the equality follows from Proposition~\ref{prop:end-fibres}.

Finally we check that the sums are finite below each energy bound and modulo each power of the ideal \(\mathfrak m\) of the bulk variables. For a fixed bound on the total energy, the polarisation of \(E\) bounds the sum of the energies of the affine trees. A positive power of this polarisation descends to an ample line bundle on the coarse space of \(\mathcal{Y}\), so the section has non-negative degree with respect to it. By Remark~\ref{rem:energy}, the number of affine trees without markings and their possible degrees are bounded. Modulo \(\mathfrak m^{l+1}\) there are at most \(l\) bulk markings. The boundedness of stable maps to the projective coarse space and the finiteness of the possible orders of the stabilisers give the same finiteness for the section classes. Hence the sums define classes in the completions.
\end{proof}

\subsection{The reference section classes}\label{ss:residual-degrees}

The shift operators of \(X\) and of \(Y\) are normalised by different reference section classes, and we compare them. We use the exact sequence
\[
0\longrightarrow H_2^T(X;\mathbb{Q})\xrightarrow{\ i_*\ }H_2^T(E;\mathbb{Q})
\xrightarrow{\ p_*\ } H_2(\mathbb P^1;\mathbb{Q})\longrightarrow 0
\]
in rational homology. To see that it is exact, note that the action of the maximal compact subgroup of \(T\times T'\) on \(X\) is Hamiltonian, since it is linearised by \(L\). By equivariant formality \cite[Proposition~5.8]{Ki-Co84}, a basis of \(H^*(X)\) lifts to \(H^*_{T\times T'}(X)\), and by the Leray-Hirsch theorem the lifted classes restrict to a basis of \(H_T^*(X)\) over \(H^*(BT)\). Since these classes are equivariant for \(T'\), the clutching construction along \(\eta\) extends them to \(H_T^*(E)\). Hence the restriction from \(H_T^*(E)\) to the fibre is surjective, and the Leray-Hirsch theorem for the fibration \(\mathcal{Z}\to\mathbb{P}^1\) with fibre \([X/T]\) gives the exact sequence.

Let \(r_X=\iota_E(\sigma_\eta^{\min})\in H_2^T(E;\mathbb{Q})\) be the image of the minimal section class of \(E\). We fix a reference section class \(\sigma_Y\) of \(\mathcal{Y}\), and we let \(r_Y=(\jmath_E)_*\sigma_Y\). If \(T\) acts freely on \(X^{\operatorname{ss}}\), then \(Y\) is a smooth projective variety, and we take \(\sigma_Y=\sigma_{\bar\eta}^{\min}\) as in \S\ref{ss:section-classes}. In general we choose the reference class in rational homology, as follows. The coarse space of \(\mathcal{Y}\) is the bundle over \(\mathbb{P}^1\) associated with the coarse space \(|Y|\) of \(Y\), as one sees by trivialising over the base. A fixed point of \(\bar\eta\) on \(|Y|\) defines a section of this bundle, whose class depends only on the connected component of the fixed locus. Since the classifying space of a finite group is rationally acyclic, the map to the coarse space induces an isomorphism in rational homology, and we may take for \(\sigma_Y\) the preimage of the class of such a section.

Both \(r_X\) and \(r_Y\) are mapped to \([\mathbb P^1]\) by \(p_*\), so by the exact sequence there is a unique class \(\Delta_\eta\in H_2^T(X;\mathbb{Q})\) such that
\begin{equation}\label{eq:residual-reference}
i_*\Delta_\eta=r_Y-r_X.
\end{equation}
If necessary, we enlarge the group \(\Gamma\) of \S\ref{s:coefficients} so that it contains \(\Delta_\eta\). For a class \(\beta\) with \(p_*\beta=[\mathbb P^1]\), let \(D_X\) and \(D_Y\) be the classes in \(H_2^T(X;\mathbb{Q})\) such that \(\beta=r_X+i_*D_X=r_Y+i_*D_Y\). Then
\[
D_X=D_Y+\Delta_\eta,
\]
so that a correspondence of degree \(\beta\) is weighted by \(q^{D_X}=q^{\Delta_\eta}q^{D_Y}\) when the reference class is changed from \(r_Y\) to \(r_X\).

The \emph{normalised degree} of a section class \(\nu\) of \(\mathcal Y\) is the class \(d_Y(\nu)\in H_2^T(X;\mathbb{Q})\) such that \(i_*d_Y(\nu)=(\jmath_E)_*\nu-r_Y\), and we also include these classes in \(\Gamma\). We define the shift operator of the quotient as follows.

\begin{definition}\label{def:quotient-shift}
Let \(\xi\) be an element of even degree of the completion of \(H^*_{T'}(IY)[z]\) with respect to the Novikov variable and the bulk variables, and suppose that its constant term in the bulk variables has positive Novikov valuation. The \emph{shift operator} of \(\bar\eta\) on the quotient at \(\xi\) is the operator on this completion given by
\[
\mathbb S^Y_{\bar\eta}(\xi)(b)
=(\Phi_{\bar\eta}^Y)^{-1}
\sum_{\nu}\sum_{k\geq0}
\frac{q^{d_Y(\nu)}}{k!}\,
B^Y_{\bar\eta,\nu;k}(b;\xi,\ldots,\xi),
\]
where the sum runs over the effective section classes \(\nu\) of \(\mathcal{Y}\) and the integers \(k\geq0\), and where the lift of each insertion is extended linearly in \(z\) and in the Novikov variable.
\end{definition}

For a free quotient with the minimal reference class, this is the shift operator of \cite[Definition~3.9]{Ir-Sh17}, extended to bulk parameters of this kind. For an orbifold quotient, the definition counts twisted sections, and their degrees are normalised by \(\sigma_Y\). The following theorem is the relation between the shift operators of \(X\) and of \(Y\) for a commuting torus action.

\begin{theorem}\label{thm:residual-shift}
Let \(T'\) be a torus acting on \(X\) and on \(L\) whose action commutes with that of \(T\), let \(\eta\) be a cocharacter of \(T'\), and let \(\tau=\sum_jt_j\tau_j\) be a bulk parameter with \(\tau_j\in H^{\mathrm{even}}_{T\times T'}(X)\). Then, for every \(a\) in the completion of \(H^*_{T\times T'}(X)[z]\) with respect to the Novikov variable and the bulk variables, we have
\begin{equation}\label{eq:residual-normalised}
D_\tau\widehat{\kappa}_X^T\bigl(\mathbb S^X_\eta(\tau)(a)\bigr)
=q^{\Delta_\eta}\,
\mathbb S_{\bar\eta}^{Y}\bigl(\widehat\kappa_X^T(\tau)\bigr)
\bigl(D_\tau\widehat{\kappa}_X^T(a)\bigr).
\end{equation}
The equality holds in the completion of \(H_{T'}^*(IY)[z]\) with respect to the Novikov variable and the bulk variables.
\end{theorem}
\begin{proof}
We multiply \eqref{eq:residual-coefficient} by \(q^{D_X}\) and sum over the classes \(\beta\). On the left-hand side, for a section class \(\sigma=\sigma_\eta^{\min}+\gamma\) the class \(D_X\) is the sum of \(\iota(\gamma)\) and of the affine degree \(d\), so we obtain \(D_\tau\widehat{\kappa}_X^T(\mathbb S^X_\eta(\tau)(a))\). On the right-hand side, the class \(D_Y\) is the sum of \(d_Y(\nu)\) and of the degrees \(d_0,\ldots,d_k\) of the affine trees, and \(q^{D_X}=q^{\Delta_\eta}q^{D_Y}\) by \eqref{eq:residual-reference}. Substituting the series \(D_\tau\widehat{\kappa}_X^T(a)=\sum_dq^dA_d(\tau)a\) and \(\widehat\kappa_X^T(\tau)=\sum_dq^dC_d(\tau)\) for the insertions, we obtain the right-hand side of \eqref{eq:residual-normalised}.
\end{proof}

At \(\tau=0\) the bulk parameter on \(Y\) is \(\widehat\kappa_X^T(0)\), and when this class vanishes \eqref{eq:residual-normalised} is a relation between the two small shift operators. At \(z=0\), let \(s^X_\eta(\tau)=\mathbb S^X_\eta(\tau)(1_X)|_{z=0}\) and \(s^Y_{\bar\eta}(\xi)=\mathbb S^Y_{\bar\eta}(\xi)(1_Y)|_{z=0}\) denote the Seidel elements of \(\eta\) and of \(\bar\eta\), where \(1_Y=1_{\mathcal{X}}\) is the unit. Applying \eqref{eq:residual-normalised} to \(1_X\) and using Lemma~\ref{lem:unit}, we obtain
\[
D_\tau\kappa_X^T\bigl(s^X_\eta(\tau)\bigr)=q^{\Delta_\eta}s^Y_{\bar\eta}\bigl(\kappa_X^T(\tau)\bigr).
\]

We compare Theorem~\ref{thm:residual-shift} with Theorem~\ref{thm:big-composition}. For a cocharacter \(\eta\) of the gauge torus, Corollary~\ref{cor:product-degree} identifies \(r_X\) with \((\delta_\eta,1)\). The induced action on the quotient is trivial, so \(\mathcal{Y}=Y\times\mathbb{P}^1\), and a constant section gives \(r_Y=(0,1)\). Thus \(\Delta_\eta=-\delta_\eta\), which is the exponent in Theorem~\ref{thm:big-composition}. To compare the operators, we let \(T'\) be a second copy of \(T\) which acts on \(X\) by the given action, and we pull the insertions back along the multiplication \(T\times T'\to T\). After the change of coordinates \((g,h)\mapsto(gh,h)\) on \(T\times T'\), the torus \(T'\) acts trivially on the quotient and on the affine correspondences, and these insertions do not involve its characters, so the change of action is the identity on their images under the affine correspondences. With these coefficients, the shift operator of the product \(Y\times\mathbb{P}^1\) acts as the identity on the image of \(D_\tau\widehat{\kappa}_X^T\). This can also be seen directly, by comparing the fibres over \(c=1\) and \(c=\infty\) in Proposition~\ref{prop:end-fibres}.

\begin{example}\label{ex:residual-reference}
We compute the class \(\Delta_\eta\) for a coordinate rotation in the example of \S\ref{ss:projective-example}. Let \(T'=\mathbb C^\times\) act on \(X=\mathbb{P}^n\) by multiplying the coordinate \(x_0\), and let \(\xi\) be its identity cocharacter. The induced action on the quotient \(Y=\mathbb P^{n-1}\) multiplies the coordinate \(x_0\) as well. For \(\xi\), the components \(F_{\min}\) of the fixed loci in \(X\) and in \(Y\) are the hyperplanes \(x_0=0\). A stable point with \(x_0=0\) and \(x_1x_n\ne0\) defines constant sections of both Seidel spaces, which represent the two reference classes and have the same image in \(H_2^T(E;\mathbb{Q})\), so that \(r_X=r_Y\) and \(\Delta_\xi=0\).

For \(-\xi\), the Seidel spaces of \(X\) and of \(Y\) are the bundles of lines in \(\mathcal O_{\mathbb{P}^1}(1)\oplus\mathcal O_{\mathbb{P}^1}^{\oplus n}\) and in \(\mathcal O_{\mathbb{P}^1}(1)\oplus\mathcal O_{\mathbb{P}^1}^{\oplus(n-1)}\) respectively, and in both cases the minimal section is given by the summand \(\mathcal O_{\mathbb{P}^1}(1)\). On the minimal section of the Seidel space of \(X\), the relative hyperplane line bundle has degree \(-1\) and the gauge bundle is trivial, so the classes \(H\) and \(H+\lambda\) both have degree \(-1\). On the minimal section of the Seidel space of \(Y\), the coordinate \(x_n\) trivialises the line bundle of class \(H\), whilst \(H+\lambda\) restricts to the relative hyperplane class, which has degree \(-1\). Thus the pairings of \(\Delta_{-\xi}\) with \(H\) and \(H+\lambda\) are \(1\) and \(0\). The classes \(\ell_X\) and \(\ell_Y\) of lines in \(X\) and in \(Y\) have the pairings \((1,1)\) and \((0,1)\) with these two classes, and we conclude that
\[
\Delta_{-\xi}=\iota(\ell_X)-\jmath_*\ell_Y.
\]
\end{example}

\begin{remark}\label{rem:nonprojective}
We have used the projectivity of \(X\) for the description \eqref{eq:effective-sections} of the effective section classes, for the properness of the moduli spaces of sections and of the cobordism, and for the construction of the ample polarisation in Lemma~\ref{lem:polarisation}. For a representation whose weights lie in an open half-space, the properness results for convex targets apply to affine gauged maps under the hypotheses of \cite[\S~5.5 and Remark~11.3]{GoSo-Pr17}. The section correspondence requires a separate properness statement. For example, let \(\mathbb C^\times\) act on \(\mathbb C\) with weight one, and consider the cocharacter \(s\mapsto s^{-1}\). The Seidel space is the total space of \(\mathcal O_{\mathbb P^1}(1)\), and the sections with a prescribed value over \(\infty\) form an affine line, so the evaluation at \(\infty\) is not proper. Iritani obtains semiprojective Seidel spaces for seminegative cocharacters \cite[Definition~3.3 and Lemmas~3.5--3.6]{Ir-Sh17}. In \S\ref{s:toric-shifts} we prove the required properness and boundedness for seminegative lifts in a toric presentation.
\end{remark}

\section{Affine Seidel spaces and smooth toric quotients}\label{s:toric-shifts}

We replace the projective target by a representation of the gauge torus whose GIT quotient is a smooth toric variety, and we take a cocharacter of the torus of its coordinates. We first prove the properness which is needed in order to apply the cobordism of \S\ref{s:comparison} to this target (Proposition~\ref{prop:toric-seidel-properness}). The affine gauged maps to the Seidel space are proper over an affine variety, and this is enough for the evaluation at the root marking to be proper. The section correspondence of the representation, on the other hand, is defined only for the cocharacters which we call seminegative. For these cocharacters we obtain the relation of Theorem~\ref{thm:residual-shift} (Theorem~\ref{thm:toric-lift-comparison}). For a smooth projective toric variety we then recover the quantum Stanley-Reisner relations from the shift operators of the gauge cocharacters, and the differential equations of Iritani for the toric mirror map from the shift operators of the rotations of the coordinates.

\subsection{The polarisation and the divisor at infinity}\label{ss:toric-seidel-properness}

Let \(H=(\mathbb C^\times)^m\) act by diagonal matrices on \(\mathbb{V}=\mathbb C^m\), with coordinates \(x_1,\ldots,x_m\), let \(T\subset H\) be a subtorus, and let \(\mu_j\in\operatorname{Hom}(T,\mathbb C^\times)\) denote the restriction to \(T\) of the \(j\)-th coordinate character of \(H\), so that \(\mathbb{V}=\bigoplus_{j=1}^m\mathbb C_{\mu_j}\) as a representation of \(T\). We fix a character \(\theta\) of \(T\), and we linearise the trivial line bundle on \(\mathbb{V}\) by \(\theta\). With our conventions, a vector whose non-zero coordinates are indexed by a subset \(I\subset\{1,\ldots,m\}\) is semistable if and only if \(\theta\) lies in the cone spanned by the weights \(\mu_j\) with \(j\in I\). We assume that the stable and the semistable loci agree and are non-empty, and that \(T\) acts freely on \(\mathbb{V}^{\operatorname{ss}}\), and we let \(Y=\mathbb{V}^{\operatorname{ss}}/T\) denote the quotient, which is a smooth toric variety. The torus \(H\) plays the role of the torus \(T'\) of \S\ref{s:end-fibres}. A cocharacter \(\eta=(a_1,\ldots,a_m)\) of \(H\) acts on the \(j\)-th coordinate line with weight \(a_j\), and we let \(\bar\eta\) denote the induced action on \(Y\). We call \(\eta\) \emph{seminegative} if \(a_j\geq0\) for all \(j\), and we then say that \(\eta\) is a seminegative lift of \(\bar\eta\). This agrees with \cite[Definition~3.3]{Ir-Sh17}, since the weights of the regular functions are the negatives of the weights of the coordinate lines.

Let \(\eta\) be a seminegative cocharacter of \(H\), and let \(p:E\to\mathbb P^1\) be the Seidel space \(E=E_\eta(\mathbb{V})\) of \eqref{eq:seidel-space}. It is the total space of a vector bundle, and we compactify it by a projective bundle. We let
\[
 \mathcal{E}=\bigoplus_{j=1}^m\mathcal O_{\mathbb P^1}(-a_j)\otimes\mathbb C_{\mu_j},\qquad
 \overline E=\mathbb P_{\mathbb P^1}(\mathcal O_{\mathbb P^1}\oplus\mathcal{E}),\qquad
 D=\mathbb P_{\mathbb P^1}(\mathcal{E}),
\]
where \(E\) is the total space of \(\mathcal{E}\), and where a projective bundle parametrises the lines in the fibres of a vector bundle. The projection to the trivial summand defines an invariant section \(s_0\) of \(\mathcal O_{\overline E}(1)\) whose zero divisor is \(D\), so that \(E=\overline E\setminus D\). We call \(D\) the \emph{divisor at infinity}. Since \(\eta\) is seminegative, the dual bundle \(\mathcal{E}^\vee\) is generated by its global sections, and hence so is \(\mathcal O_{\overline E}(D)\). More precisely, let \(\mathbb{U}=H^0(\mathbb P^1,\mathcal{E}^\vee)^\vee\). The dual of the evaluation map embeds \(\mathcal{E}\) in the trivial bundle with fibre \(\mathbb{U}\), and we obtain closed immersions
\[
E\hookrightarrow\mathbb P^1\times\mathbb{U},\qquad
\overline E\hookrightarrow\mathbb P^1\times\mathbb P(\mathbb C\oplus\mathbb{U}).
\]
In particular, the morphism \(E\to\mathbb{U}\) is projective. The weights of \(T\) on \(\mathbb{U}\) are the weights \(\mu_j\), with the multiplicities \(a_j+1\), so a cocharacter of \(T\) which is strictly positive on all the \(\mu_j\) is strictly positive on all the weights of \(\mathbb{U}\). This is the situation of the convex targets of \cite[\S~5.5 and Remark~11.3]{GoSo-Pr17}.

We choose the \emph{polarisation}
\[
\overline L=\mathcal O_{\overline E}(\ell D)\otimes\mathbb C_\theta\otimes p^*\mathcal O_{\mathbb P^1}(N)
\]
of \(\overline E\), where \(\ell\) is a sufficiently large integer, \(N>0\), and \(T\) acts trivially on \(\mathcal O_{\mathbb P^1}(N)\). It is ample, by the product embedding above. The section \(s_0\) trivialises \(\mathcal O_{\overline E}(D)\) on \(E\), so the energy of a gauged map to \(E\) of gauged degree \(d\in H_2(BT;\mathbb{Z})\) and of base degree \(k\) is \(\langle\theta,d\rangle+Nk\). Here \(d\) is the degree of the gauge bundle on the domain itself, before any change of the reference, and in the cobordism we have \(k=1\).

Let \(Z=\operatorname{Spec}\mathbb C[\mathbb{U}]^T\) be the affine quotient of the representation \(\mathbb{U}\). The projective morphism \(E\to\mathbb{U}\), followed by the quotient map, induces a morphism \([E/T]\to Z\). The moduli spaces of affine gauged maps to \(E\) need not be proper, and the following proposition shows that they are proper over \(Z\).

\begin{proposition}\label{prop:toric-seidel-properness}
For a fixed number of finite markings and a fixed bound on the energy, the stack of stable affine gauged maps to \(E\) with energy below the bound is of finite type and proper over \(Z\), and its evaluation at the root marking, with values in \(E_{\bar\eta}(Y)\), is proper. The same holds for the stack of the maps of base degree one with the incidence conditions \(f(x_1)=0\) and \(f(x_0)=\infty\) of \S\ref{ss:family}, whose evaluation at the root marking takes values in \(Y\). If some cocharacter of \(T\) is strictly positive on all the \(\mu_j\), then \(Z\) is a point, and both stacks are proper.
\end{proposition}
\begin{proof}
We first compare the stability condition of \(\overline L\) on \(\overline E\) with that of \(\theta\) on \(\mathbb{V}\). The torus \(T\) acts trivially on the base, so we may argue on a fibre of \(\overline E\), which is \(\mathbb P(\mathbb C\oplus\mathbb{V})\). By the Hilbert-Mumford criterion, a point of this fibre is semistable if and only if \(\theta/\ell\) lies in the convex hull of the weights of its non-zero homogeneous coordinates. On the chart \(s_0\ne0\) this convex hull contains zero. If \(\theta\) is a non-negative combination of the weights \(\mu_j\) with \(j\in I\), then for \(\ell\) large the coefficients of \(\theta/\ell\) have sum less than one. Since there are finitely many subsets \(I\), for \(\ell\) large a point of \(E\) is semistable for \(\overline L\) if and only if it is semistable for \(\theta\) in its fibre. We may also choose \(\ell\) so that every semistable point of \(\overline E\) is stable. Otherwise, for a sequence of values of \(\ell\) which tends to infinity, there is a fixed set of non-zero coordinates whose convex hull of weights has a face of dimension less than \(\dim T\), possibly the whole hull, which contains \(\theta/\ell\). This face is closed, so it contains zero, and the cone spanned by its weights contains \(\theta\). The coordinates of \(\mathbb{V}\) which occur in this face then index semistable points of \(\mathbb{V}\) whose weights lie in a proper linear subspace, and such points have stabilisers of positive dimension. This contradicts our assumption on \(\theta\).

The morphism to \(Z\) is defined as follows. For a family of affine gauged maps to \(E\), the invariant functions on \(\mathbb{U}\) pull back to functions on the domain, which is proper and connected over the base of the family. Since the push-forward of the structure sheaf of a family of curves of genus zero is the structure sheaf of the base, compatibly with base change, these functions descend to the base, and they define a morphism from the moduli stack to \(Z\). To prove the existence part of the valuative criterion over \(Z\), we consider a family over the fraction field of a discrete valuation ring whose image in \(Z\) extends over the valuation ring. By the first paragraph, the properness theorem for projective targets \cite[Theorem~1.1 and Corollary~11.2]{GoSo-Pr17} applies to \(\overline E\), so after a finite base change the family has a stable limit with values in \(\overline E\). We show that the limit takes values in \(E\).

Suppose that a point of the special fibre of the domain is mapped to a semistable point of \(\overline E\) which lies on \(D\). Let \([0:u]\) be the image of this point in \(\mathbb P(\mathbb C\oplus\mathbb{U})\), and choose a basis of \(\mathbb{U}\) which consists of weight vectors. The convex hull of the weights of the non-zero coordinates of \(u\) contains \(\theta/\ell\). Each of the finitely many convex hulls of weights which do not contain zero has positive distance from zero, so for \(\ell\) large this convex hull contains zero. A rational convex combination of these weights which is equal to zero gives, after clearing denominators, an invariant monomial \(g\) of positive degree \(e\) such that \(g(u)\ne0\). Let \(\bar g\) denote the function on \(Z\) defined by \(g\). The homogenisation of \(g\) is an invariant section of \(\mathcal O_{\overline E}(eD)\), which on \(E\) is equal to \(\bar g\,s_0^e\). On the generic fibre of the family, the pull-back of this section is therefore the product of the pull-back of \(s_0^e\) and of the value of \(\bar g\) at the given point of \(Z\), and since the family is flat over the valuation ring the same equality holds on the whole family. At the point under consideration the product vanishes, because \(s_0\) vanishes on \(D\), whereas the homogenisation of \(g\) does not vanish. This contradiction shows that every point of the special fibre whose image is semistable is mapped to \(E\).

It remains to consider the other points of the special fibre. The degree of the pull-back of the equivariant line bundle \(\mathcal O_{\overline E}(D)\) is zero on the generic fibre, and hence on the special fibre. On a component of the special fibre which is not contained in \(D\), the pull-back of \(s_0\) is a non-zero section, so this degree is non-negative, and it is positive if the component meets \(D\). A component which is contained in \(D\) has zero scaling, because the image of a component with infinite scaling is semistable everywhere and the image of a transition component is semistable at its pole. By Definition~\ref{def:affine-gauged} the gauge bundle is trivial on such a component, so its degree is non-negative, because \(\mathcal O_{\overline E}(D)\) is generated by global sections. Since the total degree is zero, every component has degree zero, and so a component which is not contained in \(D\) does not meet \(D\). The component which carries the root marking is not contained in \(D\), because the image of the root marking is semistable. Since the domain is connected, it follows that no component meets \(D\), and the limit takes values in \(E\).

This proves the existence part of the valuative criterion over \(Z\). Separatedness follows from the separatedness of the moduli stack of affine gauged maps to \(\overline E\). The condition that a map does not meet \(D\) is open in families, because the universal curve is proper. Hence the stack of the maps to \(E\) with bounded energy is an open substack of the corresponding stack for \(\overline E\), with the same bound, and it is of finite type. The maps of base degree one form a union of connected components, and the two incidence conditions are closed. Finally, the morphism to \(Z\) factors through the evaluation at the root marking, whose target \([E^{\operatorname{ss}}/T]=E_{\bar\eta}(Y)\) is separated over \(Z\). Hence the evaluation at the root marking is the composition of its graph, which is a closed immersion in the fibre product with \(E_{\bar\eta}(Y)\) over \(Z\), and of the projection of this fibre product to \(E_{\bar\eta}(Y)\), which is proper. The same argument for the stack with the incidence conditions shows that its evaluation with values in \(Y\) is proper. If a cocharacter of \(T\) is strictly positive on all the \(\mu_j\), then \(\mathbb C[\mathbb{U}]^T=\mathbb C\), so \(Z\) is a point.
\end{proof}

The Seidel space \(E_{\bar\eta}(Y)\) of the quotient is projective over the same affine variety \(Z\). To see this, let \([y:u]\) denote the homogeneous coordinates on \(\mathbb P(\mathbb C\oplus\mathbb{U})\), and choose monomial generators \(g_1,\ldots,g_n\) of \(\mathbb C[\mathbb{U}]^T\) of positive degrees, with the corresponding functions \(\bar g_1,\ldots,\bar g_n\) on \(Z\). Let \(\overline E_Z\subset\overline E\times Z\) be the closed subscheme defined by the homogeneous equations
\[
g_i(u)=\bar g_i\,y^{\deg g_i},\qquad 1\leq i\leq n.
\]
It is projective over \(Z\). Over the locus \(y\ne0\) it is the graph of the morphism \(E\to Z\), and on the locus \(y=0\) all the invariant monomials of positive degree vanish. By the argument with the convex hulls of weights in the proof of Proposition~\ref{prop:toric-seidel-properness}, the semistable locus of \(\overline E_Z\) is the graph over \(E_\eta(\mathbb{V}^{\operatorname{ss}})\), so the GIT quotient of \(\overline E_Z\) relative to \(Z\), with respect to \(\overline L\), is \(E_{\bar\eta}(Y)\). More precisely, the algebra of the invariants of degree zero in the relative projective spectrum is finite over \(\mathbb C[Z]\), since \(\overline E_Z\) is projective over \(Z\). It follows that the stable maps to \(E_{\bar\eta}(Y)\) of a fixed degree form a stack which is proper over \(Z\), because a connected proper curve is mapped to a point of the affine variety \(Z\).

\begin{example}\label{ex:toric-relative-line}
Let \(T=\mathbb C^\times\) act on \(\mathbb{V}=\mathbb C^3\) with weights \((1,1,-1)\), and let \(\theta\) be the identity character. A point is semistable if and only if \((x_1,x_2)\ne(0,0)\), and \(Y\) is the total space of \(\mathcal O_{\mathbb P^1}(-1)\). Let \(\eta=(0,0,1)\) be the rotation of the third coordinate. Then \(\mathcal{E}=\mathcal O_{\mathbb P^1}^{\oplus2}\oplus\mathcal O_{\mathbb P^1}(-1)\), and the weight spaces of \(\mathbb{U}\) of weights \(1\) and \(-1\) both have dimension two. The four products of a coordinate of weight \(1\) and a coordinate of weight \(-1\) generate \(\mathbb C[\mathbb{U}]^T\), and the only relation between them is the vanishing of their determinant. Thus \(Z\) is the cone of the matrices of size two and of rank at most one. The Seidel space \(E_{\bar\eta}(Y)\) is the total space of \(\mathcal O(-1,-1)\) over \(\mathbb P^1\times\mathbb P^1\), where the two factors parametrise the lines spanned by the components of weight \(1\) and of weight \(-1\) of a point of \(\mathbb{U}\), and its morphism to \(Z\) contracts the zero section. The affine gauged maps to \(E\) of degree zero with one finite marking already form this total space, which is not proper. Proposition~\ref{prop:toric-seidel-properness} says that it is proper over the cone \(Z\).
\end{example}

\subsection{The comparison for a seminegative lift}\label{ss:toric-lift-comparison}

The section correspondence of \(\mathbb{V}\) requires the evaluation at \(\infty\) to be proper on the spaces of stable sections of \(E\), and for this we use the seminegativity of \(\eta\). A bubble in a fibre is mapped to an affine space, so it is constant. On the component of base degree one, a section of \(E\) is a tuple of sections of the line bundles \(\mathcal O_{\mathbb P^1}(-a_j)\). Since \(a_j\geq0\), its coordinates with \(a_j>0\) vanish and the others are constant. The same description holds in families, as one sees by pushing the structure sheaf forward along the contraction of the rational tails and applying the projection formula to \(\mathcal{E}\). Hence the space of stable sections with the two incidence conditions and with further markings is the product of the fixed subspace
\[
\mathbb{V}^\eta=\bigoplus_{a_j=0}\mathbb C_{\mu_j}
\]
and of the corresponding space of stable maps of degree one to \(\mathbb P^1\), which is proper. In particular, the evaluation at \(\infty\) is proper. If some \(a_j\) is negative, then the sections with two markings whose value at \(\infty\) is the origin form the affine space \(\bigoplus_jH^0(\mathbb P^1,\mathcal O_{\mathbb P^1}(-a_j-1))\), which has positive dimension, and the evaluation is not proper. Thus the restriction on the signs is needed also when \(Y\) is projective.

We keep the rotation group \(\mathbb C_z^\times\) and the action of \(H\) on \(\mathbb{V}\) and on \(Y\), and we take curve degrees in the completion of \S\ref{s:coefficients}. Since \(Y\) is projective over an affine variety and not necessarily projective, we define the push-forward at the outgoing marking as the proper push-forward in equivariant Borel-Moore homology, which we identify with equivariant cohomology by Poincar\'e duality, using the smoothness of \(Y\). The same convention defines the correspondences of stable maps to \(Y\), and in particular its quantum products and its shift operators, since every connected proper curve in \(Y\) is mapped to a point of the affine variety. With these conventions, the quantum Kirwan map \(\widehat\kappa_{\mathbb{V}}^T\) is defined as in \S\ref{s:affine}, where the evaluation at the root marking is proper by Proposition~\ref{prop:toric-seidel-properness} for the trivial cocharacter, restricted to a fibre of the Seidel space. The shift operators \(\mathbb S^{\mathbb{V}}_\eta(\tau)\) and \(\mathbb S^Y_{\bar\eta}(\xi)\) are defined as in \S\ref{ss:residual-correspondences} and in Definition~\ref{def:quotient-shift}, with \(\mathbb{V}\) in place of \(X\).

We fix the reference section classes. Since \(E\) is a vector bundle over \(\mathbb P^1\), we have \(H_2^T(E;\mathbb{Q})=H_2(BT;\mathbb{Q})\oplus H_2(\mathbb P^1;\mathbb{Q})\), and we let \(i_*\) denote the inclusion of the first summand, which is induced by the inclusion of a fibre. The sections of \(E\) form a single class, and we let \(r_{\mathbb{V}}\in H_2^T(E;\mathbb{Q})\) denote its image. On the quotient we use the component \(F_{\min}\) of the fixed locus of \(\bar\eta\), as in \S\ref{ss:section-classes}. A seminegative cocharacter contracts \(\mathbb{V}\) onto \(\mathbb{V}^\eta\). Since the regular functions on the affinisation of \(Y\) are the \(T\)-invariant polynomials in the coordinates, their weights for \(\bar\eta\) are non-positive. Hence the minimal section class of \(E_{\bar\eta}(Y)\) exists, by \cite[\S~3.2]{Ir-Sh17} when \(Y\) is a semiprojective toric variety, or by the explicit construction in \S\ref{ss:toric-residual-divisors}. We let \(r_Y\in H_2^T(E;\mathbb{Q})\) denote its image, and as in \eqref{eq:residual-reference} we define the class \(\Delta_\eta\in H_2(BT;\mathbb{Q})\) by
\[
i_*\Delta_\eta=r_Y-r_{\mathbb{V}}.
\]
We identify the cocharacters of \(T\) with the classes in \(H_2(BT;\mathbb{Z})=H_2^T(\mathbb{V};\mathbb{Z})\). The following theorem extends Theorem~\ref{thm:residual-shift} and Theorem~\ref{thm:big-composition} to the representation \(\mathbb{V}\).

\begin{theorem}\label{thm:toric-lift-comparison}
Let \(\eta\) be a seminegative cocharacter of \(H\), and let \(\tau=\sum_jt_j\tau_j\) be a bulk parameter with \(\tau_j\in H^{\mathrm{even}}_{T\times H}(\mathbb{V})\). Then, for every \(a\) in the completion of \(H^*_{T\times H}(\mathbb{V})[z]\) with respect to the Novikov variable and the bulk variables, we have
\[
 D_\tau\widehat\kappa_{\mathbb{V}}^T\bigl(\mathbb S_\eta^{\mathbb{V}}(\tau)(a)\bigr)
 =
 q^{\Delta_\eta}\,\mathbb S_{\bar\eta}^Y\bigl(\widehat\kappa_{\mathbb{V}}^T(\tau)\bigr)
       \bigl(D_\tau\widehat\kappa_{\mathbb{V}}^T(a)\bigr).
\]
Moreover, if \(b\) is a cocharacter of \(T\) such that \(\langle\mu_j,b\rangle\geq0\) for all \(j\), then
\[
D_\tau\widehat\kappa_{\mathbb{V}}^T\bigl(\mathbb S_b^{\mathbb{V}}(\tau)(a)\bigr)=q^b\,D_\tau\widehat\kappa_{\mathbb{V}}^T(a)
\]
for every bulk parameter \(\tau\) and every class \(a\) as in Theorem~\ref{thm:big-composition}, with \(\mathbb{V}\) in place of \(X\).
\end{theorem}
\begin{proof}
We consider the family of the affine gauged maps to \(E\) of base degree one with the two incidence conditions, as in Proposition~\ref{prop:toric-seidel-properness}, and we follow the proof of Theorem~\ref{thm:residual-shift}. The morphism to the parameter line \(B\), the equations of the two special fibres on the stack of projected domains, and their multiplicities depend only on the projected scaled curve. The relative tangent complex of the open substack \([E/T]\subset[\overline E/T]\) is the restriction of that of \([\overline E/T]\). Hence the normalisation triangles at the nodes, and the refined pull-backs along the diagonals in the cutting formulae, are those which are used in Proposition~\ref{prop:residual-composition}. All these statements concern maps whose image lies in \(E\), and in particular the evaluation of the sections of \(E\) takes values in \(\mathbb{V}\).

As in Proposition~\ref{prop:end-fibres}, the virtual classes of the fibres over \(c=0\) and \(c=\infty\) have the same push-forward to the total space, because the rational function \(c\) on \(B\) is invariant and has the divisor \([0]-[\infty]\). We push this equality forward to \(Y\) along the evaluation at the root marking, which is proper by Proposition~\ref{prop:toric-seidel-properness}. Over \(c=0\), the normalisation at the cut gives the section correspondence of \(\mathbb{V}\) followed by the linearised quantum Kirwan map. Over \(c=\infty\), the section of \(E_{\bar\eta}(Y)\) is attached to the affine gauged map which carries \(x_1\) and to the unordered affine gauged maps at moving points, which give \(D_\tau\widehat\kappa_{\mathbb{V}}^T(a)\) and the bulk parameter \(\widehat\kappa_{\mathbb{V}}^T(\tau)\), as in \eqref{eq:residual-coefficient}.

We check that the sums are finite below each energy bound and modulo each power of the ideal of the bulk variables. The sections of \(E\) have a single class. Below a bound on the energy, the degrees of the affine gauged maps lie in a finite set, by the boundedness for the projective target \(\overline E\). For the sections of \(E_{\bar\eta}(Y)\), the polarisation descends from \(\overline L\) to the quotient of the semistable locus, and it extends to an ample rational line bundle on the projective GIT quotient of \(\overline E\). Hence the degrees of these sections are non-negative, and their classes are bounded, also as classes in \(H_2^T(E;\mathbb{Q})\), by the boundedness of the maps to the projective target and because the degrees of the gauge bundles are locally constant on the strata of cut curves. Equivalently, for a bound on the energy and a fixed number of markings, the whole stack with the incidence conditions is of finite type, the stack of the choices of a prescribed number of nodes is finite over its nodal locus, and the number of such choices is bounded. Finally, a non-constant affine gauged map without markings has positive energy. These bounds give the required finiteness. Subtracting the two reference classes gives the exponent \(\Delta_\eta\), which proves the first identity.

For a cocharacter \(b\) of \(T\), we compare the fibre over \(c=0\) with the fibre over \(c=1\) instead, by means of the product description of \S\ref{s:product}, as in the proof of Theorem~\ref{thm:big-composition}. Since \(H_2(\mathbb{V})=0\), the reference degree is \(\delta_b=-b\) by Lemma~\ref{lem:classifying-degree}, and we obtain the second identity.
\end{proof}

We describe the cocharacters to which Theorem~\ref{thm:toric-lift-comparison} applies in terms of the fan. Suppose that \(Y=\mathbb{V}^{\operatorname{ss}}/T\) is the Cox presentation of a smooth semiprojective toric variety, and let \(\Sigma\) denote the fan of \(Y\) in the lattice of the cocharacters of the torus \(H/T\). Its support \(|\Sigma|\) is a convex cone. A cocharacter of \(H/T\) has a seminegative lift if and only if it lies in \(|\Sigma|\). Indeed, the standard basis cocharacters of \(H\) are mapped to the primitive generators of the rays of \(\Sigma\), so the image of a seminegative cocharacter lies in \(|\Sigma|\) by convexity. Conversely, a lattice point of \(|\Sigma|\) lies in a cone of \(\Sigma\), which is smooth, and so it is a non-negative integral combination of the primitive generators of its rays. In particular, when the fan is complete every cocharacter of \(H/T\) has a seminegative lift. The shift operator of \(\mathbb{V}\) and the class \(\Delta_\eta\) depend on the lift \(\eta\), and not only on \(\bar\eta\).

\subsection{Gauge shifts and the toric presentation}\label{ss:toric-gauge-relations}

Suppose now that \(Y\) is a smooth projective toric variety, and let \(Y=\mathbb{V}^{\operatorname{ss}}/T\) be its \emph{Cox presentation}, with one coordinate for each ray of the fan \(\Sigma\) of \(Y\). Thus \(H=(\mathbb C^\times)^m\) is the torus of the coordinates, the quotient \(H/T\) is the torus of \(Y\), which we call the \emph{residual torus}, and the homomorphism \(H\to H/T\) sends the \(j\)-th standard basis cocharacter \(e_j\) of \(H\) to the primitive generator \(\bar e_j\) of the \(j\)-th ray. We also regard the weight \(\mu_j\) as a class in \(H_T^2(\mathbb{V})=H^2(BT)\). The weights \(\mu_j\) lie in an open half-space. Since the fan is complete, each \(-\bar e_j\) is a non-negative rational combination of the primitive generators of the rays. Adding these relations and clearing denominators, we obtain a cocharacter \(b_0\) of \(T\) such that \(\langle\mu_j,b_0\rangle>0\) for all \(j\).

Let \(d\) be a cocharacter of \(T\), and let \(a_j=\langle\mu_j,d\rangle\). We first assume that \(a_j\geq0\) for all \(j\), and we compute the Seidel element \(s_d^{\mathbb{V}}(0)=\mathbb S_d^{\mathbb{V}}(0)(1)|_{z=0}\). As in \S\ref{ss:toric-lift-comparison}, the sections of \(E_d(\mathbb{V})\) form a single class. There are no stable sections with bubbles in the fibres, because such a bubble is constant and the two markings lie over different points of the base. On the component which is mapped isomorphically to the base, the \(j\)-th coordinate is a section of \(\mathcal O_{\mathbb P^1}(-a_j)\). Consequently the space of stable sections with two markings is the fixed subspace \(\mathbb{V}^d\subset\mathbb{V}\), on which the coordinates with \(a_j>0\) vanish, and the evaluation at \(\infty\) is its inclusion. At \(z=0\), this inclusion contributes the equivariant Euler class \(\mu_j\) of the normal line for each coordinate with \(a_j>0\), and the obstruction space \(H^1(\mathbb P^1,\mathcal O_{\mathbb P^1}(-a_j))\otimes\mathbb C_{\mu_j}\) contributes \(\mu_j^{a_j-1}\). Since the reference bundle has degree \(-d\) and \(H_2(\mathbb{V})=0\), the reference degree is \(\delta_d=-d\). The proof of Lemma~\ref{lem:unit} applies to \(\mathbb{V}\), so \(D_0\kappa_{\mathbb{V}}^T\) preserves the unit. The second identity of Theorem~\ref{thm:toric-lift-comparison}, at \(\tau=0\) and \(z=0\) and applied to the unit, then gives
\[
s_d^{\mathbb{V}}(0)=\prod_{j=1}^m\mu_j^{a_j},
\qquad
D_0\kappa_{\mathbb{V}}^T\left(\prod_{j=1}^m\mu_j^{a_j}\right)=q^d1_Y .
\]

These relations, for the cocharacters with non-negative pairings, give all the binomial relations of the toric presentation, including those whose degree has pairings of both signs with the weights. We work over the Novikov ring \(\Lambda\) of \eqref{eq:novikov}.

\begin{proposition}\label{prop:toric-shift-binomials}
For a cocharacter \(b\) of \(T\) such that \(\langle\mu_j,b\rangle\geq0\) for all \(j\), let
\[
R_b=\prod_{j=1}^m\mu_j^{\langle\mu_j,b\rangle}-q^b\in H^*(BT)\otimes\Lambda.
\]
The ideal generated by these elements is the \emph{quantum Stanley-Reisner ideal}, that is, the ideal generated by the binomials
\[
\prod_{a_j>0}\mu_j^{a_j}
-
q^d\prod_{a_j<0}\mu_j^{-a_j},
\qquad a_j=\langle\mu_j,d\rangle,
\]
for all the cocharacters \(d\) of \(T\). This ideal is contained in the kernel of \(D_0\kappa_{\mathbb{V}}^T\).
\end{proposition}
\begin{proof}
Let \(d\) be a cocharacter of \(T\), and let \(P_+=\prod_{a_j>0}\mu_j^{a_j}\) and \(P_-=\prod_{a_j<0}\mu_j^{-a_j}\). We choose a positive multiple \(b\) of \(b_0\) such that the integers \(c_j=\langle\mu_j,b\rangle\) satisfy \(c_j+a_j\geq0\) for all \(j\), and we let \(C=\prod_j\mu_j^{c_j-\max(0,-a_j)}\). Then \(R_{b+d}=CP_{+}-q^{b+d}\) and \(R_b=CP_{-}-q^b\), and therefore
\[
P_-R_{b+d}-P_+R_b=q^b\bigl(P_+-q^dP_-\bigr).
\]
Since \(q^b\) is a unit of \(\Lambda\), the binomial of \(d\) lies in the ideal generated by the elements \(R_b\). Conversely, \(R_b\) is the binomial of the cocharacter \(b\). This proves the first assertion. For the second, note that the quantum product of \(\mathbb{V}\) is the cup product, because \(\mathbb{V}\) contains no non-constant proper curves. The linearised quantum Kirwan map is a homomorphism of the products, as in \eqref{eq:K-multiplicative}, and \(D_0\kappa_{\mathbb{V}}^T(R_b)=0\) by the computation above.
\end{proof}

In our joint work with Woodward \cite[Proposition~3.5]{GoWo-To19}, these binomials are shown to lie in the kernel of the linearised quantum Kirwan map by imposing conditions on the jets of an affine gauged map. Proposition~\ref{prop:toric-shift-binomials} gives another proof, which uses only the cocharacters whose section correspondence is defined. To identify the whole kernel one has to pass to a formal completion. In the tangent algebra at the chosen rational polarisation, the kernel is the closure of the quantum Stanley-Reisner ideal, and the quotient is the tangent algebra of the quantum cohomology of \(Y\) at the image of the polarisation under the quantum Kirwan map \cite[Theorems~1.7, 2.6, and~4.19 and Definition~3.3]{GoWo-To19}. The equality of dimensions which is used for this last statement comes from the toric minimal model programme, in there the monomial \(q^d\) is written \(q^{\langle\omega,d\rangle}\), where \(\omega\) is the class of the polarisation.

There is also a version of these relations with the rotation parameter. For an integer \(k\geq0\), we define the polynomial
\[
F_k(x)=\prod_{i=0}^{k-1}(x-iz)\in\mathbb Z[x,z],
\]
so that \(F_0=1\), and for a cocharacter \(d\) of \(T\) we let
\[
P_d^+=\prod_{a_j>0}F_{a_j}(\mu_j),\qquad P_d^-=\prod_{a_j<0}F_{-a_j}(\mu_j).
\]
These are elements of \(H^*(B\widehat T)=H^*(BT)[z]\), and at \(z=0\) they specialise to the monomials \(P_+\) and \(P_-\) above. Recall from \S\ref{ss:shift-correspondence} the automorphism \(\varphi_d\) of \(H^*(B\widehat T)\), which sends \(\lambda_\chi\) to \(\lambda_\chi-\langle\chi,d\rangle z\) and fixes \(z\). Then, for every \(f\in H^*(B\widehat T)\) and every cocharacter \(d\) of \(T\), we have
\[
D_0\widehat\kappa_{\mathbb{V}}^T\bigl(P_d^+\varphi_d(f)\bigr)
=q^dD_0\widehat\kappa_{\mathbb{V}}^T\bigl(P_d^-f\bigr).
\]
To see this, we first compute the shift operator of a cocharacter \(b\) of \(T\) with non-negative pairings \(c_j=\langle\mu_j,b\rangle\). If \(c_j>0\), then in the trivialisation at \(0\) the classes of \(w^{-k}\), for \(1\leq k<c_j\), form a basis of \(H^1(\mathbb P^1,\mathcal O_{\mathbb P^1}(-c_j))\), where \(w\) is the affine coordinate of the base, and their weights are \(\mu_j+kz\). The normal line at \(\infty\) has the weight \(\mu_j+c_jz\). Applying \(\Phi_b^{-1}\) to these weights gives the factors of \(F_{c_j}(\mu_j)\). By Lemma~\ref{lem:semilinearity}, we have
\[
\mathbb S_b^{\mathbb{V}}(0)(g)=P_b^+\varphi_b(g)
\]
for every \(g\in H^*(B\widehat T)\). Now let \(b\) be as in the proof of Proposition~\ref{prop:toric-shift-binomials}. The identity \(F_r(x)F_s(x-rz)=F_{r+s}(x)\), applied to one coordinate at a time, gives \(P_b^+\varphi_b(P_d^+)=P_{b+d}^+\varphi_{b+d}(P_d^-)\), and hence
\[
\mathbb S_b^{\mathbb{V}}(0)\bigl(P_d^+\varphi_d(f)\bigr)=\mathbb S_{b+d}^{\mathbb{V}}(0)\bigl(P_d^-f\bigr).
\]
Applying \(D_0\widehat\kappa_{\mathbb{V}}^T\) and the second identity of Theorem~\ref{thm:toric-lift-comparison} to both sides, and cancelling \(q^b\), we obtain the stated relation. At \(z=0\) and for \(f=1\) it is the binomial relation of \(d\), which we thus obtain without using the multiplicativity of \(D_0\kappa_{\mathbb{V}}^T\).

\begin{example}\label{ex:toric-shift-fone}
Let \(T=(\mathbb C^\times)^2\), with the coordinate characters \(\chi_1\) and \(\chi_2\), act on \(\mathbb{V}=\mathbb C^4\) with the weights \((\mu_1,\ldots,\mu_4)=(\chi_1,\chi_1,\chi_1+\chi_2,\chi_2)\), and let \(\theta=2\chi_1+\chi_2\). A point is semistable if and only if \((x_1,x_2)\ne(0,0)\) and \((x_3,x_4)\ne(0,0)\). The quotient by the second factor of \(T\) replaces \((x_3,x_4)\) by a point of a projective line. The first factor then acts on \((x_1,x_2)\) by scalar multiplication and on this projective line with the weights \((1,0)\), so that \(Y\) is the first Hirzebruch surface, that is, the blow-up of \(\mathbb P^2\) at a fixed point of the torus. We also let \(\chi_1\) and \(\chi_2\) denote the corresponding classes in \(H^2(BT)\). The cocharacters \((1,0)\) and \((0,1)\) of \(T\) have non-negative pairings with the weights, and they give
\[
R_{(1,0)}=\chi_1^2(\chi_1+\chi_2)-q^{(1,0)},\qquad
R_{(0,1)}=\chi_2(\chi_1+\chi_2)-q^{(0,1)}.
\]
We have
\[
\chi_2R_{(1,0)}-\chi_1^2R_{(0,1)}=q^{(0,1)}\bigl(\chi_1^2-q^{(1,-1)}\chi_2\bigr).
\]
Thus we recover the relation of the exceptional curve, although its degree \((1,-1)\) has the pairing \(-1\) with \(\mu_4\). The other primitive relation is \(R_{(0,1)}\), the relation of the fibre of the ruling. Both relations hold after applying \(D_0\kappa_{\mathbb{V}}^T\), for the quantum product of \(Y\) at the bulk parameter \(\kappa_{\mathbb{V}}^T(0)\).
\end{example}

\subsection{Residual shifts and toric divisors}\label{ss:toric-residual-divisors}

We keep the notation of \S\ref{ss:toric-gauge-relations}, and we consider the action of \(H\) on \(\mathbb{V}\) and its induced action on \(Y\) through the residual torus. Let \(\lambda_j\in H^2(BH)\) denote the equivariant first Chern class of the \(j\)-th coordinate character of \(H\), so that the \(j\)-th coordinate line of \(\mathbb{V}\) has the equivariant first Chern class \(\mu_j+\lambda_j\in H^2_{T\times H}(\mathbb{V})\).

We first consider the cocharacter \(e_j\), which rotates the \(j\)-th coordinate. Its fixed locus in \(\mathbb{V}\) is the hyperplane \(x_j=0\), and its weight on the normal line is one. A point of this hyperplane whose other coordinates are all non-zero is stable, because the \(j\)-th ray belongs to the fan, and its image lies in the dense orbit of the \emph{toric divisor} \(D_j\subset Y\) of the \(j\)-th ray. The divisor \(D_j\) is fixed by \(\bar e_j\), and the weight on its normal bundle is also one. Hence the constant sections at this point and at its image represent the two reference section classes, and the gauge bundle of the latter is trivial. It follows that \(\Delta_{e_j}=0\) in \eqref{eq:residual-reference}, and Theorem~\ref{thm:toric-lift-comparison} gives
\[
D_\tau\widehat\kappa_{\mathbb{V}}^T\bigl(\mathbb S^{\mathbb{V}}_{e_j}(\tau)(a)\bigr)
=
\mathbb S^Y_{\bar e_j}\bigl(\widehat\kappa_{\mathbb{V}}^T(\tau)\bigr)
\bigl(D_\tau\widehat\kappa_{\mathbb{V}}^T(a)\bigr).
\]
Recall that the change of the equivariant parameters of \(H\) in \(\mathbb S^Y_{\bar e_j}\) is the one defined by the lift \(e_j\) of \(\bar e_j\).

The same description gives the class \(\Delta_\eta\) for every seminegative cocharacter \(\eta\) of \(H\). We first choose a particular lift of \(\bar\eta\). Let \(\sigma\) be a maximal cone of \(\Sigma\) which contains \(\bar\eta\). The primitive generators of its rays form a basis of the lattice, so \(\bar\eta=\sum_jc_j\bar e_j\) with non-negative integers \(c_j\), where \(c_j=0\) if the \(j\)-th ray is not a ray of \(\sigma\), and we let \(\eta_\sigma=(c_1,\ldots,c_m)\). The coordinates of the toric chart of \(\sigma\) have the weights \(c_j\) for the rays of \(\sigma\), so the fixed point of the torus in this chart lies on the component \(F_{\min}\) of the fixed locus of \(\bar\eta\). This fixed point is the image of the stable point of \(\mathbb{V}\) whose coordinates are zero for the rays of \(\sigma\) and one for the other rays. The latter point lies in the fixed subspace of \(\eta_\sigma\), and as above we find that \(\Delta_{\eta_\sigma}=0\).

Now let \(\eta=(a_1,\ldots,a_m)\) be an arbitrary seminegative lift of \(\bar\eta\). The difference \(\eta-\eta_\sigma\) is the image of a unique cocharacter \(d\) of \(T\). On the base of the Seidel space \(E_\eta(\mathbb{V})\) we take a principal \(T\)-bundle of degree \(d\). The \(j\)-th coordinate of a gauged section with this bundle is a section of a line bundle of degree \(\langle\mu_j,d\rangle-a_j=-c_j\). Taking the zero section for the rays of \(\sigma\) and the constant section one for the other rays, we obtain a gauged section with values in the semistable locus, which descends to the minimal section of \(E_{\bar\eta}(Y)\) described above. On the other hand, the sections of \(E_\eta(\mathbb{V})\) carry the trivial gauge bundle. In the decomposition \(H_2^T(E_\eta(\mathbb{V});\mathbb{Q})=H_2(BT;\mathbb{Q})\oplus H_2(\mathbb P^1;\mathbb{Q})\), whose first component is the degree of the gauge bundle, we therefore have \(r_Y=(d,1)\) and \(r_{\mathbb{V}}=(0,1)\), and hence
\[
\Delta_\eta=d.
\]
If \(\bar\eta\) lies in several maximal cones, then its non-zero coefficients \(c_j\) are its coordinates with respect to the generators of the rays of the smallest cone which contains it, so the lift \(\eta_\sigma\) does not depend on the choice of \(\sigma\).

The relation for the cocharacters \(e_j\) gives differential equations for the quantum Kirwan map in the directions of the toric divisors. We work at \(z=0\), and we keep the equivariance for \(H\). Let \(t_1,\ldots,t_m\) be formal variables, let \(y_j=e^{t_j}\), let \(\tau=\sum_jt_j(\mu_j+\lambda_j)\), and let
\[
\Theta(y)=\kappa_{\mathbb{V}}^T(\tau)
\]
denote the value of the quantum Kirwan map at this bulk parameter, which lies in the completion of \(H^*_H(Y)\) with respect to the Novikov variable and the variables \(t_j\), and which we regard as a function of \(y=(y_1,\ldots,y_m)\). By the computation of \S\ref{ss:toric-gauge-relations} for a single coordinate, we have \(s^{\mathbb{V}}_{e_j}(0)=\mu_j+\lambda_j\). To compute the Seidel element at \(\tau\), we consider the lift of the class \(\mu_k+\lambda_k\) to the Seidel space of \(e_j\). The lift of \(\mu_k\) is pulled back from the coefficient ring, whilst the coordinate character of \(H\) contributes the line bundle \(\mathcal O_{\mathbb P^1}(-\delta_{jk})\) on the base, so the lift has degree \(-\delta_{jk}\) on the section class, as in Example~\ref{ex:big-character}, and the divisor equation gives
\[
s^{\mathbb{V}}_{e_j}(\tau)=y_j^{-1}(\mu_j+\lambda_j).
\]
Applying the relation above to the unit and using the chain rule, we obtain
\[
\frac{\partial\Theta}{\partial y_j}
=\frac{1}{y_j}D_\tau\kappa_{\mathbb{V}}^T(\mu_j+\lambda_j)
=s^Y_{\bar e_j}\bigl(\Theta(y)\bigr),
\qquad \Theta(1,\ldots,1)=\kappa_{\mathbb{V}}^T(0).
\]
These are the differential equations of Iritani \cite[Theorem~1.3]{Ir-Sh17}. His theorem characterises the toric mirror map by these equations together with the form of its Novikov expansion, whose coefficient in each positive degree \(d\) is a constant cohomology class times \(\prod_jy_j^{D_j\cdot d}\). The formula above gives instead the initial value in terms of invariants of affine gauged maps. The Seidel element of the quotient in these equations is evaluated at the equivariant bulk parameter \(\Theta(y)\).

We compare these Seidel elements with the literature. We use the convention of Remark~\ref{rem:sign} for the Seidel space, for which the divisor \(D_j\) is the component \(F_{\min}\) of the fixed locus of \(\bar e_j\), that is, the component which is used to normalise the action. For the small quantum product, McDuff-Tolman \cite[Theorem~1.10]{McTo-Ha06} compute the leading term of the normalised Seidel element of such an action from the fixed divisor. When \(Y\) is Fano, the Seidel element is the class \([D_j]\). When the anticanonical class is only nef, there can be corrections from the curve classes of anticanonical degree zero. By \cite[Theorem~1.1]{GoIr-Se12}, the small Seidel element in flat coordinates is the product of the corresponding Batyrev class in mirror coordinates and of a scalar series. The second Hirzebruch surface shows the difference between these classes.

\begin{example}\label{ex:toric-shift-ftwo}
Let \(Y\) be the second Hirzebruch surface, let \(D\subset Y\) be the section with \(D^2=-2\), and let \(u\) denote the Novikov variable of the class of \(D\) in flat coordinates. In the coordinates of \cite[\S~3.5]{GoIr-Se12}, the corresponding mirror variable is \(y=u/(1+u)^2\), and the logarithmic derivative of the mirror map gives the Batyrev class
\[
\widetilde D=\frac{1+u}{1-u}\,[D].
\]
Only the positive multiples of the class of \(D\) contribute to the scalar correction, because the anticanonical class vanishes precisely on this ray of the Mori cone, and the correction is the series
\[
g(y)=\sum_{n\geq1}\frac{(2n-1)!}{(n!)^2}\,y^n.
\]
By the binomial expansion we have \(y\,g'(y)=\frac12\bigl((1-4y)^{-1/2}-1\bigr)\). Substituting \(y=u/(1+u)^2\), we find that the derivative of \(g(y(u))\) with respect to \(u\) is \(1/(1+u)\), and \(g(0)=0\). Thus the small Seidel element of the rotation which fixes \(D\) is
\[
e^{-g(y)}\widetilde D=\frac{[D]}{1-u}.
\]
The same surface is treated from the point of view of gauged maps in \cite[Example~3.6]{GoWo-To19}, where the derivatives of the mirror transformation give the Batyrev classes at the bulk parameter defined by the quantum Kirwan map.
\end{example}

\section{Quantum \texorpdfstring{\(K\)}{K}-theory}\label{s:quantum-k}

We prove the analogues of Theorem~\ref{thm:central} and of Theorem~\ref{thm:residual-shift} in quantum \(K\)-theory. We return to the family of affine gauged maps of \S\ref{s:comparison}, and we use its virtual structure sheaf in place of its virtual fundamental class. Over \(c=0\) the trees between successive cutting nodes now contribute two-point invariants of \(X\), which add up to the inverse of the quantum metric of \(X\). At the root marking, the quantum metric of the GIT quotient enters through the Maurer-Cartan map of \cite[\S\S 2--3]{GoWo-Qu22}.

\subsection{Quantum metric}

Let \(G\) and \(X\) satisfy the hypotheses of Theorem~\ref{thm:central}, and let \(\eta\) be a cocharacter of the centre of \(G\). As in \S\ref{s:end-fibres}, we let \(Y\) denote the GIT quotient, which is now \(\mathcal{X}_G=[X^{\operatorname{ss}}/G]\). We let \(v\) denote the class of the representation \(\mathbb{C}_1\) of weight one of the rotation group, so that the representation ring of the rotation group is \(\mathbb{Z}[v^{\pm1}]\). We work in ordinary quantum \(K\)-theory of genus zero, with labelled markings and with rational coefficients. For a moduli stack with a relative perfect obstruction theory, we let \(\mathcal O^{\mathrm{vir}}\) denote its \emph{virtual structure sheaf} \cite[\S 2]{Le-Qu04}, \cite[\S 2]{Qu-Vi18}. Its class is the \(K\)-theoretic pull-back of the structure sheaf of the intrinsic normal cone along the zero section of the obstruction bundle stack, which for a presentation by vector bundles is the alternating sum of the Tor sheaves with the zero section. All the push-forwards along evaluation maps below are proper equivariant push-forwards.

Our coefficients are as follows. Curve degrees take values in the group \(\Gamma\) of \S\ref{s:coefficients}, and we use the \(K\)-group \(K^0_G(X)_{\mathbb Q}[v^{\pm1}]\) with the Novikov completion and the formal bulk variables of \S\ref{s:big-shift}. We call a series \emph{topologically small} if each of its terms has positive energy or positive total degree in the bulk variables. Inverses of operators are first formed for series with non-negative energies, and the resulting identities are then extended by means of the multiplication by the monomials \(q^\gamma\) of \S\ref{s:coefficients}. Throughout this section \(\tau\) denotes a formal bulk parameter with coefficients in \(K^0_G(X)_{\mathbb Q}\) and with zero constant term in the bulk variables.

We first recall the conventions for a smooth projective variety \(Z\), possibly with a group action, in which case all the constructions are equivariant. We regard the curve classes \(\gamma\) of \(Z\) as elements of \(\Gamma\) by means of the appropriate inclusion. For a topologically small bulk class \(b\), the \emph{Maurer-Cartan map with zero constant term} is the series \cite[(8)--(9)]{GoWo-Qu22}
\[
\operatorname{MC}_Z^0(b)
=\sum_{\gamma}\sum_{m\geq1}\frac{q^\gamma}{m!}
(e_+)_*\!\left(\mathcal O^{\mathrm{vir}}\otimes\bigotimes_{j=1}^m e_j^*b
                \otimes e_\bullet^*1_Z\right),
\]
where \(\gamma\) runs over the effective curve classes, including zero, and \(m\) runs over the positive integers. Here \(\mathcal O^{\mathrm{vir}}\) is the virtual structure sheaf of \(\overline{\mathcal M}_{0,m+2}(Z,\gamma)\), whose markings are \(m\) bulk markings with evaluations \(e_1,\ldots,e_m\), a marking with evaluation \(e_\bullet\) which carries the unit \(1_Z\), and a last marking with evaluation \(e_+\). The \emph{quantum metric} of \(Z\) at \(b\) is the differential \(M_Z(b)=D_b\operatorname{MC}_Z^0\), which is given by
\[
M_Z(b)a=a+
\sum_{\substack{\gamma\text{ effective},\,m\geq0\\ (\gamma,m)\ne(0,0)}}\frac{q^\gamma}{m!}
(e_+)_*\!\left(\mathcal O^{\mathrm{vir}}\otimes e_-^*a
     \otimes\bigotimes_{j=1}^m e_j^*b\right),
\]
where \(e_-\) and \(e_+\) are the evaluations at the two distinguished markings of \(\overline{\mathcal M}_{0,m+2}(Z,\gamma)\). Indeed, differentiating singles out the marking with the insertion \(a\), and the marking which carries the unit can then be forgotten. The push-forward along the forgetful morphism preserves the virtual structure sheaf \cite[\S 3]{Le-Qu04}, because its fibres are connected nodal curves of genus zero, for which \(H^0(\mathcal O)=\mathbb C\) and \(H^1(\mathcal O)=0\). The only exception is the term of degree zero without bulk markings, in which the constant map with three markings contributes \(a\). Every other term increases the energy or the degree in the bulk variables. Therefore \(M_Z(b)\) is invertible, with inverse
\[
M_Z(b)^{-1}=\sum_{k\geq0}(-1)^k\bigl(M_Z(b)-1\bigr)^k,
\]
and \(\operatorname{MC}_Z^0\) has a unique formal inverse at the origin. In degree zero we have \(M_Z(b)a=\exp(b)\otimes a\), since \(\chi(\overline{\mathcal M}_{0,m+2},\mathcal O)=1\) for \(m\geq1\).

One may also include in the Maurer-Cartan series the stable terms without bulk markings. Forgetting the marking which carries the unit, we find that their sum is
\[
C_Z=\sum_{\gamma\ne0}q^\gamma(e_+)_*\bigl[\mathcal O^{\mathrm{vir}}_{\overline{\mathcal M}_{0,1}(Z,\gamma)}\bigr],
\]
which has positive Novikov valuation. With this convention the Maurer-Cartan map is \(\operatorname{MC}_Z^{\mathrm{st}}(b)=C_Z+\operatorname{MC}_Z^0(b)\), so that
\[
(\operatorname{MC}_Z^{\mathrm{st}})^{-1}(b'+C_Z)=(\operatorname{MC}_Z^0)^{-1}(b'),
\]
which translates the argument from one convention to the other. Both maps have the same differential \(M_Z\). The convention with zero constant term is the one in the display which defines the Maurer-Cartan map in \cite[\S 2]{GoWo-Qu22}, whilst the stable terms without markings occur in the computation of the bulk parameter at the origin in \cite[\S 3]{GoWo-Qu22}.

We recall the quantum Kirwan map in quantum \(K\)-theory. Let \(F_{X,v}(\tau)\) denote the \emph{affine series} of \cite[Definition~3.3]{GoWo-Qu22}, in which we keep the rotation of the scaling, that is,
\[
F_{X,v}(\tau)=\sum_d\sum_{n\geq0}\frac{q^d}{n!}
(e_\infty)_*\!\left(\mathcal O^{\mathrm{vir}}\otimes\bigotimes_{j=1}^n e_j^*\tau\right),
\]
where \(\mathcal O^{\mathrm{vir}}\) is the \(\mathbb{C}_z^\times\)-equivariant virtual structure sheaf of \(A_{n,d}(X)\) and \((e_\infty)_*\) is the push-forward along the evaluation at the root marking. All the insertions are primary, and the sum includes the stable terms without finite markings. Since there is no stable affine gauged map of degree zero without finite markings, the constant term of \(F_{X,v}(\tau)\) in the bulk variables has positive Novikov valuation. For a free quotient, the \emph{rotation-equivariant quantum Kirwan map} in quantum \(K\)-theory and its \emph{linearisation} are
\[
\begin{aligned}
\xi=\widehat\kappa_X^{G,K}(\tau)&=(\operatorname{MC}_Y^{\mathrm{st}})^{-1}F_{X,v}(\tau),\\
D_\tau\widehat\kappa_X^{G,K}(a)&=M_Y(\xi)^{-1}D_\tau F_{X,v}(a),
\end{aligned}
\]
where the derivative \(D_\tau F_{X,v}(a)\) is given by the same sum as \(F_{X,v}(\tau)\) with the class \(a\) inserted at one distinguished finite marking. Equivalently, \(\operatorname{MC}_Y^0(\xi)=F_{X,v}(\tau)-C_Y\). The second formula follows from the first by the chain rule, since \(M_Y(\xi)\) is the differential at \(\xi\) of both \(\operatorname{MC}_Y^{\mathrm{st}}\) and \(\operatorname{MC}_Y^0\). We let \(\kappa_X^{G,K}\) denote the specialisation of \(\widehat\kappa_X^{G,K}\) at \(v=1\). In the proof of Proposition~\ref{prop:k-rotating-connection} below we check that, with this choice of the constant term, \(\widehat\kappa_X^{G,K}\) is the map which appears in the localised graph potential formula of \cite{GoWo-Qu22}. When the action of \(G\) on the semistable locus is only locally free, the evaluation at the root marking takes values in the rigidified inertia stack of \(Y\), and we use the push-forward at the root together with the Maurer-Cartan correction of the quotient as in \cite[Definition~3.3 and the formula for its linearisation]{GoWo-Qu22}. In the proof of Theorem~\ref{thm:gauge-quantum-k} we compare the two affine push-forwards on the target of the evaluation at the root, before the quantum metric of the quotient is applied.

\subsection{Central cocharacters}

We define the section correspondence in \(K\)-theory as in \eqref{eq:big-B}. A bulk insertion is lifted to \(E_\eta(X)\) by pull-back along the projection \(\Psi\) of \S\ref{s:central}, that is, an equivariant vector bundle on \(X\) is lifted to the associated vector bundle on \(E_\eta(X)\), and we let \(\widehat{\tau}_\eta\) denote the lift of \(\tau\). The \emph{section correspondence} is
\[
B_\eta^{X,K}(\tau)a
=\sum_{\gamma\in\operatorname{Eff}(X)}\sum_{m\geq0}\frac{q^{\iota(\gamma)}}{m!}
(e_\infty)_*\!\left(\mathcal O^{\mathrm{vir}}\otimes e_0^*a
\otimes\bigotimes_{j=1}^m\operatorname{ev}_{y_j}^*\widehat{\tau}_\eta\right),
\]
where \(\mathcal O^{\mathrm{vir}}\) is the \(\widehat{G}\)-equivariant virtual structure sheaf of the space \(N_{\eta,\sigma;m}\) of stable sections of class \(\sigma=\sigma_\eta^{\min}+\gamma\). Recall that the action of \(\widehat{G}\) on the fibre \(X_\infty\) is obtained from the action on \(X_0\) by the automorphism \((r,g)\mapsto(r,g\eta(r))\). We let \(\Phi_\eta\) denote the induced isomorphism in equivariant \(K\)-theory, as in Lemma~\ref{lem:fibre-actions}. On the class \(e^\chi\) of a character \(\chi\) of a maximal torus, it is given by \(\Phi_\eta(e^\chi)=v^{\langle\chi,\eta\rangle}e^\chi\).

\begin{definition}\label{def:k-shift}
The \emph{shift operator} of \(\eta\) at \(\tau\) in quantum \(K\)-theory is
\[
\mathbb S_\eta^{X,K}(\tau)=M_X(\tau)^{-1}\circ\Phi_\eta^{-1}\circ B_\eta^{X,K}(\tau).
\]
\end{definition}

The inverse of the quantum metric in this definition is already needed when \(X\) is a point and \(\eta\) is trivial. In that case, at the bulk parameter \(t\cdot1\), forgetting the bulk markings of a section of \(\mathbb P^1\to\mathbb P^1\) one at a time contributes the unit at each step, so the section correspondence is the multiplication by \(\sum_{m\geq0}t^m/m!=e^t\). The quantum metric is also the multiplication by \(e^t\), and the shift operator is the identity. For general \(X\), the correction by the quantum metric comes from the intermediate trees over \(c=0\), as the proof of the following theorem shows.

\begin{theorem}\label{thm:gauge-quantum-k}
Let \(G\), \(X\), and \(\eta\) be as above. Then, for every \(a\) in the completion of \(K^0_G(X)_{\mathbb{Q}}[v^{\pm1}]\), we have
\[
\begin{aligned}
D_\tau F_{X,v}\bigl(\mathbb S_\eta^{X,K}(\tau)a\bigr)
&=q^{-\delta_\eta}D_\tau F_{X,v}(a),\\
D_\tau\widehat\kappa_X^{G,K}\bigl(\mathbb S_\eta^{X,K}(\tau)a\bigr)
&=q^{-\delta_\eta}D_\tau\widehat\kappa_X^{G,K}(a).
\end{aligned}
\]
The first identity holds in the completed \(K\)-theory of the target of the evaluation at the root marking, and the second identity uses the correction by the quantum metric of the quotient \cite[(13)]{GoWo-Qu22} at the bulk parameter \(\xi=\widehat\kappa_X^{G,K}(\tau)\). Setting \(v=1\) gives the corresponding identity for \(D_\tau\kappa_X^{G,K}\).
\end{theorem}
\begin{proof}
We first work in a fixed total degree and with labelled insertions, on the moduli space \(W=W_{\eta,D;n}\) of \S\ref{s:big-shift} for the group \(G\).

We begin by comparing the fibres of \(W\) over \(c=0\) and over \(c=1\). The rotation group acts trivially on the parameter line \(B\), and the structure sheaf of a point \(c_0\in B\) has the class \(1-[\mathcal O_B(-c_0)]\) in equivariant \(K\)-theory, which does not depend on \(c_0\). Hence the pull-backs to \(W\) of the two-term resolutions of the structure sheaves of the points \(0\) and \(1\), tensored with \(\mathcal O_W^{\mathrm{vir}}\), have the same class in the Grothendieck group \(K_0(W)\) of equivariant coherent sheaves. These classes are the push-forwards of the virtual structure sheaves of the two fibres, by the compatibility of the obstruction theories in Lemma~\ref{lem:relative-class} and by the functoriality of virtual pull-backs in \(K\)-theory \cite[Proposition~2.11]{Qu-Vi18}. Over \(c=1\), the product description preserves the evaluations and the relative obstruction theory, as in the proof of Proposition~\ref{prop:general-fibre}. Summing the corresponding push-forwards with their weights therefore gives \(D_\tau F_{X,v}(a)\), by the same isomorphism of moduli spaces as in \eqref{eq:big-general-push}.

We compute the structure sheaf of the fibre over \(c=0\) on the stack of projected domains. In contrast with the fundamental class, it is not the sum of the structure sheaves of the boundary branches. Already for two cutting nodes, its class is \([\mathcal O_{D_1}]+[\mathcal O_{D_2}]-[\mathcal O_{D_1\cap D_2}]\), where \(D_1\) and \(D_2\) are the two local branches. In general, by Lemma~\ref{lem:boundary-multiplicity} the local equation on a chart of the stack of projected domains is \(c=u\prod_{e\in\Pi}\varepsilon_e\), where the smoothing parameters \(\varepsilon_e\) are independent coordinates. For a subset \(J\subset\Pi\), let \(D_J\) denote the closed locus defined by \(\varepsilon_e=0\) for all \(e\in J\). The structure sheaf of \(c^{-1}(0)\) has the resolution
\[
0\longrightarrow\mathcal O_{c^{-1}(0)}\longrightarrow\bigoplus_{|J|=1}\mathcal O_{D_J}
\longrightarrow\bigoplus_{|J|=2}\mathcal O_{D_J}\longrightarrow\cdots,
\]
whose differentials are the alternating sums of the restriction maps. Indeed, this complex is obtained from the corresponding complex for the coordinate hyperplanes of an affine space by tensoring with the ring of the remaining coordinates. The latter complex is exact in each multidegree, because the summands in which a given monomial is non-zero are indexed by the faces of the simplex whose vertices are the coordinates which do not divide the monomial. For \(k\geq1\), let \(H_k\) denote the stack of projected domains over \(c=0\) with a choice of \(k\) distinct cuts on the path of Lemma~\ref{lem:boundary-multiplicity}, which the path orders from the section tree towards the affine tree, and let \(h_k\) denote the morphism which forgets the cuts. The morphism \(h_k\) is finite, since the relative singular locus is finite over the base and the path determines the order of the chosen nodes. The charts and the passage to twisted domains are flat, and the order along the path gives compatible signs on the overlaps of the charts, so the complexes above glue, and their terms are the sheaves \((h_k)_*\mathcal O_{H_k}\). It follows that
\[
\bigl[\mathcal O_{c^{-1}(0)}\bigr]=\sum_{k\geq1}(-1)^{k-1}\bigl[(h_k)_*\mathcal O_{H_k}\bigr],
\]
so that a choice of \(k\) cuts contributes with the sign \((-1)^{k-1}\).

We apply to this equality the virtual pull-back of \(W\) relative to the stack of projected domains, which commutes with proper push-forward and with refined pull-back \cite[\S 2]{Qu-Vi18}. Every chosen node is an ordinary node. Normalising at the \(k\) chosen nodes divides the domain into a section tree, \(k-1\) intermediate trees with zero scaling which are mapped to the fibre \(X_\infty\), and an affine tree over \(\infty\). On each intermediate tree the two cut points become two labelled markings, which may lie on different components, and the gauge bundle is trivial on the whole tree by Lemma~\ref{lem:central-tree}, so that, after the choice of a frame, each intermediate tree is a stable map to \(X_\infty\) with two distinguished markings. Conversely, pieces whose evaluations at adjacent markings agree in a common frame can be glued, together with their bundles, and taking the quotient of the framings by \(G\) gives the unframed object, as in Lemma~\ref{lem:gluing-objects}. Under the partial normalisation, the relative tangent complex fits in the triangle \eqref{eq:normalisation-triangle} at each node, and the terms which come from the changes of frame cancel the infinitesimal gauge actions, exactly as in the proof of Proposition~\ref{prop:zero-virtual}. By the compatibility with the maps to the cotangent complexes, the virtual structure sheaf of each gluing space is the derived pull-back along the diagonals of the exterior product of the virtual structure sheaves of its pieces \cite[\S 3]{Le-Qu04}. The directions along \(\mathbb P^1\), which are common to the pieces, have already been removed by fixing the base projection of the domain. By the projection formula, the push-forward from a gluing space is therefore the composition of the correspondences in \(K\)-theory defined by its pieces.

We identify these correspondences. On an intermediate tree the rotation fixes the zero scaling and acts on the target through the action \(\rho_\eta\) on \(X_\infty\), and the bulk insertions are \(\Phi_\eta(\tau)\). After the change of action \(\Phi_\eta^{-1}\), the correspondence of each intermediate tree is therefore \(M_X(\tau)-1\), for the original action on the target. On the affine tree the rotation still multiplies the scaling, and after the same change of action its push-forward is \(D_\tau F_{X,v}\), as in Lemma~\ref{lem:untwist-affine}. The number of distributions of \(n\) labelled bulk markings over the pieces, with \(m_j\) markings on the \(j\)-th piece, is \(n!/\prod_jm_j!\), and dividing by \(n!\) gives the weights \(1/m_j!\) of the exponential series. There is no symmetry factor for the intermediate trees, because their two ends and their positions on the path are fixed.

Finally, the degree of a section of class \(\sigma_\eta^{\min}+\gamma\) in the product description is \(\delta_\eta+\iota(\gamma)\). Summing the contributions of all the non-empty sets of cuts with their signs, we obtain
\[
\begin{aligned}
D_\tau F_{X,v}(a)
&=q^{\delta_\eta}\,D_\tau F_{X,v}\!
 \left(\sum_{j\geq0}(-1)^j\bigl(M_X(\tau)-1\bigr)^j\,
 \Phi_\eta^{-1} B_\eta^{X,K}(\tau)a\right)\\
&=q^{\delta_\eta}\,D_\tau F_{X,v}
 \bigl(\mathbb S_\eta^{X,K}(\tau)a\bigr).
\end{aligned}
\]
Every intermediate tree is stable, so it has positive energy or at least one bulk marking, and the sum is finite below each energy bound and in each degree in the bulk variables. Multiplying by \(q^{-\delta_\eta}\) gives the first identity, and applying \(M_Y(\xi)^{-1}\) gives the second. All the cuts are ordinary nodes, and the twist over \(c=1\) does not change the gerbe at the root marking. Hence the conventions at the root marking agree on the two fibres, also when the quotient has finite stabilisers.
\end{proof}

\begin{remark}\label{rem:k-constant}
If one defines a map by \((\operatorname{MC}_Y^0)^{-1}F_{X,v}(\tau)\) instead, its value can differ from \(\xi\) when \(C_Y\ne0\). Its linearisation nevertheless satisfies the second identity of Theorem~\ref{thm:gauge-quantum-k}, as one sees by applying the inverse of \(M_Y\) at that value to the first identity.
\end{remark}

\subsection{Gauged graphs with two marked points}

For the shift operator of a commuting torus action we need a relation between the quantum products and the linearised quantum Kirwan map in which the rotation character is kept. We derive it from the localised graph potential of \cite[Theorem~5.4]{GoWo-Qu22}. Since we shall apply it to a Seidel space, we state it for a general target. Let \(U\) be a smooth projective polarised \(T\)-variety whose stable and semistable loci agree and are non-empty, suppose that \(T\) acts freely on the semistable locus \(U^{\operatorname{ss}}\), and let \(\bar U=U/\!\!/T\) denote the GIT quotient. We keep the equivariance for any further torus which acts on the polarised variety \(U\) and commutes with \(T\). Such a torus acts on the targets, on the universal maps, and on the obstruction theories in the adiabatic limit theorem, and the same equivariant push-forwards and virtual pull-backs give the theorem with these additional parameters, which are independent of the rotation.

By a \emph{parametrised gauged graph} we mean a gauged map of genus zero from a curve \(C\) to \(U\) together with a map \(f:C\to\mathbb P^1\) of degree one, such that the gauge bundle is pulled back from \(\mathbb{P}^1\) along \(f\). We call \(\mathbb{P}^1\) the \emph{parametrised line} and the component of \(C\) on which \(f\) has degree one the \emph{principal component}. On the principal component the section is required to be Mundet stable, and on the trees attached to it we impose the stability condition of stable maps. In each degree we work in the chamber of large linearisations, which exists by \cite[Corollary~6.2 and Lemma~6.3]{GoSo-Pr17}, and in the conventions of \cite[\S 5.1]{GoWo-Qu22} the parameter \(\rho\) tends to zero. In this chamber a semistable gauged map meets \(U^{\operatorname{ss}}\) on its principal component. We check the hypothesis on the stability of gauged maps in the adiabatic limit theorem. An automorphism of a torus bundle on the parametrised line is constant, so it is determined by its value at any point, and if it preserves the section then it fixes a point of \(U^{\operatorname{ss}}\), hence it is the identity. The stability of the attached bubbles leaves only finitely many automorphisms of the curve. Moreover, beyond the last wall in a given degree, a section which is generically stable is Mundet stable, by the same criterion for large linearisations. Thus the hypothesis holds, also for the Seidel space \(E_\eta(X)\) with the polarisation of \S\ref{s:end-fibres}, and for a finite collection of degrees the chamber can be chosen in common.

Fix a formal bulk class \(\theta\) on \(U\). All the labelled insertions of a parametrised gauged graph are mapped by \(f\) to one of the two poles of the parametrised line, which we call the \emph{marked pole}, and we let \(h\) denote the character of the rotation on the tangent line of the parametrised line at the marked pole. Of the two localised graph potentials of \cite[\S 5.1]{GoWo-Qu22}, which are exchanged by inverting the action, we let \(J_U^T\) denote the one determined by this choice, and we let \(J_{\bar U}\) denote the corresponding potential of the quotient. These are the series \(\tau^T_{U,\pm}\) and \(\tau_{\bar U,\pm}\) of \cite[\S 5.1]{GoWo-Qu22}. They are computed from the extremal fixed loci of the spaces of parametrised gauged graphs, on which the pair consisting of the bundle and the section is trivialisable near the opposite pole, by pushing forward to the fibre over the opposite pole. Each fixed locus enters with its virtual structure sheaf divided by the \(K\)-theoretic Euler class of the moving part of its virtual conormal complex. With this choice the cotangent line at the marked pole has character \(h^{-1}\), as in the toric computation of \cite[Example~5.3]{GoWo-Qu22}. The relation with affine gauged maps is the following. The scaling of a tree which is contracted to the marked pole takes values in the dualising sheaf of the tree tensored with the tangent line of the parametrised line at the pole, and a frame of this tangent line makes it an affine scaling, which the rotation therefore multiplies by \(h\), cf.~\cite[Lemma~9.16]{Wo-Qu15c}. Let \(\widehat\kappa_{\mathrm{ad}}\) denote the rotation-equivariant quantum Kirwan map in the localised adiabatic limit theorem \cite[Theorem~5.4]{GoWo-Qu22}. The theorem gives the factorisation
\[
J_U^T(\theta)=J_{\bar U}\bigl(\widehat\kappa_{\mathrm{ad}}(\theta)\bigr).
\]
We use this factorisation with primary insertions. The incidence condition on two markings which we introduce below is used to compute the derivatives of each of the two graph potentials separately.

For a smooth projective variety \(Z\), let \(P_Z(a,b)\) denote the \emph{three-point correspondence} at a given bulk parameter, with the classes \(a\) and \(b\) inserted at two of the markings and with the push-forward along the evaluation at the third, summed over the curve classes and over the number \(n\) of further labelled bulk markings with the weights \(1/n!\). The \emph{quantum product} of \(Z\) at the bulk parameter \(\theta\) is \cite[\S 2]{GoWo-Qu22}
\[
a\star_\theta^Zb=M_Z(\theta)^{-1}P_Z(a,b).
\]
We use this definition for \(U\), keeping the action of \(T\). The following lemma relates the second derivatives of the localised graph potential to the quantum product, by a computation with stable map bubbles on a parametrised gauged graph.

\begin{lemma}\label{lem:k-graph-two-marks}
For classes \(a\) and \(b\) on \(U\) and for a formal bulk class \(\theta\), we have
\[
(1-h^{-1})D_\theta^2J_U^T(a,b)
=D_\theta J_U^T(a\star_\theta^U b).
\]
The same identity holds for \(J_{\bar U}\) with the quantum product of \(\bar U\).
\end{lemma}
\begin{proof}
We consider the space of parametrised gauged graphs with two distinguished finite markings, before localisation. Let \(e_1\) and \(e_2\) denote the maps which send a parametrised gauged graph to the images under \(f\) of the two markings, and let \(\Delta\) denote the diagonal of \(\mathbb{P}^1\times\mathbb{P}^1\). We insert the pull-back by \((e_1,e_2)\) of the structure sheaf \(\mathcal{O}_\Delta\), with its natural linearisation, and we compute the contribution of the extremal fixed loci in two ways. On an extremal fixed locus both markings are mapped to the marked pole, and the derived restriction of \(\mathcal{O}_\Delta\) to this point is \(1-h^{-1}\), the \(K\)-theoretic Euler class of the cotangent line at the marked pole. Hence the contribution with this insertion is the left-hand side.

On the other hand, we compute the pull-back of \(\mathcal{O}_\Delta\) on the stack of prestable projected domains, before applying the virtual pull-back for the gauged map. The principal component is mapped isomorphically to the parametrised line, so distinct points of the principal component, and in particular the points at which the trees are attached, have distinct images. Hence the two markings have the same image precisely when they lie on the same tree attached to the principal component. Starting from the principal component, we follow the common part of the paths towards the two markings, up to the first component on which the two paths separate, where a marking which lies on that component counts as a direction of its own. The nodes on this common path are linearly ordered by their distance from the principal component. In terms of the smoothing parameters \(\varepsilon_e\) of the nodes, the equation of the locus \(e_1=e_2\) is an invertible function times the product of the parameters \(\varepsilon_e\) of the nodes \(e\) on the common path. Indeed, when we cross a node \(e\) towards the principal component, the difference of the two points in a coordinate on the nearer component is, up to an invertible function, the product of \(\varepsilon_e\) and of their difference in a coordinate on the further component, and on the last component of the common path the difference is invertible because the two directions are distinct. The smoothing parameters of the nodes are independent coordinates on the stack of prestable domains of gauged graphs. In particular, the computation does not require forgetting the other markings at the pole.

As in the proof of Theorem~\ref{thm:gauge-quantum-k}, the structure sheaf of this divisor is resolved by the structure sheaves of the intersections of the coordinate divisors. The term in which \(r\geq1\) cuts are chosen has the sign \((-1)^{r-1}\), and the cuts are ordered along the path. Cutting at the \(r\) chosen nodes leaves a parametrised gauged graph with one new marking, \(r-1\) trees with two distinguished markings, and one tree which carries the two original markings and the attaching point. The remaining markings are distributed amongst these pieces. Since the gauge bundle is pulled back from the parametrised line, its restriction to a tree attached to the principal component is the trivial bundle whose fibre is the fibre at the attaching point. A frame of this fibre identifies the tree with a stable map to \(U\), and the changes of the frame give precisely the \(T\)-equivariant correspondence defined by its evaluations. In particular, a cocharacter which acts on this fibre at a fixed locus acts also on the classes carried by the trees.

We apply the virtual pull-back to the resolution. In a frame, the normalisation triangle at each chosen node has the term \(T_U\) at the node, with the difference of the differentials of the two evaluations, and it identifies the virtual structure sheaf of the space of glued maps with the derived pull-back along the diagonal of the virtual structure sheaves of the pieces. Equivariant virtual pull-backs commute with proper push-forwards and with pull-backs along regular embeddings \cite[Propositions~8 and~11]{Le-Qu04}, \cite[\S 2]{Qu-Vi18}. Therefore the \(r-1\) intermediate trees contribute the \((r-1)\)-st power of \(M_U(\theta)-1\), where the identity is subtracted because a curve of degree zero with two markings and no other marking is unstable, and the last tree contributes the three-point correspondence \(P_U(a,b)\). The sum of the contributions of the intermediate trees with their signs is \(M_U(\theta)^{-1}\), so the insertion at the new marking of the remaining graph is \(M_U(\theta)^{-1}P_U(a,b)=a\star_\theta^Ub\). The factorials count the distributions of the labelled bulk markings amongst the ordered pieces, and only finitely many terms occur below a given energy and modulo a given power of the ideal of the bulk variables.

Finally we apply virtual localisation and keep the extremal fixed loci. Attaching trees over the marked pole, or cutting them, preserves the gauged graph and its behaviour near the opposite pole. Hence the preimage of the extremal fixed locus in each gluing space consists precisely of the extremal gauged graphs with their trees over the marked pole. By the localisation formula, the push-forward from the fixed loci, with the Euler classes of the moving parts, is compatible with the proper push-forward along the gluing morphisms, and these Euler classes are already included in the restriction of the equivariant correspondence of stable maps to the fibre of the gauge bundle. We obtain the right-hand side. For \(J_{\bar U}\) the same proof applies with the trivial gauge group.
\end{proof}

It follows that the linearisation of the rotation-equivariant quantum Kirwan map is compatible with the quantum products up to a term which involves its second derivative.

\begin{proposition}\label{prop:k-rotating-connection}
Let \(\xi=\widehat\kappa_U^{T,K}(\theta)\), where \(\widehat\kappa_U^{T,K}\) is defined by means of \(\operatorname{MC}^{\mathrm{st}}_{\bar U}\) as above, with the rotation character \(h\). Then, for all classes \(a\) and \(b\) on \(U\), we have
\[
\begin{aligned}
 D_\theta\widehat\kappa_U^{T,K}(a\star_\theta^U b)
 &=D_\theta\widehat\kappa_U^{T,K}(a)\star_\xi^{\bar U} D_\theta\widehat\kappa_U^{T,K}(b)\\
 &\quad +(1-h^{-1})D_\theta^2\widehat\kappa_U^{T,K}(a,b).
\end{aligned}
\]
\end{proposition}
\begin{proof}
We first prove the identity for \(\widehat\kappa_{\mathrm{ad}}\). We differentiate the factorisation \(J_U^T(\theta)=J_{\bar U}(\widehat\kappa_{\mathrm{ad}}(\theta))\) twice, in the directions \(a\) and \(b\), we multiply by \(1-h^{-1}\), and we apply Lemma~\ref{lem:k-graph-two-marks} to both sides. Comparing with the first derivative of the factorisation in the direction \(a\star_\theta^Ub\), we obtain the stated identity for \(\widehat\kappa_{\mathrm{ad}}\) after the application of the operator \(D_{\widehat\kappa_{\mathrm{ad}}(\theta)}J_{\bar U}\). To cancel this operator, we observe that, modulo terms of positive Novikov degree and modulo the ideal of the bulk variables, \((1-h^{-1})D_{\widehat\kappa_{\mathrm{ad}}(\theta)}J_{\bar U}\) is the identity, because for a parametrised graph of degree zero with one marking the marking lies over the marked pole and the only moving direction is the tangent line at the marking. Hence \(D_{\widehat\kappa_{\mathrm{ad}}(\theta)}J_{\bar U}\) is invertible over the localised coefficient ring. In each degree, the coefficients of the resulting identity are Laurent polynomials in \(h\), since the affine correspondences and the correspondences of stable maps are proper, and since the rotation of the affine scaling acts trivially on the quotient at the root marking. Laurent polynomials in \(h\) with coefficients in the \(K\)-theory of \(\bar U\), equivariant for any further torus which acts on the target, inject into Laurent series in \(h^{-1}\). Therefore the identity for \(\widehat\kappa_{\mathrm{ad}}\) holds before localisation.

Next we compute \(D_\theta\widehat\kappa_{\mathrm{ad}}\) on the unit. Let \(\mathfrak{p}\) denote the marked pole. On the same space of parametrised gauged graphs we add a marking which carries the unit, and we insert at this marking the pull-back by \(f\) of the structure sheaf \(\mathcal{O}_{\mathfrak{p}}\) of the marked pole. The universal curve has degree one over the parametrised line, and the line bundle \(f^*\mathcal O(-\mathfrak{p})\) has degree \(-1\) on the principal component and is trivial on the attached trees, so both its cohomology groups vanish. By the exact sequence of the divisor \(\mathfrak{p}\) and by \(R\pi_*\mathcal O=\mathcal O\), forgetting this marking contributes the unit. In the localised sum only the fixed loci on which the marking lies over \(\mathfrak{p}\) contribute, and there the restriction of \([\mathcal O_{\mathfrak{p}}]\) is \(1-h^{-1}\). Forgetting a marking which carries the unit preserves the virtual structure sheaf, by the argument with the contraction and base change used above. Consequently
\[
(1-h^{-1})D_\theta J_U^T(1)=J_U^T(\theta),
\]
and the same holds for \(J_{\bar U}\). Differentiating the factorisation in the direction of the unit and cancelling \(D_{\widehat\kappa_{\mathrm{ad}}(\theta)}J_{\bar U}\) as before, we obtain \(D_\theta\widehat\kappa_{\mathrm{ad}}(1)=1\).

Finally we identify \(\widehat\kappa_{\mathrm{ad}}\) with the map of the statement. By \cite[Definition~3.3 and (13)]{GoWo-Qu22}, we have
\[
M_{\bar U}\bigl(\widehat\kappa_{\mathrm{ad}}(\theta)\bigr)\circ D_\theta\widehat\kappa_{\mathrm{ad}}=D_\theta F_{U,h},
\]
and this identity does not depend on the additive constant in the primitive of the quantum metric. Forgetting a marking which carries the unit gives \(D_\theta F_{U,h}(1)=1+F_{U,h}(\theta)\), where the additional unit is the contribution of the affine gauged map of degree zero with a single finite marking. In the same way we have \(M_{\bar U}(b)1=1+\operatorname{MC}^{\mathrm{st}}_{\bar U}(b)\), including the stable terms without bulk markings. For affine gauged maps, the morphism which forgets a finite marking is the universal curve followed by the stabilising contractions of \cite[Example~4.2(d) and Proposition~5.30]{Wo-Qu15b}. The pull-back of the bundle and of the map through such a contraction \(g\) preserves the relative obstruction theory, by the projection formula and by \(Rg_*\mathcal O=\mathcal O\) for the contraction of trees of rational curves, and the flat pull-back along the universal curve then gives the forgetful identity for the virtual structure sheaves. Applying the displayed identity to the unit and using \(D_\theta\widehat\kappa_{\mathrm{ad}}(1)=1\), we obtain \(\operatorname{MC}^{\mathrm{st}}_{\bar U}(\widehat\kappa_{\mathrm{ad}}(\theta))=F_{U,h}(\theta)\). By the uniqueness of the formal inverse, \(\widehat\kappa_{\mathrm{ad}}\) is the map \(\widehat\kappa_U^{T,K}\) of the statement.
\end{proof}

We shall apply Proposition~\ref{prop:k-rotating-connection} in a form in which the inverse of the quantum metric at the root marking has not yet been applied. The second derivative of \(\operatorname{MC}^{\mathrm{st}}_{\bar U}\) at \(\xi\) is \(P_{\bar U}\), since the marking which carries the unit can be forgotten when three distinguished markings remain. Applying the chain rule to \(F_{U,h}=\operatorname{MC}^{\mathrm{st}}_{\bar U}\circ\widehat\kappa_U^{T,K}\) and using \(P_{\bar U}(b,b')=M_{\bar U}(\xi)(b\star_\xi^{\bar U}b')\), we obtain
\begin{equation}\label{eq:k-affine-three}
\begin{aligned}
 D_\theta F_{U,h}(a\star_\theta^U b)
 &= h^{-1}P_{\bar U}\bigl(D_\theta\widehat\kappa_U^{T,K}(a),D_\theta\widehat\kappa_U^{T,K}(b)\bigr)\\
 &\quad +(1-h^{-1})D_\theta^2 F_{U,h}(a,b).
\end{aligned}
\end{equation}

\subsection{The shift operator of the quotient}

We return to the commuting actions of \(T\) and \(T'\) of \S\ref{s:end-fibres}, with a cocharacter \(\eta\) of \(T'\), and we use the notation \(E=E_\eta(X)\) and \(\mathcal{Y}=E_{\bar\eta}(Y)\) for the two Seidel spaces. In this subsection we assume that \(T\) acts freely on \(X^{\operatorname{ss}}\), so that \(Y=X/\!/T\) is a smooth projective variety, and we keep the equivariant parameters of \(T'\). The shift operator \(\mathbb S^{X,K}_\eta\) of \(X\) is defined as in Definition~\ref{def:k-shift}, for the torus \(T\times T'\). On \(Y\) we use the minimal section class as the reference class, and we define the shift operator \(\mathbb S^{Y,K}_{\bar\eta}\) in the same way as on \(X\), that is, by the count of sections with two distinguished markings, the change of the action on the fibre, and the inverse of the quantum metric. A bulk insertion on \(Y\) is lifted to \(\mathcal{Y}\) by the associated bundle construction of \S\ref{ss:residual-correspondences} in equivariant \(K\)-theory. For classes which depend on the rotation character or on the Novikov variable, the lift is extended coefficient by coefficient, keeping these variables fixed. Recall the class \(\Delta_\eta\) of \eqref{eq:residual-reference}.

In cohomology we obtained the relation for a commuting torus action by comparing the fibres of \(W\) over \(c=0\) and over \(c=\infty\). The first half of this comparison is also available in \(K\)-theory. Indeed, the rotation group acts trivially on the parameter line \(B\), the structure sheaves of the points \(0\) and \(\infty\) of \(B\) have the same class in equivariant \(K\)-theory, and the ordered cuts over \(c=0\) compute the affine correspondence composed with the shift operator of \(X\), by the proof of Theorem~\ref{thm:gauge-quantum-k} with the action on the fibre over \(\infty\) treated as in Proposition~\ref{prop:residual-composition}. We do not analyse the structure sheaf of the fibre over \(c=\infty\). To identify the corresponding shift operator of \(Y\), we instead use Proposition~\ref{prop:k-rotating-connection} in base degree one.

\begin{theorem}\label{thm:k-residual}
Suppose that \(T\) acts freely on \(X^{\operatorname{ss}}\). Let \(\tau\) be a formal bulk parameter with coefficients in \(K^0_{T\times T'}(X)_{\mathbb Q}\), and let \(\xi=\widehat\kappa_X^{T,K}(\tau)\). Then, for every \(a\) in the completion of \(K^0_{T\times T'}(X)_{\mathbb Q}[v^{\pm1}]\), we have
\begin{equation}\label{eq:k-residual}
D_\tau\widehat\kappa_X^{T,K}\bigl(\mathbb S^{X,K}_\eta(\tau)a\bigr)
=q^{\Delta_\eta}\,
\mathbb S^{Y,K}_{\bar\eta}(\xi)\bigl(D_\tau\widehat\kappa_X^{T,K}(a)\bigr).
\end{equation}
The equality holds in the completion of \(K^0_{T'}(Y)_{\mathbb Q}[v^{\pm1}]\) with respect to the Novikov variable and the bulk variables.
\end{theorem}
\begin{proof}
We apply Proposition~\ref{prop:k-rotating-connection} to the Seidel space \(E\) and its GIT quotient \(\mathcal{Y}\), keeping the equivariance for \(T'\) and for the rotation of the base of the Seidel spaces. During the proof we let \(h\) denote the character by which the rotation group multiplies the affine scaling, and we let \(s\) denote the character of an independent copy of \(\mathbb{C}^\times\) which rotates the coordinate \(w\) on the base. Let \(i_w:X_w\hookrightarrow E\) and \(j_w:Y_w\hookrightarrow\mathcal{Y}\) denote the inclusions of the fibres over \(w\in\{0,\infty\}\). Let \(\theta\) denote the lift of \(\tau\) to \(E\), and let \(\Xi=\widehat\kappa_E^{T,K}(\theta)\). For a series indexed by curve classes, the superscript \([k]\) denotes the sum of its terms of degree \(k\) over \(\mathbb P^1_w\), where we keep the full curve class as the exponent of the Novikov variable. Only non-negative base degrees occur.

We first describe the terms of base degree zero. A connected curve of base degree zero is mapped to a single fibre, and a frame of \(V\) over the corresponding point of the base identifies the moduli spaces of affine gauged maps and of stable maps to this fibre with those of \(X\). In the deformation complex, the summand in the direction of the base is the tangent line of the base, since \(R\pi_*\mathcal O_C=\mathcal O\) for a family of connected nodal curves of genus zero. Two frames differ by the action of \(\eta\), which is compatible with the evaluations and with the obstruction theories in the direction of the fibres. Consequently the affine series and the Maurer-Cartan series of \(E\) and of \(\mathcal{Y}\) in base degree zero are obtained from the series of the fibres by the associated bundle construction, and inverting the Maurer-Cartan series we find that \(\Xi^{[0]}\) is the lift of \(\widehat\kappa_X^{T,K}(\tau)\), with the character \(h\) retained. For \(w\in\{0,\infty\}\), let \(\tau_w=i_w^*\theta\), and let \(\widehat\kappa_{X_w}^{T,K}\) denote the quantum Kirwan map of the fibre \(X_w\) with its induced action.

Let \(\alpha=(i_0)_*a\), and let \(D\) denote the pull-back to \(E\), or to \(\mathcal{Y}\), of the class \([\mathcal O_{\infty}]\) of the structure sheaf of the point \(\infty\in\mathbb P^1_w\). Since the conormal line of this point has character \(s\), the self-intersection formula gives \(i_0^*D=0\) and \(i_\infty^*D=1-s\), and the same restrictions hold on \(\mathcal{Y}\). By the description of the terms of base degree zero and by the projection formula, we have
\[
\bigl(D_\theta\widehat\kappa_E^{T,K}(\alpha)\bigr)^{[0]}=(j_0)_*D_{\tau_0}\widehat\kappa_{X_0}^{T,K}(a),
\qquad
\bigl(D_\theta\widehat\kappa_E^{T,K}(D)\bigr)^{[0]}=D,
\]
where for the second equality we use the fact that \(D_{\tau_w}\widehat\kappa_{X_w}^{T,K}(1)=1\) on each fibre, which was shown in the proof of Proposition~\ref{prop:k-rotating-connection}.

We compute the effect of forgetting a marking which carries \(D\) on a curve of base degree one. Let \(f:C\to\mathbb P^1_w\) be a map of degree one from a nodal curve of genus zero. The line bundle \(f^*\mathcal O(-\infty)\) has degree \(-1\) on the component which is mapped isomorphically to the base, and it is trivial on each tree attached to this component. A global section vanishes on that component, and hence on all the attached trees, and since the Euler characteristic is zero the first cohomology group vanishes as well. By cohomology and base change for the universal curve \(\pi\), we obtain \(R\pi_* f^*\mathcal O(-\infty)=0\), and the exact sequence of the divisor gives \(R\pi_* f^*\mathcal O_\infty=\mathcal{O}\), also equivariantly. Thus forgetting a marking which carries \(D\) contributes the unit in base degree one. For stable maps this uses \cite[Proposition~8]{Le-Qu04}. For affine gauged maps a distinguished finite marking remains after the marking which carries \(D\) has been forgotten, so the forgetful argument in the proof of Proposition~\ref{prop:k-rotating-connection} applies.

Let \(B_X\) and \(B_Y\) denote the section correspondences of \(E\) and of \(\mathcal{Y}\) in base degree one, with the bulk insertions \(\theta\) and \(\Xi^{[0]}\) respectively, where we keep the total degree and the action over \(\infty\), and where we neither subtract the reference classes nor apply the inverse of the quantum metric. Let \(M_{X_\infty}\) and \(M_{Y_\infty}\) denote the quantum metrics of the fibres over \(\infty\) at the restrictions of these bulk classes, and let
\[
A_\infty=M_{Y_\infty}\circ D_{\tau_\infty}\widehat\kappa_{X_\infty}^{T,K},
\qquad
b=D_{\tau_0}\widehat\kappa_{X_0}^{T,K}(a),
\qquad
R=j_\infty^*\bigl(D_\theta\widehat\kappa_E^{T,K}(\alpha)\bigr)^{[1]}.
\]
We apply \eqref{eq:k-affine-three} to the classes \(\alpha\) and \(D\) on \(E\), and we restrict its part of base degree one to \(Y_\infty\). We claim that the three terms of \eqref{eq:k-affine-three}, without their scalar coefficients, are
\[
\begin{aligned}
 j_\infty^*\bigl(D_\theta F_{E,h}(\alpha\star_\theta^E D)\bigr)^{[1]}
     &= A_\infty M_{X_\infty}^{-1}B_X(a),\\
 j_\infty^* P_{\mathcal{Y}}\bigl(D_\theta\widehat\kappa_E^{T,K}(\alpha),D_\theta\widehat\kappa_E^{T,K}(D)\bigr)^{[1]}
     &= B_Y(b)+(1-s)M_{Y_\infty}R,\\
 j_\infty^*\bigl(D_\theta^2F_{E,h}(\alpha,D)\bigr)^{[1]}
     &= B_Y(b)+M_{Y_\infty}R,
\end{aligned}
\]
where \(P_{\mathcal{Y}}\) is the three-point correspondence of \(\mathcal{Y}\) at \(\Xi\).

For the first equality, the part of base degree zero of \(\alpha\star_\theta^E D\) vanishes, because \(\alpha\) and \(D\) have disjoint supports. On a curve of base degree one the marking which carries \(D\) can be forgotten, and the other two markings impose the incidence conditions over \(0\) and over \(\infty\), the latter after restriction along \(i_\infty\). Hence the three-point correspondence gives \(B_X(a)\), and only the parts of base degree zero of the inverse quantum metric and of the affine derivative act on this term.

For the second equality, if the curve in \(\mathcal{Y}\) has base degree one, then all its insertions have base degree zero, and they give the count of sections \(B_Y(b)\) by the same forgetful computation. Otherwise the curve lies in a fibre, which after the restriction is the fibre over \(\infty\). If the positive base degree belongs to \(D_\theta\widehat\kappa_E^{T,K}(D)\) or to a bulk insertion, then the curve carries the insertion \((j_0)_*b\), whose restriction to the fibre over \(\infty\) vanishes. If it belongs to \(D_\theta\widehat\kappa_E^{T,K}(\alpha)\), then the other insertion is \((1-s)\cdot1\). Since a three-point correspondence with the unit inserted is the quantum metric, we obtain \((1-s)M_{Y_\infty}R\).

For the third equality, forgetting the marking of the affine gauged map which carries \(D\) gives \(j_\infty^*(D_\theta F_{E,h}(\alpha))^{[1]}\), and we use \(D_\theta F_{E,h}=M_{\mathcal{Y}}(\Xi)\circ D_\theta\widehat\kappa_E^{T,K}\). The part of base degree zero of the quantum metric gives \(M_{Y_\infty}R\). Its part of base degree one, applied to \((j_0)_*b\), counts sections with the two prescribed evaluations, and gives \(B_Y(b)\). As before, a bulk insertion of positive base degree on a curve in a fibre gives zero, because the supports are disjoint.

Substituting the three equalities in \eqref{eq:k-affine-three}, we obtain
\[
 A_\infty M_{X_\infty}^{-1}B_X(a)-B_Y(b)
 =(1-s/h)\,M_{Y_\infty}R.
\]
In each degree this is an identity in equivariant \(K\)-theory before localisation, so we may restrict it to the diagonal torus \(h=s=v\), on which the right-hand side vanishes. We then apply \(M_{Y_\infty}^{-1}\), and we undo the change of the action on the fibre by \(\Phi_{\bar\eta}^{-1}\). By the naturality of the affine push-forward, we have \(\Phi_{\bar\eta}^{-1}\circ D_{\tau_\infty}\widehat\kappa_{X_\infty}^{T,K}=D_\tau\widehat\kappa_X^{T,K}\circ\Phi_\eta^{-1}\), exactly as in the proof of Proposition~\ref{prop:residual-composition}. This identifies the two shift operators, with their quantum metrics, in each total degree. Finally, by \eqref{eq:residual-reference}, the weight of a total degree with respect to the reference class of \(X\) is \(q^{\Delta_\eta}\) times its weight with respect to the reference class of \(Y\). This proves \eqref{eq:k-residual}.
\end{proof}

At \(v=1\), let \(s_\eta^{X,K}(\tau)=\mathbb S_\eta^{X,K}(\tau)(1_X)|_{v=1}\) denote the Seidel element of \(\eta\) in quantum \(K\)-theory, and define \(s_{\bar\eta}^{Y,K}\) in the same way. Since \(D_\tau\kappa_X^{T,K}(1_X)=1_Y\) by the proof of Proposition~\ref{prop:k-rotating-connection}, \eqref{eq:k-residual} gives
\[
D_\tau\kappa_X^{T,K}\bigl(s_\eta^{X,K}(\tau)\bigr)=q^{\Delta_\eta}s_{\bar\eta}^{Y,K}\bigl(\kappa_X^{T,K}(\tau)\bigr).
\]
The bulk parameter on the quotient in \eqref{eq:k-residual} can have terms of positive Novikov valuation even at \(\tau=0\). For the coordinate rotation of Example~\ref{ex:residual-reference}, the factor is again \(1\) for the cocharacter \(\xi\) and \(q^{\iota(\ell_X)-\jmath_*\ell_Y}\) for \(-\xi\).

\section{Quantum \texorpdfstring{\(K\)}{K}-theory of smooth toric quotients}\label{s:toric-quantum-k}

We prove the analogues in quantum \(K\)-theory of the results of \S\ref{s:toric-shifts}. We compute the shift operator of a representation for the gauge cocharacters with non-negative pairings with the weights, we recover from these shift operators the quantum \(K\)-theoretic Stanley-Reisner relations of \cite[Proposition~4.1]{GoWo-Qu22}, and we prove the relation between the shift operators of the representation and of the quotient for the seminegative cocharacters of the torus of the coordinates.

Let \(T\) be a torus, and let \(\mathbb{V}=\bigoplus_{j=1}^m\mathbb C_{\mu_j}\) be a representation of \(T\) whose weights lie in an open half-space. Since the inequalities which define this condition are strict and rational, there is a cocharacter \(b_0\) of \(T\) such that \(\langle\mu_j,b_0\rangle>0\) for all \(j\). We choose a character \(\theta\) of \(T\) for which the stable and the semistable loci agree and are non-empty, such that \(T\) acts freely on \(\mathbb{V}^{\operatorname{ss}}\) and the quotient \(Y=\mathbb{V}^{\operatorname{ss}}/T\) is projective. These assumptions hold for the Cox presentation of a smooth projective toric variety of positive dimension. We work with rational coefficients. Let \(R(T)_{\mathbb Q}=\mathbb Q[\operatorname{Hom}(T,\mathbb C^\times)]\) denote the \emph{representation ring} of \(T\), let \(U_j=e^{\mu_j}\in R(T)_{\mathbb Q}\) denote the class of \(\mathbb C_{\mu_j}\), and let
\[
A_j=1-U_j^{-1}.
\]
By homotopy invariance, we have \(K_T^0(\mathbb{V})_{\mathbb Q}=R(T)_{\mathbb Q}\). Since every map from a proper rational curve to \(\mathbb{V}\) is constant, at zero bulk parameter the quantum product of \(\mathbb{V}\) is the tensor product and its quantum metric is the identity. We keep the rotation character \(v\) of \S\ref{s:quantum-k}, and as in \S\ref{s:toric-shifts} we identify the cocharacters of \(T\) with the classes in \(H_2^T(\mathbb{V};\mathbb{Z})\). The quantum Kirwan map \(\widehat\kappa_{\mathbb{V}}^{T,K}\) and the shift operators \(\mathbb S_d^{\mathbb{V},K}\) are defined as in \S\ref{s:quantum-k}, with \(\mathbb{V}\) in place of \(X\). The push-forwards in these definitions are proper, by Proposition~\ref{prop:toric-seidel-properness} and by the description of the sections in \S\ref{ss:toric-lift-comparison}.

\subsection{The shift operator of a representation}

For a cocharacter \(d\) of \(T\), let \(a_j=\langle\mu_j,d\rangle\), and let
\[
\Pi_d^+(v)=\prod_{a_j>0}\prod_{i=0}^{a_j-1}\bigl(1-v^iU_j^{-1}\bigr),
\qquad
\Pi_d^-(v)=\prod_{a_j<0}\prod_{i=0}^{-a_j-1}\bigl(1-v^iU_j^{-1}\bigr),
\]
where an empty product is one. These are elements of \(R(T)_{\mathbb Q}[v]\), and at \(v=1\) they specialise to \(\prod_{a_j>0}A_j^{a_j}\) and \(\prod_{a_j<0}A_j^{-a_j}\). Recall the isomorphism \(\Phi_d\) of \S\ref{s:quantum-k}. Its inverse fixes \(v\) and the Novikov variable, and it sends \(e^\chi\) to \(v^{-\langle\chi,d\rangle}e^\chi\). In the following proposition the pairings \(a_j\) are non-negative, and we keep the rotation of the domain. Its specialisation at \(v=1\) will give the toric relations.

\begin{proposition}\label{prop:toric-k-rotating-shift}
Let \(d\) be a cocharacter of \(T\) such that \(\langle\mu_j,d\rangle\geq0\) for all \(j\). Then, for every \(a\in R(T)_{\mathbb Q}[v^{\pm1}]\), we have
\[
\mathbb S_d^{\mathbb{V},K}(0)a=\Pi_d^+(v)\,\Phi_d^{-1}(a),
\qquad
D_0\widehat\kappa_{\mathbb{V}}^{T,K}\bigl(\Pi_d^+(v)\,\Phi_d^{-1}(a)\bigr)
=q^d D_0\widehat\kappa_{\mathbb{V}}^{T,K}(a).
\]
Both identities extend to the Novikov completion, coefficient by coefficient.
\end{proposition}
\begin{proof}
We begin with the first identity. The Seidel space \(E_d(\mathbb{V})\) is the total space of \(\bigoplus_j\mathcal O_{\mathbb P^1}(-a_j)\otimes\mathbb C_{\mu_j}\), and its sections are the constant sections with values in the fixed subspace \(\mathbb{V}^d=\bigoplus_{a_j=0}\mathbb C_{\mu_j}\). There are no non-constant bubbles in the fibres, and a contracted tree which carries at most one of the two markings is not stable. Hence the space of stable sections with two markings is \(\mathbb{V}^d\), and the evaluation at \(\infty\) is the closed immersion of \(\mathbb{V}^d\) in the fibre \(\mathbb{V}_\infty\). There is a single section class, and its gauged degree is \(-d\) by Lemma~\ref{lem:seidel-degree}.

A coordinate with \(a_j>0\) contributes the obstruction space \(H^1(\mathbb P^1,\mathcal O_{\mathbb P^1}(-a_j))\otimes\mathbb C_{\mu_j}\). In the trivialisation at \(0\), the \v{C}ech cocycles \(w^{-i}\), for \(1\leq i<a_j\), have the characters \(U_jv^i\), and the virtual structure sheaf contributes the product of the factors \(1-U_j^{-1}v^{-i}\). The push-forward along the closed immersion contributes the factor \(1-U_j^{-1}v^{-a_j}\) of the normal line at \(\infty\), whose character is \(U_jv^{a_j}\). Thus, before the change of the action on the fibre, the contribution of the \(j\)-th coordinate is \(\prod_{i=1}^{a_j}(1-U_j^{-1}v^{-i})\), and applying \(\Phi_d^{-1}\) gives the factors of \(\Pi_d^+(v)\) with the exponents \(0,\ldots,a_j-1\). The insertion at \(0\) undergoes the same change of action, which proves the first identity.

We prove the second identity on the moduli spaces of affine gauged maps with one finite marking, by a rotation-equivariant version of the jet computation of \cite[Proposition~4.1]{GoWo-Qu22}. Consider the space \(A_{1,D}(\mathbb{V})\) of the stable affine gauged maps of degree \(D\) with one finite marking \(x_1\). The scaling is finite at \(x_1\), by condition~\ref{it:scaled-markings} of Definition~\ref{def:scaled-curve}. Moreover, the domain has no components with zero scaling, because a tree of such components is mapped to a point of \(\mathbb{V}\), it is attached at a single node, and it carries at most one marking, so it is not stable. Hence \(x_1\) lies on a transition component, and the scaling trivialises the cotangent line at \(x_1\). As an equivariant line bundle, this cotangent line has the character \(v^{-1}\), because the rotation by \(r\) multiplies the scaling, and hence the frame which it defines, by \(r\).

Let \(\pi:C\to A_{1,D}(\mathbb{V})\) be the universal curve, let \(P\) be the universal bundle on \(C\), and let \(\mathcal{L}_j=P(\mathbb C_{\mu_j})\), so that the \(j\)-th coordinate of the universal gauged map is a section of \(\mathcal{L}_j\). Its jet along the divisor \(a_jx_1\) is a section of the vector bundle \(\pi_*(\mathcal{L}_j|_{a_jx_1})\), which has a filtration with the successive quotients \(x_1^*\mathcal{L}_j\otimes(x_1^*\omega_\pi)^{\otimes i}\) for \(0\leq i<a_j\). Consequently the \(K\)-theoretic Euler class of the sum of these jet bundles, that is, the alternating sum of the exterior powers of its dual, is the pull-back of \(\Pi_d^+(v)\) by the evaluation at \(x_1\).

On the common zero locus of the jets, the \(j\)-th coordinate is divisible by the canonical section of \(\mathcal O_C(a_jx_1)\). After division, the coordinates are sections of the line bundles associated with the bundle \(P'=P\otimes(\mathcal O_C(-x_1)^\times\times_dT)\), in the notation of Definition~\ref{def:tensor}. This operation lowers the degree by \(d\). Away from \(x_1\), the trivialisation of \(\mathcal O_C(-x_1)\) identifies the two gauged maps, together with their evaluations at the root marking. The transition component which carries \(x_1\) has a finite marking and a pole, and an automorphism of the bundle which fixes the section is trivial, because the value of the section at the pole is stable and has trivial stabiliser. Hence stability is preserved in both directions. Multiplying by the same canonical sections gives the inverse construction in families, and we obtain an isomorphism between the zero locus of the jets and \(A_{1,D-d}(\mathbb{V})\).

This isomorphism is compatible with the virtual structure sheaves. Over the stack of scaled curves with one finite marking and a principal \(T\)-bundle, twisting at the marking identifies the base stacks before and after the change of the degree. The relative deformation complexes of the sections are the derived push-forwards of \(\bigoplus_j\mathcal{L}_j\) and of \(\bigoplus_j\mathcal{L}_j(-a_jx_1)\), and by the exact sequences of the divisors \(a_jx_1\) their quotient is the sum of the jet bundles, placed in degree zero. The map to this quotient is the restriction of the universal sections to the divisors \(a_jx_1\), so it is the differential of the section defined by the jets. By the compatibility of the obstruction theories, the virtual structure sheaf of the zero locus is the virtual pull-back of the virtual structure sheaf of \(A_{1,D}(\mathbb{V})\) along the zero section of the sum of the jet bundles, and its push-forward to \(A_{1,D}(\mathbb{V})\) is the product of the virtual structure sheaf of \(A_{1,D}(\mathbb{V})\) and of the Euler class of the sum of the jet bundles \cite[Proposition~2.11]{Qu-Vi18}.

For a character \(\chi\) of \(T\), the fibres at \(x_1\) of the associated line bundles satisfy \(P'(\mathbb C_\chi)|_{x_1}=P(\mathbb C_\chi)|_{x_1}\otimes(x_1^*\omega_\pi)^{\otimes\langle\chi,d\rangle}\), by Lemma~\ref{lem:tensor}, so the insertion of a class \(a\) at \(x_1\) for the bundle \(P'\) is the insertion of \(\Phi_d^{-1}(a)\) for the bundle \(P\). Pushing the identity of the previous paragraph forward along the evaluation at the root marking, and summing over \(D\) with the weights \(q^D\), we obtain
\[
D_0F_{\mathbb{V},v}\bigl(\Pi_d^+(v)\,\Phi_d^{-1}(a)\bigr)=q^dD_0F_{\mathbb{V},v}(a),
\]
where the factor \(q^d\) comes from the change of the index of summation. Applying the inverse of the quantum metric of \(Y\) at \(\widehat\kappa_{\mathbb{V}}^{T,K}(0)\), as in \S\ref{s:quantum-k}, gives the second identity.
\end{proof}

The computation with one finite marking also applies when the quotient \(Y\) is only semiprojective, for every cocharacter of \(T\) with non-negative pairings with the weights. In this case we use the same series of virtual structure sheaves and the convention \(\operatorname{MC}^{\mathrm{st}}\) of \S\ref{s:quantum-k} for the Maurer-Cartan map. The push-forward at the root marking in the affine series is proper by Proposition~\ref{prop:toric-seidel-properness}, applied to the trivial cocharacter and restricted to a fibre of the Seidel space. For the series of stable maps to \(Y\), recall that \(Y\) is projective over \(\operatorname{Spec}\mathbb C[\mathbb{V}]^T\). The moduli space of stable maps of a fixed degree is proper over this affine variety, because a connected proper curve is mapped to one of its points, and the evaluation at the outgoing marking is proper by the argument with the graph in the proof of Proposition~\ref{prop:toric-seidel-properness}. With these push-forwards, the jet computation and the inverse of the quantum metric give the two identities of Proposition~\ref{prop:toric-k-rotating-shift}. In the remainder of this section \(Y=\mathbb{V}^{\operatorname{ss}}/T\) is the Cox presentation of a smooth projective toric variety, as in \S\ref{ss:toric-gauge-relations}.

\subsection{The toric relations}

Let \(\xi_0=\kappa_{\mathbb{V}}^{T,K}(0)\) denote the bulk parameter of the quotient at the origin, with the rotation character specialised to \(v=1\). For a cocharacter \(d\) of \(T\), the difference \(\Pi_d^+(1)-q^d\,\Pi_d^-(1)\) is the \emph{quantum \(K\)-theoretic Stanley-Reisner relation} of degree \(d\) of \cite[Proposition~4.1]{GoWo-Qu22}. The shift operators of the cocharacters with non-negative pairings produce all these relations, including those for which some of the pairings \(a_j\) are negative.

\begin{corollary}\label{cor:toric-k-relations}
For every cocharacter \(d\) of \(T\) and every \(a\in R(T)_{\mathbb Q}\), we have
\[
D_0\kappa_{\mathbb{V}}^{T,K}\bigl(\Pi_d^+(1)\,a\bigr)=q^dD_0\kappa_{\mathbb{V}}^{T,K}\bigl(\Pi_d^-(1)\,a\bigr).
\]
Moreover, these relations generate the kernel of \(D_0\kappa_{\mathbb{V}}^{T,K}\) as a closed ideal in the completion of \cite[Definition~4.2]{GoWo-Qu22}, where the quantum product of \(Y\) is taken at the bulk parameter \(\xi_0\).
\end{corollary}
\begin{proof}
We choose a positive multiple \(b\) of \(b_0\) such that \(\langle\mu_j,b+d\rangle\geq0\) for all \(j\). Comparing the exponents of each \(A_j\), we find that \(\Pi_{b+d}^+(1)\,\Pi_d^-(1)=\Pi_b^+(1)\,\Pi_d^+(1)\). We multiply this identity by \(a\) and apply \(D_0\kappa_{\mathbb{V}}^{T,K}\). By Proposition~\ref{prop:toric-k-rotating-shift} at \(v=1\), for the cocharacters \(b+d\) and \(b\), we obtain
\[
q^{b+d}D_0\kappa_{\mathbb{V}}^{T,K}\bigl(\Pi_d^-(1)\,a\bigr)=q^bD_0\kappa_{\mathbb{V}}^{T,K}\bigl(\Pi_d^+(1)\,a\bigr).
\]
Cancelling the monomial \(q^b\), which is allowed by the conventions of \S\ref{s:coefficients}, proves the formula. The statement about the kernel now follows from the presentation theorem of \cite[Theorems~1.2 and~4.4]{GoWo-Qu22}.
\end{proof}

\begin{remark}\label{rem:toric-k-completion}
The statement about the kernel in Corollary~\ref{cor:toric-k-relations} refers to the completed ideal and to the extension of the linearised quantum Kirwan map to the completion. For a free quotient, the filtration of \cite[Definition~4.2(a)]{GoWo-Qu22} is by the multiples of the products \(\prod_jA_j^{l_j}\) with \(l_j\geq0\), over the Novikov ring which is used there. One first forms the completion over the lattice of the effective Novikov exponents, and then allows the multiplication by the monomials \(q^\gamma\), and the two steps cannot be exchanged. For instance, for the projective space of Example~\ref{ex:toric-k-projective} below, over a ring in which \(q\) is already invertible, in a completion with respect to the powers of \(A\) alone the element \(A^{r+1}-q\) would be a unit.
\end{remark}

The same cancellation gives a relation with the rotation character. For every cocharacter \(d\) of \(T\) and every \(a\in R(T)_{\mathbb Q}[v^{\pm1}]\), we have
\[
D_0\widehat\kappa_{\mathbb{V}}^{T,K}\bigl(\Pi_d^+(v)\,\Phi_d^{-1}(a)\bigr)
=q^dD_0\widehat\kappa_{\mathbb{V}}^{T,K}\bigl(\Pi_d^-(v)\,a\bigr).
\]
Indeed, \(\Phi_b^{-1}\) sends \(U_j^{-1}\) to \(v^{\langle\mu_j,b\rangle}U_j^{-1}\), and joining the ranges of the exponents in each coordinate we find that
\[
\Pi_b^+(v)\,\Phi_b^{-1}\bigl(\Pi_d^+(v)\bigr)=\Pi_{b+d}^+(v)\,\Phi_{b+d}^{-1}\bigl(\Pi_d^-(v)\bigr)
\]
for \(b\) as in the proof of Corollary~\ref{cor:toric-k-relations}. Multiplying by \(\Phi_{b+d}^{-1}(a)\) and applying Proposition~\ref{prop:toric-k-rotating-shift} to \(b\) and to \(b+d\), we obtain the formula. Because of the semilinear operator \(\Phi_d^{-1}\), this is an identity between the values of \(D_0\widehat\kappa_{\mathbb{V}}^{T,K}\) on two classes, and not a relation in a ring. At \(v=1\) it becomes the relation of Corollary~\ref{cor:toric-k-relations}.

\subsection{Residual shifts}\label{ss:toric-k-residual-coordinates}

Let \(H=(\mathbb C^\times)^m\) be the torus of the coordinates of the Cox presentation, which acts on \(\mathbb{V}\), and on \(Y\) through the residual torus \(H/T\), as in \S\ref{s:toric-shifts}. Let \(\eta=(a_1,\ldots,a_m)\) be a seminegative cocharacter of \(H\), and let \(\bar\eta\) denote its image in \(H/T\). Every cocharacter of \(H/T\) has such a lift. The generators of the rays of a maximal cone form a basis of the lattice of the cocharacters of \(H/T\), so every cocharacter of \(H/T\) has a lift to \(H\), and adding a large multiple of \(b_0\) to a lift makes all its coordinates non-negative. Let \(\Delta_\eta\) be the class of \eqref{eq:residual-reference} for the lift \(\eta\), which is computed in \S\ref{ss:toric-residual-divisors}. We deduce the relation between the shift operators of \(\mathbb{V}\) and of \(Y\) from the relation for a projective completion of \(\mathbb{V}\).

\begin{theorem}\label{thm:toric-k-residual}
Let \(\eta\) be a seminegative cocharacter of \(H\), let \(\tau\) be a formal bulk parameter with coefficients in \(K^0_{T\times H}(\mathbb{V})_{\mathbb Q}\) and with zero constant term in the bulk variables, and let \(\xi=\widehat\kappa_{\mathbb{V}}^{T,K}(\tau)\). Then, for every \(a\) in the completion of \(K^0_{T\times H}(\mathbb{V})_{\mathbb Q}[v^{\pm1}]\), we have
\[
D_\tau\widehat\kappa_{\mathbb{V}}^{T,K}\bigl(\mathbb S^{\mathbb{V},K}_\eta(\tau)a\bigr)
=q^{\Delta_\eta}\,\mathbb S^{Y,K}_{\bar\eta}(\xi)
\bigl(D_\tau\widehat\kappa_{\mathbb{V}}^{T,K}(a)\bigr),
\]
where the shift operators are defined as in \S\ref{s:quantum-k}, with \(H\) in the role of \(T'\), and where \(H\) acts on \(Y\) through \(H/T\).
\end{theorem}
\begin{proof}
We apply Theorem~\ref{thm:k-residual} to the projective completion \(\overline{\mathbb{V}}=\mathbb P(\mathbb C\oplus\mathbb{V})\), the space of the lines in \(\mathbb C\oplus\mathbb{V}\), where \(T\) and \(H\) act trivially on the summand \(\mathbb C\), and we then extract the part of the resulting identity which does not involve the boundary \(\mathbb P(\mathbb{V})\). Let \(s_0\) denote the invariant section of \(\mathcal O_{\overline{\mathbb{V}}}(1)\) defined by the projection to the summand \(\mathbb C\), whose zero divisor is the boundary. We polarise \(\overline{\mathbb{V}}\) by \(\mathcal O_{\overline{\mathbb{V}}}(\ell)\otimes\mathbb C_\theta\) with \(\ell\) large. Then the semistable locus of \(\overline{\mathbb{V}}\) is \(\mathbb{V}^{\operatorname{ss}}\). Indeed, as in the proof of Proposition~\ref{prop:toric-seidel-properness}, the character \(\theta/\ell\) tends to zero, the convex hull of the weights of the non-zero coordinates of a point of the boundary has positive distance from zero because the weights lie in an open half-space, and on \(\mathbb{V}\) the numerical criterion is the cone criterion for \(\theta\) when \(\ell\) is large. By homotopy invariance, the class \(a\) and the coefficients of \(\tau\) lie in the representation ring of \(T\times H\), and we extend them to \(\overline{\mathbb{V}}\) by pull-back from a point, coefficient by coefficient in the Novikov variable, the rotation character, and the bulk variables.

We define the \emph{boundary degree} of a curve class as its degree with respect to the equivariant line bundle \(\mathcal O_{\overline{\mathbb{V}}}(1)\), or with respect to the associated line bundle on the Seidel space of \(\overline{\mathbb{V}}\). We first consider the affine gauged maps to \(\overline{\mathbb{V}}\). On a transition component the pull-back of \(s_0\) is non-zero at the pole, so the boundary degree is non-negative. On a component which is mapped to the quotient, \(s_0\) vanishes nowhere. On a bubble with zero scaling the gauge bundle is trivial, and the boundary degree is non-negative because \(\mathcal O_{\overline{\mathbb{V}}}(1)\) is nef. Hence an affine gauged map of boundary degree zero takes values in \(\mathbb{V}\), because its root marking is mapped to \(\mathbb{V}\), and a component of boundary degree zero which meets \(\mathbb{V}\) is contained in \(\mathbb{V}\). This also holds for the maps without finite markings. The obstruction theories restrict to the open substack of such maps, so the parts of boundary degree zero of the affine series of \(\overline{\mathbb{V}}\) and of its derivative are the affine series of \(\mathbb{V}\) and its derivative. On the quotient \(Y\), the section \(s_0\) trivialises the line bundle, and every curve class has boundary degree zero.

Next we consider the sections. The Seidel space \(E_\eta(\overline{\mathbb{V}})\) is the bundle of the lines in \(\mathcal O_{\mathbb P^1}\oplus\bigoplus_j\mathcal O_{\mathbb P^1}(-a_j)\), and its relative hyperplane line bundle is nef, because the dual of this vector bundle is generated by global sections. The component \(F_{\min}\) of the fixed locus of \(\eta\) in \(\overline{\mathbb{V}}\) is the projectivisation of the subspace of weight zero, which contains the summand \(\mathbb C\), and the corresponding sections have boundary degree zero. Every section and every bubble in a fibre has non-negative boundary degree. Consider a stable section of boundary degree zero whose marking over \(\infty\) is mapped to \(\mathbb{V}_\infty\). The section \(s_0\) has no zero on the component which carries this marking, and the same argument at the nodes applies successively to the other components, so the stable section takes values in \(E_\eta(\mathbb{V})\). Conversely, every stable section of \(E_\eta(\mathbb{V})\) has boundary degree zero. The minimal section class of \(E_\eta(\overline{\mathbb{V}})\) restricts to the section class of \(E_\eta(\mathbb{V})\), which is unique because \(\mathbb{V}\) is contractible. When there are further markings, the evaluation of these sections at \(\infty\) is proper over \(\mathbb{V}\), being the restriction to boundary degree zero of the proper evaluation for \(\overline{\mathbb{V}}\).

Every stable map to \(\overline{\mathbb{V}}\) of boundary degree zero is constant, so after the restriction to an outgoing marking in \(\mathbb{V}\), the correspondences defined by such maps, including those in the inverse of the quantum metric of \(\overline{\mathbb{V}}\), are the correspondences of \(\mathbb{V}\). On the spaces of sections identified above, the lifts of the bulk classes restrict to their lifts for \(\mathbb{V}\). It follows that the part of boundary degree zero of the shift operator of \(\overline{\mathbb{V}}\), restricted to \(\mathbb{V}\), is \(\mathbb S^{\mathbb{V},K}_\eta(\tau)\).

All the series in the identity of Theorem~\ref{thm:k-residual} for \(\overline{\mathbb{V}}\) have non-negative boundary degrees, before the multiplication by the monomials \(q^\gamma\) is allowed. Hence taking the part of boundary degree zero commutes with composition, with the formal inverse of the Maurer-Cartan map, and with the inversion of the quantum metrics. In particular, it sends the bulk parameter of the quotient for \(\overline{\mathbb{V}}\) to \(\xi\). The reference section of \(E_{\bar\eta}(Y)\) lifts to the semistable locus, so it has boundary degree zero, as does the reference section of \(E_\eta(\overline{\mathbb{V}})\). Under the inclusion of \(\mathbb{V}\), the gauged degrees of \(\mathbb{V}\) are identified with the classes of boundary degree zero in \(H_2^T(\overline{\mathbb{V}})\), by the equivariant projective bundle formula, since \(\mathcal O_{\overline{\mathbb{V}}}(1)\) has degree one on a line of \(\overline{\mathbb{V}}\) and is trivial on \(\mathbb{V}\). Thus the monomial of the reference classes in the identity for \(\overline{\mathbb{V}}\) restricts to \(q^{\Delta_\eta}\). Taking the part of boundary degree zero of the identity for \(\overline{\mathbb{V}}\), we obtain the theorem for \(a\) in the representation ring, and the general case follows by linearity over the Novikov ring and by continuity.
\end{proof}

We make the theorem explicit for the rotations of the coordinates. Let \(e_i\) be the \(i\)-th standard basis cocharacter of \(H\), whose image \(\bar e_i\) is the primitive generator of the \(i\)-th ray, and let \(\lambda_i\) denote the \(i\)-th coordinate character of \(H\), with class \(e^{\lambda_i}\) in the representation ring of \(H\).

\begin{corollary}\label{prop:toric-k-coordinate-shift}
Let \(\widehat\xi_0=\widehat\kappa_{\mathbb{V}}^{T,K}(0)\). Then, for every \(a\) in the completion of \(K^0_{T\times H}(\mathbb{V})_{\mathbb Q}[v^{\pm1}]\), we have
\[
D_0\widehat\kappa_{\mathbb{V}}^{T,K}\!\left(\bigl(1-U_i^{-1}e^{-\lambda_i}\bigr)\Phi_{e_i}^{-1}(a)\right)
=\mathbb S^{Y,K}_{\bar e_i}(\widehat\xi_0)\bigl(D_0\widehat\kappa_{\mathbb{V}}^{T,K}(a)\bigr),
\]
where \(\Phi_{e_i}^{-1}\) fixes the characters of \(T\) and sends \(e^{\lambda_j}\) to \(v^{-\delta_{ij}}e^{\lambda_j}\). In particular, let \(s_{\bar e_i}^{Y,K}(\xi_0)\) denote the class obtained from \(\mathbb S^{Y,K}_{\bar e_i}(\widehat\xi_0)(1)\) by specialising \(v=1\) and then forgetting the equivariance for \(H\), where the section correspondence is formed with the \(H\)-equivariant bulk parameter before the equivariance is forgotten. Then
\[
D_0\kappa_{\mathbb{V}}^{T,K}(A_i)=s_{\bar e_i}^{Y,K}(\xi_0).
\]
\end{corollary}
\begin{proof}
The \(i\)-th coordinate line has the character \(U_ie^{\lambda_i}\) for \(T\times H\). For the cocharacter \(e_i\), this line is the only normal direction of the space of sections of \(E_{e_i}(\mathbb{V})\), and the corresponding line bundle \(\mathcal O_{\mathbb P^1}(-1)\) has no first cohomology, so the computation in the proof of Proposition~\ref{prop:toric-k-rotating-shift} gives \(\mathbb S^{\mathbb{V},K}_{e_i}(0)a=(1-U_i^{-1}e^{-\lambda_i})\Phi_{e_i}^{-1}(a)\). As in \S\ref{ss:toric-residual-divisors}, a vector with \(x_i=0\) whose other coordinates are non-zero is stable, and its image lies in the dense orbit of the toric divisor \(D_i\). The rotation of the \(i\)-th coordinate fixes this vector and its image, and it contracts the dense orbit of \(Y\) to \(D_i\). Hence both reference section classes are represented by this vector with the trivial gauge bundle, and \(\Delta_{e_i}=0\). The first identity now follows from Theorem~\ref{thm:toric-k-residual}. For the second, we take \(a=1\) and use the fact that \(D_0\kappa_{\mathbb{V}}^{T,K}\) preserves the unit.
\end{proof}

It follows that the classes \(s_{\bar e_i}^{Y,K}(\xi_0)\) satisfy the relations of Corollary~\ref{cor:toric-k-relations}, for the quantum product of \(Y\) at \(\xi_0\). Their terms of degree zero are the structure sheaves of the toric divisors, by the exact sequence of the divisor \(D_i\) on \(Y\).

\subsection{Projective space and the first Hirzebruch surface}

\begin{example}\label{ex:toric-k-projective}
Let \(T=\mathbb C^\times\) act on \(\mathbb{V}=\mathbb C^{r+1}\) by scalar multiplication, with \(r\geq1\), so that \(Y=\mathbb P^r\). Let \(U\in R(T)\) be the class of the identity character, let \(A=1-U^{-1}\), and let \(\gamma\in H_2(\mathbb P^r;\mathbb Z)\) denote the class of a line. For the cocharacter \(d=1\) we have \(\Pi_1^+(v)=A^{r+1}\) and \(\Phi_1^{-1}(U)=v^{-1}U\). In this presentation \(\xi_0=0\), and the class \([\mathcal O_{\mathbb P^{r-1}}]=1-[\mathcal O_{\mathbb P^r}(-1)]\) of the structure sheaf of a hyperplane satisfies
\[
[\mathcal O_{\mathbb P^{r-1}}]^{\star(r+1)}=q^{\jmath_*\gamma}\,1,
\]
where \(\star\) is the small quantum product \cite[Example~1.3 and \S 4]{GoWo-Qu22}. For the cocharacter \(d=2\), the value of the shift operator on the unit already depends on the rotation character, namely \(\Pi_2^+(v)=\bigl((1-U^{-1})(1-vU^{-1})\bigr)^{r+1}\).
\end{example}

\begin{example}\label{ex:toric-k-blowup}
Let \(T=(\mathbb C^\times)^2\) act on \(\mathbb{V}=\mathbb C^4\) as in Example~\ref{ex:toric-shift-fone}, that is, with the weights \((1,0),(1,0),(1,1),(0,1)\) and with \(\theta=(2,1)\). Then \(Y\) is the first Hirzebruch surface, and the projection to \([x_1:x_2]\) is its ruling. We have \(A_1=A_2\) and \(A_3=A_1+A_4-A_1A_4\). The divisors \(x_1=0\) and \(x_2=0\) are fibres, whilst \(x_4=0\) is a section on which the line bundle of the character \((0,1)\) has degree \(-1\), because \(x_3\) trivialises the line bundle of the character \((1,1)\) on it. The classes of a fibre of the ruling and of the exceptional section are therefore the cocharacters \(f=(0,1)\) and \(e=(1,-1)\). The pairings of the weights with \(f\) are \((0,0,1,1)\), and those with \(e\) are \((1,1,0,-1)\). Thus the relations of Corollary~\ref{cor:toric-k-relations} for \(f\) and for \(e\) are
\[
 A_3A_4=q^f,\qquad A_1^2=q^eA_4,
\]
where the products become quantum products at \(\xi_0\) after the application of \(D_0\kappa_{\mathbb{V}}^{T,K}\). The second relation is obtained from the cocharacters \(f\) and \(e+f=(1,0)\), which have non-negative pairings with the weights. We have \(\Pi_f^+(1)=A_3A_4\) and \(\Pi_{e+f}^+(1)=A_1^2A_3\), so that \(A_4\,\Pi_{e+f}^+(1)=A_1^2\,\Pi_f^+(1)\), and only the monomial \(q^f\) is cancelled.
\end{example}

\bibliographystyle{alpha}
\bibliography{kir_seidel}
\end{document}